\documentclass[11pt,reqno]{amsart}
\usepackage[a4paper,margin=1.05in]{geometry}
\usepackage[T1]{fontenc}
\usepackage[utf8]{inputenc}
\usepackage{lmodern}
\usepackage{mathrsfs}
\usepackage{amsmath,amssymb,amsthm,mathtools}
\usepackage{enumitem}
\usepackage{booktabs,longtable,array}
\usepackage{xcolor}
\usepackage[colorlinks=true,linkcolor=blue!50!black,citecolor=blue!50!black,urlcolor=blue!50!black]{hyperref}
\newtheorem{theorem}{Theorem}[section]
\newtheorem{lemma}[theorem]{Lemma}
\newtheorem{proposition}[theorem]{Proposition}
\newtheorem{corollary}[theorem]{Corollary}
\theoremstyle{definition}
\newtheorem{definition}[theorem]{Definition}
\newtheorem{remark}[theorem]{Remark}
\newtheorem{example}[theorem]{Example}
\numberwithin{equation}{section}

\newcommand{\F}{\mathbb F}

\newcommand{\Z}{\mathbb Z}
\newcommand{\Q}{\mathbb Q}

\newcommand{\val}{\operatorname{val}}
\newcommand{\mult}{\operatorname{mult}}
\newcommand{\ms}{\operatorname{ms}}
\newcommand{\eu}{\operatorname{eu}}

\newcommand{\End}{\operatorname{End}}
\newcommand{\Hom}{\operatorname{Hom}}

\newcommand{\GL}{\mathrm{GL}}
\newcommand{\Gr}{\mathrm{Gr}}

\newcommand{\rk}{\operatorname{rk}}
\newcommand{\coeff}{\operatorname{coeff}}

\newcommand{\Kr}{\operatorname{Kr}}                   

\newcommand{\Lgr}{\Lambda^{\mathrm{gr}}}              
\newcommand{\Vgr}{\mathcal V^{\mathrm{gr}}}           
\newcommand{\bza}{\mathsf a}                          
\newcommand{\bzb}{\mathsf b}

\newcommand{\sH}{\mathsf H}                           
\newcommand{\sP}{\mathsf P}                           
\newcommand{\sY}{\mathsf Y}                           
\newcommand{\sV}{\mathsf V}
\newcommand{\sW}{\mathsf W}
\newcommand{\sE}{\mathsf E}

\newcommand{\sm}{\mathsf m}                           
\newcommand{\Tan}{\operatorname{Tan}}

\newcommand{\wt}{\operatorname{wt}}

\newcommand{\cI}{\mathcal I}
\newcommand{\cQ}{\mathcal Q}
\newcommand{\cC}{\mathcal C}

\newcommand{\cJ}{\mathcal J}

\newcommand{\LL}{\mathbb L}

\newcommand{\Fl}{\operatorname{Fl}}

\newcommand{\Spec}{\operatorname{Spec}}

\newcommand{\gauss}[2]{\genfrac{[}{]}{0pt}{}{#1}{#2}}

\allowdisplaybreaks[2]
\newcommand{\Quot}{\operatorname{Quot}}
\newcommand{\InvGr}{\operatorname{InvGr}}
\newcommand{\Tot}{\operatorname{Tot}}
\newcommand{\daff}{d_{\mathrm{aff}}}
\newcommand{\Sym}{\mathrm{Sym}}
\newcommand{\MS}{\underline\mu}
\title[Motivic classes and elliptic Hall operators]{Motivic polynomiality and elliptic Hall operators for plane branches}
\author{Alexei Oblomkov}
\address{
A.~Oblomkov\\
Department of Mathematics and Statistics\\
University of Massachusetts at Amherst\\
Lederle Graduate Research Tower\\
710 N. Pleasant Street\\
Amherst, MA 01003 USA
}

\subjclass[2020]{14C05, 14H20, 14M15, 14G15, 05E05}
\keywords{Plane branch, Quot scheme, Grothendieck ring of varieties, equisingularity, affine Springer fibre, elliptic Hall algebra, graded module}
\hypersetup{pdftitle={Motivic polynomiality and elliptic Hall operators for plane branches},pdfsubject={Motivic lattice and flag series, elliptic Hall operators, and equisingular invariance}}

\begin{document}
\begin{abstract}
Let $A\subseteq O=k[[t]]$ be a split plane branch over a field.
We prove that the Grothendieck classes of generating $A$-submodules
of $O^r$, their invariant chains, and their admissible flags are
integral polynomials in the affine-line class, determined by the
multiplicity sequence and the discrete moduli data. An explicit
formula in elliptic Hall slope operators computes these polynomials
from the Gaussian flag characteristic of the smooth branch. It
retains colength and flag length and holds in the ordinary
Grothendieck ring without localization.


\end{abstract}

\maketitle
\setcounter{tocdepth}{1}
\tableofcontents

\section{Introduction}\label{sec:introduction}

Let $A$ be a split plane branch with normalization $O=k[[t]]$.
We compute the Grothendieck classes of finite-colength
$A$-submodules generating $O^n$, their invariant chains, and their
admissible flags. These classes are integral polynomials in the
affine-line class. The polynomials depend only on the multiplicity
sequence and the rank, and for chains
$L^0\supseteq\cdots\supseteq L^r=uL^0$ also on the chain type and
on $\operatorname{val}u$. An explicit elliptic Hall formula computes
them and retains both colength and flag length.

The proof is a geometric recursion along quadratic transforms.
Saturation sends a lattice to a lattice over the transformed branch,
and we describe its fibre in two stages, first by an associated graded
chain and then by a generating subspace in degree zero. A relative
incidence identity then expresses the classes of subspaces with a given
profile in terms of invariant flags. Since these flags are chains for
the transformed branch, the construction can be iterated.

This recursion already establishes polynomiality. To identify the
transfer itself, we pass to a homogeneous regular semisimple family.
There the branch-permutation character determines the operator, and
the homogeneous affine Springer formula expresses it in elliptic Hall
terms. Iterating from the smooth branch then gives the main identity.

\subsection{The main results}

Let $k$ be a field, $O=k[[t]]$, and let
$A=k[[u,w]]\subseteq O$ have finite codimension. We call such an
$A$ a \emph{split plane branch}. Its normalization is the specified
$O$, and its residue field is $k$. We write
\[
 \delta_A=\dim_k(O/A),\qquad
 \ms(A)=(\mu_0,\mu_1,\ldots)
\]
for its delta invariant and the sequence of multiplicities under
successive quadratic transforms. The sequence is continued by $1$'s
after the transform is smooth.

For $n\ge1$ and $c\ge0$, let $E_A^c(O^n)$ be the finite-type scheme
of $A$-stable lattices $L\subseteq O^n$ satisfying
\[
 OL=O^n,\qquad \dim_k(O^n/L)=c.
\]
We call $OL=O^n$ the \emph{generating condition}, or
\emph{standardness}, and we give the construction over arbitrary test
algebras in Section~\ref{sec:preliminaries}. Throughout, we work in
$K_0(\operatorname{Var}_k)$ with its usual scissor relations, and we write
$[X]=[X_{\mathrm{red}}]$ and $\mathbb L=[\mathbb A^1_k]$.
We neither localize this coefficient ring nor complete it by dimension,
and the Quot generating series lives in the formal power series in $T$
over it. We write $Q$ for a formal Lefschetz variable and $T$ for
colength, so that motivic formulas are obtained by evaluating $Q=\mathbb L$.

\begin{theorem}[Motivic polynomiality for generating lattices]\label{thm:main}\label{mot:main}
For every multiplicity sequence $\MS$ of a split plane branch and
every $n\ge1$, there is a polynomial
\[
 \mathcal P_{\MS,n}(Q,T)
 =\sum_{c\ge0}P_{\MS,n,c}(Q)T^c\in\mathbb Z[Q,T]
\]
such that, over every field $k$ and for every split plane branch $A$
with $\ms(A)=\MS$,
\begin{equation}\label{eq:intro-main}
 \sum_{c\ge0}[E_A^c(O^n)]T^c
 =\mathcal P_{\MS,n}(\mathbb L,T).
\end{equation}
We set $\delta(\MS)=\sum_{j\ge0}\binom{\mu_j}{2}$.
The polynomial has constant term $1$ in $T$, and its degree and leading
coefficient are
\[
 \deg_T\mathcal P_{\MS,n}=n\delta(\MS),\qquad
 [T^{n\delta(\MS)}]\mathcal P_{\MS,n}=Q^{n^2\delta(\MS)}.
\]

The polynomials are computed by the finite recursion of
Section~\ref{sec:algorithm}.
\end{theorem}

Let $Q_A^\ell(O^n)$ denote the reduced punctual Quot variety of
$A$-submodules of $O^n$ of colength $\ell$, without a generating
condition. Its reduced finite model is defined in
Section~\ref{sec:quot-springer}. Saturation by $O$ relates these
varieties to the generating loci and gives the following series.

\begin{theorem}[Normalization-module Quot series]\label{thm:quot}
In $K_0(\operatorname{Var}_k)[[T]]$ we have
\begin{equation}\label{eq:intro-quot}
 \sum_{\ell\ge0}[Q_A^\ell(O^n)]T^\ell
 =\frac{\mathcal P_{\ms(A),n}(\mathbb L,T)}
        {\prod_{i=0}^{n-1}(1-\mathbb L^iT)}.
\end{equation}
The denominator is inverted as a formal power series with constant
term $1$.
\end{theorem}

\subsection{The elliptic Hall formula}\label{sub:intro-eha}

The elliptic Hall formula assigns an operator to each Euclidean
block of the branch and applies their composite to the characteristic
of the smooth branch. A third variable $a$ records admissible-flag
length. Throughout this subsection we set $\MS=\ms(A)$.

Let us choose a complete geometric block word
$\mathcal W=((e_\ell,d_\ell;g_\ell))_{\ell=1}^s$ of the branch
as in Definition~\ref{jpre:complete-block-word}. It records a sequence
of frames and block transforms ending at a smooth frame whose first
parameter has valuation one. We write $D=g_0$ for the initial frame
valuation. Then $e_\ell g_\ell=g_{\ell-1}$ and $g_s=1$.

Let $\Sym=\mathbb Z[e_1,e_2,\ldots]$ be the integral ring of
symmetric functions. 
We use the
elliptic Hall slope alphabet $X^{d,e}_{q,t}$ in
\cite[\S2.1]{KO26}. For positive coprime $e,d$, we define
\[
 \mathsf E_{e,d}^{Q,T}(f)
 =\left.(f[-(1-q)(1-t)X^{d,e}_{q,t}]\cdot1)
   \right|_{q=Q^{-1},\ t=T}.
\]
Here the slope element $f[-(1-q)(1-t)X^{d,e}_{q,t}]$ acts on the
vacuum $1$ in the Fock representation.
Section~\ref{sub:intro-operator-strategy} explains this construction
in more detail.
For the chosen word we set
\[
 \begin{split}
 \mathsf E_{\mathcal W}^{Q,T}
 &=\mathsf E_{e_1,d_1}^{Q,T}\circ\cdots\circ
       \mathsf E_{e_s,d_s}^{Q,T},\\
 \Delta_{e,d}(N)&=\frac{edN^2-(e+d-1)N}{2},\qquad
 B_r(\mathcal W)=\binom r2+\sum_\ell\Delta_{e_\ell,d_\ell}(rg_\ell).
 \end{split}
\]
The innermost transformation, on the right, acts first. The
terminal smooth characteristic is the Gaussian symmetric function
\[
 \widetilde h_r[Y;Q]=(Q;Q)_r h_r\!\left[\frac{Y}{1-Q}\right],
 \qquad (Q;Q)_r=\prod_{i=1}^r(1-Q^i).
\]

Let $\epsilon_a:\Sym\longrightarrow\mathbb Z[a]$ be the algebra
homomorphism determined by $\epsilon_a(e_j)=1+a$ for every $j>0$.
In \eqref{eq:intro-eha-formula} it is applied after extension of
scalars to $\mathbb Q(Q,T)$.

\begin{theorem}[Motivic elliptic Hall formula]\label{thm:intro-eha}
For a split plane branch $A$ and every rank $r\geq1$, the expression
\begin{equation}\label{eq:intro-eha-formula}
 \mathcal P_{\MS,r}(Q,T,a)
 =\frac{Q^{B_r(\mathcal W)}\epsilon_a\!\left(
      \mathsf E_{\mathcal W}^{Q,T}
       (\widetilde h_r[Y;Q^{-1}])\right)}
       {\prod_{i=0}^{r-1}(1+aQ^i)}
\end{equation}
is an element of $\mathbb Z[Q,T,a]$. Its specialization at $a=0$
is the generating-lattice polynomial of Theorem~\ref{thm:main}, so
\begin{equation}\label{eq:intro-eha-motive}
 [E_A^c(O^r)]
 =\left.[T^c]\left(
 Q^{B_r(\mathcal W)}\epsilon_0\!\left(
 \mathsf E_{\mathcal W}^{Q,T}
   (\widetilde h_r[Y;Q^{-1}])\right)\right)
 \right|_{Q=\mathbb L}.
\end{equation}

More generally, for the admissible-flag loci
$\mathcal Z_{A,r}^{c,m}$ defined in Section~\ref{sec:admissible-flags},
\[
 \sum_{c,m}[\mathcal Z_{A,r}^{c,m}]T^ca^m
 =\mathcal P_{\ms(A),r}(\mathbb L,T,a).
\]
If $m_A=\operatorname{mult}(A)$ is invertible in $k$, the Puiseux
characteristic $(m_A;\beta_1,\ldots,\beta_h)$ gives the complete
word of Lemma~\ref{jpre:puiseux-frames}. With $\beta_0=0$ and
initial valuation $D=m_A$, its exponent is
\[
 B_r(\mathcal W_{\mathrm{Puiseux}})
 =r^2\delta_A+(m_A+\beta_h)\binom r2.
\]
\end{theorem}

Theorem~\ref{thm:intro-eha} is proved as
Theorem~\ref{thm:motivic-elliptic-hall}.
The comparison is made one block at a time. Its central identity is
\begin{equation}\label{eq:intro-eha-block}
 \mathsf T_{e,d,N}(Q,T)
 =Q^{\Delta_{e,d}(N)}\omega_{\mathrm{sym}}
        \mathsf E_{e,d}^{Q,T}\omega_{\mathrm{sym}},
\end{equation}
where $\mathsf T_{e,d,N}$ is the universal geometric transfer of one
block, described in Section~\ref{sub:intro-operator-strategy}, and
$\omega_{\mathrm{sym}}$ interchanges elementary and complete
symmetric functions.

The geometric polynomiality theorem is proved independently of the
character formulas used in this comparison.
Theorem~\ref{thm:intro-eha}
uses three external inputs. These are the parahoric monodromy and
character formulas of Boixeda Alvarez--Hameister--Ma
\cite[Proposition~5.2 and Corollary~5.23]{BAHM26}, their
identification with an elliptic Hall expression by Kim--Oh
\cite[Theorem~A, (1.2), and (2.5)]{KO26}, and the affine-paving
theorem of Goresky--Kottwitz--MacPherson \cite[Theorem~0.2]{GKM},
which supplies purity.
Lemma~\ref{lem:positive-parahoric-character} checks that this paving
restricts to the positive loci of fixed colength, and
Section~\ref{sec:full-weighted-operator} states the precise inputs.
Section~\ref{sub:intro-operator-strategy} explains the two alphabets,
the normalization shifts, and the comparison of lattice conventions.


Over a finite field, applying the point-count homomorphism gives the
same universal polynomials evaluated at $q$. Over $\mathbb C$, applying
the compactly supported Hodge--Deligne realization gives
\[
 \mathbb E_c(E_A^c(O^n);x_H,y_H)=P_{\ms(A),n,c}(x_Hy_H).
\]

Our results concern classes of reduced varieties.
Throughout, the ambient module is the normalization
module $O^n$. We do not address the corresponding problem for
$\Quot_A(A^n)$, which includes $\operatorname{Hilb}(A)$ in rank one.

\subsection{First examples and boundary coefficients}\label{sub:intro-examples}

We begin with the simplest examples. The following rank-one
generating polynomials hold over every field.
\begin{center}
\renewcommand{\arraystretch}{1.25}
\begin{tabular}{@{}lll@{}}
\toprule
$A$ & $\delta_A$ & $\mathcal P_{\ms(A),1}(Q,T)$ \\
\midrule
$k[[t^2,t^3]]$ & $1$ & $1+QT$ \\
$k[[t^2,t^5]]$ & $2$ & $1+QT+Q^2T^2$ \\
$k[[t^3,t^4]]$ & $3$ & $1+(Q+Q^2)T+Q^2T^2+Q^3T^3$ \\
\bottomrule
\end{tabular}
\end{center}
The first two belong to the family $A_s=k[[t^2,t^{2s+1}]]$,
with $\mathcal P_{\ms(A_s),1}(Q,T)=\sum_{c=0}^sQ^cT^c$.
The third has two affine cells at colength one.
Section~\ref{sec:examples} gives explicit coordinates.

The colength-one and maximal-colength coefficients have uniform
geometric descriptions in every rank.
If $m=\operatorname{mult}(A)$, then
\[
 P_{\ms(A),n,1}(Q)=\sum_{j=n}^{mn-1}Q^j,
 \qquad
 P_{\ms(A),n,n\delta_A}(Q)=Q^{n^2\delta_A}.
\]
The first formula comes from
$(E_A^1(O^n))_{\mathrm{red}}\simeq
\mathbb P^{mn-1}\setminus\mathbb P^{n-1}$. The second comes from
the scheme isomorphism
$E_A^{n\delta_A}(O^n)\simeq\mathbb A^{n^2\delta_A}$.
Propositions~\ref{ex:colength-one} and~\ref{ex:max-colength}
prove these descriptions directly in conductor coordinates.

The same elementary family illustrates the reduction convention through
the isomorphism
\[
 E_{A_s}^1(O)\simeq\operatorname{Spec}k[a,b]/(b^s).
\]
Its class is $\mathbb L$ for every $s\ge1$, although its
infinitesimal structure varies with $s$
\textup{(Proposition~\ref{ex:nonreduced-line})}.

The elliptic Hall formula reproduces the first row of the table and
refines it by admissible-flag length.

\begin{example}[The cusp]\label{ex:intro-cusp}
Let $A=k[[t^2,t^3]]$ and $r=1$. The frame $(t^2,t^3)$ gives the
single block $(2,3)_1$, with $D=2$
\textup{(Example~\ref{jpre:cusp-words})}. Thus
$B_1(\mathcal W)=\Delta_{2,3}(1)=1$, and the smooth characteristic
is $\widetilde h_1[Y;Q^{-1}]=e_1$. To evaluate the operator, we use
the second word $(1,1)_2(2,1)_1$ of Example~\ref{jpre:cusp-words}.
By \cite[Proposition~3.3.4 and (35)]{BHMPS}, the slope element
$e_1[-(1-q)(1-t)X^{1,2}_{q,t}]$ acts as the coefficient of $z^{-2}$
in the vertex operator $D(z)$, and
$D(z)\cdot1=\sum_{a\ge0}e_a[X]z^{-a}$. Hence
$\mathsf E_{2,1}^{Q,T}(e_1)=e_2$. The modified Macdonald polynomials
of Section~\ref{sub:intro-operator-strategy} in degree two are
$\widetilde H_{(2)}=s_2+qs_{11}$ and $\widetilde H_{(1,1)}=s_2+ts_{11}$.
Since $e_2=(\widetilde H_{(2)}-\widetilde H_{(1,1)})/(q-t)$, we have
$\nabla_{q,t}e_2=s_2+(q+t)s_{11}$. The shear
\eqref{eq:elementary-word-shear} and
$\mathsf E_{1,1}^{Q,T}=\nabla_{Q^{-1},T}$ give
\[
 \mathsf E_{2,3}^{Q,T}(e_1)
 =\mathsf E_{1,1}^{Q,T}\bigl(\mathsf E_{2,1}^{Q,T}(e_1)\bigr)
 =s_2+(Q^{-1}+T)s_{11}.
\]
Since $\epsilon_a(s_2)=a(1+a)$ and $\epsilon_a(s_{11})=1+a$,
formula \eqref{eq:intro-eha-formula} becomes
\[
 \mathcal P_{\ms(A),1}(Q,T,a)
 =\frac{Q(1+a)(a+Q^{-1}+T)}{1+a}
 =1+QT+Qa.
\]
At $a=0$ this is the first entry of the table. The term $Qa$ is the
colength-zero boundary $\prod_{i=r}^{rm-1}(1+aQ^i)$ of
\eqref{eq:zero-colength-normalization}, with $r=1$ and $m=2$.
The second word has the exponent
$\Delta_{1,1}(2)+\Delta_{2,1}(1)=1$, the same as the first, and it
gives the same polynomial, as Corollary~\ref{cor:block-word-independence}
asserts for all complete words.
\end{example}

\subsection{The key steps of the proof}\label{sub:intro-strategy}
\label{sub:intro-incidence}

The recursion is formulated for ordinary lattice chains
$L^0\supseteq\cdots\supseteq L^r=uL^0$ in $O^n$, where
$L^0$ is generating, $n$ is the module rank, and $r$ is the chain length. A single
lattice would not give a closed recursion, since one step produces
invariant flags, which become chains for the next transform.

The following maps carry out this passage. In outline, Step~1
saturates the top lattice and sends a chain to its graded chain of
initial pieces, with affine fibres. Step~2 keeps the degree-zero piece
$W$ of that graded chain together with its Krylov profile. The
remaining graded data form a fixed graded Quot scheme with an affine
paving. Step~3 replaces the classes of profile loci by classes of
invariant flags, and these are chain classes for the transformed
branch. Step~4 identifies the resulting transfer on symmetric
functions.

\emph{Step 1. Saturation and initial chains.}
For a block transform $A\subseteq A_1=k[[\varpi,\omega]]$, the
saturation of the top lattice is $\Lambda=A_1L^0$. To construct
this operation in families, we choose $H$ large enough that
$t^HO\subseteq A$ and every chain term contains $t^HO^n$.
We set $U_H=O^n/t^HO^n$ and $B_{1,H}=A_1/t^HO$.
On the finite chain scheme $Z$, let
$\overline{\mathcal L}^{\,0}\subseteq U_H\otimes_k\mathcal O_Z$
be the tautological top subbundle. The multiplication map between
the finite-rank vector bundles is
\[
 m_{\mathrm{sat}}:B_{1,H}\otimes_k\overline{\mathcal L}^{\,0}
       \longrightarrow U_H\otimes_k\mathcal O_Z,
 \qquad b\otimes v\longmapsto bv.
\]

At a chain $L^\bullet$, its image is $A_1L^0/t^HO^n$.
Thus saturation colength $c_1$ corresponds to rank
$\sigma=nH-c_1$ of $m_{\mathrm{sat}}$.
 Let $Z_{c_1}$ be its exact rank-$\sigma$ locus, defined
by the vanishing of the $(\sigma+1)$-minors and the open condition
that some $\sigma$-minor is invertible.

Locally, the matrix then
reduces to an identity block of size $\sigma$ and zeros elsewhere.
Its image and cokernel are therefore vector bundles, so the image defines a
Grassmannian morphism and hence
\[
 \operatorname{sat}_{c_1}:Z_{c_1}\longrightarrow
       E_{A_1}^{c_1}(O^n),\qquad
 L^\bullet\longmapsto A_1L^0.
\]
This is the saturation morphism on an exact saturation stratum
\textup{(Lemma~\ref{jtrans:saturation})}.
Over a fixed saturation base $B=E_{A_1}^{c_1}(O^n)$, let $\Lambda$
be the universal lattice, put $V=\Lambda/\varpi\Lambda$, and let
$\Omega$ be the nilpotent endomorphism induced by $\omega$.


We filter each $L^j$ by $L^j\cap\varpi^i\Lambda$. An $A$-lattice
need not be stable under $\varpi$, so these are the intersections
with the filtration of its saturation. Under
$\operatorname{gr}_{\varpi}\Lambda=V[z]$, its initial pieces are
\[
 z^iM_i^j=
 \frac{(L^j\cap\varpi^i\Lambda)+\varpi^{i+1}\Lambda}
      {\varpi^{i+1}\Lambda}.
\]

To define the initial-chain morphism in families, each initial piece
$z^iM_i^j$ must be a subbundle of $z^iV$ of a prescribed rank
$\delta_i^j$, and its formation must commute with base change.
We impose these requirements by exact rank conditions on maps
between finite vector bundles.

Let us choose $h$ large enough that $\varpi^h\Lambda\subseteq L^r$, and set
$E=\Lambda/\varpi^h\Lambda$,
$F^i=\varpi^i\Lambda/\varpi^h\Lambda$, and
$\overline L^j=L^j/\varpi^h\Lambda$. The intersections are the
kernels of the explicit projection maps
\[
 p_i^j:\overline L^j\longrightarrow E/F^i,
 \qquad \ker p_i^j=\overline L^j\cap F^i.
\]

We impose exact rank $\sum_{a=0}^{i-1}\delta_a^j$ on every $p_i^j$.
Their kernels and successive quotients are then vector bundles.
The latter are rank-$\delta_i^j$ subbundles of
$F^i/F^{i+1}\simeq z^iV$. Moreover, pulling back the family and
then forming these kernels and quotients gives the same result as
pulling back the already constructed initial pieces. This is the
base-change compatibility needed for a morphism to a Grassmannian,
and subsequently for the relative affine-fibration theorem.
Constant dimensions on geometric fibres alone would not ensure it
over a nonreduced base.

The target
$Y_\delta(V,\Omega)$ parametrizes the entire graded chain
$M^j=\bigoplus_i z^iM_i^j$, with these ranks, stability under the
leading operators $u_0,w_0$ below, endpoint $M^r=u_0M^0$, and
generation $M_0^0+\Omega V=V$. It is a finite incidence scheme because
a uniform tail bound forces all sufficiently high pieces to be $V$.
Let $\mathcal X_\delta(\Lambda;u,w)$ be the scheme of chains
$L^\bullet$ in $\Lambda$ that satisfy these exact rank conditions,
$u,w$-stability, the endpoint condition $L^r=uL^0$, and generation.
The initial-chain map is the morphism
\[
 \rho_\delta:\mathcal X_\delta(\Lambda;u,w)
       \longrightarrow Y_\delta(V,\Omega),\qquad
 L^\bullet\longmapsto\operatorname{gr}_{\Lambda}L^\bullet.
\]

Theorem~\ref{rel:affine} identifies its fibres with the filtered
lifts of the graded chain and proves that it is Zariski locally a
product with $\mathbb A^{\daff(\delta)}$. The proof solves the
stability equations in increasing filtration degree.

\emph{Step 2. The degree-zero subspace and its profile.}
The next map retains $W=M_0^0\subseteq V$. Its profile records the
dimensions of the spaces
\[
 \Kr_{-1}(W)=0,\qquad
 \Kr_j(W)=W+\Omega W+\cdots+\Omega^jW\qquad(j\ge0).
\]
The filtration by these spaces comes from the relation between the
two leading multiplication operators
\[
 u_0=z^e(1+\Omega)^{-\bzb},\qquad
 w_0=z^d(1+\Omega)^{\bza},\qquad \bza e+\bzb d=1,
\]
which satisfy
\[
 w_0^e=u_0^d(1+\Omega),\qquad
 u_0^dW+w_0^eW=u_0^d(W+\Omega W).
\]
Thus the first two monomials of equal weighted degree already
produce $W+\Omega W$. More generally, the monomials of any fixed
weighted degree act, after an invertible common factor is removed,
by consecutive powers of $1+\Omega$. Their span is the corresponding
span of powers of $\Omega$, since the binomial change of powers is
unitriangular. Lemma~\ref{jstr:weighted-images} gives the exact
formula. This is why the proof uses the \emph{Krylov filtration}
$\Kr_\bullet(W)$. The graded constructions use the weighted
polynomial ring $S=k[x,y]$, whose variables $x,y$ have degrees $e,d$
and act by $u_0,w_0$, respectively. They encode the leading actions
of the original generators $u,w$.

If $W$ generates $V$ under $\Omega$, the successive increments
$\dim\Kr_j(W)-\dim\Kr_{j-1}(W)$ are weakly decreasing and sum to
$N$. They form a partition $\kappa'$, and its conjugate $\kappa$ is
the \emph{profile} of $W$, with
$\dim\Kr_j(W)=\sum_l\min(\kappa_l,j+1)$.
 For a matrix $B_0$
whose columns form a basis of $W$, the spaces $\Kr_j(W)$ are the
column spaces of the block Krylov matrices
$[B_0,\Omega B_0,\ldots,\Omega^jB_0]$
\cite[Definition~2.7
]{FLS}.

For a profile partition $\kappa$, let $Y_{\kappa,\delta}$ be the
locus where the degree-zero space has successive Krylov increments
$\kappa'$, and put
$\mathcal X_{\kappa,\delta}=\rho_\delta^{-1}(Y_{\kappa,\delta})$.
The two successive maps are
\[
 \mathcal X_{\kappa,\delta}
 \xrightarrow{\ \rho_\delta\ }Y_{\kappa,\delta}
 \xrightarrow{\ \operatorname{ev}_0\ }
 \mathcal G_{\kappa'}(V,\Omega),\qquad
 \operatorname{ev}_0(M^\bullet)=M_0^0.
\]
The second map is locally a product with a fixed graded Quot scheme,
whose affine paving supplies the second polynomial factor in the
transfer. Thus the two maps separate filtered lifting from the
choice of a graded chain over $W$.

\emph{Step 3. Return to the transformed branch.}
Steps 1--2 express the class of the original chains over the
saturation base $B$ as a sum of profile classes multiplied by
universal polynomials. The generating subspace $W=M_0^0$ need
not be $\Omega$-invariant, so its profile locus does not directly
describe chains for $A_1$. The purpose of this step is to replace
these profile classes by invariant-flag classes.
Corollary~\ref{cor:relative-profile} does this over the whole base
$B$, with integral polynomial coefficients depending only on the
rank data. The polynomials may have negative coefficients. The
identity takes place in the relative Grothendieck ring
$K_0(\operatorname{Var}_B)$.

The reason for using invariant flags is concrete. We write
$\pi_\Lambda:\Lambda\to V=\Lambda/\varpi\Lambda$ for the quotient.
Taking inverse images of an invariant flag gives the chain
\[
 \begin{gathered}
 V=F^0\supseteq\cdots\supseteq F^s=0,
 \qquad \Omega F^j\subseteq F^j,\\
 \Lambda=\Lambda^0\supseteq\cdots\supseteq
 \Lambda^s=\varpi\Lambda,
 \qquad \Lambda^j=\pi_\Lambda^{-1}(F^j).
 \end{gathered}
\]
Each $\Lambda^j$ is automatically stable under $\varpi$, since
it contains $\varpi\Lambda$. Stability under $\omega$ is equivalent
to $\Omega F^j\subseteq F^j$. Thus these are precisely the
$A_1=k[[\varpi,\omega]]$-stable chains between the displayed
endpoints. Quotienting by $\varpi\Lambda$ gives the inverse
construction. These maps preserve locally free quotients and
commute with arbitrary base change.

To obtain the profile replacement, first write the Krylov spaces
of $W$ in descending order. Proposition~\ref{prop:profile-phi}
identifies the profile locus with a flag scheme having prescribed
ranks of $K_\Omega(U)=\ker(U\xrightarrow{\Omega}V/U)$.
Let us insert intermediate subbundles to form
\[
 U_1\supseteq W_1\supseteq U_2\supseteq W_2\supseteq\cdots,
 \qquad \Omega W_i\subseteq U_i,
\]
with prescribed ranks. The projections $p_U$ and $p_W$ forget the
$W$-terms and the $U$-terms, respectively. They give two expressions
for the class of this incidence scheme. On exact-rank strata,
their fibres choose subbundles in the intervals
\[
 U_{i+1}\subseteq W_i\subseteq K_\Omega(U_i),\qquad
 W_i+\Omega W_i\subseteq U_i\subseteq W_{i-1},
\]
respectively, with $W_0=V$. These are products of Grassmann bundles.

When the prescribed ranks of $W_i$ equal those of
$K_\Omega(U_i)$, we must have
$W_i=K_\Omega(U_i)$. The desired class therefore occurs with
coefficient one and can be isolated by subtraction. Writing
$a_i,b_i$ for the prescribed ranks of $U_i,K_\Omega(U_i)$,
suppose that some $a_i>b_i$. Every remaining term with nonzero
coefficient has smaller weight than $\sum_i(2a_i-b_i)$.
The recursion terminates when all $a_i=b_i$, so every flag term is
invariant \textup{(Theorem~\ref{thm:relative-phi})}.

Substituting this class identity into the preceding fibre
calculation and using the inverse-image correspondence gives the
chain transfer from $A$ to $A_1$
\textup{(Theorem~\ref{mot:chain-transfer})}.
Summing over saturation colengths assembles the transformed chain
series. We can now repeat the same construction on the transformed
branch. Iteration ends at a smooth frame, where the chain classes
are invariant-flag polynomials for a nilpotent operator.

\emph{Step 4. Identify the operator.}
A relative M\"obius identity extracts admissible flags from ordinary
chains. It remains to identify the induced transfer on symmetric
functions, and we explain this step next.

\subsection{From the geometric transfer to elliptic Hall operators}
\label{sub:intro-operator-strategy}

Let us now explain how monodromy identifies the geometric transfer on
chain characteristics with an elliptic Hall map. We begin with the map
itself.

\emph{Slope subalgebras and the vacuum action.}
Over
$K=\mathbb Q(q,t)$, a primitive direction $(d,e)$ determines a
commutative slope subalgebra, written as a copy of
$\Sym_K=K\otimes_{\mathbb Z}\Sym$ via
\[
 \iota_{d,e}:\Sym_K\hookrightarrow\mathcal E_{q,t},\qquad
 f[Y]\longmapsto f[X^{d,e}_{q,t}].
\]
The slope alphabet names this embedding.

The Fock representation
$\rho:\mathcal E_{q,t}\to\operatorname{End}_K(\Sym_K)$ turns a
slope element into an operator. We set $M=(1-q)(1-t)$. The normalized
block map is the composite
\begin{equation}\label{eq:intro-vacuum-composite}
 f[Y]\longmapsto f[-MX^{d,e}_{q,t}]
 \longmapsto\rho(f[-MX^{d,e}_{q,t}])
 \longmapsto\rho(f[-MX^{d,e}_{q,t}])(1),
\end{equation}
followed by $q=Q^{-1}$ and $t=T$. The four terms belong to
$\Sym_K$, $\mathcal E_{q,t}$, $\operatorname{End}_K(\Sym_K)$,
and $\Sym_K$, respectively. The first arrow substitutes into the
slope subalgebra, the second applies the representation, and the
last evaluates the resulting operator on the vacuum $1$.

For $h\in\mathcal E_{q,t}$, the notation $h\cdot1$ used below
means $\rho(h)(1)$. Evaluation on $1$ is only linear, so the block
map need not preserve products. The conventions and the
Fock action are those of \cite[\S2.1, Proposition~2.1]{KO26}.

\emph{Plethystic conventions.}
The minus sign in the input denotes the additive inverse of an alphabet, so
\[
 p_j[-M\mathcal A]=-(1-q^j)(1-t^j)p_j[\mathcal A].
\]
For example, if $P_j=p_j[X^{d,e}_{q,t}]$, then
\[
 e_2[-MX^{d,e}_{q,t}]
 =\frac{M^2P_1^2+(1-q^2)(1-t^2)P_2}{2}.
\]
Both terms have lattice degree $(2d,2e)$. Higher-degree inputs thus
use the whole slope subalgebra. A familiar example is
\[
 \mathsf E_{1,d}^{Q,T}=\nabla_{Q^{-1},T}^{\,d},
\]
where $\widetilde H_\lambda[X;q,t]$ is the modified Macdonald
polynomial and
\[
 \nabla_{q,t}\widetilde H_\lambda[X;q,t]
 =\bigl(\prod_{(i,j)\in\lambda}q^{j-1}t^{i-1}\bigr)
   \widetilde H_\lambda[X;q,t].
\]
See \cite[(2.2)--(2.4)]{KO26}. For $e>1$, the block map instead
multiplies symmetric-function degree by $e$.

\emph{The comparison.}
To recover the geometric transfer as a linear operator, we need
all of its input columns. The monodromy representations carried
by residual flags record them. The comparison proceeds in three
steps.

\emph{(i) Apply the general residual construction.}
This step allows us to use the lattice calculation for a single
branch in the auxiliary homogeneous family of step~(ii).
For a branch, the residual operator $\Omega$ on
$V=\Lambda/\varpi\Lambda$ is nilpotent. In the auxiliary family,
$1+\Omega$ has distinct nonzero eigenvalues.
Sections~\ref{sec:structure}--\ref{sec:affine-strata} therefore
treat an arbitrary residual operator $\Omega$ for which
$1+\Omega$ is invertible. This invertibility makes the integer
powers of $1+\Omega$ in the leading operators $u_0,w_0$ well defined.

We write $N=\dim V$ and let $W=M_0^0$ be the degree-zero subspace.
The required generation condition says that the iterates of $W$
under $\Omega$ span $V$. Cayley--Hamilton reduces this to the finite
condition $\Kr_{N-1}(W)=V$, or equivalently to surjectivity of the
map in \eqref{jstr:finite-krylov-map}. For nilpotent $\Omega$, it is
equivalent to the earlier condition $W+\Omega V=V$. For a general
residual operator, we use the Krylov generation condition itself.
Lemma~\ref{jstr:krylov} also proves the criterion for bundles over
arbitrary bases, where generation is an open condition preserved
by base change.

Generation is also what makes filtered lifting possible.
The stability equations are solved in increasing filtration
degree, and the new correction enters linearly at each stage.
On each geometric fibre, the residue--trace pairing and the chain
endpoint $M^r=u_0M^0$ show that a failure of surjectivity of this
linear map would produce a nonzero endomorphism $\eta_*$ of $V$
commuting with $\Omega$ and vanishing on $W$
\textup{(Proposition~\ref{jaff:ad-surjective})}.
But then $\eta_*\Omega^jW=\Omega^j\eta_*W=0$ for every $j$,
so generation forces $\eta_*=0$, a contradiction.
The linear maps are therefore surjective. Over the base they split
locally, and the successive corrections form affine fibres.

The structural and lifting theorems consequently give the same
universal coefficients expressing chain classes in terms of
invariant-flag classes in both settings
\textup{(Lemma~\ref{lem:invertible-residual-extension})}.
Step~(ii) uses the homogeneous family to record these coefficients
through monodromy.

\emph{(ii) Record the branch-permutation character.}
Over $\mathbb C$, let $B$ parametrize unordered configurations of
$N$ distinct nonzero numbers $\xi_1,\ldots,\xi_N$, and use the
universal residual operator $\theta=1+\Omega$ with these
eigenvalues. Its plane curve is
$\prod_i(w^e-\xi_i u^d)=0$. The invariant-flag covers over the
unordered spectral base have monodromy characteristics $h_\gamma[Y]$.
Thus the relative transfer determines a joint kernel
\[
 \mathcal K^{\mathrm{std}}(X,Y;Q,T)
 =\sum_{\alpha\vdash eN}m_\alpha[X]
      \sum_{\gamma\models N}
      \Theta_{\alpha,\gamma}^{e,d}(Q,T)h_\gamma[Y].
\]

Because $h_\gamma$ depends only on the sorted partition of
$\gamma$, this kernel collects the corresponding composition
coefficients. For example, the types $(2,1)$ and $(1,2)$ contribute
to the same input column. Hall duality gives the corresponding operator identity
\[
 \langle\mathcal K^{\mathrm{std}}(X,Y;Q,T),f[Y]\rangle_Y
 =\bigl(\mathsf T_{e,d,N}(Q,T)f\bigr)[X].
\]

We also need the kernel for all \emph{positive} lattices. For
$b\in B$, let $\mathcal O_b=\bigoplus_i\mathbb C[[z_i]]$ be
the normalization, and let $\mathcal P_{\alpha,b}^c$ parametrize
$u,w$-stable chains
\[
 L=L^0\supseteq L^1\supseteq\cdots\supseteq L^{\ell(\alpha)}=uL,
 \qquad L\subseteq\mathcal O_b,\qquad
 \dim(\mathcal O_b/L)=c,
\]
with successive quotient dimensions
$\alpha=(\alpha_1,\ldots,\alpha_{\ell(\alpha)})$. Positivity means the
displayed containment. Standardness additionally requires
$\mathcal O_bL=\mathcal O_b$. We define
\[
 \mathcal K^{\mathrm{pos}}(X,Y;Q,T)
 =\sum_{\alpha\vdash eN}m_\alpha[X]
      \sum_{c,i\ge0}T^cQ^i\,
      \operatorname{Frob}_{S_N}\!\left(
        H^{2i}(\mathcal P_{\alpha,b}^c,\mathbb Q)\right)[Y].
\]

Thus $X$ records chain type, $Y$ records the monodromy
representation permuting the $N$ branches, $T$ records colength,
and $Q$ records half the cohomological degree.
Lemma~\ref{lem:positive-parahoric-character} verifies projectivity
and obtains even cohomology of Tate type from the paving of
Goresky--Kottwitz--MacPherson. The monodromy factorization through
$S_N$ follows separately from the family comparison with
\cite{BAHM26}. The lemma therefore justifies
this definition and identifies its coefficients with the relative
weight characters. The positive kernel is a formal series in $T$.
Standard lattices have bounded colength and give a polynomial.

A positive lattice with saturation $\bigoplus_i z_i^{s_i}O_i$ is
carried to a standard lattice by multiplication by
$(z_i^{-s_i})_i$. Permuting branches permutes the tuple $(s_i)$.
For a permutation with cycle lengths $\ell_1,\ldots,\ell_s$, the
fixed tuples have generating series $\prod_j(1-T^{\ell_j})^{-1}$.
The power-sum rule
$p_j[Y/(1-T)]=p_j[Y]/(1-T^j)$ therefore gives
\[
 \mathcal K^{\mathrm{pos}}(X,Y;Q,T)
 =\mathcal K^{\mathrm{std}}\left(X,\frac{Y}{1-T};Q,T\right).
\]
For two branches, the identity permutation has shift series
$(1-T)^{-2}$ and the transposition has $(1-T^2)^{-1}$.

\emph{(iii) Apply the homogeneous character formula.}
A cyclic block matrix, constructed over the unordered spectral
base itself, identifies our family with the pullback of the
homogeneous parahoric family of \cite[\S5.2]{BAHM26}.
Its root cover is exactly the cover ordering the $\xi_i$.
This identifies the monodromy on the original base. Lattice
duality identifies sublattices with the source's superlattices.

The parahoric formula of \cite[Corollary~5.23]{BAHM26}
computes each coefficient of $\mathcal K^{\mathrm{pos}}$ as an
explicit cyclic-Hessenberg sum. Kim--Oh identify that sum with
an elliptic Hall expression \cite[Theorem~A and (2.5)]{KO26}.
This identity also appears in \cite[\S9.6, Theorems~9.6--9.7]{BAHM26},
where Theorem~9.6 is credited to Kim--Oh. With the substitutions
$Y\mapsto(1-q)Y$, $q=Q^{-1}$, and $t=T$, it gives
\[
 \mathcal K^{\mathrm{pos}}(X,Y;Q,T)
 =Q^{\Delta_{e,d}(N)}\omega_X
 \bigl(e_N[-(1-Q^{-1})X^{d,e}_{Q^{-1},T}Y]\cdot1\bigr).
\]

The substitution $Y\mapsto(1-T)Y$ then removes the saturation
shifts and gives
\[
 \mathcal K^{\mathrm{std}}(X,Y;Q,T)
 =Q^{\Delta_{e,d}(N)}\omega_X
 \bigl(e_N[-(1-Q^{-1})(1-T)X^{d,e}_{Q^{-1},T}Y]\cdot1\bigr).
\]
Here $\omega_X$ applies $\omega_{\mathrm{sym}}$ in the alphabet
$X$ and leaves $Y$ fixed.

Hall pairing with an arbitrary degree-$N$ symmetric function in
$Y$, followed by the dual Cauchy identity, proves
\eqref{eq:intro-eha-block}. Iteration cancels adjacent involutions.
The Gaussian initial state and the integral exterior evaluator
then give Theorem~\ref{thm:intro-eha}. The vacuum $1$ is internal
to each block map. The Gaussian characteristic is the input to their
composition. The comparison determines the already constructed
polynomial coefficients, which are then evaluated at $\mathbb L$.

\subsection{Relation to earlier work}

Tsai's 2015 work on Shalika germs and affine Springer fibres
\cite[\S6, Theorem~6.4 and Proposition~6.6]{Tsai15} gives an
antecedent to the geometric recursion. His induction changes
parahoric lattice data, separates strata according to residual
nilpotent orbits, and descends to affine Springer fibres for twisted
Levi subgroups. The finite-dimensional fibres are of Hessenberg
type, and the fibrations are locally trivial in the \'etale topology.
In particular, Tsai uses a variant of the saturation map as the main engine
of his geometric recursion.


The generating-lattice spaces and their flag refinements also occur
in the work of Cherednik and Cherednik--Philipp.
Cherednik--Philipp introduced flagged Jacobian factors for plane
branches \cite[\S2.3]{CPFlags} and studied generating functions of
their finite-field point counts \cite[\S5.4]{CPFlags}.
Cherednik formulated the corresponding colength series of standard
modules and flags \cite[Definition~4.4 and (4.34)]{ChMot}.

The higher-rank construction of Cherednik--Philipp
\cite[\S2.2.2 and \S2.2.4]{CPRank} uses standard submodules
$M\subseteq O^n$, defined by $OM=O^n$, together with flags whose
successive added valuations increase. Our varieties $E_A^c(O^n)$
are the fixed-colength loci of these standard modules. Their
deviation is $n\delta_A-c$ in the notation of
\cite[(2.11)]{CPRank}. The flag conventions are compared in
Section~\ref{sec:admissible-flags}.

Oblomkov \cite[Theorem~1.2]{Ob} proves integral polynomiality and
multiplicity-sequence dependence for the total generating-lattice count
over finite fields, using orbital integrals and a transfer through the
Iwahori--Hecke algebra. Our theorem retains the colength and
establishes an identity of classes in the ordinary Grothendieck ring.
The transfer above gives the geometric class identity from which
the fixed-colength point counts follow by realization.

For torus branches $k[[t^e,t^d]]$ with coprime $e,d\ge1$, Huang--Jiang--Oblomkov
\cite[Theorems~1.1--1.2]{HJO} construct affine-cell decompositions of
the normalization-module Quot varieties and compute their motivic
series over arbitrary fields. Their cells form a finite locally
closed partition \cite[Introduction, before Theorem~1.1]{HJO}.
We extend polynomiality to all split plane branches, using affine
pavings of the fixed graded Quot factors.

The normalization of their polynomial $N_{e,d;n}$ is related to ours by
\begin{equation}\label{eq:intro-HJO-normalization}
 \mathcal P_{\ms(k[[t^e,t^d]]),n}(Q,T)
 =Q^{n^2\delta}T^{n\delta}N_{e,d;n}(Q^{-1},T^{-1}),
 \qquad \delta=\frac{(e-1)(d-1)}2.
\end{equation}
This is an identity of polynomials after the indicated Laurent
substitution. Comparing their Theorem~1.2 with \eqref{eq:intro-quot} cancels the
common formal-series denominator. Lemma~\ref{jpre:polynomial-classes}
identifies the numerator polynomials after clearing the monomials.

Huang--Jiang \cite[Theorem~6.2 and Corollary~6.3]{HJ} establish motivic
rationality and identify the normalization-lattice numerator with the
extension-fibre series over an algebraically closed field. Formula
\eqref{eq:intro-quot} is compatible with that description. What is new
here is the integral polynomial dependence of its coefficients on
$\mathbb L$ and the multiplicity sequence.

The finite-field antecedents of the profile calculation are
Chen--Tseng's interleaved-subspace recursion \cite[\S2]{CT},
its extension to arbitrary operators by
Aggarwal--Ram \cite[Lemma~2.6]{AR}, and the universal profile-to-flag
expansion of Prasad--Ram
\cite[\S4.1]{PR}.
Ram \cite[Definition~2.17, Lemma~2.18, Theorem~2.19]{Ram}
places the expansion in the symmetric-function framework and obtains
explicit $q$-Whittaker formulas. Corollary~\ref{cor:relative-profile}
establishes the relative class identity used here, with exact-rank
schemes, Grassmann-bundle projections, and arbitrary base change.

The companion paper \cite{ObProfiles} identifies the summands of the
transfer indexed by generating-subspace profiles with slope-operator
images of Hall--Littlewood functions. These statements belong to the
theory of shuffle theorems. The refinement by touch points is due to
Haglund--Morse--Zabrocki \cite{HMZ}, and the rational and non-coprime
versions were formulated by Bergeron--Garsia--Leven--Xin \cite{BGLX}.
They were proved by Carlsson--Mellit \cite{CM} and Mellit \cite{Mel}.
Blasiak--Haiman--Morse--Pun--Seelinger \cite{BHMPS} extended the
unrefined theorem to paths under any line, in the conventions used
here.

For torus branches, Gorsky--Mazin \cite{GM} describe
Piontkowski's cells by rational Dyck paths, with dimension
$\delta_A-\operatorname{dinv}$. Gorsky--Mazin--Oblomkov
\cite{GMO} extend this paving to Puiseux exponents $(Ne,Nd,Nd+1)$
and relate the area--$\operatorname{dinv}$ polynomial to an elliptic
Hall matrix element. The comparison with our colength refinement,
and an interpretation of the touch-point refinement through
generating-subspace profiles in every rank, are given in
\cite{ObProfiles}.

Kivinen--Tsai express the orbital symmetric functions of tamely
ramified inertially elliptic elements through iterated Dyck-path
homomorphisms and recover parahoric orbital integrals by Hall
pairing \cite[Theorems~1.8 and~5.46]{KTv4}. Their annular symmetric
function encodes the Newton data \cite[Definition~1.5 and \S4.3]{KTv4}.
These formulas give the total-colength antecedent of the elliptic
Hall expression, and our homogeneous-family comparison in
Section~\ref{sec:full-weighted-operator} retains the colength variable.

The connection between normalization-Quot spaces and compactified
Picard schemes is developed by Kivinen--Trinh \cite[\S1.3]{KiTr}.
Their Propositions~7.2 and~7.4 give parabolic affine Springer
identifications for the indicated complex torus models.
Section~\ref{sub:affine-springer} gives the bounded lattice-functor
identification relevant to the present higher-rank theorem. When the
parameter extension is separable, its operator is semisimple. In module
rank greater than one it is not regular. In arbitrary
characteristic we use the invariant-lattice definition without a
separability hypothesis.

\subsection{Organization and notation}

The geometric polynomiality theorem, Theorem~\ref{thm:main}, is
proved in Section~\ref{sec:transfer}, using the finite models of
Section~\ref{sec:preliminaries}, the profile identity of
Section~\ref{sec:profile-proof}, and the graded and filtered
constructions of Sections~\ref{sec:structure}--\ref{sec:LB}.

Sections~\ref{sec:admissible-flags}--\ref{sec:chain-characteristic}
prepare the flag evaluator for the elliptic Hall comparison in
Section~\ref{sec:full-weighted-operator}, which proves
Theorem~\ref{thm:intro-eha}.
Section~\ref{sec:quot-springer} treats normalization-module Quot
varieties and proves Theorem~\ref{thm:quot}. The last two sections
give the finite coefficient algorithm and explicit geometric examples.
The summands of the transfer indexed by profiles, and their path
formulas, are treated in the companion paper \cite{ObProfiles}.

The geometric transfer uses $n$ for module rank and $r$ for chain
length. The iterated operator formula uses $r$ for module rank.
These are local conventions, specified in the relevant sections.
The branch generator $\omega$, its residual endomorphism $\Omega$,
and the symmetric-function involution $\omega_{\mathrm{sym}}$ are
distinct. We write $\operatorname{Exp}[\cdot]$ for the plethystic
exponential. Successive frames are indexed as
$(u^{(i)},w^{(i)})$. The subscripts in $u_0,w_0$ denote leading
graded operators.
The remaining notation is summarized below. The graded data are
defined in Sections~\ref{sec:structure} and~\ref{sec:affine-strata}.
\begingroup
\small
\renewcommand{\arraystretch}{1.15}
\begin{longtable}{@{}p{0.23\textwidth}p{0.73\textwidth}@{}}
\toprule
Symbol & Meaning \\
\midrule
\endfirsthead
\toprule
Symbol & Meaning (continued) \\
\midrule
\endhead
\bottomrule
\endfoot
$n$ or $r$ & Module rank, according to the local convention above. \\
$D$ & Valuation of the chosen first parameter $u$. \\
$g,e,d$ & $\val u=ge$, $\val w=gd$, with $(e,d)=1$. \\
$N=gn$, $N_{\mathrm{ch}}=rD$ & Residual rank and period-quotient rank, respectively. The residual rank $N$ is the rank of $V=\Lambda/\varpi\Lambda$ after saturation. \\
$z$, $\Omega$ & Actions of $\varpi$, $\omega$ on $\operatorname{gr}_{\varpi}\Lambda=V[z]$. Their degrees are $1$, $0$. \\
$S=k[x,y]$ & In the graded constructions, $x,y$ have degrees $e,d$ and act by $u_0,w_0$. \\
$\alpha$, $\gamma$ & Chain types before and after the transform. Their parts sum to $eN$ and $N$. \\
$\Kr_j(W)$ & Krylov space $W+\Omega W+\cdots+\Omega^jW$ of a subspace or subbundle $W\subseteq V$. \\
$\kappa$, $\kappa'$ & Profile partition and its conjugate. The conjugate $\kappa'$ records the successive Krylov increments. \\
$Q,T,a$ & Lefschetz variable, colength, and admissible-flag length. \\
$X,Y$, $\Sym$ & Symmetric-function alphabets and their ring. \\
$\Delta_{e,d}(N)$, $B_r(\mathcal W)$ & Scalar block exponent and total exponent for a chosen complete word. \\
$\delta_i^j$ & Dimension of degree $i$ in the $j$th initial chain term. \\
$c(\delta)$, $\daff(\delta)$ & Colength inside $\Lambda$ and dimension of the affine lifting space. \\
$\mathcal X_\delta$, $Y_\delta$ & Filtered chains in the saturation with initial ranks $\delta$, and the generating graded chains with these ranks (Section~\ref{jaff:relative}). \\
\end{longtable}
\endgroup

We use \emph{subbundle} to mean a locally free submodule with locally
free quotient. All family conditions are imposed before taking
reductions. In $K_0(\operatorname{Var}_B)$ the product is the class of
the reduction of the fibre product. Pushforward of a relative class
means composition of its structure morphism and is additive. For a
graded module $M$, our shift convention is $M(a)_i=M_{i+a}$, and
$\mathbb N=\{0,1,2,\ldots\}$. A composition
has positive parts. Zero parts may be inserted to repeat a flag term
and are then deleted.

\noindent{\bf Acknowledgements.} 
I would like to thank Cheng-Chiang Tsai for explaining his paper \cite{Tsai15} back in 2016. This paper grew out of my attempts to
understand the geometry of the saturation map used in \cite{Tsai15}.
I would like to thank Eugene Gorsky, Yifeng Huang, Ruofan Jiang, and Oscar Kivinen for discussions related to various aspects of the paper.
This material is based upon work supported by the National Science Foundation under Grant No. DMS-2424139 while the author was in residence at the Simons Laufer Mathematical Sciences Institute in Berkeley,
California, during the Fall 2026 semester.

\noindent{\bf Declaration of AI use.} During the preparation of this work, the author used Claude
and Claude Code to assist with mathematical discussions, the development and exposition of
proofs, literature searches, and the drafting and editing of the manuscript. The author independently verified all mathematical arguments and references, revised all AI-assisted material,
and take full responsibility for the content of the paper.

\section{Lattices, families, and branch transforms}\label{sec:preliminaries}\label{sec:finite}

The conductor places all generating lattices in one finite
Grassmannian. We establish this model in families, construct the
formal frames and residual bundles needed after saturation, and
describe the branch transforms. 

\subsection{Complete subalgebras and the conductor}

Throughout the paper $k$ is a field, $O=k[[t]]$, and
$K'=k((t))$. For $f\ne0$, we write $\val(f)$ for its $t$-valuation.
All completed algebras are taken inside $O$ with its $t$-adic topology.

\begin{lemma}\label{jpre:complete}
If $x\in tO\setminus0$ and $m=\val(x)$, then $O$ is free over
$k[[x]]$ with basis $1,t,\ldots,t^{m-1}$. For $y\in tO$ we have
\[
 k[[x,y]]=k[[x]][y].
\]
This is a finite, closed $k[[x]]$-submodule of $O$. It has finite
codimension in $O$ if and only if $k((x))(y)=K'$.
\end{lemma}
\begin{proof}
The elements $x^at^b$, $a\ge0$ and $0\le b<m$, have distinct leading
valuations $am+b$. Successively cancelling the leading term of a
series gives an expansion $\sum_{b<m}f_b(x)t^b$, and the successive
cancellations converge $t$-adically. A nonzero such sum has a unique
summand of least valuation, proving uniqueness. This division works in every characteristic, including when
$k((t))/k((x))$ is inseparable.

Multiplication by $y$ on the finite free $k[[x]]$-module $O$ satisfies
its monic characteristic polynomial. Thus $k[[x]][y]$ is finite over
$k[[x]]$ and is a closed submodule of $O$. Indeed, a submodule of a finite
module over the complete discrete valuation ring $k[[x]]$ is complete
and closed for the induced topology. This topology agrees with the
$t$-adic topology. The module contains $k[x,y]$, and every one of its
elements is a limit of polynomials in $x,y$, proving the displayed
identity. It is also the image of $k[[X,Y]]$ under evaluation.

The rank of $k[[x]][y]$ over $k[[x]]$ is
$[k((x))(y):k((x))]$. Its quotient in $O$ is finite-dimensional over
$k$ exactly when the ranks agree. Since $[K':k((x))]=m$, this is
equivalent to the final assertion.
\end{proof}

A split plane branch is a finite-codimension algebra
$A=k[[x,y]]\subseteq O$, where $x,y\in tO$. Let us choose $x\ne0$.
The preceding lemma shows that $A$ is a finite module of full rank
over $k[[x]]$, so $x^sO\subseteq A$ for some $s$. Consequently there
is a conductor exponent $C\ge1$ such that
\begin{equation}\label{eq:conductor}
 t^CO\subseteq A.
\end{equation}
We may enlarge $C$ at any point. In particular we take $C\ge1$ also
when $A=O$.

For a $k$-algebra $R$, we set $O_R=R[[t]]$. The completed algebra $A_R$
is the image of $R[[X,Y]]$ under $X\mapsto x$, $Y\mapsto y$.
The leading-term division in Lemma~\ref{jpre:complete} works over $R$
as well, since the leading coefficient of $x$ is a unit coming from $k$.
Thus $1,t,\ldots,t^{m-1}$ remains an $R[[x]]$-basis of $O_R$.
The elements $t^C,\ldots,t^{C+m-1}$ are a corresponding basis of
$t^CO_R$. Their fixed expressions in $k[[x]][y]$ show that
$t^CO_R\subseteq R[[x]][y]\subseteq A_R$.
Modulo a fixed $t$-power this action factors through a finite-dimensional
$k$-algebra, followed by tensoring with $R$. Every stability condition
used below is imposed in such a finite truncation.

\subsection{The generating-lattice schemes}

Stability is a closed condition in the finite Grassmannian, and
generation is open. Their intersection gives the following moduli
scheme of embedded lattices.

Let $V_C=(O/t^CO)^n$. We define $E_A^c(O^n)$ to be the locally closed
subscheme of $\Gr(nC-c,V_C)$ whose universal subbundle $\overline L$
satisfies
\begin{equation}\label{eq:E-model}
 x\overline L\subseteq\overline L,\qquad
 y\overline L\subseteq\overline L,\qquad
 \overline L\longrightarrow O^n/tO^n\text{ is surjective}.
\end{equation}
An impossible Grassmannian rank gives the empty scheme. The stability
conditions are the vanishing of maps from the universal subbundle to
the universal quotient. Generation is an open condition.

\begin{lemma}\label{jpre:E-functor}
The definition of $E_A^c(O^n)$ is independent of $C$ satisfying
\eqref{eq:conductor}. Over a test algebra $R$, its points are the
$A_R$-stable submodules $L\subseteq O_R^n$ with finite locally free
quotient of rank $c$ and $O_RL=O_R^n$. Every such family contains
$t^CO_R^n$. The construction and the universal quotient commute with
arbitrary base change. Moreover,
\[
 E_A^c(O^n)=\varnothing\quad(c>n\delta_A),
 \qquad E_A^0(O^n)=\Spec k.
\]
\end{lemma}
\begin{proof}
For a generating $A_R$-stable family, the conductor gives, over every
test algebra,
\[
 t^CO_R^n=(t^CO_R)(O_RL)\subseteq A_RL=L.
\]
Every such family therefore lies in the same finite truncation.

For a submodule containing this fixed tail, generation is equivalent
to surjectivity modulo $t$. Locally on $\Spec R$, we choose $n$ elements
of $L$ whose reductions are a basis of $R^n$. Their column matrix $h$
has invertible constant determinant and belongs to $\GL_n(R[[t]])$.
In particular $hA_R^n\subseteq L$. This identifies the lattice
functor with the stated Grassmannian conditions. Enlarging the
truncation does not change the functor, and its finite presentation
commutes with base change.

Over any field extension, $hA^n\subseteq L$ bounds the colength by
$\dim_k(O^n/A^n)=n\delta_A$. The delta invariant is unchanged under
extension of the coefficient field, as is immediate from the quotient
modulo the conductor. For larger $c$ the finite-type scheme has no
geometric points and is empty. A quotient of rank zero is zero,
proving the last assertion as a scheme statement.
\end{proof}

\subsection{Formal lattices and base change}

After saturation, the ambient lattice itself varies with the base.
Coordinates on this lattice therefore require a formal frame that
can be chosen locally and transported under base change. The following
lemma provides such frames and shows that the finite residual
quotients are vector bundles.

\begin{lemma}\label{rel:formal-lattice}
Let $R$ be a commutative ring, $B=R[[z]]$, and let $B^m\twoheadrightarrow Q$
be a $B$-linear surjection. Suppose that $Q$ is finite projective over
$R$ and that $z$ acts on it by a nilpotent endomorphism $N$. Let us define
$\Lambda=\ker(B^m\to Q)$. Then $\Lambda$ is finite projective over
$B$ of rank $m$, and $\Lambda/z^h\Lambda$ is finite projective over
$R$ of rank $hm$ for every $h\ge1$. These constructions commute
with arbitrary completed base change $R[[z]]\to R'[[z]]$.
Locally on $\Spec R$, a basis of $\Lambda/z\Lambda$ lifts to a formal
basis of $\Lambda$.
\end{lemma}
\begin{proof}
We first prove projectivity of the kernel, then compatibility with
completed base change. These facts will allow a residual basis to
be lifted to a formal basis on an open subset of the original base.

We set $P=B\otimes_RQ$, a finite projective $B$-module. Evaluation at
$N$ gives a projective resolution
\[
 0\longrightarrow P\xrightarrow{z-N}P\longrightarrow Q
 \longrightarrow0.
\]
If $N^s=0$, then
\[
 (z-N)(z^{s-1}+z^{s-2}N+\cdots+N^{s-1})=z^s.
\]
Multiplication by $z$ is injective on $P$, so the first arrow is
injective. Formal division using
$z^j-N^j=(z-N)\sum_{a=0}^{j-1}z^{j-1-a}N^a$ identifies its image
with the evaluation kernel. Every coefficient in the division is
a finite sum because $N$ is nilpotent.

Schanuel's lemma compares this presentation with
$B^m\twoheadrightarrow Q$. Taking their fibre product and splitting
its two projections gives
\[
 \Lambda\oplus P\simeq B^m\oplus P.
\]
Hence $\Lambda$ is finite projective of rank $m$. Reducing modulo $z$
shows that $\Lambda/z\Lambda$ is finite projective of rank $m$ over $R$.

For $R\to R'$, the displayed resolution remains exact over $R'[[z]]$
by the same nilpotence argument. Therefore
$\operatorname{Tor}_1^B(Q,R'[[z]])=0$, and, since $z^sQ=0$,
\[
 Q\otimes_B R'[[z]]
 \simeq Q\otimes_{R[z]/(z^s)}R'[z]/(z^s)
 \simeq Q\otimes_R R'.
\]
Base change of the original kernel sequence proves the kernel
assertion. Quotienting by $z^h$ proves the assertion for truncations.
The resolution proves this exactness even when $R'[[z]]$ is not
flat over $R[[z]]$.

Now we choose an open $D(f)\subseteq\Spec R$ on which
$\Lambda/z\Lambda$ is free. Let us apply the completed base change just
proved, and lift a basis to the lattice over $R_f[[z]]$. The resulting
map from $R_f[[z]]^m$ is an isomorphism modulo $z$. Since $z$ lies
in the Jacobson radical, Nakayama's lemma makes it surjective. It
splits by projectivity, and its finite projective kernel has zero
reduction modulo $z$, so the kernel vanishes. Reducing this formal
basis modulo $z^h$ gives rank $hm$ for every finite truncation.
\end{proof}

\begin{corollary}\label{rel:universal-truncations}
Let $f\in tO\setminus0$ have valuation $d$, and let $\mathcal L$
be a family of $f$-stable lattices in $O^n$ whose quotient is finite
locally free over the base and which contains a fixed tail
$t^HO_R^n$. Then
$\mathcal L/f^h\mathcal L$ is a vector bundle of rank $hdn$,
compatible with base change, and $\mathcal L$ admits local formal
bases over the parameter $f$.
\end{corollary}
\begin{proof}
The fixed basis $1,t,\ldots,t^{d-1}$ of $O$ over $k[[f]]$
remains a basis over $R[[f]]$. A sufficiently large power of $f$
maps $O_R^n$ into the fixed tail, so $f$ acts nilpotently on the
quotient. Let us apply Lemma~\ref{rel:formal-lattice}
on affine opens. Its base-change assertion makes the finite bundles
and their identifications glue.
\end{proof}

\subsection{Exact rank strata and Jordan frames}

For a map between vector bundles, the \emph{exact-rank-$s$ locus}
is defined by vanishing of the $(s+1)$-minors and the open condition
that some $s$-minor be invertible. On a pivot chart, row and column
operations identify the map with $\operatorname{diag}(I_s,0)$.
Its kernel, image, and cokernel are therefore bundles and commute
with arbitrary base change. We always use this scheme structure.

\begin{lemma}\label{rel:jordan}
Let $V$ be a vector bundle with a nilpotent endomorphism $N$.
On the exact rank stratum of its powers corresponding to a partition
$\nu$, the pair $(V,N)$ is Zariski locally isomorphic to
$(\mathcal O^{|\nu|},J_\nu)$.
\end{lemma}
\begin{proof}
At a point we choose Jordan generators $v_l$ of lengths $\nu_l$ over
the residue field. Since $\ker N^{\nu_l}$ is a bundle and commutes
with base change, each generator lifts locally to a section of that
kernel. The resulting map
\[
 \bigoplus_l\mathcal O[z]/(z^{\nu_l})\longrightarrow V,
 \qquad 1_l\longmapsto v_l,
\]
with $z$ acting as $N$, is well defined. Its determinant is invertible
at the chosen point, and hence on a Zariski neighbourhood in the
given base. This gives the claimed local isomorphism without an
extension of that base.
\end{proof}

Constant Jordan type on geometric points alone is insufficient on
a nonreduced base. For example, multiplication by $\varepsilon$ on
$k[\varepsilon]/(\varepsilon^2)$ has zero geometric fibres but is not
the zero map. On a reduced constant-type locus the requisite minors
vanish scheme-theoretically, so reduced exact-rank strata suffice
for all Grothendieck-class identities.

\subsection{Quadratic transforms}\label{sub:branch-transform}

The transfer groups consecutive quadratic transforms into a Euclidean
block. The delta-drop calculation ensures termination. The block
coordinates specify the new parameter used for chain endpoints.

The maximal ideal of $A=k[[x,y]]$ is $(x,y)$, and its multiplicity
is $m=\min(\val x,\val y)$, with $\val0=\infty$. Suppose
$\val x=m\le\val y$, and let $c$ be the constant term of $y/x$.
We define its quadratic transform along $O$ by
\[
 A'=k[[x,y/x-c]].
\]
This complete ring is independent of the minimal-valuation parameter.
If $g\in\mathfrak m_A$ has valuation $m$, then $g/x$ belongs to $A'$
and is a unit there, so the complete rings generated by
$A[\mathfrak m_A/x]$ and $A[\mathfrak m_A/g]$ agree. The reverse
inclusion follows in the same way. It is again a split plane branch.

\begin{lemma}\label{jpre:delta-drop}
We have $\delta_A-\delta_{A'}=\binom m2$. In particular the transforms
terminate at $O$, and
\[
 \delta_A=\sum_{j\ge0}\binom{\mu_j}{2}.
\]
\end{lemma}
\begin{proof}
We set $z=y/x-c$. Both $A=k[[x]][y]$ and $A'=k[[x]][z]$ have rank $m$
over $k[[x]]$. Their fraction fields are $K'$, and the minimal
polynomials of $y$ and $z$ over $k((x))$ have degree $m$ and coefficients
in $k[[x]]$, since the elements are integral over this integrally
closed ring. Thus $1,y,\ldots,y^{m-1}$ and
$1,z,\ldots,z^{m-1}$ are respective bases. The change-of-basis matrix
given by $y=x(z+c)$ is triangular with diagonal
$1,x,\ldots,x^{m-1}$. Its determinant has $x$-valuation
$\sum_{i=0}^{m-1}i$. The index of two lattices over $k[[x]]$ is
the valuation of their change-of-basis determinant. Since the
residue field is $k$, this index is also $\dim_k(A'/A)$.

If $m=1$, the element $x$ is a uniformizer of $O$, so $A=O$.
Otherwise the delta invariant strictly decreases. Iteration proves
termination and the sum formula.
\end{proof}

For the block formulas, a \emph{frame} of $A$ is a pair $(u,w)$ with $u\in tO\setminus0$,
$w\in tO$, and $A=k[[u,w]]$. By Lemma~\ref{jpre:complete},
$k((u))(w)=K'$. We set $D=\val u$. If $w=0$, then $A=O$ and $D=1$.
Otherwise we write
\[
 (\val u,\val w)=(ge,gd),\qquad (e,d)=1,
 \qquad \mathsf a e+\mathsf b d=1.
\]
Let $\mathsf c\in k^\times$ be the constant term of $w^e/u^d$ and set
\begin{equation}\label{eq:block-transform}
 \varpi=u^{\mathsf a}w^{\mathsf b},\qquad
 \omega=\mathsf c^{-1}w^e/u^d-1,\qquad
 A_1=k[[\varpi,\omega]].
\end{equation}

\begin{proposition}\label{jpre:transform}\label{C:transform}
The ring $A_1$ contains $A$, has $\val\varpi=g$, and is the transform
obtained after the Euclidean block for $(e,d)$. More precisely, if
$\eu(1,1)=(1)$ and each subtractive Euclidean step records the
smaller entry, then
\begin{equation}\label{eq:ms-transform}
 \ms(A)=(g\eu(e,d),\ms(A_1)).
\end{equation}
The ring $A_1$ is independent of the chosen Bezout coefficients.
If $A\ne O$, its multiplicity sequence has fewer entries before
the first $1$ than that of $A$.
\end{proposition}
\begin{proof}
We write $\theta=\mathsf c(1+\omega)$. Direct multiplication gives
\begin{equation}\label{eq:inverse-block}
 u=\varpi^e\theta^{-\mathsf b},\qquad
 w=\varpi^d\theta^{\mathsf a}.
\end{equation}
All displayed elements belong to $O$, and $\val\varpi=g$.
The identities show that $A\subseteq A_1$ and that the fraction
fields agree. Lemma~\ref{jpre:complete} supplies the necessary
completeness. Replacing $(\mathsf a,\mathsf b)$ by
$(\mathsf a+sd,\mathsf b-se)$ multiplies $\varpi$ by $\theta^{-s}$,
a unit in $k[[\omega]]$, and does not change $A_1$.

If $e<d$, the first quadratic transform replaces $(u,w)$ by
$(u,w/u)$ and $(e,d)$ by $(e,d-e)$. The unit ratio is unchanged,
and replacing the Bezout pair by $(\mathsf a+\mathsf b,\mathsf b)$
leaves $\varpi$ unchanged. The case $d<e$ follows by exchanging the
coordinates. Such an exchange inverts the unit ratio. Its normalized
positive-valuation part is $-\omega/(1+\omega)$, which generates
the same complete ring as $\omega$.

At $e=d=1$, the next transform is $k[[u,w/u-\mathsf c]]$.
Since $\mathsf a+\mathsf b=1$, the element $\varpi$ differs from
$u$ by a power of $w/u=\mathsf c(1+\omega)$. Thus this transform
is exactly $A_1$. Induction on $e+d$ proves \eqref{eq:ms-transform}.
Each recorded multiplicity is $g$ times the corresponding Euclidean
entry. Lemma~\ref{jpre:delta-drop} proves the last assertion.
\end{proof}

The formulas \eqref{eq:inverse-block} also reverse the construction.
Starting from any frame $(\varpi,\omega)$, coprime $e,d\ge1$, and
$\theta=1+\omega$, they give a frame of type $(e,d)$ whose transform
is the prescribed pair. This observation will identify the universal
polynomials over different coefficient fields.

To iterate the transfer, we record both the transformed rings and
their first parameters. Reaching the smooth ring need not finish this
process, since its chosen parameter may still have valuation greater
than one. The terminal condition below ensures that the last period
quotient is the rank-$n$ space on which the smooth flag characteristic
is defined.

\begin{definition}[Complete geometric block word]
\label{jpre:complete-block-word}
A \emph{smooth period-one frame} is $(O;u,0)$ with $\val u=1$.
A \emph{complete geometric block datum} for an initial frame
$(A;u^{(0)},w^{(0)})$ consists of split plane branches
$A=A_0\subseteq A_1\subseteq\cdots\subseteq A_s=O$ and frames
$(u^{(i)},w^{(i)})$ of $A_i$ with the following properties. For
$1\le\ell\le s$, the pair $(A_\ell,u^{(\ell)})$ is the block
transform and parameter obtained from $(A_{\ell-1};u^{(\ell-1)},w^{(\ell-1)})$
by \eqref{eq:block-transform}. After that transform, its second
generator may be replaced by any $w^{(\ell)}\in tO$ satisfying
$A_\ell=k[[u^{(\ell)},w^{(\ell)}]]$. The sequence stops the first time
$\val u^{(s)}=1$, and we then take $w^{(s)}=0$.

The associated \emph{complete geometric block word} is
\[
 \mathcal W=((e_\ell,d_\ell;g_\ell))_{\ell=1}^s,
 \qquad
 (\val u^{(\ell-1)},\val w^{(\ell-1)})
       =(g_\ell e_\ell,g_\ell d_\ell),
 \qquad g_\ell=\val u^{(\ell)}.
\]
Its weights will sometimes be displayed as $(e_\ell,d_\ell)_{g_\ell}$.
If $\val u^{(0)}=1$, the word is empty, and replacing the second generator
by zero gives the terminal frame immediately.
\end{definition}

The word records the chosen successive frames. Changing the second
generator while keeping the ring and the first generator fixed changes
neither the lattice-chain
functor nor its endpoint. In particular, the normalization of
Lemma~\ref{jpre:frame-normalization} is allowed between successive
blocks. The operator attached to a word will be denoted by
$\mathsf E_{\mathcal W}$. Independence of the final lattice and flag
polynomials is a conclusion of the motivic formula.

\begin{lemma}[Completion to period one]\label{jpre:block-completion}
Every frame admits a complete geometric block datum. If
$D=\val u^{(0)}$ and $g_0=D$, then its word satisfies
\[
 e_\ell g_\ell=g_{\ell-1}\quad(1\le\ell\le s),
 \qquad g_s=1,\qquad \prod_{\ell=1}^s e_\ell=D.
\]
The product is $1$ for the empty word. A sequence that reaches the
smooth branch with first-parameter valuation $D'>1$ is completed
by one block $(D',1)_1$.
\end{lemma}
\begin{proof}
As long as $A_i\ne O$, Proposition~\ref{jpre:transform} strictly
decreases the number of entries before the first $1$ in the
multiplicity sequence. Consequently finitely many blocks reach
$O$. If the first parameter there has valuation $D'>1$, its second
frame generator has valuation $1$, since the two generators generate
the maximal ideal of $O$. Their block therefore has
$(e,d,g)=(D',1,1)$ and produces a parameter of valuation one.
If the first parameter already has valuation one, no further block
is taken. At that point $k[[u^{(s)}]]=O$ and the second generator may
be set to zero. The identities for $e_\ell$ and $g_\ell$ follow
from their definitions and telescope to the asserted product.
\end{proof}

\begin{lemma}[Puiseux characteristics and complete block words]
\label{jpre:puiseux-frames}
Suppose that $m=\val x$ is invertible in $k$ for a frame $(x,y)$.
If $m>1$, a change of uniformizer and subtraction of a series in
$x$ from $y$ give a frame in the form
\[
 x=c_xt^m,\qquad \val y=\beta_1,\qquad
 g_0=m,\quad g_i=\gcd(g_{i-1},\beta_i),\qquad
 m=g_0>g_1>\cdots>g_h=1,
\]
where $c_x\in k^\times$ and $\beta_1<\cdots<\beta_h$ are the
characteristic exponents of $y$ relative to $x$. They form the
Puiseux characteristic of the branch when $m=\mult(A)$.
Explicitly, for $1\le i<h$, all exponents
occurring in $y$ below $\beta_{i+1}$ are divisible by $g_i$, and
the coefficient at $t^{\beta_{i+1}}$ is nonzero. Its associated word
\begin{equation}\label{eq:puiseux-geometric-word}
 \mathcal W=
 \left(\left(\frac{g_{i-1}}{g_i},
                    \frac{\beta_i-\beta_{i-1}}{g_i};g_i\right)
                    \right)_{i=1}^h,\qquad \beta_0=0,
\end{equation}
is a complete geometric block word. If $m=1$, the word is empty.

More precisely, let us apply the first block to a frame in this
characteristic form, with
$(e,d,g)=(m/g_1,\beta_1/g_1,g_1)$.
If $h\ge2$ then there are a uniformizer $s=t+O(t^2)$ and a series
$F(T)\in Tk[[T]]$ such that the frame
$(\varpi,\omega-F(\varpi))$ of $A_1$ has characteristic
\[
 (g_1;\beta_2-\beta_1,\ldots,\beta_h-\beta_1)
\]
in $s$, with $\varpi=c's^{g_1}$ for some $c'\in k^\times$.
If $h=1$, then $\val\varpi=1$ and $A_1=O$.
\end{lemma}
\begin{proof}
For any integer $a$ invertible in $k$, every principal unit has a
unique $a$th root with constant term one. Indeed, successive
comparison of coefficients determines the coefficient of degree
$j$ by a linear equation with coefficient $a$. This construction
commutes with reduction modulo powers of the parameter and works
inside each subring $k[[t^b]]$. Applying it to the principal-unit
factor of $x$ gives a uniformizer in which $x=c_xt^m$.

We subtract from $y$ the series consisting of its terms with exponent
divisible by $m$. This is a series in $x$ and does not change the
ring or the first parameter. If $m>1$, the remaining series is
nonzero, since $k((x))(y)=k((t))$. We define $\beta_1$ to be its first
exponent, and recursively let $\beta_{i+1}$ be the first exponent
not divisible by $g_i$. As long as $g_i>1$, such an exponent
exists. Otherwise both generators would belong to
$k[[t^{g_i}]]$, contrary to the same fraction-field equality.
The strictly decreasing sequence of positive gcd's therefore ends
at $1$, and gives the stated characteristic form.

We write $y=c_yt^{\beta_1}U$, where $U\equiv1\pmod t$. The normalized
unit ratio in \eqref{eq:block-transform} and the Bezout identity
give
\[
 \omega=U^e-1,\qquad
 \varpi=c't^{g_1}U^{\mathsf b},\qquad
 c'=c_x^{\mathsf a}c_y^{\mathsf b}.
\]
The assertion for $h=1$ follows immediately. For $h\ge2$, let
$\psi$ be the unique principal unit satisfying
$\psi^{g_1}=U^{\mathsf b}$, and put $s=t\psi$. Then
$\varpi=c's^{g_1}$. The root exists because $g_1$ divides $m$.
This definition uses no binomial coefficients or division by
factorials, so it applies in every characteristic allowed by the
hypothesis.

For $1\le i<h$, we set $n_i=\beta_{i+1}-\beta_1$ and
$\mathcal S_i=k[[t^{g_i}]]$. The characteristic conditions give
\[
 U\equiv U_i+a_it^{n_i}\pmod{t^{n_i+1}},\qquad
 U_i\in\mathcal S_i,\quad U_i(0)=1,\quad a_i\ne0,
 \quad g_i\nmid n_i.
\]
Let $\psi_i\in\mathcal S_i$ be the principal-unit $g_1$th root of
$U_i^{\mathsf b}$. The root construction gives
$\psi\equiv\psi_i\pmod{t^{n_i}}$. Hence
\[
 s^{g_i}\equiv\sigma_i:=t^{g_i}\psi_i^{g_i}
                    \pmod{t^{n_i+g_i}}.
\]

The element $\sigma_i$ is a uniformizer of $\mathcal S_i$, so
every element of $\mathcal S_i$ is a series in $\sigma_i$.
Replacing $\sigma_i$ by $s^{g_i}$ in such a series changes it
only by a multiple of $t^{n_i+g_i}$, hence does not change its
class modulo $t^{n_i+1}$. Since $s/t\equiv1\pmod t$, it follows
that, for a suitable $G_i(T)\in Tk[[T]]$,
\[
 \omega\equiv G_i(s^{g_i})+e a_i s^{n_i}
                         \pmod{s^{n_i+1}}.
\]

Here $ea_i\ne0$ because $e$ divides $m$. Let us choose
$F(T)=G_1(T/c')$. The displayed congruence for $i=1$ then gives
$\val(\omega-F(\varpi))=n_1$. For every later $i$, the series
$F(\varpi)$ belongs to $k[[s^{g_1}]]\subseteq k[[s^{g_i}]]$.
Subtracting it preserves the condition that all exponents below
$n_i$ are divisible by $g_i$ and preserves the nonzero coefficient
at $s^{n_i}$. The new gcd sequence is $g_1,g_2,\ldots,g_h$, since
\[
 \gcd(g_i,\beta_{i+1}-\beta_1)
 =\gcd(g_i,\beta_{i+1})=g_{i+1}.
\]
Finally $k[[\varpi,\omega-F(\varpi)]]=A_1$, so this is an
allowed change of the second generator. Iteration gives
\eqref{eq:puiseux-geometric-word}, and its last first parameter
has valuation $g_h=1$, as required.
\end{proof}


\begin{example}[Different complete words for the cusp]
\label{jpre:cusp-words}
For $A=k[[t^2,t^3]]$, the frame $(t^2,t^3)$ gives the single
block $(2,3)_1$, while $(t^3,t^2)$ gives $(3,2)_1$. Keeping the
first parameter $t^2$ and replacing the second by $t^2+t^3$ gives
\[
 (k[[t^2,t^3]];t^2,t^2+t^3)
 \longmapsto (O;t^2,t)
 \longmapsto (O;t,0),
\]
with word $(1,1)_2(2,1)_1$. These constructions work over every
field. The first and third choices have the same initial period
$D=2$, whereas the second has $D=3$. Their chain characteristics
therefore have degrees $2n$ and $3n$, respectively. 
\end{example}

\subsection{Chain schemes and change of frame}\label{sub:chains}

Chains between a lattice and its multiple by the chosen parameter
encode the flag data produced by the incidence identity. The transfer
preserves this enlarged moduli problem, so it is convenient to
introduce its family functor now.

Let us fix the frame $(u,w)$ and the module rank $n$. The notation
$\mathcal C_A^{c,\alpha}$ below suppresses these choices.
In particular its endpoint is $uL^0$.
For a composition $\alpha=(\alpha_1,\ldots,\alpha_r)\models Dn$,
we define $\mathcal C_A^{c,\alpha}$ to parametrize chains
\[
 L^0\supseteq\cdots\supseteq L^r=uL^0,
 \qquad L^0\in E_A^c(O^n),\qquad
 \rk(L^{j-1}/L^j)=\alpha_j,
\]
whose terms are $A$-stable and whose quotients are locally free over
the test base. They are finite incidence schemes in
$O^n/t^{C+D}O^n$. The image $uL^0$ is a subbundle in that truncation.
The kernel of $u$ on $L^0/t^{C+D}O^n$ is the fixed tail
$t^CO^n/t^{C+D}O^n$. Its cokernel is locally free, either by the
formal-lattice lemma or by the resulting exact quotient sequence.
All constructions commute with base change.

We set
\begin{equation}\label{eq:chain-series}
 \mathcal C_\alpha(A;u,w;n;T)
 =\sum_c[\mathcal C_A^{c,\alpha}]T^c.
\end{equation}
This is a polynomial because the colength of the first lattice is
at most $n\delta_A$. In particular
\begin{equation}\label{eq:onepart-chain}
 \mathcal C_{(Dn)}(A;u,w;n;T)
 =\sum_c[E_A^c(O^n)]T^c.
\end{equation}

The action of $u$ vanishes on the period quotient $L^0/uL^0$,
so a subbundle of this quotient lifts to an $A$-stable intermediate
lattice precisely when it is invariant under $w$.
The residual endomorphism $w$ on $L^0/uL^0$ is globally nilpotent,
since $uL^0$ contains $t^{C+D}O_R^n$ and $w$ has positive valuation.
The formal-lattice lemma makes $L^0/uL^0$ a vector bundle of rank
$Dn$. Taking the quotients $L^j/uL^0$ and taking inverse images
under $L^0\to L^0/uL^0$ are mutually inverse. They identify the
chain scheme with the relative invariant-flag scheme over
$E_A^c(O^n)$ on arbitrary test algebras.

\begin{lemma}\label{jpre:frame-normalization}
The change $w\mapsto w+u$ leaves the chain schemes and their residual
endomorphism unchanged. If $A\ne O$, we can therefore arrange
$\val w=m_0=\mult(A)$ while leaving $u$ fixed. The block parameters
then satisfy
\[
 g=\gcd(D,m_0),\qquad e=D/g,\qquad d=m_0/g,
\]
and $\ms(A_1)$ is determined by $(\ms(A),D)$.
For $A=O$ the chain series is the class of the nilpotent invariant-flag
variety of type $\alpha$ for Jordan type $(D^n)$.
\end{lemma}
\begin{proof}
Every intermediate term obeys $uL^j\subseteq uL^0\subseteq L^j$.
Thus $w$-stability and $(w+u)$-stability are equivalent in families,
and the two residual operators agree. If $\val w>D$, we replace $w$
by $w+u$. Otherwise no change is required. The unequal valuations
in the first case preclude cancellation of leading terms.
Formula \eqref{eq:ms-transform} gives the claimed tail.

For $A=O$ generation forces $L^0=O^n$. If $D=1$, the residual
operator is zero. If $D>1$, a frame of $O$ has $\val w=1$, so
$O=k[[w]]$ and $u$ is a unit times $w^D$. The action on $O/uO$
has a single Jordan block of length $D$, and on $O^n/uO^n$ it has
type $(D^n)$.
\end{proof}

\subsection{Uniqueness of polynomial classes}

The constructions below express motivic classes as polynomials in
$\mathbb L$. To compare the resulting polynomials across different
choices of frames, we will use the following injectivity statement.
Its proof uses only the finite presentation of a Grothendieck-ring
relation and point counting after specialization.

\begin{lemma}[Polynomial classes over a field]
\label{jpre:polynomial-classes}
For every field $k$, the homomorphism
\[
 \mathbb Z[Q]\longrightarrow K_0(\operatorname{Var}_k),
 \qquad Q\longmapsto\mathbb L,
\]
is injective. Consequently the same holds after adjoining any
finite collection of formal variables coefficientwise.
\end{lemma}
\begin{proof}
Suppose $f(\mathbb L)=0$ for $f\in\mathbb Z[Q]$.
By the presentation of the Grothendieck group, this equality is a
finite integral combination of scissor relations and isomorphism
relations. Only finitely many varieties, closed immersions,
complements, and isomorphisms occur in such a certificate.

Let us choose
a subring $R\subseteq k$, finitely generated over the prime subring,
over which all these
schemes and morphisms are defined. Enlarging $R$ by finitely many
coefficients and then inverting a nonzero element makes every
displayed isomorphism and its inverse, closed immersion, and open
complement descend together with the required identities. This is
finite-presentation descent. The defining equations for each map
and the equalities expressing the inverse and incidence relations
use only finitely many coefficients. Hence the same scissor
certificate remains valid after any specialization of $R$.

The nonzero finitely generated ring $R$ has a closed point with
finite residue field $\mathbb F_q$. Specializing the certificate
there and counting points after every extension
$\mathbb F_q\subseteq\mathbb F_{q^j}$ gives
$f(q^j)=0$ for all $j\ge1$. The reductions of the specialized
schemes have the same point counts, so no reducedness of the
models is needed. A polynomial with infinitely many distinct roots
is zero. Applying this argument to each coefficient proves the
last assertion.
\end{proof}

\section{Generating profiles and invariant flags}\label{sec:profile-proof}\label{jprof:section}

Throughout this section, $k$ is an arbitrary field, $B$ is a finite-type
$k$-scheme, $V$ is a vector bundle of rank $N$ on $B$, and $\Omega $ is an
endomorphism of $V$. We write $[X\to B]$ for the class of the reduction
of $X$ in $K_0(\operatorname{Var}_B)$, and
$\LL_B=[\mathbb A^1_B\to B]$. All products in this ring are understood
with the same reduction convention.
We assume $N>0$ in the profile construction. For $N=0$ the empty
profile and empty flag both give $B$.

The saturation transfer produces generating subspaces with prescribed
Krylov ranks. To continue the induction, we must replace their classes
by classes of invariant flags. The first half of this section makes
that replacement over the whole base $B$, with coefficients depending
only on the rank data (Corollary~\ref{cor:relative-profile}). The
endomorphism $\Omega$ may vary with the base and need not be nilpotent.

The second half treats a fixed nilpotent Jordan type. We first compute
flags on whose successive quotients the induced operator is zero, and
then recover arbitrary invariant flags by a signed refinement identity.
The resulting polynomial (Theorem~\ref{jprof:invariant-flag-motive})
supplies the smooth base case of the induction on the branch.

The finite-field profile expansion is established by
Prasad--Ram \cite[Proposition~4.5 and Corollary~4.6]{PR}
and Ram \cite[Definition~2.17, Lemma~2.18, Theorem~2.19]{Ram}.
The underlying finite-field recursion is
Aggarwal--Ram \cite[Lemma~2.6]{AR}, following
Chen--Tseng \cite[\S2]{CT}.
The relative geometric identity follows by comparing two projections
of an interleaved-flag incidence scheme. Their Grassmann-bundle
descriptions give a recursion with leading coefficient $1$, which
can be solved in the ordinary relative Grothendieck ring.

\subsection{Rank strata and Grassmann classes}\label{jprof:rank-strata}

An exact-rank condition on a map of vector bundles means the
determinantal locally closed subscheme on which all larger minors vanish
and the minors of the specified size generate the unit ideal locally.
On an open set where one such minor is invertible, row and column
operations put the map in the form $\operatorname{diag}(I_s,0)$.
Consequently its kernel, image, and cokernel are vector bundles, and their
exact sequences commute with arbitrary base change. We impose rank
conditions in this sense before taking reductions.
We also use that nested subbundles $E\subseteq F\subseteq V$
have locally free quotient $F/E$, since it is the kernel of the surjection
$V/E\to V/F$ between vector bundles.

We write $\gauss ab_Q\in\mathbb Z[Q]$ for the Gaussian polynomial, with
value zero unless $0\le b\le a$. For $a\ge0$ it is characterized by
\[
 \gauss a0_Q=\gauss aa_Q=1,\qquad
 \gauss ab_Q=\gauss{a-1}b_Q+Q^{a-b}\gauss{a-1}{b-1}_Q.
\]
The recurrence is used for $0<b<a$, and the displayed boundary values
apply when $b=0$ or $b=a$.

The usual graph charts relative to a hyperplane give
\begin{equation}\label{jprof:grassmann-class}
 [\Gr_b(E)\to S]=\gauss ab_{\LL_S}[S\to S]
\end{equation}
for a rank-$a$ vector bundle $E$ on a finite-type base $S$. Indeed the
recurrence describes the two loci according to whether the subbundle
is contained in the hyperplane. The second is an affine bundle of rank
$a-b$ over the appropriate smaller Grassmannian. A local frame of $E$
and the scissor relation give the relative statement.

We shall also use the polynomial identity
\begin{equation}\label{jprof:gaussian-alternation}
 \sum_{j=0}^s(-1)^jQ^{\binom j2}\gauss sj_Q
 =\prod_{i=0}^{s-1}(1-Q^i)
 =\begin{cases}1,&s=0,\\0,&s>0.\end{cases}
\end{equation}
The first equality follows by induction from the Gaussian recurrence.

\subsection{An incidence recursion}\label{sec:recursion}\label{jprof:recursion}

Let us fix a positive integer $r$. For integer sequences $a=(a_i)$ and $b=(b_i)$
with
\begin{equation}\label{jprof:admissibility}
 N\ge a_1\ge b_1\ge a_2\ge b_2\ge\cdots\ge a_r\ge b_r\ge0,
\end{equation}
let $\Phi_\Omega (a,b)$ be the scheme of flags
$U_1\supseteq\cdots\supseteq U_r$ of subbundles of $V$ such that
\[
 \rk U_i=a_i,\qquad
 K(U_i):=\ker(U_i\xrightarrow{\Omega }V/U_i),\qquad
 \rk K(U_i)=b_i,\qquad U_{i+1}\subseteq K(U_i).
\]
Here $U_{r+1}=0$. The kernel ranks are exact-rank conditions and the
containments are closed incidence equations on those loci. Thus
$\Phi_\Omega (a,b)$ is a locally closed subscheme of a relative flag scheme.

The kernel $K(U)$ consists of the sections of $U$ whose images under
$\Omega$ still lie in $U$. The notation $U\cap\Omega^{-1}U$ also
denotes this kernel and requires no inverse of $\Omega$.
For inadmissible data we set $\Phi_\Omega (a,b)=\varnothing$.
We set $a_{r+1}=b_{r+1}=0$ and $b_0=N$.

The difference $a_i-b_i$ measures the failure of $U_i$ to be invariant.
Let us insert rank-$b_i$ subbundles $W_i$ between $U_{i+1}$ and $K(U_i)$,
and compute the resulting incidence class by forgetting either the
$U$-terms or the $W$-terms.
The following identity is the relative geometric form of the finite-field recursion in
\cite[Lemma~2.6]{AR}. The proof checks the scheme identifications over
a varying base.
In the sums below, $\mathbf k=(k_i)$ and $j=(j_i)$ denote rank
sequences. The bold symbol distinguishes $\mathbf k$ from the field $k$.

\begin{proposition}\label{prop:incidence}\label{jprof:incidence}
The following identity holds in $K_0(\operatorname{Var}_B)$:
\begin{align}
 &\sum_{\substack{b_i\le k_i\le a_i\\1\le i\le r}}
 [\Phi_\Omega(a,\mathbf k)\to B]
 \prod_{i=1}^r\gauss{k_i-a_{i+1}}{b_i-a_{i+1}}_{\LL_B}
 \notag\\
 &\qquad=
 \sum_{\substack{b_{i+1}\le j_i\le b_i\\1\le i\le r}}
 [\Phi_\Omega (b,j)\to B]
 \prod_{i=1}^r
 \gauss{b_{i-1}-2b_i+j_i}{a_i-2b_i+j_i}_{\LL_B}.
 \label{eq:double-recursion}
\end{align}
\end{proposition}

\begin{proof}
Let us consider the incidence scheme $Z_\Omega (a,b)$ of interleaved flags
\[
 U_1\supseteq W_1\supseteq U_2\supseteq W_2\supseteq\cdots
 \supseteq U_r\supseteq W_r
\]
with $\rk U_i=a_i$, $\rk W_i=b_i$, and $\Omega W_i\subseteq U_i$.
It is closed in the relative flag scheme with these dimensions.

\emph{Projection to the $U$-flag.}
We forget the $W$-terms. Their containments imply
$U_{i+1}\subseteq K(U_i)$. We stratify the resulting $U$-flags by
the exact kernel ranks $\mathbf k=(k_i)$, where $k_i=\rk K(U_i)$.
Over $\Phi_\Omega(a,\mathbf k)$, choosing $W_i$ is equivalent to
choosing its quotient by $U_{i+1}$ inside $K(U_i)/U_{i+1}$.
The latter bundle has rank $k_i-a_{i+1}$, and the chosen subbundle
must have rank $b_i-a_{i+1}$. Its parameter scheme is therefore
\[
 \Gr_{b_i-a_{i+1}}\bigl(K(U_i)/U_{i+1}\bigr).
\]
Taking inverse images recovers $W_i$ from its quotient. The choices
for distinct $i$ are independent, since the fixed $U$-terms already enforce
all the interleaving conditions. Thus the inverse image of the rank
stratum is the fibre product of these Grassmann bundles.
Formula~\eqref{jprof:grassmann-class} gives the left side of
\eqref{eq:double-recursion}.

\emph{Projection to the $W$-flag.}
We forget the $U$-terms and put $W_0=V$. Both $W_i$ and $\Omega W_i$
lie in $U_i\subseteq W_{i-1}$, so
$W_i\subseteq K(W_{i-1})$ for $i>1$. Stratifying by the exact
ranks $j_i=\rk K(W_i)$ gives the schemes $\Phi_\Omega(b,j)$.
On such a stratum $S_i=W_i+\Omega W_i$ is a subbundle and
\begin{equation}\label{eq:sum-rank}
 \rk S_i=2b_i-j_i.
\end{equation}
Indeed $S_i/W_i$ is the image of
$W_i\xrightarrow{\Omega}V/W_i$. Its kernel is $K(W_i)$, so the
exact-rank condition makes the image a rank-$(b_i-j_i)$ subbundle.
Taking its inverse image in $V$ gives $S_i$ and the displayed rank
formula, without requiring $\Omega|_{W_i}$ to be injective.

Now $U_i$ must contain $S_i$ and lie in $W_{i-1}$. Its quotient
by $S_i$ is therefore parametrized by
\[
 \Gr_{a_i-2b_i+j_i}\bigl(W_{i-1}/S_i\bigr),
\]
with ambient quotient of rank $b_{i-1}-2b_i+j_i$. As before the
choices are independent, and their classes give the right side.
If a displayed dimension is inadmissible, the corresponding relative
Grassmannian is empty, in agreement with our convention.

All quotient bundles used above exist on the specified exact-rank
loci. Quotient and inverse image commute with arbitrary base change,
so these are scheme identifications over the two flag bases. Both
sums therefore compute the class of $Z_\Omega(a,b)$.
\end{proof}

For a composition $\alpha=(\alpha_1,\ldots,\alpha_s)$ of $N$, let
$\Fl_\alpha(V,\Omega )$ denote the scheme of $\Omega $-invariant descending flags
\[
 V=F^0\supseteq F^1\supseteq\cdots\supseteq F^s=0,
 \qquad \operatorname{rk}(F^{i-1}/F^i)=\alpha_i.
\]
In particular $\Fl_{(a,N-a)}$ parametrizes invariant subbundles of
rank $N-a$. Zero parts, when present, are removed because they merely
repeat a flag term.

The incidence identity now gives a terminating recursion to invariant
flags.

\begin{theorem}[Relative profile-to-flag expansion]\label{thm:relative-phi}\label{jprof:flag-expansion}
For every admissible $(a,b)$ there are polynomials
$C_{a,b;\alpha}(Q)\in\mathbb Z[Q]$, indexed by compositions of $N$,
such that
\begin{equation}\label{eq:relative-phi}
 [\Phi_\Omega (a,b)\to B]
 =\sum_{\alpha\models N}C_{a,b;\alpha}(\LL_B)
 [\Fl_\alpha(V,\Omega )\to B].
\end{equation}
The coefficients depend only on $N,a,b$. They are obtained by a finite
recursion involving Grassmann polynomials, addition, and subtraction.
\end{theorem}

\begin{proof}
We induct on the nonnegative integer
\[
 \mathfrak w(a,b)=\sum_i(2a_i-b_i).
\]
On $\Phi_\Omega(a,b)$ this is the total rank of the
subbundles $U_i+\Omega U_i$, by the rank calculation in
\eqref{eq:sum-rank}. When $a=b$, the
rank condition says that each $U_i$
is invariant.
After adjoining $V$ and $0$ and deleting repeated terms, the scheme is
$\Fl_\alpha(V,\Omega)$, where $\alpha$ is obtained by deleting zeros from
\[
 (N-a_1,a_1-a_2,\ldots,a_{r-1}-a_r,a_r).
\]
These are the initial cases.

If $a\ne b$, the $\mathbf k=b$ summand on the left of
\eqref{eq:double-recursion} has coefficient $1$.
The other summands on the left have $\mathbf k\ge b$ with
some strict inequality, so
\[
 \mathfrak w(a,\mathbf k)
 =\mathfrak w(a,b)-\sum_i(k_i-b_i)
 <\mathfrak w(a,b).
\]

On the right, omit summands with a zero Gaussian coefficient.
In each remaining summand its lower indices are nonnegative, so
$2b_i-j_i\le a_i$ for every $i$. Hence
\[
 \mathfrak w(b,j)\le\sum_i a_i
 <\mathfrak w(a,b),
\]
where the strict inequality uses $a\ne b$.
Thus, after moving the other left-hand terms to the right, every
class needed to determine $[\Phi_\Omega(a,b)\to B]$ has smaller
weight. The recursion terminates at invariant flags. Since the
isolated coefficient is $1$, all resulting coefficients are integral
polynomials and no division is needed.
\end{proof}

\subsection{The profile identity}\label{sec:profiles}\label{jprof:profiles}

Reversing a generating subspace's Krylov flag identifies its profile
scheme with a scheme $\Phi_\Omega(a,b)$. The inverse map retains the
smallest flag term.

Let $\lambda=(\lambda_1,\ldots,\lambda_s)$ be a partition of $N$ and put
$p_j=\lambda_1+\cdots+\lambda_j$, $p_0=0$. We define
$\mathcal G_\lambda(V,\Omega )$ to be the locally closed scheme of subbundles
$W\subseteq V$ of rank $\lambda_1$ such that
\[
 \Kr_j(W)=W+\Omega W+\cdots+\Omega ^jW
 \quad\text{has exact rank }p_{j+1}\quad(0\le j<s).
\]
The last condition is $\Kr_{s-1}(W)=V$. Thus these are generating
subspaces, and $\lambda$ records the successive Krylov increments.
In the notation of a profile partition $\kappa$, we have $\lambda=\kappa'$
and $\rk W=\ell(\kappa)$.

In the incidence construction we take $r=s$ and set
\[
 a_i=p_{s-i+1},\qquad b_1=N,\qquad
 b_i=2a_i-a_{i-1}\quad(2\le i\le s).
\]
The inequalities $\lambda_i\ge\lambda_{i+1}$ imply
\eqref{jprof:admissibility}.

\begin{proposition}\label{prop:profile-phi}\label{jprof:profile-isomorphism}
There is an isomorphism of $B$-schemes
\[
 \mathcal G_\lambda(V,\Omega )\xrightarrow{\sim}\Phi_\Omega (a,b),
 \qquad W\longmapsto\bigl(\Kr_{s-i}(W)\bigr)_{i=1}^s.
\]
\end{proposition}

\begin{proof}
On the profile locus the Krylov spaces are image subbundles compatible
with base change. We write $U_i=\Kr_{s-i}(W)$. Their ranks are $a_i$,
and $U_i+\Omega U_i=U_{i-1}$ for $i>1$. Formula~\eqref{eq:sum-rank}
gives $\rk K(U_i)=2a_i-a_{i-1}=b_i$. The containments
$U_{i+1}\subseteq K(U_i)$ follow from the Krylov construction.
Also $U_1=V$ and $K(U_1)=V$.

Conversely a flag in $\Phi_\Omega (a,b)$ satisfies
$U_i+\Omega U_i\subseteq U_{i-1}$ and
$\rk(U_i+\Omega U_i)=2a_i-b_i=a_{i-1}$ for $i>1$.
Both sides are subbundles of $V$, so their inclusion is an isomorphism.
Locally it is a square matrix invertible on every residue field.
Hence $U_{i-1}=U_i+\Omega U_i$ as subbundles. Starting with $W=U_s$,
induction recovers each $U_i$ as the corresponding Krylov space.
Projection to $U_s$ is therefore the inverse morphism. These operations
commute with arbitrary base change, which proves the scheme assertion.
\end{proof}

\begin{remark}[Krylov flags as an open partial Hessenberg locus]
\label{jprof:krylov-hessenberg}
There is a geometric interpretation of the preceding isomorphism.
Let $\kappa\vdash N$, put $h_{\mathrm{Kr}}=\kappa_1-1$ and
$r_j=\sum_l\min(\kappa_l,j+1)$ for $0\le j\le h_{\mathrm{Kr}}$.
In the relative partial flag scheme of $V$, we consider the closed
incidence subscheme
\[
 \mathcal H_{\kappa}(V,\Omega )
 =\{F_0\subseteq\cdots\subseteq F_{h_{\mathrm{Kr}}}=V:
       \rk F_j=r_j,\ \Omega  F_j\subseteq F_{j+1}\ (j<h_{\mathrm{Kr}})\}.
\]
These are partial Hessenberg conditions, allowing the operator to advance
one step in the flag. For the classical full-flag construction see
\cite[pp.~529--530]{DMP}, and for its partial-flag formulation see
\cite[\S2.1 and equation~(2.10)]{Horiguchi}.
We use only these definitions and give the required identification
over arbitrary fields and bases directly.

On $\mathcal H_{\kappa}(V,\Omega )$ the bundle maps
\[
 F_j\oplus F_j\longrightarrow F_{j+1},
 \qquad(v,w)\longmapsto v+\Omega w
 \qquad(0\le j<h_{\mathrm{Kr}})
\]
are defined by the incidence conditions. Let
$\mathcal H_{\kappa}^{\mathrm{gen}}(V,\Omega )$ be the open locus on
which all these maps are surjective. There are inverse morphisms
\[
 \mathcal G_{\kappa'}(V,\Omega )
 \underset{F_\bullet\mapsto F_0}
 {\overset{W\mapsto(\Kr_j(W))_{j=0}^{h_{\mathrm{Kr}}}}{\rightleftarrows}}
 \mathcal H_{\kappa}^{\mathrm{gen}}(V,\Omega ).
\]
For the forward map, the exact profile ranks give the Krylov image
subbundles, and $\Kr_{j+1}=\Kr_j+\Omega \Kr_j$ gives surjectivity.
Conversely the open conditions imply
$F_{j+1}=F_j+\Omega F_j$, so induction gives
$F_j=\sum_{h=0}^j\Omega^hF_0$ over every test base.
These are the prescribed image subbundles, proving the inverse
assertion with its scheme structure.

The invariant-flag schemes used at the end of the incidence recursion
impose $\Omega F_j\subseteq F_j$. The recursion therefore relates classes
of these generating open Hessenberg loci to invariant-flag classes.
The open-locus identification itself does not supply an affine
paving of a profile scheme.
\end{remark}

\begin{corollary}\label{cor:relative-profile}\label{jprof:profile-flags}
For every partition $\kappa$ of $N$ there are universal polynomials
$C_{\kappa,\alpha}(Q)\in\mathbb Z[Q]$ such that
\begin{equation}\label{eq:relative-profile}
 [\mathcal G_{\kappa'}(V,\Omega )\to B]
 =\sum_{\alpha\models N}C_{\kappa,\alpha}(\LL_B)
 [\Fl_\alpha(V,\Omega )\to B]
 \quad\text{in }K_0(\operatorname{Var}_B).
\end{equation}
The identity holds for every endomorphism $\Omega $, without a nilpotence or
invertibility assumption.
\end{corollary}
\begin{proof}
Let us apply Theorem~\ref{thm:relative-phi} to the data of
Proposition~\ref{prop:profile-phi}.
\end{proof}

For example, when $N=2$ and $\kappa=(2)$, the identity reads
\[
 [\mathcal G_{(1,1)}(V,\Omega )\to B]
 =(1+\LL_B)[B]-[\Fl_{(1,1)}(V,\Omega )\to B].
\]
It is the decomposition of the line Grassmannian according to whether
the line is invariant.

\begin{example}[A residual operator whose Jordan type jumps]\label{ex:varying-nilpotent}
Let $B=\mathbb A^1_k$ with coordinate $s$, let $V=\mathcal O_Be_1\oplus
\mathcal O_Be_2$, and set
\[
 \Omega e_1=0,\qquad \Omega e_2=s e_1.
\]
A line represented by $a e_1+b e_2$ is invariant precisely when
$s b^2=0$. Thus the invariant-line scheme $I\subseteq\mathbb P^1_B$
has reduction equal to the union of the section $[1:0]$ and the whole
fibre over $s=0$. Their intersection is one point, so
\[
 [I\to B]=[B\to B]+\mathbb L_B[\{0\}\to B].
\]

A line has generating profile $(1,1)$ exactly when $s$ and $b$ are
units. With affine coordinate $\xi=a/b$, it is written uniquely as
$\langle e_2+\xi e_1\rangle$. This gives an isomorphism of $B$-schemes
\[
 \mathcal G_{(1,1)}(V,\Omega)
 \simeq \mathbb A^1_k\times\mathbb G_m,
 \qquad(\xi,s)\longmapsto s.
\]

The profile identity here is simply the decomposition into invariant
and noninvariant lines:
\begin{align*}
 [\mathcal G_{(1,1)}(V,\Omega)\to B]
 &=(1+\mathbb L_B)[B\to B]-[I\to B]\\
 &=\mathbb L_B[B\setminus\{0\}\to B].
\end{align*}
The generating-profile fibre is an affine line for $s\ne0$ and is
empty at $s=0$. The same relative formula accounts for both strata.
This is the feature used in the saturation transfer, where $\Omega$
varies over a moduli space instead of the affine line.
\end{example}

\subsection{Subspaces in a flag}\label{jprof:flag-position}

For a nilpotent operator, we first compute flags with zero induced
operator on successive quotients. Their last nonzero term lies in the
socle, and its position in the socle flag determines the quotient Jordan
type. The following lemma gives the class of each position stratum.

\begin{lemma}\label{jprof:flag-position-formula}
Let $K_0\supseteq K_1\supseteq\cdots\supseteq K_L=0$ be a flag of
vector bundles on $S$, with ranks $k_j$. Let $(d_0,\ldots,d_L)$ be
an integer sequence with $d_L=0$. The scheme of
subbundles $F\subseteq K_0$ with
$\rk(F\cap K_j)=d_j$ has relative class
\begin{equation}\label{jprof:flag-position-polynomial}
 \prod_{j=0}^{L-1}
 \LL_S^{(k_{j+1}-d_{j+1})(d_j-d_{j+1})}
 \gauss{k_j-k_{j+1}}{d_j-d_{j+1}}_{\LL_S}\,[S]
\end{equation}
if
$0\le d_j-d_{j+1}\le k_j-k_{j+1}$ for every $j$, and is empty
otherwise. The intersections are imposed as exact-rank conditions.
\end{lemma}

\begin{proof}
We construct $F_j=F\cap K_j$ in the order $j=L-1,L-2,\ldots,0$.
Once $F_{j+1}$ is chosen, the image of $F_j$ in $K_j/K_{j+1}$ is an
arbitrary rank-$(d_j-d_{j+1})$ subbundle, giving the displayed
Grassmann factor. For a chosen image $A$, its lifts are splittings of
\[
 0\longrightarrow K_{j+1}/F_{j+1}
 \longrightarrow \widetilde A/F_{j+1}
 \longrightarrow A\longrightarrow0,
\]
where $\widetilde A$ is the inverse image of $A$ in $K_j$.
This is a torsor under
$\Hom(A,K_{j+1}/F_{j+1})$, Zariski locally trivial because the sequence
is a sequence of vector bundles. Its rank is
$(d_j-d_{j+1})(k_{j+1}-d_{j+1})$.
The construction gives all subbundles with the prescribed
intersections and is reversible on every test scheme. Multiplication
of these relative classes proves the formula.
\end{proof}

\subsection{Flags with semisimple quotients}\label{jprof:semisimple-flags}

Let $M_\nu=(k^N,J_\nu)$ be the nilpotent module of Jordan type
$\nu\vdash N$. In this fixed module we write $\Omega=J_\nu$.
For a sequence $\underline r=(r_1,\ldots,r_s)$ of
positive integers summing to $N$, let $\mathcal A_\nu(\underline r)$
be the scheme of flags
\[
 M_\nu=N_0\supseteq N_1\supseteq\cdots\supseteq N_s=0,
 \qquad \Omega N_{i-1}\subseteq N_i,\qquad
 \rk(N_{i-1}/N_i)=r_i.
\]
Its successive quotients have zero induced operator. Over a field,
this is precisely the semisimplicity condition for a nilpotent module.
Zero entries in
$\underline r$ may be deleted. For an empty sequence, the scheme is a
point when $N=0$ and is empty otherwise.

Let us choose the last nonzero term in $\ker\Omega$ and stratify by its
intersection dimensions with $\ker\Omega\cap\Omega^jM_\nu$.
The following data describe the position stratum and its quotient
Jordan type. For a nonempty sequence, we set
$L=\nu_1$, $k_j=\nu'_{j+1}$ for $0\le j<L$, and $k_L=0$.
Let $\mathcal D_\nu(r_s)$ consist of sequences
$(d_0,\ldots,d_L)$ with
\[
 d_0=r_s,\qquad d_L=0,\qquad
 0\le d_j-d_{j+1}\le k_j-k_{j+1}\quad(0\le j<L).
\]
For such $d$ we define
\begin{align}
 s_{\nu,d}(Q)
 &=\prod_{j=0}^{L-1}
 Q^{(k_{j+1}-d_{j+1})(d_j-d_{j+1})}
 \gauss{k_j-k_{j+1}}{d_j-d_{j+1}}_Q,
 \label{jprof:socle-weight}\\
 \overline\nu(d)'_{j+1}&=k_j-d_j+d_{j+1}\quad(0\le j<L).
 \label{jprof:quotient-type}
\end{align}
The second sequence is a partition, since its $(j+1)$st term is at least
$k_{j+1}$, whereas its next term is at most $k_{j+1}$.
Its size is $N-r_s$.

Starting with $a_{\varnothing,()}(Q)=1$, put $a_{\nu,()}=0$ for
$\nu\ne\varnothing$ and set
\begin{equation}\label{jprof:semisimple-recursion}
 a_{\nu,\underline r}(Q)
 =\sum_{d\in\mathcal D_\nu(r_s)}s_{\nu,d}(Q)
 a_{\overline\nu(d),(r_1,\ldots,r_{s-1})}(Q).
\end{equation}
Incompatible dimensions give zero. Here $s_{\nu,d}$ is the class
polynomial of the chosen position stratum, and the remaining factor
is the polynomial for the flag in its quotient. The formula defines
polynomials in $\mathbb Z_{\ge0}[Q]$.

\begin{proposition}\label{prop:semisimple-motive}\label{jprof:semisimple-motive}
For every field $k$,
\[
 [\mathcal A_\nu(\underline r)]
 =a_{\nu,\underline r}(\LL)
 \quad\text{in }K_0(\operatorname{Var}_k).
\]
\end{proposition}

\begin{proof}
For the empty sequence the assertion is the stated convention.
Let us assume $s>0$.
The penultimate term $F=N_{s-1}$ is an $r_s$-plane in $\ker \Omega $.
We stratify its Grassmannian by intersection ranks with
\[
 K_j=\ker \Omega \cap \Omega ^jM_\nu,
 \qquad \dim K_j=\nu'_{j+1}=k_j.
\]
The stratum indexed by $d$ has class $s_{\nu,d}(\LL)$ by
Lemma~\ref{jprof:flag-position-formula}.

On it, the universal quotient $M_\nu/F$ has a nilpotent operator with
\[
 \rk \Omega ^j(M_\nu/F)
 =\dim \Omega ^jM_\nu-d_j.
\]
The equality follows from the kernel $F\cap \Omega ^jM_\nu=F\cap K_j$.
These kernels are subbundles on the exact intersection-rank stratum.
Indeed $\ker \Omega /K_j$ embeds as a fixed subspace of
$M_\nu/\Omega ^jM_\nu$, so the same rank conditions make
$\Omega ^jM_\nu+F$ a subbundle of $M_\nu$ and its quotient by $F$ a
subbundle of $M_\nu/F$. Thus these are exact ranks in families.
Taking consecutive rank differences gives
\eqref{jprof:quotient-type}.

The quotient is therefore on the exact Jordan-type stratum
$\overline\nu(d)$. Lemma~\ref{rel:jordan} gives Zariski-local Jordan
bases. Over these opens the scheme of the remaining flag terms is the
product with
$\mathcal A_{\overline\nu(d)}(r_1,\ldots,r_{s-1})$.
Induction on $s$, the scissor relation, and
\eqref{jprof:semisimple-recursion} prove the assertion.
\end{proof}

\subsection{Invariant-flag classes}\label{jprof:nilpotent-flags}

To recover an arbitrary invariant flag, we refine its successive quotients
by semisimple flags. The next identity weights these refinements so
that their total relative class is the class of the base.

For a nilpotent endomorphism $\Omega$ of a rank-$d$ vector bundle $\mathcal Q$ on $S$,
let $\mathcal A_\mathcal Q(\underline r)$ denote the relative semisimple-flag
scheme defined by the same conditions.

\begin{lemma}\label{lem:resolution-one}\label{jprof:resolution-one}
In $K_0(\operatorname{Var}_S)$ we have
\begin{equation}\label{jprof:relative-resolution}
 \sum_{\underline r\models d}
 \left(\prod_i(-1)^{r_i+1}\LL_S^{\binom{r_i}{2}}\right)
 [\mathcal A_\mathcal Q(\underline r)\to S]=[S].
\end{equation}
When $d=0$, the empty composition contributes $1$.
\end{lemma}

\begin{proof}
We induct on $d$. For $d=0$ only the empty composition occurs.
For $d>0$ and $0\le s\le d$, let $S_s\subseteq S$ be the exact
rank-$(d-s)$ locus of $\Omega$. On this locus $\mathcal Q/\Omega\mathcal Q$ is a
rank-$s$ vector bundle. Every nonempty stratum has $s>0$, since a
surjective nilpotent endomorphism would force $\mathcal Q=0$.

We work in $K_0(\operatorname{Var}_{S_s})$. The first proper term $N_1$ of a semisimple flag
contains $\Omega \mathcal Q$. If $\rk(\mathcal Q/N_1)=j$, it is specified by a subbundle of
codimension $j$ in $\mathcal Q/\Omega \mathcal Q$, hence by a Grassmann bundle with class
$\gauss sj_{\LL_{S_s}}[S_s]$.

Taking the inverse image of the chosen subbundle defines $N_1$, a
rank-$(d-j)$ vector bundle stable under the operator. Its remaining
flag is semisimple, and induction says that the weighted sum of all
such flags is the class of this Grassmannian. Only the weight of
the first quotient remains. Thus the left side of
\eqref{jprof:relative-resolution}, restricted to $S_s$, becomes
\[
 \sum_{j=1}^s(-1)^{j+1}\LL_{S_s}^{\binom j2}
 \gauss sj_{\LL_{S_s}}[S_s]=[S_s]
\]
by \eqref{jprof:gaussian-alternation}. Pushing to $S$ and summing the rank strata proves
the identity over $S$.
\end{proof}

For a composition $\alpha$ of $N$, we define
\begin{equation}\label{jprof:invariant-flag-polynomial}
 H_{\alpha,\nu}(Q)
 =\sum_{\underline r\text{ refining }\alpha}
 \left(\prod_i(-1)^{r_i+1}Q^{\binom{r_i}{2}}\right)
 a_{\nu,\underline r}(Q).
\end{equation}
This is a finite sum in $\mathbb Z[Q]$.

\begin{theorem}[Invariant flags of a nilpotent operator]\label{jprof:invariant-flag-motive}
For every nilpotent Jordan type $\nu\vdash N$ and every composition $\alpha\models N$,
\begin{equation}\label{eq:motivic-hall}
 [\Fl_\alpha(M_\nu,\Omega )]=H_{\alpha,\nu}(\LL)
 \quad\text{in }K_0(\operatorname{Var}_k).
\end{equation}
The polynomials are independent of the field and its characteristic.
\end{theorem}

\begin{proof}
Over $\Fl_\alpha(M_\nu,\Omega )$, each successive quotient of the universal
flag is a vector bundle with a nilpotent endomorphism. Let us apply
Lemma~\ref{lem:resolution-one} to each quotient, multiply the resulting
relative identities, and push forward to $\operatorname{Spec}k$.
A choice of semisimple flags in those quotients is equivalent, on every
test scheme, to a semisimple refinement of the original flag.
The refined dimension composition $\underline r$ determines the
original terms at the prescribed partial sums of $\alpha$.
Consequently the result is the sum in
\eqref{jprof:invariant-flag-polynomial}, with
$[\mathcal A_\nu(\underline r)]$ in place of $a_{\nu,\underline r}(Q)$.
Proposition~\ref{prop:semisimple-motive} completes the proof.
\end{proof}

\begin{corollary}\label{jprof:profile-polynomial-motive}
For $\nu,\kappa\vdash N$, we set
\[
 G_{\nu,\kappa}(Q)
 =\sum_{\alpha\models N}C_{\kappa,\alpha}(Q)H_{\alpha,\nu}(Q).
\]
Then $G_{\nu,\kappa}\in\mathbb Z[Q]$ and, over every field,
\[
 [\mathcal G_{\kappa'}(M_\nu,\Omega )]=G_{\nu,\kappa}(\LL).
\]
\end{corollary}
\begin{proof}
We combine Corollary~\ref{cor:relative-profile} with
Theorem~\ref{jprof:invariant-flag-motive}.
\end{proof}

The two outputs of the section serve different parts of the transfer.
The relative identity \eqref{eq:relative-profile} replaces profiles by
invariant flags while retaining the varying residual operator over
the saturation base. The fixed-type polynomial supplies the value at
the smooth end of the induction. Both are identities of classes
obtained using subtraction. They do not give affine pavings of the
profile loci.

\section{The relative structure of generating graded chains}\label{sec:S}\label{sec:structure}

We separate the degree-zero generating subspace $W$ from the remaining
data of a graded chain. Every chain term contains $u_0SW$, where the
weighted polynomial ring $S$ acts through the two leading operators.
Applying $u_0^{-1}$ and then taking the quotient by $SW$ places the chain in a finite
truncation of $\Vgr/SW$. We prove that this truncated module is locally
determined by the Krylov profile $\kappa$ of $W$.

The free relations among the generators in $W$ give a fixed model
$E_\kappa$ for the truncated quotient and hence the relative product
description of Theorem~\ref{thm:relative-structure}. Residue duality
and a change of grading turn its fixed fibre into a graded Quot
scheme. The paving in Section~\ref{sec:LB} then gives the universal
factors of Corollary~\ref{jstr:motivic-factors}.

\subsection{Krylov profiles and the degree filtration}

Let $k$ be a field, let $V$ have dimension $N\ge1$, and let
$\Omega\in\End_k(V)$ satisfy $\theta_0=1+\Omega\in\operatorname{Aut}_k(V)$.
Let us fix coprime integers $e,d\ge1$ and integers $\bza,\bzb$ such that
$\bza e+\bzb d=1$. We give $S=k[x,y]$ the grading
$\deg x=e$, $\deg y=d$, and set
\[
 \Lgr=V[z],\qquad \Vgr=V[z,z^{-1}],\qquad
 u_0=z^e\theta_0^{-\bzb},\qquad
 w_0=z^d\theta_0^{\bza}.
\]
The variable $z$ has degree one, and $S$ acts on these spaces by
$x=u_0$, $y=w_0$. Both actions are invertible on $\Vgr$.
We identify the degree-$i$ space $z^iV$ with $V$ when writing
subspaces or ranks. This degree records powers of $z$, whereas the Krylov
index introduced next instead counts applications of $\Omega$.

For $W\subseteq V$ we define
\[
 \Kr_j(W)=\sum_{s=0}^j\Omega^sW\quad(j\ge0),
 \qquad \Kr_{-1}(W)=0.
\]
We call $W$ \emph{generating} if $k[\Omega]W=V$.
The successive dimensions measure how many new directions each power
of $\Omega$ supplies. They will determine the profile. The finite
generation criterion below applies over arbitrary base schemes.
When $\Omega$ is nilpotent it also recovers the criterion
$W+\Omega V=V$ used for a single branch.


\begin{lemma}\label{jstr:krylov}
For a subspace $W\subseteq V$, we have
\[
 k[\Omega]W=V\quad\Longleftrightarrow\quad\Kr_{N-1}(W)=V.
\]
Moreover $\sum_{s=0}^j\theta_0^sW=\Kr_j(W)$ for every $j\ge0$.
If $W$ is generating and $m=\dim W$, there is a unique partition
$\kappa=\kappa(W)\vdash N$, with $m$ parts, such that
\begin{equation}\label{jstr:krylov-dimensions}
 \dim\Kr_j(W)=\sum_{l=1}^m\min(\kappa_l,j+1)
 \qquad(j\ge-1).
\end{equation}

For a rank-$N$ vector bundle $V$, an endomorphism $\Omega$, and a
subbundle $W\subseteq V$ over any scheme $B$, generation means
$\mathcal O_B[\Omega]W=V$ and is equivalent to surjectivity of
\begin{equation}\label{jstr:finite-krylov-map}
 \beta_{N-1}:W^{\oplus N}\longrightarrow V,
 \qquad(v_0,\ldots,v_{N-1})\longmapsto
       \sum_{s=0}^{N-1}\Omega^sv_s.
\end{equation}
This is an open condition, can be tested on residue fields, and is
preserved by arbitrary base change. The equality of the two spans
also holds over every coefficient ring. If $\Omega$ is locally
nilpotent, generation is furthermore equivalent to $W+\Omega V=V$.
\end{lemma}

\begin{proof}
We work locally in a frame of $V$. The degree-$N$ characteristic
polynomial of $\Omega$ and Cayley--Hamilton give
\[
 \Omega^N+a_{N-1}\Omega^{N-1}+\cdots+a_0=0.
\]
Induction expresses every higher power as a linear combination of
$1,\Omega,\ldots,\Omega^{N-1}$ over the coefficient ring. Thus
$\mathcal O_B[\Omega]W=\operatorname{im}\beta_{N-1}$ as submodules,
which proves the finite criterion over any base, including a
nonreduced one. The binomial expansions of $(1+\Omega)^s$ and of
$\Omega^s=((1+\Omega)-1)^s$ give the equality of spans, since both
coefficient matrices are triangular with diagonal entries $1$.
This calculation is integral and valid in every characteristic.

Over a field, we set
$\lambda_{j+1}=\dim_k\bigl(\Kr_j(W)/\Kr_{j-1}(W)\bigr)$ for $j\ge0$.
Multiplication by $\Omega$ induces a surjection
\[
 \Kr_{j-1}(W)/\Kr_{j-2}(W)
 \longrightarrow\Kr_j(W)/\Kr_{j-1}(W)\quad(j\ge1).
\]
Thus $\lambda_1=m\ge\lambda_2\ge\cdots\ge0$, and generation makes
their sum $N$. Omitting zero terms gives a partition $\lambda$.
We set $\kappa=\lambda'$, so $\lambda=\kappa'$. Summing the first
$j+1$ column lengths of $\kappa$ gives
\eqref{jstr:krylov-dimensions}, and the increments determine
$\kappa$ uniquely.

The cokernel of \eqref{jstr:finite-krylov-map} is of finite type.
It vanishes exactly when all its residue-field fibres vanish, by
Nakayama's lemma. In local frames, surjectivity is the open condition
that the maximal minors generate the unit ideal. A surjection onto
$V$ splits locally, so it remains surjective after every base change.
This proves all the relative assertions about generation without
requiring the intermediate Krylov images to be subbundles.

Finally, generation always implies $W+\Omega V=V$ by reduction
modulo $\Omega V$. Conversely, if this equality holds and
$\Omega^M=0$ locally, iteration gives
$V=\sum_{s=0}^{M-1}\Omega^sW$. Cayley--Hamilton then reduces this
span to the first $N$ powers. The nilpotent criterion therefore
holds on nonreduced bases as well, even when the nilpotence
exponent exceeds $N$.
\end{proof}

The filtration has a direct module-theoretic meaning. We regard $V$ as
a $k[\xi]$-module by letting $\xi$ act as $\Omega$. The evaluation
map
\[
 \Phi_W:k[\xi]\otimes_kW\longrightarrow V,\qquad
 f\otimes v\longmapsto f(\Omega)v
\]
is surjective when $W$ is generating. We give its source the
polynomial-degree filtration, with $W$ in degree zero. Its image
filtration is
\begin{equation}\label{jstr:generator-degree-filtration}
 \Phi_W(k[\xi]_{\le j}\otimes W)
 =\Kr_j(W).
\end{equation}
Thus the Krylov filtration is the image of the ordinary degree
filtration under the chosen presentation of $V$. Its dependence on
$W$ is essential, since it measures the degrees needed to reach vectors
from these generators, rather than an invariant of the operator alone.

\begin{lemma}[The graded module of a generating space]
\label{jstr:krylov-associated-graded}
Let $\Omega$ be any endomorphism of a finite-dimensional
$k$-vector space $V$, and let $W\subseteq V$ satisfy
$k[\Omega]W=V$. Let $\kappa$ be the conjugate of the successive
Krylov-dimension increments. Multiplication by $\Omega$ induces a
degree-one operator on
\[
 \operatorname{gr}_{\Kr}V
 =\bigoplus_{j\ge0}\Kr_j(W)/\Kr_{j-1}(W).
\]
There is a noncanonical graded isomorphism
\begin{equation}\label{jstr:krylov-graded-strings}
 \operatorname{gr}_{\Kr}V
 \simeq\bigoplus_{l=1}^{\dim W}k[\xi]/(\xi^{\kappa_l}),
 \qquad \deg\xi=1,
\end{equation}
with every summand generated in degree zero. In particular $\kappa$
is the Jordan type of this induced degree-raising operator.
\end{lemma}

\begin{proof}
The inclusion $\Omega\Kr_j\subseteq\Kr_{j+1}$ defines the graded
action, and every class in degree $j$ is represented by
$\Omega^jv$ with $v\in W$. We set
\[
 A_j=\{v\in W:\Omega^jv\in\Kr_{j-1}(W)\}.
\]
Then $A_0=0$, the $A_j$ form an increasing flag, and $A_j=W$ for
large $j$. Let us choose a basis $v_1,\ldots,v_m$ adapted to this flag,
and let $h_l$ be the first index with $v_l\in A_{h_l}$.
The kernel in degree $j$ of the graded evaluation map is
$\xi^jA_j$. Its full homogeneous kernel is therefore generated
by $\xi^{h_l}v_l$, giving the direct sum of $k[\xi]/(\xi^{h_l})$.
The dimension in degree $j$ is $\#\{l:h_l>j\}$.
Thus the decreasing rearrangement of the $h_l$ is precisely
$\kappa$, which proves the formula.
\end{proof}

The partition $\kappa$ is therefore the Jordan type of the induced
operator on the associated graded, and can vary with $W$ even when
$\Omega$ is fixed. The intrinsic filtrations by $\ker\Omega^j$ and
$\Omega^jV$ depend only on the operator. For nilpotent $\Omega$ they
are the socle and radical filtrations of its $k[\xi]$-module.
A Krylov space need not itself be invariant, since $\Omega$ generally
carries it into the next term of the filtration.

\begin{example}[One operator, two generating filtrations]
\label{ex:krylov-versus-jordan}
Let $V$ have basis $e_0,e_1,e_2,f$, with
\[
 \Omega e_0=e_1,\qquad \Omega e_1=e_2,\qquad
 \Omega e_2=\Omega f=0.
\]
Its Jordan type is $(3,1)$. Both subspaces
$W_A=\langle e_0,f\rangle$ and
$W_B=\langle e_0,e_1+f\rangle$ generate $V$, but
\[
 \begin{array}{c|ccc|c}
 W&\dim\Kr_0&\dim\Kr_1&\dim\Kr_2&\kappa(W)\\\hline
 W_A&2&3&4&(3,1)\\
 W_B&2&4&4&(2,2).
 \end{array}
\]
For $W_B$, we write $v_1=e_0$, $v_2=e_1+f$. Then
\[
 V\simeq
 \frac{k[\xi]v_1\oplus k[\xi]v_2}
 {\langle\xi^2v_1-\xi v_2,\ \xi^2v_2\rangle}.
\]
The highest-degree terms give the graded relations
$\xi^2v_1=\xi^2v_2=0$. The lower-degree term $\xi v_2$ permits
a length-three Jordan string in the original module, while its
degree filtration has two graded strings of length two.
All these statements hold over every field.
\end{example}

\begin{remark}[Rees interpretation]\label{jstr:krylov-rees}
The degree filtration gives an explicit flat family. We introduce a
parameter $h$ and set
\[
 \mathcal R_{\Kr}(V)=\bigoplus_{j\ge0}\Kr_j(W)h^j
 \subseteq V[h].
\]
If $v_1,\ldots,v_N$ is a filtered basis and $d_a$ is the first
index with $v_a\in\Kr_{d_a}(W)$, then
$\mathcal R_{\Kr}(V)=\bigoplus_a k[h]\,h^{d_a}v_a$.
It is therefore finite free over $k[h]$.
The homogenized operator $\eta=h\Omega$ preserves it, since
$\Omega\Kr_j\subseteq\Kr_{j+1}$, and defines a $k[h,\eta]$-module.
Its fibres at $h=1$ and $h=0$ are respectively $(V,\Omega)$
and the graded module in \eqref{jstr:krylov-graded-strings}.
After inverting $h$ it is $V[h,h^{-1}]$ with operator $h\Omega$.
When $\Omega$ is nilpotent, scaling successive vectors in a Jordan
string by powers of $h$ conjugates this operator to $\Omega$.
The resulting degeneration need not preserve the chosen subspace
$W$ under this conjugation.

For $W_B$ in Example~\ref{ex:krylov-versus-jordan}, the family is
\[
 \frac{k[h,\eta]v_1\oplus k[h,\eta]v_2}
 {\langle\eta^2v_1-h\eta v_2,\ \eta^2v_2\rangle}.
\]
It is free over $k[h]$ with basis
$v_1,v_2,\eta v_1,\eta v_2$, and the Jordan type changes from
$(3,1)$ to $(2,2)$ at $h=0$.
On an exact profile stratum, the filtration and its successive
quotients are bundles. Filtered bases exist locally, so the Rees
module is locally free on the product with $\mathbb A^1$ and the
construction commutes with base change. The graded string
decomposition is likewise local, obtained by choosing a local basis of $W$
adapted to the kernel subbundles $A_j$.
\end{remark}

\subsection{Why weighted monomials produce Krylov spaces}

To see why the same filtration controls a two-variable graded module,
we consider the relation between its leading operators:
\begin{equation}\label{jstr:equal-weight-operator-relation}
 y^e=x^d\theta_0,\qquad
 y^e-x^d=x^d\Omega.
\end{equation}
These are identities of operators on $\Vgr$. The monomials
$x^d$ and $y^e$ have the same weighted degree. Exchanging one
for the other applies an additional factor $1+\Omega$ without
changing that degree. This is the graded form of the branch
transform $\omega=w^e/u^d-1$ in the normalized coordinates.

For every integer $i$ we set
\begin{equation}\label{jstr:profile-hilbert}
 r_i=\#\{(p,q)\in\mathbb Z_{\ge0}^2:pe+qd=i\}=\dim_k S_i,
 \qquad
 \mathsf n_i(\kappa)=\sum_{l=1}^{\ell(\kappa)}\min(\kappa_l,r_i).
\end{equation}
Both numbers are zero for $i<0$. The number $r_i$ counts the
monomials available in degree $i$. Their actions on $W$, after a
common invertible factor is removed, give consecutive powers of
$\theta_0$. The following lemma makes this precise and shows that
$\mathsf n_i(\kappa)$ is the dimension of their combined image.

\begin{lemma}\label{jstr:weighted-images}
For $i\in\mathbb Z$ and $h\ge0$ we have
\begin{equation}\label{jstr:r-shift}
 r_{i-hed}=\max(r_i-h,0).
\end{equation}
In particular $r_i\ge1$ for $i\ge(e-1)(d-1)$ and $r_i\ge N$
for $i\ge Ned$.

Let $W\subseteq V$ and let $N_W=S W\subseteq\Lgr$. For every
$i$ with $r_i>0$ there is an integer $c_i$, depending only on
$(e,d,\bza,\bzb,i)$, such that
\begin{equation}\label{jstr:weighted-image-formula}
 (N_W)_i=\theta_0^{c_i}\Kr_{r_i-1}(W).
\end{equation}
For $r_i=0$ the image is zero. If $W$ is generating with profile
$\kappa$, then
\begin{equation}\label{jstr:weighted-image-ranks}
 \dim(N_W)_i=\mathsf n_i(\kappa),\qquad
 (N_W)_i=V\quad(i\ge Ned).
\end{equation}
The image identity holds over every coefficient ring. The full-tail
assertion holds for a generating subbundle over any base, with
generation understood as in \eqref{jstr:finite-krylov-map}.
More explicitly, if $(p_0,q_0)$ is the nonnegative solution of
$ep+dq=i$ with $p_0$ smallest, we may take
\[
 c_i=\bza q_0-\bzb p_0-r_i+1.
\]
\end{lemma}

\begin{proof}
Suppose $r_i>0$. Let us choose the solution $(p_0,q_0)$ of $pe+qd=i$
with smallest nonnegative $p$. Then $0\le p_0<d$, and all
nonnegative solutions are
\[
 (p_0+sd,q_0-se),\qquad 0\le s<r_i.
\]
Indeed any two integral solutions differ by a multiple of $(d,-e)$.
Subtracting $hd$ from the first coordinate identifies the solutions
of $pe+qd=i-hed$ with the displayed solutions for which $s\ge h$.
This proves \eqref{jstr:r-shift}. If $r_i=0$, both sides vanish.

For $i\ge(e-1)(d-1)$, we choose $0\le p<d$ with $pe\equiv i$
modulo $d$. Then $i-pe\ge-(d-1)>-d$, so the multiple $i-pe$
of $d$ is nonnegative. This gives $r_i\ge1$. Let us apply
\eqref{jstr:r-shift} with $h=N-1$ to obtain $r_i\ge N$ when
$i\ge Ned$.

On $V[z,z^{-1}]$, the monomial $x^py^q$ acts as
$z^{pe+qd}\theta_0^{-\bzb p+\bza q}$. Along the displayed
progression the exponent of $\theta_0$ decreases by one, because
$\bzb d+\bza e=1$. Hence the degree-$i$ image is an invertible
power of $\theta_0$ times
$\sum_{s=0}^{r_i-1}\theta_0^sW$. Lemma~\ref{jstr:krylov}
gives \eqref{jstr:weighted-image-formula}, the rank formula, and
the full tail. The same monomial calculation and unitriangular
change of powers work over every base. The relative generation
statement of Lemma~\ref{jstr:krylov} supplies the full tail there.
\end{proof}

\subsection{The free kernel and the truncated quotient}

The weighted-image formula determines the Hilbert function of $SW$,
but the chain problem requires its full module structure. We obtain
that structure from the relations among its generators. These relations
have a free basis with degrees determined by $\kappa$, even though
the embedding of $W$ in $V$ varies. The resulting description of
$\Vgr/SW$ is needed only from degree $-e$ onward. Its infinitely many
lower-degree pieces play no role in the chain functor.

For a graded module $Z$ we write $Z(-a)_i=Z_{i-a}$ and
$Z_{\ge a}=\bigoplus_{i\ge a}Z_i$, with the analogous notation
for a strict inequality. These truncations are $S$-submodules,
since $e,d>0$. For a partition $\kappa\vdash N$ with $m$ parts,
we define
\[
 \sH=
 k[x^{\pm1},y^{\pm1}]/
 \bigl(k[x^{\pm1},y]+k[x,y^{\pm1}]\bigr),
 \qquad
 \sH_\kappa=\bigoplus_{l=1}^{m}\sH(-\kappa_led).
\]
The module $\sH$ has basis $x^{-a}y^{-b}$ with $a,b\ge1$.
In particular $\sH_i=0$ for $i>-e-d$. The finite-dimensional
module used below is
\begin{equation}\label{jstr:universal-truncation}
 E_\kappa=(\sH_\kappa)_{\ge-e}.
\end{equation}

\begin{theorem}[Structure theorem over a field]\label{thm:S}
Let $\Omega\in\End_k(V)$ have $1+\Omega$ invertible, and let
$W\subseteq V$ satisfy $k[\Omega]W=V$. We set $\kappa=\kappa(W)$,
$m=\dim W$, and $N_W=S W$, with the graded $S$-action above.
For the multiplication map
\[
 \pi:S\otimes_kW\longrightarrow N_W,
 \qquad s\otimes w\longmapsto s w,
\]
its kernel $K_W$ is graded free, with
\begin{equation}\label{jstr:field-kernel}
 K_W\simeq\bigoplus_{l=1}^mS(-\kappa_led).
\end{equation}
There is an isomorphism of graded $S$-modules
\begin{equation}\label{jstr:field-truncation}
 (\Vgr/N_W)_{>-e-d}\simeq(\sH_\kappa)_{>-e-d}.
\end{equation}
In particular $(\Vgr/N_W)_{\ge-e}\simeq E_\kappa$.
\end{theorem}

\begin{proof}
\emph{Freeness of the relation module.}
Multiplication by $x$ is injective on $N_W$, since it is invertible
on $\Vgr$. Thus, if an element of $S\otimes W$ becomes a relation
after multiplication by $x$, it was already a relation. This gives
\[
 K_W\cap x(S\otimes W)=xK_W,
 \qquad K_W/xK_W\hookrightarrow k[y]\otimes W.
\]

The module $\overline K=K_W/xK_W$ is finitely generated, graded,
and torsion free over $k[y]$. Let us choose a minimal homogeneous generating
set $\overline k_1,\ldots,\overline k_s$. It is a basis. Indeed,
choose a nonzero homogeneous relation of least degree if one exists.
Each nonzero coefficient is a scalar times a power of $y$. A constant
coefficient would make one generator redundant. Otherwise all
coefficients are divisible by $y$, and torsion freeness permits division
of the relation by $y$, contradicting minimality of its degree.

We lift this basis to homogeneous $k_1,\ldots,k_s\in K_W$.
Reduction modulo $x$ expresses a homogeneous element of $K_W$
as a combination of the $k_l$ plus $x$ times another relation.
The latter has smaller degree because $e>0$. Since $K_W$ has no
negative degrees, repetition terminates and proves generation over
$S$. For independence, a homogeneous relation can
be divided by the largest common power of $x$ in its coefficients,
since $x$ is injective on $S\otimes W$. Its reduction modulo $x$
would then be a nonzero relation among the $\overline k_l$.
Thus the $k_l$ form a homogeneous $S$-basis.

\emph{Degrees of the relations.}
For a formal variable $\tau$, let $h_S(\tau)=\sum_i r_i\tau^i$.
The exact presentation, followed by
Lemmas~\ref{jstr:krylov} and \ref{jstr:weighted-images}, gives
\begin{align*}
 \left(\sum_{l=1}^s\tau^{\deg k_l}\right)h_S(\tau)
 &=\sum_i\bigl(mr_i-\mathsf n_i(\kappa)\bigr)\tau^i\\
 &=\sum_i\sum_{l=1}^m\max(r_i-\kappa_l,0)\tau^i
 =\left(\sum_{l=1}^m\tau^{\kappa_led}\right)h_S(\tau).
\end{align*}
The last equality uses \eqref{jstr:r-shift} with $h=\kappa_l$.
Cancellation in the integral domain $\mathbb Z[[\tau]]$ identifies
the multiset of generator degrees and proves
\eqref{jstr:field-kernel}.

\emph{Recovery of the truncated quotient.}
We write
\[
 S_x=k[x^{\pm1},y],\quad S_y=k[x,y^{\pm1}],\quad
 S_{xy}=k[x^{\pm1},y^{\pm1}],\quad M=S\otimes W.
\]
Any homogeneous Laurent vector enters the full tail of $N_W$ after
multiplication by a sufficiently large power of $x$, or of $y$.
Both operators are invertible on $\Vgr$, so
$(N_W)_x=(N_W)_y=\Vgr$.
The localized kernels of $M_x,M_y,M_{xy}\to\Vgr$ are
$(K_W)_x,(K_W)_y,(K_W)_{xy}$.
For $v\in\Vgr$ we choose lifts $\alpha\in M_x$ and
$\beta\in M_y$ and define
\[
 \partial(v)=[\alpha-\beta]
 \in (K_W)_{xy}/\bigl((K_W)_x+(K_W)_y\bigr)
 =H^2_{(x,y)}(K_W).
\]
The difference lies in $(K_W)_{xy}$ because its two terms have the
same image $v$. Changing either lift adds an element of the
denominator, so $\partial$ is well defined. Addition and scalar
multiplication of lifts show that it is $S$-linear, and homogeneous
lifts show that it preserves degrees.

Its kernel is $N_W$. One inclusion follows by taking equal lifts
in $M$. Conversely, if $\alpha-\beta=k_x-k_y$ with
$k_x\in(K_W)_x$ and $k_y\in(K_W)_y$, then
\[
 \alpha-k_x=\beta-k_y\in M_x\cap M_y=M,
\]
so $v\in N_W$. Here $M_x\cap M_y=M$ follows coefficientwise from
the Laurent monomial basis. Belonging to both localizations excludes
negative powers of either variable.

The inclusion $K_W\subseteq M$ induces
$H^2_{(x,y)}(K_W)\to\sH\otimes W$. A class lies in its kernel
exactly when it has a representative $\alpha-\beta$ with
$\alpha\in M_x$ and $\beta\in M_y$. Their images in $\Vgr$
are equal. Thus
\begin{equation}\label{jstr:cech-exact}
 0\longrightarrow\Vgr/N_W
 \xrightarrow{\partial}H^2_{(x,y)}(K_W)
 \longrightarrow\sH\otimes W
\end{equation}
is exact. The last term vanishes in degrees $>-e-d$.
The basis in \eqref{jstr:field-kernel} identifies the middle
term with $\sH_\kappa$, proving the truncated isomorphism.
The restriction to $\ge-e$ is valid because $d>0$.
\end{proof}

The module isomorphism in \eqref{jstr:field-truncation} preserves
both $x$ and $y$, as the chain construction requires. Its strict
cutoff is precisely the vanishing range of the last term of
\eqref{jstr:cech-exact}. Degree $-e-d$ must in general be excluded.

\begin{example}[The relation module and truncation for the cusp]\label{ex:cusp-kernel}
Let us take $e=2$, $d=3$, $V=W=k$, and $\Omega=0$. Then
$x$ and $y$ act on $k[z,z^{-1}]$ by $z^2$ and $z^3$, and
\[
 SW=k[z^2,z^3],\qquad
 K_W=(y^2-x^3)\simeq S(-6).
\]
Indeed every polynomial modulo $y^2-x^3$ has a unique form
$f(x)+y g(x)$, and its two summands have distinct even and odd
$z$-exponents. The profile is $\kappa=(1)$, so the relation degree
$6$ is the predicted value $\kappa_1ed$.

The quotient $k[z,z^{-1}]/k[z^2,z^3]$ has all negative powers of $z$
and the single nonnegative gap $z$ as a basis. Its truncation from
degree $-e=-2$ is therefore
\[
 E_{(1)}=\langle z^{-2},z^{-1},z\rangle,
 \qquad
 xz^{-1}=z,\quad yz^{-2}=z,
\]
with the other products by $x$ or $y$ equal to zero.
In the local-cohomology description these three basis vectors
correspond to
\[
 x^{-1}y^{-2},\qquad x^{-2}y^{-1},\qquad x^{-1}y^{-1}
 \quad\text{in }\sH(-6),
\]
whose degrees are $-2,-1,1$. Multiplication gives the same two
nonzero arrows. The truncation retains the negative degrees required
by the chain endpoint. Keeping only the semigroup gap in degree $1$
would lose this module structure.
\end{example}

\subsection{Homogeneous bases in families}

Let $B$ be a finite-type $k$-scheme, let $V$ be a rank-$N$ vector
bundle on $B$, and let $\Omega$ be an endomorphism such that
$\theta_0=1+\Omega$ is an automorphism. We set
$S_B=\mathcal O_B[x,y]$ and use the same graded actions on
$V[z,z^{-1}]$ as above. A subbundle $W$ is generating when
$\mathcal O_B[\Omega]W=V$, equivalently when
\eqref{jstr:finite-krylov-map} is surjective.
We fix its profile while allowing both the eigenvalues and the
Jordan type of $\Omega$ to vary. To obtain a relative version of
Theorem~\ref{thm:S}, we must choose its homogeneous relation bases on
open subsets of the profile scheme, rather than separately on fibres.

For $\kappa\vdash N$ with $m$ parts, we define the profile scheme
$G_\kappa(V,\Omega)\subseteq\Gr_B(m,V)$ using the tautological
bundle $\mathcal U$ and the maps
\[
 \beta_j:\mathcal U^{\oplus(j+1)}\longrightarrow V,
 \qquad(v_0,\ldots,v_j)\longmapsto\sum_{s=0}^j\Omega^sv_s.
\]
It is the intersection, for $0\le j<N$, of the exact-rank
strata
\begin{equation}\label{jstr:profile-ranks}
 \rk\beta_j=\sum_{l=1}^m\min(\kappa_l,j+1).
\end{equation}
Each exact-rank condition means the vanishing of the larger
minors and the open condition that the minors of the stated
size generate the unit ideal. In particular $\beta_{N-1}$ is
surjective, so the tautological subbundle is generating.
This is the scheme $\mathcal G_{\kappa'}(V,\Omega)$ of
Section~\ref{sec:profiles}. The cumulative parts of $\kappa'$
are precisely the ranks in \eqref{jstr:profile-ranks}, and
after the first full image all later image conditions are automatic.

The exact-rank convention of Section~\ref{sec:preliminaries} is
essential here. Inverting a size-$s$ minor and using the larger-minor
equations puts the matrix in the form $\operatorname{diag}(I_s,0)$.
Its image, kernel, and cokernel are therefore bundles compatible
with arbitrary base change, including over nonreduced bases.

On $G=G_\kappa(V,\Omega)$ put
\[
 \mathcal N=S_G\mathcal U\subseteq V_G[z],\qquad
 \mathcal K=\ker(S_G\otimes\mathcal U\longrightarrow\mathcal N).
\]
If $r_i=0$, then $\mathcal N_i=0$. For $0<r_i<N$, formula
\eqref{jstr:weighted-image-formula} expresses $\mathcal N_i$ as an
invertible translate of one of the exact image bundles above. For
$r_i\ge N$ it is all of $V_G$.
Thus every $\mathcal N_i$ is a subbundle of rank
$\mathsf n_i(\kappa)$ compatible with arbitrary base change.
The same holds for $\mathcal K_i$, from the locally split exact sequence
\begin{equation}\label{jstr:relative-presentation}
 0\longrightarrow\mathcal K_i\longrightarrow S_i\otimes_k\mathcal U
 \longrightarrow\mathcal N_i\longrightarrow0.
\end{equation}

\begin{lemma}[Local homogeneous bases]\label{lem:relative-basis}
There is a Zariski open cover of $G$ on which
\begin{equation}\label{jstr:relative-kernel}
 \mathcal K\simeq\bigoplus_{l=1}^mS_G(-\kappa_led)
\end{equation}
as graded modules. The presentation and these isomorphisms
remain valid after arbitrary base change.
\end{lemma}

\begin{proof}
For a point $s\in G$, we write $\mathcal K(s)$ and $\mathcal U(s)$
for the fibres. The exact sequences \eqref{jstr:relative-presentation}
identify $\mathcal K(s)$ with the field-valued kernel attached to
$\mathcal U(s)$. Theorem~\ref{thm:S} gives a homogeneous basis
of degrees $a_l=\kappa_led$ on that fibre. Let $a_{\max}=\max_l a_l$ and
\[
 \mathcal Q_i=
 \mathcal K_i/(x\mathcal K_{i-e}+y\mathcal K_{i-d}).
\]

This quotient records the new generators needed in degree $i$.
Formation of the cokernel commutes with base change, and the fibre
bases need no generators above $a_{\max}$. Thus every fibre of
$\mathcal Q_i$ is zero for $i>a_{\max}$. Nakayama's lemma
gives $\mathcal Q_i=0$ in these degrees. Since $\mathcal K_i=0$
for $i<0$, induction on degree shows that $\mathcal K$ is
generated by its pieces in degrees at most $a_{\max}$.

At a point $s$ we lift a homogeneous basis of $\mathcal K(s)$ to
local sections of the bundles $\mathcal K_{a_l}$. These sections
define
\[
 \Phi:\bigoplus_lS_U(-a_l)\longrightarrow\mathcal K|_U
\]
on a neighbourhood $U$ of $s$. The preceding bound lets us choose
one neighbourhood for all degrees. For the finitely many degrees
$0\le i\le a_{\max}$, source and target have equal rank and the fibre
map at $s$ is invertible. We shrink $U$ so that all these maps are
isomorphisms.

Generation in degrees at most $a_{\max}$ then makes
$\Phi$ surjective in every degree. Its source and target have
equal rank in every degree by \eqref{jstr:field-kernel} and
\eqref{jstr:relative-presentation}, so each $\Phi_i$
is an isomorphism. This proves the assertion. Compatibility
with base change follows from \eqref{jstr:relative-presentation}
and from the actual graded-module isomorphism just constructed.
\end{proof}

\begin{proposition}[Relative truncated quotient]\label{jstr:relative-cech}
The canonical connecting map gives an isomorphism
\[
 (V_G[z,z^{-1}]/\mathcal N)_{>-e-d}
 \xrightarrow{\sim}H^2_{(x,y)}(\mathcal K)_{>-e-d},
\]
compatible with arbitrary base change. On the open sets of
Lemma~\ref{lem:relative-basis} it induces
\begin{equation}\label{jstr:relative-truncation}
 E:=(V_G[z,z^{-1}]/\mathcal N)_{\ge-e}
 \simeq E_\kappa\otimes_k\mathcal O_G
\end{equation}
as graded $S_G$-modules.
\end{proposition}

The connecting map is canonical, while its identification with the
constant module $E_\kappa$ uses a local homogeneous basis of
$\mathcal K$. Thus the preceding proposition supplies local product
structures without asserting a preferred global trivialization.

\begin{proof}
The full tail of $\mathcal N$ gives
$\mathcal N_x=V_G[z,z^{-1}]=\mathcal N_y$.
The construction of \eqref{jstr:cech-exact} works over each
coefficient ring. We locally trivialize $\mathcal U$, use the
intersection $\mathcal M_x\cap\mathcal M_y=\mathcal M$ for
$\mathcal M=S_G\otimes\mathcal U$, and take the difference
of the two lifts. It gives
\[
 0\longrightarrow V_G[z,z^{-1}]/\mathcal N
 \longrightarrow H^2_{(x,y)}(\mathcal K)
 \longrightarrow\sH\otimes_k\mathcal U.
\]
The same vanishing range proves the first assertion.
The local homogeneous basis identifies the middle term with
$\sH_\kappa\otimes_k\mathcal O_G$, proving
\eqref{jstr:relative-truncation}.

The presentation commutes with base change degreewise.
Localization and the top \v{C}ech cokernel commute with tensor
product, and the difference-of-lifts construction is unchanged
by base change. On a homogeneous basis the local-cohomology
modules are direct sums of the fixed module $\sH$, so the
asserted compatibility, including for a nonflat base change,
also follows directly from these explicit modules.
\end{proof}

\subsection{The relative chain functor}

We apply the truncated-quotient isomorphism to the chain functor.
The endpoint will become an inverse-image condition under $x$,
which explains the defining conditions on the fixed fibre below.

A dimension datum of length $r\ge1$ is a collection
$\underline\delta=(\delta_i^j)_{0\le j<r,\ i\ge0}$ with
$0\le\delta_i^j\le N$ and with each sequence eventually equal
to $N$. We extend it by
\[
 \delta_i^0=0\quad(i<0),\qquad
 \delta_i^r=\delta_{i-e}^0.
\]
The chain functor $Y_{\underline\delta}(V,\Omega)$ associates to a
test morphism $B'\to B$ the graded $S_{B'}$-submodule subbundles
\begin{equation}\label{jstr:graded-chain}
 M^0\supseteq M^1\supseteq\cdots\supseteq M^r=u_0M^0
 \quad\text{in }V_{B'}[z],\qquad \rk M_i^j=\delta_i^j,
\end{equation}
with $\mathcal O_{B'}[\Omega]M_0^0=V_{B'}$.
The term subbundle is understood in every degree. Generation is the
open surjectivity condition \eqref{jstr:finite-krylov-map} for $W=M_0^0$.

The generating condition implies
$M_i^0=V_{B'}$ for $i\ge Ned$ and $M_i^j=V_{B'}$ for
$i\ge Ned+e$, because every term contains $u_0S_{B'}M_0^0$.
Thus this functor is represented by a finite-type incidence
scheme in a finite product of Grassmannians. Data inconsistent
with these tails or with the chain inclusions give the empty
scheme. Its colength and its quotient ranks are
\begin{equation}\label{jstr:chain-data}
 c(\underline\delta)=\sum_{i\ge0}(N-\delta_i^0),
 \qquad
 \alpha_j=\sum_{i\ge0}(\delta_i^{j-1}-\delta_i^j),
 \qquad\sum_j\alpha_j=eN.
\end{equation}
The last equality follows by telescoping the shifted endpoint.

The morphism that retains only $M_0^0$ takes this scheme to
$\Gr_B(\delta_0^0,V)$. Let $Y_{\kappa,\underline\delta}$ be
its inverse image of $G_\kappa(V,\Omega)$. It is empty if
$\ell(\kappa)\ne\delta_0^0$.

We define a fixed $k$-scheme $F_\kappa^{e,d,r}(\underline\delta)$
as follows. For a test $k$-scheme $B'$, its points are flags of
graded $S_{B'}$-submodule subbundles
\[
 X^r\subseteq\cdots\subseteq X^1\subseteq E_\kappa\otimes_k\mathcal O_{B'}
\]
such that
\begin{equation}\label{jstr:universal-chain-conditions}
 X_i^r=0\ (i\le0),\qquad xX^1\subseteq X^r,
 \qquad
 \rk X_i^j=\delta_{i+e}^j-\mathsf n_i(\kappa)
 \quad(i\ge-e,\ 1\le j\le r).
\end{equation}
Invalid ranks define the empty scheme. These are closed
conditions in a finite product of flag varieties, so this is
a projective scheme.

We set
\[
 X^0=x^{-1}(X^r)
 :=\{v\in E_\kappa\otimes\mathcal O_{B'}:xv\in X^r\}.
\]
Here $x^{-1}(X^r)$ is an inverse image under multiplication by $x$
on the truncated module. This map surjects onto
$(E_\kappa)_{\ge0}$, so the inverse image is a subbundle,
as the proof below explains. In particular
$F_\kappa^{e,d,r}(\underline\delta)=\varnothing$ if
$\delta_0^0\ne m$, since the degree-zero condition on $X^r$ would
otherwise prescribe the nonzero rank $\delta_0^0-m$.

\begin{theorem}[Relative structure theorem]\label{thm:relative-structure}
For every finite-type base $B$, rank-$N$ bundle $V$, endomorphism
$\Omega$ with $1+\Omega$ invertible, profile $\kappa$, and dimension datum
$\underline\delta$, the morphism
\[
 Y_{\kappa,\underline\delta}\longrightarrow G_\kappa(V,\Omega)
\]
is Zariski locally trivial with fibre
$F_\kappa^{e,d,r}(\underline\delta)$. The local trivializations
are isomorphisms of schemes, valid on arbitrary nonreduced test
bases. No constancy of the eigenvalues or Jordan type of $\Omega$ is assumed.
\end{theorem}

\begin{proof}
We work over $G=G_\kappa(V,\Omega)$ with its universal $\mathcal U$
and $\mathcal N=S_G\mathcal U$. For a chain over $B'\to G$,
$\mathcal N_{B'}\subseteq M^0$ and
$u_0\mathcal N_{B'}\subseteq M^r\subseteq M^j$. Hence
\[
 X^j:=u_0^{-1}M^j/\mathcal N_{B'}
 \subseteq E_{B'}=(V_{B'}[z,z^{-1}]/\mathcal N_{B'})_{\ge-e}.
\]
Multiplication by $u_0$ identifies the ambient quotient
$E_{B',i}/X_i^j$ with $V_{B'}/M_{i+e}^j$ in each degree $i$.
The latter is locally free, proving that the $X_i^j$ are subbundles.
The endpoint relation says $X^r=M^0/\mathcal N_{B'}$.
Since $M^0$ has no negative degrees and
$M_0^0=\mathcal U_{B'}=(\mathcal N_{B'})_0$, we have $X_i^r=0$
for $i\le0$. The definition of $X^0$ gives
\begin{equation}\label{jstr:inverse-image-condition}
 X^0=\{v\in E_{B'}:xv\in X^r\}.
\end{equation}
The ranks satisfy
\begin{equation}\label{eq:dimX}
 \rk M_{i+e}^j=\mathsf n_i(\kappa)+\rk X_i^j
 \qquad(i\ge-e).
\end{equation}

To recover the chain, suppose $X^r\subseteq\cdots\subseteq X^1$ are
subbundles of $E_{B'}$ satisfying
\eqref{jstr:universal-chain-conditions}. Let
$\pi:V_{B'}[z,z^{-1}]_{\ge-e}\to E_{B'}$ be the quotient map and set
\[
 M^0=\pi^{-1}(X^r),\qquad
 M^j=u_0\pi^{-1}(X^j)\quad(1\le j\le r).
\]
In degrees $i\le0$, the inverse image of $X_i^r=0$ is
$(\mathcal N_{B'})_i$. This vanishes for $i<0$ and equals
$\mathcal U_{B'}$ for $i=0$, so
$M^0\subseteq V_{B'}[z]$ and $M_0^0=\mathcal U_{B'}$.
Since $\pi$ intertwines $u_0$ with $x$, the relation
$xX^1\subseteq X^r$ gives $M^1\subseteq M^0$.
The other inclusions follow from those among the $X^j$, and
$M^r=u_0M^0$ holds by construction. All terms are $S_{B'}$-stable
and contain $u_0\mathcal N_{B'}$, hence have the full tail.

Their ambient quotients are locally free degreewise. The quotient
for $M^0$ in degree $i\ge0$ is $E_{B',i}/X_i^r$, and for $M^j$ in
degree $i+e$ it is $E_{B',i}/X_i^j$. Thus the inverse-image
constructions commute with arbitrary base change.
Equation~\eqref{eq:dimX} gives the prescribed ranks for $j\ge1$, while
\[
 \rk M_i^0=\mathsf n_i(\kappa)+\rk X_i^r
 =\delta_{i+e}^r=\delta_i^0.
\]
The constructions are inverse on every test scheme and hence give
an isomorphism of relative functors.

The auxiliary term $X^0=x^{-1}(X^r)$ is also a subbundle.
Multiplication by $x$ gives a surjection
$E_{B'}\twoheadrightarrow(E_{B'})_{\ge0}$. A representative of degree
$i\ge0$ has a preimage under $u_0$ of degree $i-e\ge-e$, still
within the truncation. Taking the inverse image of the
subbundle $X^r$ therefore commutes with arbitrary base change.
The relation $xX^1\subseteq X^r$ gives $X^1\subseteq X^0$,
and commutation of $x,y$ makes $X^0$ an $S_{B'}$-submodule.
Let us apply \eqref{jstr:relative-truncation}. Its local
graded-module isomorphisms preserve all the conditions just
listed, which involve only $x,y$, the grading, and ranks.
They identify the chain functor locally with the product by
$F_\kappa^{e,d,r}(\underline\delta)$, proving the theorem.
\end{proof}

\begin{corollary}[Relative factorization]\label{cor:factor}
With $[Z]$ denoting the class of the reduction of $Z$, we have
\begin{equation}\label{jstr:relative-factorization}
 [Y_{\underline\delta}(V,\Omega)\to B]
 =\sum_{\kappa\vdash N}
 [G_\kappa(V,\Omega)\to B]
 [F_\kappa^{e,d,r}(\underline\delta)]
 \quad\text{in }K_0(\operatorname{Var}_B).
\end{equation}
The last factor acts through its constant base change to $B$.
\end{corollary}

\begin{proof}
The finitely many exact profile loci partition the underlying
space of the degree-zero Grassmannian restricted to generating
subspaces. Their inverse images partition the chain scheme.
For each profile, we refine a finite trivializing open cover from
Theorem~\ref{thm:relative-structure} into disjoint locally
closed pieces. Multiplicativity on each product and the
scissor relation give its contribution to
\eqref{jstr:relative-factorization}.

The rank strata have the specified underlying locally closed subsets,
and their reduced inverse images are the strata used in the scissor
relation. Equivalently, we may reduce a profile locus before pulling
it back. Higher minors vanish on that reduced locus, and this changes
the inverse-image stratum only by a nilpotent thickening. Hence the
identity holds in the ordinary relative Grothendieck ring.
\end{proof}

\subsection{Residue duality and a fixed graded Quot scheme}

The fixed fibre parametrizes a chain of submodules in $E_\kappa$.
To apply the graded Quot paving, we convert this into one quotient of
a graded free module. The residue pairing first replaces the chain
of submodules by a chain of finite-length quotients. The cyclic
endpoint condition then permits us to place its successive terms
in distinct grading classes and combine them. Both constructions
identify the full family functors.

We set
\[
 b_l=\kappa_led-e-d,\qquad
 \sP_\kappa=\bigoplus_{l=1}^mS\epsilon_l,
 \qquad\deg\epsilon_l=-b_l.
\]
For $\xi=(\xi_l)_l\in\sH_\kappa$ and
$p=\sum_lp_l\epsilon_l\in\sP_\kappa$, we define
\begin{equation}\label{jstr:residue-pairing}
 \langle\xi,p\rangle=
 \sum_l\coeff_{x^{-1}y^{-1}}(\xi_lp_l).
\end{equation}

\begin{proposition}[Dual form]\label{prop:dual}
The pairing \eqref{jstr:residue-pairing} is perfect in opposite
degrees and satisfies $\langle s\xi,p\rangle=\langle\xi,sp\rangle$.
Over any test scheme, annihilators identify
$F_\kappa^{e,d,r}(\underline\delta)$ with the functor of
graded $S$-submodules
\[
 \mathcal I^1\subseteq\cdots\subseteq\mathcal I^r
 \subseteq\sP_\kappa
\]
having locally free degreewise quotients and satisfying
\begin{equation}\label{jstr:dual-conditions}
 \begin{gathered}
 x\mathcal I^r\subseteq\mathcal I^1,\qquad
 \mathcal I^r\supseteq(\sP_\kappa)_{\ge0},\qquad
 \mathcal I^1\supseteq(\sP_\kappa)_{>e},\\
 \rk(\sP_\kappa/\mathcal I^j)_{i'}
   =\delta^j_{e-i'}-\mathsf n_{-i'}(\kappa)
   \quad(i'\le e,\ 1\le j\le r).
 \end{gathered}
\end{equation}
The quotient ranks are zero for $i'>e$. Here $S$ and $\sP_\kappa$
are understood after pullback to the test scheme. All these
correspondences commute with arbitrary base change.
\end{proposition}

\begin{proof}
Every monomial in $k[x^{\pm1},y]+k[x,y^{\pm1}]$ has a nonnegative
exponent in at least one variable, which multiplication by $p_l\in S$
preserves. It therefore cannot contribute to the coefficient of
$x^{-1}y^{-1}$. This proves that the pairing is well defined.
Associativity of multiplication gives its balancing property.
The basis vector $x^{-a}y^{-b}$ in the $l$th summand of
$\sH_\kappa$ has degree $\kappa_led-ae-bd$ and is paired
with the basis vector $x^{a-1}y^{b-1}\epsilon_l$ of degree
$ae+bd-\kappa_led$. These are explicit dual bases in every
degree, over every coefficient ring.

Consequently a degreewise subbundle $X$ corresponds to the
annihilator submodule $X^\perp\subseteq\sP_\kappa$, whose
quotient is locally free and has rank
$\rk(\sP_\kappa/X^\perp)_{-i}=\rk X_i$.
If $p$ annihilates $X$ and $sX\subseteq X$, then
$\langle\xi,sp\rangle=\langle s\xi,p\rangle=0$ for $\xi\in X$,
so $X^\perp$ is an $S$-submodule. Annihilators reverse inclusions
and commute with base change because the degreewise bundle sequences
are locally split.

Multiplication by $x$ on $\sH_\kappa$ is a split surjection
in every degree. A preimage of $x^{-a}y^{-b}$ is
$x^{-a-1}y^{-b}$. Its transpose is the split monomial injection
by $x$ on $\sP_\kappa$. Dualizing the resulting locally split
exact sequences gives
\[
 (x^{-1}X)^\perp=xX^\perp,\qquad
 ((\sH_\kappa)_{\ge-e})^\perp=(\sP_\kappa)_{>e}.
\]
In particular, if $X^0=x^{-1}X^r$ is taken inside the truncated
module, then
\begin{equation}\label{jstr:dual-zero-term}
 \mathcal I^0=(X^0)^\perp
   =x\mathcal I^r+(\sP_\kappa)_{>e}.
\end{equation}
The extra summand records the truncation. At degree $i'\le e$
the annihilator is $x\mathcal I^r_{i'-e}$, whereas for $i'>e$
there is no opposite degree in $E_\kappa$, so the whole ambient
space annihilates it.

Now $X_i^r=0$ for $i\le0$ is equivalent to
$\mathcal I^r\supseteq(\sP_\kappa)_{\ge0}$.
The inclusions through $X^1\subseteq X^0$ give the first
and third conditions in \eqref{jstr:dual-conditions}, using
\eqref{jstr:dual-zero-term}. The rank conditions are exactly
the remaining formula there.
Conversely, we define $\mathcal I^0$ by
\eqref{jstr:dual-zero-term} and take annihilators.
This $\mathcal I^0$ is a subbundle degreewise. Below the cutoff
it follows from the split monomial injection by $x$, and above
the cutoff the submodule is everything. Hence this inverse
construction is valid on arbitrary bases and gives all of
\eqref{jstr:universal-chain-conditions}.
\end{proof}

For the second change of description, the chain length must be coprime
to $e$. This restriction is harmless because repeating the endpoint changes
the length without changing the parameter scheme.

\begin{lemma}[Padding]\label{lem:padding}
For $r'\ge r$ we define a length-$r'$ datum by
\begin{equation}\label{jstr:padding-data}
 (\delta')_i^j=
 \begin{cases}
 \delta_i^j&0\le j<r,\\
 \delta_{i-e}^0&r\le j\le r'.
 \end{cases}
\end{equation}
Repeating the endpoint gives isomorphisms of the corresponding
graded-chain schemes, and also
\[
 F_\kappa^{e,d,r}(\underline\delta)
 \simeq F_\kappa^{e,d,r'}(\underline\delta').
\]
The degree-zero term and its colength are unchanged.
The quotient-rank sequence gains zero terms, so the
affine-stratum dimension $\daff(\underline\delta)$ of
Section~\ref{sec:affine-strata} is unchanged.
\end{lemma}

\begin{proof}
It is enough to add one term. We send
$(M^0,\ldots,M^r)$ to $(M^0,\ldots,M^r,M^r)$.
Conversely, in a chain with the padded datum the inclusion
$M^{r+1}=u_0M^0\subseteq M^r$ is between subbundles of equal
rank in every degree. Its quotient is locally free of rank
zero, so the two terms are equal. This argument is valid
over nonreduced bases.
For the fixed functor, repeat $X^r$ and use the same argument
on the two last subbundles, whose prescribed ranks coincide.
All constructions commute with base change. The additional
terms in $\daff(\underline\delta)$ have a zero quotient-rank factor.
\end{proof}

The folding construction replaces $x$ by an $r$th power
$\widetilde x^r$. Multiplication by $\widetilde x$ advances one
step along the chain, and its $r$th application uses the endpoint
condition. We multiply each original degree by $r$ and add a shift
recording the chain index. Coprimality ensures that the new degree
determines both pieces of information, so no chain data are lost.

\begin{lemma}[Folding into a graded quotient]\label{lem:chainsquot}
Suppose $\gcd(r,e)=1$. For the partition $\kappa$ and datum
$\underline\delta$, we set
\begin{equation}\label{jstr:folded-degrees}
 S'=k[\widetilde x,y],\qquad
 (\deg\widetilde x,\deg y)=(e,rd),\qquad
 \widetilde{\sP}=\bigoplus_{l=1}^mS'\epsilon_l,
 \quad \deg\epsilon_l=r(e+d-\kappa_led)=-rb_l.
\end{equation}
Every integer $h$ has a unique expression
$h=ri'+e(j-1)$ with $i'\in\mathbb Z$ and $1\le j\le r$.
We define the finitely supported function
$\widetilde{\underline n}=\widetilde{\underline n}
(e,d,r,\kappa,\underline\delta)$ by
\begin{equation}\label{jstr:folded-hilbert}
 \widetilde n_{ri'+e(j-1)}=
 \begin{cases}
 \delta^j_{e-i'}-\mathsf n_{-i'}(\kappa)&i'\le e,\\
 0&i'>e.
 \end{cases}
\end{equation}
If $\delta_0^0=m$ and every $\widetilde n_h\ge0$, then
$F_\kappa^{e,d,r}(\underline\delta)$ is isomorphic to the
graded Quot scheme of $\widetilde{\sP}$ with Hilbert function
$\widetilde{\underline n}$. If either condition fails, the
fixed chain scheme is empty. The isomorphism identifies the locally
free quotient functors over arbitrary test schemes.
\end{lemma}

\begin{proof}
The unique expression for $h$ follows by reducing it modulo $r$.
Since $e$ is invertible modulo $r$, this determines $j$, and then
$i'$. The function has finite support. It vanishes for $i'>e$.
For $i'\ll0$, both terms in the first line of
\eqref{jstr:folded-hilbert} are $N$.
For the uniform chain tail $\delta_i^j=N$ when $i\ge Ned+e$,
only the indices $-Ned<i'\le e$ can contribute.

We embed $S$ in $S'$ by $x\mapsto\widetilde x^r$, and regard
$\sP_\kappa$ as the submodule spanned over $S$ by the same
generators. An original degree $i'$ becomes degree $ri'$.
Since $S'$ is free over $S$ on
$1,\widetilde x,\ldots,\widetilde x^{r-1}$,
\[
 \widetilde{\sP}
   =\bigoplus_{j=1}^r\widetilde x^{j-1}\sP_\kappa,
 \qquad
 \widetilde{\sP}_{ri'+e(j-1)}
   =\widetilde x^{j-1}(\sP_\kappa)_{i'}.
\]
All generator degrees are multiples of $r$, and $e$ is invertible
modulo $r$, so the $r$ summands occupy distinct residue classes.
Each graded piece
belongs to exactly one summand, proving the second equality.

A graded submodule therefore cannot mix these summands. Over any
test scheme it has the unique form
\[
 \widetilde{\mathcal I}
   =\bigoplus_{j=1}^r\widetilde x^{j-1}\mathcal I^j.
\]
It is stable under $\widetilde x,y$ exactly when
\[
 y\mathcal I^j\subseteq\mathcal I^j,
 \qquad \mathcal I^1\subseteq\cdots\subseteq\mathcal I^r,
 \qquad x\mathcal I^r\subseteq\mathcal I^1.
\]

These conditions also give
$x\mathcal I^j\subseteq x\mathcal I^r\subseteq\mathcal I^1
\subseteq\mathcal I^j$, so the $\mathcal I^j$ are
$S$-submodules. Degreewise locally free quotients correspond,
and their ranks satisfy
\[
 \rk(\widetilde{\sP}/\widetilde{\mathcal I})_{ri'+e(j-1)}
   =\rk(\sP_\kappa/\mathcal I^j)_{i'}.
\]
Thus the Hilbert function in \eqref{jstr:folded-hilbert}
imposes exactly the quotient ranks in
\eqref{jstr:dual-conditions} and the cutoff $i'>e$.

It remains to check $\mathcal I^r\supseteq
(\sP_\kappa)_{\ge0}$. For $0<i'\le e$, the relevant
rank in \eqref{jstr:folded-hilbert} is
$\delta^r_{e-i'}-\mathsf n_{-i'}(\kappa)
=\delta^0_{-i'}=0$. At $i'=0$ it is
$\delta_0^0-m$, and for $i'>e$ it is zero by definition.
Hence, when $\delta_0^0=m$, the required quotient ranks
are zero in all nonnegative degrees. A locally free module
of rank zero is zero on every base. This proves the cutoff.
If $\delta_0^0\ne m$, the fixed chain scheme is already
empty, and negative ranks likewise give the empty functor.
All constructions are inverse and commute with base change,
which proves the scheme isomorphism.
\end{proof}

We can now separate the dependence on the residual operator from the
universal graded-chain contribution. The former remains in the
profile scheme $G_\kappa(V,\Omega)$, and the latter is computed by the
graded Quot theorem of Section~\ref{sec:LB}.

\begin{corollary}[Universal motivic factors]\label{jstr:motivic-factors}
For every $e,d,r,\kappa,\underline\delta$ as above there is a
polynomial
$b^{e,d,r}_{\kappa,\underline\delta}(Q)\in\mathbb Z_{\ge0}[Q]$,
independent of the field, such that
\[
 [F_\kappa^{e,d,r}(\underline\delta)]
   =b^{e,d,r}_{\kappa,\underline\delta}(\mathbb L).
\]
It has the following finite description. We pad by
\eqref{jstr:padding-data} to the smallest $r'\ge r$ coprime
to $e$, and use \eqref{jstr:folded-degrees} and
\eqref{jstr:folded-hilbert} with $r'$ and
$\underline\delta'$. If $\delta_0^0\ne\ell(\kappa)$ or some
Hilbert entry is negative, set the polynomial to zero.
Otherwise the graded Quot paving gives
\begin{equation}\label{jstr:quot-polynomial}
 b^{e,d,r}_{\kappa,\underline\delta}(Q)
   =\sum_{\sY\in\operatorname{St}(\widetilde{\underline n})}
      Q^{n^+(\sY)}.
\end{equation}
The staircase set and the exponents are those of
Theorem~\ref{lem:B} for the explicit weights and shifts in
\eqref{jstr:folded-degrees}. An empty staircase set gives zero.
Consequently
\begin{equation}\label{jstr:polynomial-factorization}
 [Y_{\underline\delta}(V,\Omega)\to B]
 =\sum_{\kappa\vdash N}
 b^{e,d,r}_{\kappa,\underline\delta}(\mathbb L_B)
 [G_\kappa(V,\Omega)\to B]
 \quad\text{in }K_0(\operatorname{Var}_B).
\end{equation}
\end{corollary}

\begin{proof}
Lemma~\ref{lem:padding} reduces to $\gcd(r,e)=1$.
Lemma~\ref{lem:chainsquot} identifies the fixed chain scheme
with the specified graded Quot scheme, or shows it is empty.
Theorem~\ref{lem:B} gives an affine paving of its reduction
and exactly the polynomial \eqref{jstr:quot-polynomial}.
Finally we substitute this class in
\eqref{jstr:relative-factorization}. All equalities take place
in the ordinary Grothendieck ring, without cancellation of
any variety class.
\end{proof}

\section{Affine strata in families}\label{sec:affine-strata}

The initial chain records the leading terms of a filtered lattice
chain. On each generating dimension stratum, we prove that the
morphism to initial chains is Zariski locally trivial with affine
fibre. Its dimension depends only on the dimensions of the graded
pieces. Exact filtration-rank conditions make the assertion valid
over arbitrary test bases.

We first normalize \(u\) to its leading operator \(u_0\). Graph
coordinates incorporate \(u_0\)-stability and the endpoint, leaving
a triangular system for \(w\)-stability. Generation makes its linear
parts surjective. The fixed-chain result is Theorem~\ref{thm:B}.
Its relative form, Theorem~\ref{rel:affine}, supplies the affine
factor in the transfer of Section~\ref{sec:transfer}.

\subsection{The filtered model}\label{jaff:setup}

Let \(k\) be a field, let \(V\) be an \(N\)-dimensional \(k\)-vector
space with \(N\ge1\), and let \(\Omega\in\operatorname{End}_k(V)\)
satisfy \(\theta_0=1+\Omega\in\operatorname{Aut}_k(V)\).
Let us fix coprime integers \(e,d\ge1\) and integers
\(\mathsf a,\mathsf b\) satisfying \(\mathsf a e+\mathsf b d=1\). With \(z\) a formal parameter, we set
\[
 \Lambda=V[[z]],\qquad
 \Lambda^{\mathrm{gr}}=V[z],\qquad
 \mathcal V=V((z)),\qquad
 \mathcal V^{\mathrm{gr}}=V[z,z^{-1}].
\]
An endomorphism of \(V\) acts coefficientwise on these spaces. The
commuting homogeneous operators
\[
 u_0=z^e\theta_0^{-\mathsf b},\qquad w_0=z^d\theta_0^{\mathsf a}
\]
have degrees \(e,d\), respectively, and are invertible on \(\mathcal V\).
They satisfy
\begin{equation}\label{jaff:recover}
 u_0^{\mathsf a}w_0^{\mathsf b}=z,\qquad w_0^eu_0^{-d}=\theta_0.
\end{equation}

The graded ring \(S=k[x,y]\), with \(\deg x=e\) and \(\deg y=d\), acts
on \(\mathcal V^{\mathrm{gr}}\) by \(x\mapsto u_0\), \(y\mapsto w_0\).
Thus \(z\) records the filtration degree, while \(\Omega\) records the
residual operator on each graded piece. The identities
\eqref{jaff:recover} will allow us to recover both from the two leading
operators.

For a linear map \(A\) on \(\Lambda\), the notation \(\deg A\ge q\)
means
\[
 A(z^i\Lambda)\subseteq z^{i+q}\Lambda\qquad(i\ge0).
\]
For maps on \(\mathcal V\), the same condition is required for every
\(i\in\mathbb Z\). A map is homogeneous of degree \(q\) if it carries
\(z^iV\) into \(z^{i+q}V\). A map of degree bounded below is continuous
and has a unique expansion into homogeneous components
\(A=\sum_{q\ge q_0}A_q\). Indeed, \(A_q(z^iv)\) is the component of
degree \(i+q\) of \(A(z^iv)\). In any fixed output degree the relevant
sum is finite. These expansions satisfy
\[
 (AB)_q=\sum_{p+p'=q}A_pB_{p'},\qquad
 \deg(AB)\ge\deg A+\deg B.
\]

If \(\deg C\ge1\), then
\begin{equation}\label{jaff:geometric-inverse}
 (1+C)^{-1}=\sum_{s\ge0}(-C)^s.
\end{equation}
This series converges in the filtration and preserves every
\(z^i\Lambda\). On the finite quotient \(\Lambda/z^H\Lambda\), it is
the polynomial \(\sum_{s=0}^{H-1}(-C)^s\).
These assertions, including the inverse formula, hold over every
commutative coefficient ring.

\begin{definition}\label{jaff:admissible}
An \emph{admissible pair} consists of commuting \(k\)-linear operators
\(u,w:\Lambda\to\Lambda\) such that
\[
 \deg(u-u_0)\ge e+1,\qquad \deg(w-w_0)\ge d+1.
\]
Linearity over \(k[[z]]\) is not required. Over a \(k\)-scheme \(B\),
an admissible family on \(V\otimes_k\mathcal O_B[[z]]\) is defined by
the same conditions, with homogeneous components required to be
regular bundle maps.
\end{definition}

If \(A\) has an invertible leading shift \(A_0\) of degree \(q\), then
\(A=A_0(1+C)\) with \(\deg C\ge1\). Consequently
\begin{equation}\label{jaff:strict-shift}
 A(z^i\Lambda)=z^{i+q}\Lambda.
\end{equation}
In particular, both members of an admissible pair are injective.
An open subspace is a \(k\)-linear subspace containing
\(z^H\Lambda\) for some \(H\). For an open subspace
\(L\subseteq\Lambda\), we write
\[
 \operatorname{in}(L)
 =\bigoplus_{i\ge0}z^iM_i,\qquad
 M_i=\{v\in V:z^iv\in L+z^{i+1}\Lambda\}.
\]
The invertibility of the leading shift gives
\(\operatorname{in}(AL)=A_0\operatorname{in}(L)\). This can be checked
either on first nonzero components or on the finite filtration of
\(\Lambda/z^H\Lambda\), where \(z^H\Lambda\subseteq L\).
Thus a \(u,w\)-stable open subspace has an \(S\)-stable initial module.
The same filtration gives
\begin{equation}\label{jaff:colength}
 \dim_k(\Lambda/L)
 =\sum_{i\ge0}\bigl(N-\dim_k M_i\bigr).
\end{equation}

\subsection{Graded chains and their finite strata}\label{jaff:finite-strata}

A graded chain of length \(r\ge1\) is a sequence of graded \(S\)-submodules
of finite colength
\[
 M^\bullet=(M^0\supseteq M^1\supseteq\cdots\supseteq M^r),
 \qquad M^r=u_0M^0.
\]
We write \(M^j=\bigoplus_{i\ge0}z^iM_i^j\), and set
\[
 \delta_i^j=\dim_k M_i^j,\qquad
 c_i^j=N-\delta_i^j,\qquad
 \gamma_i^j=\delta_i^j-\delta_i^{j+1}\quad(0\le j<r).
\]
We extend \(\delta_i^0\) by zero for \(i<0\), so that
\(\delta_i^r=\delta_{i-e}^0\).
The type and initial colength are
\[
 \alpha_j=\sum_{i\ge0}\gamma_i^{j-1}\quad(1\le j\le r),
 \qquad
 c(\delta)=\sum_{i\ge0}c_i^0.
\]
Telescoping gives \(\sum_j\alpha_j=eN\).
Zero entries of \(\alpha\) are allowed and correspond to repeated chain
terms.

We define
\begin{equation}\label{jaff:dimension}
 \daff(\delta)
 =\sum_{j=0}^{r-1}\sum_{i\ge0}
   (\delta_i^j-\delta_i^{j+1})
   \sum_{\ell=1}^d(N-\delta_{i+\ell}^j).
\end{equation}
The inner sum measures the available quotient directions in the next
\(d\) degrees, weighted by the number of generators in the
\(j\)-th chain step. The telescoping calculation at the end of the
fixed-chain proof will identify \(\daff(\delta)\) with the number of free
coordinates. Every summand is nonnegative for the dimension data of a
chain.

The chain is \emph{generating} if
\[
 k[\Omega]M_0^0=V.
\]
By Lemma~\ref{jstr:krylov}, this is equivalent to surjectivity of
\eqref{jstr:finite-krylov-map} with \(W=M_0^0\). When \(\Omega\)
is nilpotent it is also equivalent to \(M_0^0+\Omega V=V\).
The elementary weighted-image calculation of
Lemma~\ref{jstr:weighted-images} gives the uniform bounds
\begin{equation}\label{jaff:uniform-tail}
 M_i^0=V\quad(i\ge h_0:=Ned),\qquad
 M_i^j=V\quad(i\ge H_0:=Ned+e,\ 0\le j\le r).
\end{equation}

By the last assertions of that lemma the first bound holds for a
generating degree-zero subbundle over every base, also when
\(\Omega\) varies. In degrees \(i\ge Ned\) we have \(r_i\ge N\), so
the weighted monomial image \(\theta_0^{c_i}\Kr_{r_i-1}(W)\) is all
of \(V\). Every chain term contains
\(u_0M^0\), giving the second bound after shifting degree by \(e\).

We now specify the scheme structure of a fixed initial-chain stratum.
Let us choose \(h\ge0\) with \(M_i^0=V\) for \(i\ge h\), take \(H\ge h+e\), and put
\[
 E_H=\Lambda/z^H\Lambda,\qquad
 F^iE_H=z^i\Lambda/z^H\Lambda\quad(0\le i\le H).
\]
The operators \(u,w\) induce endomorphisms of \(E_H\).
Throughout, a subbundle of a finite locally free module means a
submodule whose quotient is locally free.

\begin{definition}\label{jaff:stratum-functor}
For a \(k\)-algebra \(R\), let \(\mathcal X(M^\bullet;u,w)(R)\) consist
of truncated chains of subbundles
\[
 \overline L^r\subseteq\cdots\subseteq\overline L^0\subseteq E_H\otimes_kR
\]
with the following properties.
\begin{enumerate}
\item The intersections with \(F^\bullet E_H\otimes_kR\), their
successive quotients, and the relevant quotient sequences are locally
free and commute with base change. For \(0\le i<H\) and
\(0\le j\le r\), their natural inclusions identify
\[
 \frac{\overline L^j\cap(F^iE_H\otimes_kR)}
      {\overline L^j\cap(F^{i+1}E_H\otimes_kR)}
 =z^iM_i^j\otimes_kR
 \subseteq (F^iE_H/F^{i+1}E_H)\otimes_kR .
\]
\item We have \(u\overline L^j\subseteq\overline L^j\), \(w\overline L^j\subseteq\overline L^j\),
and \(\overline L^r=u\overline L^0\).
\end{enumerate}
\end{definition}

The exact-rank filtration conditions ensure that the initial chain
is defined by subbundles and is compatible with base change. Equality
of the initial modules on geometric fibres alone would not impose
these conditions on a nonreduced base.

\begin{theorem}[Affine lifts of a fixed graded chain]\label{thm:B}
If \(M^\bullet\) is generating, then
\(\mathcal X(M^\bullet;u,w)\) is represented by a locally closed
subscheme of a finite flag variety, is independent of sufficiently
large \(H\), and admits an isomorphism
\[
 \mathcal X(M^\bullet;u,w)\simeq\mathbb A_k^{\daff(\delta)}.
\]
The assertion holds in every characteristic and identifies the
represented functors on arbitrary \(k\)-algebras.
\end{theorem}

We first describe the finite scheme by giving each chain term its own
graph chart. Simultaneous coordinates, constructed below, will also
incorporate the inclusions and the endpoint. The remaining stability
equations are solved in Section~\ref{jaff:solve}, completing the
proof of the theorem.
Let us choose graded complements
\[
 E_H=M^j_{<H}\oplus Q^j,\qquad
 M^j_{<H}=\bigoplus_{0\le i<H}z^iM_i^j.
\]
Projection along \(Q^j\otimes_kR\) restricts to a filtered map
\(\overline L^j\to M^j_{<H}\otimes_kR\) inducing the identity on associated
graded. It is an isomorphism, since induction through a finite filtration
proves that a filtered map inducing isomorphisms on every graded
piece is an isomorphism. Consequently
\begin{equation}\label{jaff:individual-graphs}
 \overline L^j
 =\{m+A^j(m):m\in M^j_{<H}\otimes_kR\},
 \qquad
 A^j\in\bigoplus_{\ell>0}
 \operatorname{Hom}_k^\ell(M^j_{<H},Q^j)\otimes_kR,
\end{equation}
where the superscript denotes the degree shift.
Conversely every such graph has the prescribed split graded quotients.

Intersection ranks define locally closed strata in the flag variety.
On each such stratum, associated graded defines a morphism to a product
of Grassmannians. Taking the fibre at \((M_i^j)\) imposes the fixed
initial chain. Stability is closed there.

The endpoint can be imposed by the closed inclusion
\(u\overline L^0\subseteq\overline L^r\). Indeed, \eqref{jaff:individual-graphs}
gives \(F^hE_H\otimes_kR\subseteq\overline L^0\). Formula
\eqref{jaff:strict-shift} gives
\[
 \ker u_H=F^{H-e}E_H,\qquad \operatorname{im}u_H=F^eE_H
\]
after every base change. Since \(H-e\ge h\), the kernel is contained
in \(\overline L^0\). Writing \(E_{H,R}=E_H\otimes_kR\), the induced map
identifies \(E_{H,R}/\overline L^0\) with \(F^eE_{H,R}/u\overline L^0\) and gives
an exact sequence
\[
 0\longrightarrow E_{H,R}/\overline L^0
 \xrightarrow{\ \bar u\ }E_{H,R}/u\overline L^0
 \longrightarrow E_{H,R}/F^eE_{H,R}\longrightarrow0.
\]

The outer terms are locally free, so the middle term is locally
free as well. Thus \(u\overline L^0\) is a subbundle over every test algebra.
Strictness of the filtered shift gives its associated graded
\(u_0M^0=M^r\). An inclusion \(u\overline L^0\subseteq\overline L^r\) therefore
induces an isomorphism on associated graded and is an equality by
the finite-filtration argument.

The graph formula also proves independence of \(H\). Above the last
nonfull graded piece, every graph map has zero target, so the
inverse-image lattice contains the corresponding tail over every test
algebra. Increasing \(H\) merely adjoins these forced full pieces.
Thus the finite model recovers the open lattice chains over fields
and imposes the same uniform tail in families.

\subsection{Normalizing the first operator}\label{jaff:normalization}

We first remove the higher terms of \(u\) without changing the initial
chain. The construction uses generators in degrees \(0,\ldots,e-1\)
and replaces each of their \(u_0\)-iterates by the corresponding
\(u\)-iterate.
Let
\[
 H_e=\bigoplus_{0\le i<e}z^iV.
\]
The subspace \(u_0^sH_e\) occupies precisely degrees
\(se,\ldots,se+e-1\), with an invertible coefficient action in each.
Thus every element of \(\Lambda\) has a unique expression
\(\sum_{s\ge0}u_0^sx_s\), with \(x_s\in H_e\). We define
\begin{equation}\label{jaff:normalizing-map}
 \Gamma\left(\sum_{s\ge0}u_0^sx_s\right)
 =\sum_{s\ge0}u^sx_s.
\end{equation}
The formula also makes sense over any coefficient algebra.

\begin{lemma}\label{jaff:normalize}
The map \(\Gamma\) is a filtration-preserving automorphism,
\(\deg(\Gamma-1)\ge1\), and
\[
 \Gamma u_0=u\Gamma,\qquad
 w'=\Gamma^{-1}w\Gamma,\qquad
 [u_0,w']=0,\qquad
 \deg(w'-w_0)\ge d+1.
\]
It induces an isomorphism
\[
 \mathcal X(M^\bullet;u,w)
 \simeq\mathcal X(M^\bullet;u_0,w').
\]
On each finite truncation, this isomorphism and its inverse are
polynomial in the higher coefficients of \(u,w\), so they apply
to admissible families and commute with arbitrary base change.
\end{lemma}
\begin{proof}
The telescoping identity
\[
 u^s-u_0^s=\sum_{j=0}^{s-1}u^j(u-u_0)u_0^{s-1-j}
\]
shows that \(\deg(u^s-u_0^s)\ge se+1\).
Applied to the homogeneous components of \(x_s\), this proves the
degree estimate for \(\Gamma-1\). Formula
\eqref{jaff:geometric-inverse} gives the inverse. Reindexing
\eqref{jaff:normalizing-map} yields \(\Gamma u_0=u\Gamma\).
Commutation of \(u,w\) gives \([u_0,w']=0\), and
\[
 w'-w_0
 =\Gamma^{-1}\bigl((w-w_0)\Gamma+
 w_0(\Gamma-1)-(\Gamma-1)w_0\bigr)
\]
has degree at least \(d+1\).

The required map on chains sends
\(L^\bullet\) to \(\Gamma^{-1}L^\bullet\), and its inverse applies
\(\Gamma\). Their associated graded maps are the identity, so they
preserve the initial chain, and conjugation carries the stability
and endpoint conditions to those for \(u_0,w'\).
Modulo \(z^H\), every defining series and inverse is finite, with
coefficients polynomial in the finitely many operator entries involved.
\end{proof}

We henceforth assume \(u=u_0\). Since
\(\mathcal V=\bigcup_{s\ge0}u_0^{-s}\Lambda\), the operator \(w\)
extends uniquely to \(\mathcal V\) by
\(w(u_0^{-s}v)=u_0^{-s}w(v)\), retaining its degree bound.

\subsection{Coordinates on chains with fixed initial module}
\label{jaff:chain-coordinates}

We choose generators adapted to the successive chain quotients and
record their lifts in chosen complements. Extending those lifts by
\(u_0\) gives coordinates compatible with the entire chain.

Let \(\mathfrak g\) be the algebra of linear endomorphisms of
\(\mathcal V\) that commute with \(u_0\) and have degree bounded below.
We write \(\mathfrak g_\ell\) for its homogeneous degree-\(\ell\) part.
Homogeneous components remain in \(\mathfrak g\), and
\(\mathfrak g_\ell\mathfrak g_{\ell'}\subseteq
\mathfrak g_{\ell+\ell'}\).
If a graded subspace \(G\subseteq \mathcal V^{\mathrm{gr}}\) gives a decomposition
\[
 \mathcal V^{\mathrm{gr}}=\bigoplus_{s\in\mathbb Z}u_0^sG,
\]
restriction induces
\begin{equation}\label{jaff:g-restriction}
 \mathfrak g_\ell
 \simeq\operatorname{Hom}_k^\ell(G,\mathcal V^{\mathrm{gr}}).
\end{equation}
To extend a map on \(G\), require \(A(u_0^sv)=u_0^sA(v)\) and then
extend continuously. In particular, \(G=H_e\) shows that
\(\dim_k\mathfrak g_\ell=eN^2\).
The restriction of any member of \(\mathfrak g\) is a
\(k[u_0,u_0^{-1}]\)-linear map
\(\mathcal V^{\mathrm{gr}}\to\mathcal V\).

We set
\[
 \mathfrak p_\ell
 =\{A\in\mathfrak g_\ell:
       AM^j\subseteq M^j\text{ for }0\le j<r\}.
\]
The quotient by \(\mathfrak p_\ell\) records only those components
of an operator that move a chain term outside itself.
We have
\(\mathfrak p_\ell\mathfrak p_{\ell'}\subseteq
\mathfrak p_{\ell+\ell'}\), and \(w_0\in\mathfrak p_d\).
Let us choose graded complements
\[
 M^j=G^j\oplus M^{j+1},\qquad
 \Lambda^{\mathrm{gr}}=M^j\oplus Q^j
 \quad(0\le j<r),
\]
and put \(G=\bigoplus_jG^j\),
\(G^{\ge j}=\bigoplus_{q\ge j}G^q\), and
\(G^{<j}=\bigoplus_{q<j}G^q\).

\begin{lemma}\label{jaff:adapted-generators}
We have
\[
 M^0=\bigoplus_{s\ge0}u_0^sG,\qquad
 \mathcal V^{\mathrm{gr}}=\bigoplus_{s\in\mathbb Z}u_0^sG,
\]
and, for every \(j\),
\begin{equation}\label{jaff:adapted-chain}
 M^j
 =\bigoplus_{s\ge0}u_0^sG^{\ge j}
  \ \oplus\
  \bigoplus_{s\ge1}u_0^sG^{<j}.
\end{equation}
Moreover, \(A\in\mathfrak g_\ell\) belongs to \(\mathfrak p_\ell\)
if and only if \(A(G^j)\subseteq M^j\) for all \(j<r\).
\end{lemma}
\begin{proof}
We iterate \(M^0=G\oplus u_0M^0\). Because \(u_0\) raises degree
and \(M^0\) has no negative degrees, the iteration terminates in
each degree, giving the first direct sum. Every homogeneous Laurent
vector enters the full tail of \(M^0\) after multiplication by a large power of
\(u_0\), giving the second. Substituting the first decomposition
into \(M^j=G^{\ge j}\oplus u_0M^0\) gives the chain formula.

Preservation of the chain implies the conditions on \(G^j\subseteq M^j\).
Conversely, we assume these conditions and commute \(A\)
past the powers of \(u_0\) in the formula.
If \(q<j\), then a generator from \(G^q\) occurs in \(M^j\) only with
a positive power of \(u_0\), and its image lies in
\(u_0M^0=M^r\subseteq M^j\). If \(q\ge j\), its image lies in
\(M^q\subseteq M^j\).
These arguments are identities of split graded modules and remain
valid over an arbitrary coefficient ring.
\end{proof}

For \(\ell\ge1\) we define
\[
 \mathcal T_\ell
 =\bigoplus_{j<r}\operatorname{Hom}_k^\ell(G^j,Q^j),
 \qquad \mathcal T=\bigoplus_{\ell\ge1}\mathcal T_\ell.
\]
Only finitely many terms are nonzero, and
\begin{equation}\label{jaff:T-rank}
 \dim_k\mathcal T_\ell
 =\sum_{j<r}\sum_{i\ge0}\gamma_i^j c_{i+\ell}^j.
\end{equation}
For \(\phi=\sum_{\ell\ge1}\phi_\ell\), we extend each \(\phi_\ell|_G\)
by \eqref{jaff:g-restriction} to
\(\widehat\phi_\ell\in\mathfrak g_\ell\), and write
\[
 g_\phi=1+\widehat\phi,\qquad
 \widehat\phi=\sum_{\ell\ge1}\widehat\phi_\ell.
\]
Let \(\mathcal C(M^\bullet)\) be the functor of
Definition~\ref{jaff:stratum-functor} with \(w\)-stability omitted.
The next proposition identifies its points with the corrections
\(\phi\in\mathcal T\). The extension to \(\widehat\phi\) propagates
each correction to all \(u_0\)-translates of its generator.

\begin{proposition}\label{jaff:graph-isomorphism}
The assignment
\[
 \phi\longmapsto
 \bigl(g_\phi(M^j_{<H}\otimes_kR)\bigr)_{0\le j\le r}
\]
defines an isomorphism from the affine space with underlying vector
space \(\mathcal T\) to \(\mathcal C(M^\bullet)\), functorially in
every \(k\)-algebra \(R\).
\end{proposition}
\begin{proof}
The map \(\widehat\phi\) strictly raises degree, so
\[
 g_\phi^{-1}=\sum_{s=0}^{H-1}(-\widehat\phi)^s
 \quad\text{on }E_H\otimes_kR.
\]
It commutes with \(u_0\) and has identity associated graded.
Its images therefore give a chain in \(\mathcal C(M^\bullet)(R)\).

Conversely, \eqref{jaff:individual-graphs} gives a direct sum
\(E_H\otimes_kR=\overline L^j\oplus(Q^j\otimes_kR)\).
For \(v\in G^j\otimes_kR\), let \(\phi(v)\) be the unique member
of \(Q^j\otimes_kR\) for which \(v+\phi(v)\in\overline L^j\).
The graph condition makes \(\phi\) strictly degree-raising.
Formula \eqref{jaff:adapted-chain} now gives
\[
 g_\phi(M^j_{<H}\otimes_kR)\subseteq\overline L^j.
\]
Indeed generators from \(G^q\), \(q\ge j\), have their chosen lifts
in \(\overline L^q\subseteq\overline L^j\). Generators with \(q<j\) occur with a
positive power of \(u_0\), and their lifts lie in
\(u_0\overline L^0=\overline L^r\subseteq\overline L^j\).
The inclusion induces an isomorphism on associated graded and is
therefore equality.

Both constructions are polynomial. The individual graph map of
\(g_\phi M^j_{<H}\) is
\[
 \operatorname{pr}_{Q^j}g_\phi|_{M^j_{<H}}\,
 \bigl(\operatorname{pr}_{M^j_{<H}}g_\phi|_{M^j_{<H}}\bigr)^{-1}.
\]
The inverse matrix is a finite geometric series in a strictly
degree-raising matrix. The inverse construction restricts an individual
graph map to \(G^j\). Thus these natural inverse transformations are
morphisms of representing schemes, including on nonreduced test bases.
\end{proof}

\subsection{Polynomial stability equations}\label{jaff:equations}

It remains to impose \(w\)-stability. For \(\phi\in\mathcal T\), we set
\(w^\phi=g_\phi^{-1}wg_\phi\). The chain corresponding to \(\phi\)
is \(w\)-stable exactly when every homogeneous component of
\(w^\phi\) preserves each \(M^j\), \(j<r\). Stability of the
endpoint follows from commutation with \(u_0\). In degree
\(d+\ell\), the new unknown \(\phi_\ell\) enters only through its
commutator with \(w_0\). The other terms depend on lower-degree
coordinates, so the equations can be treated in increasing order
of \(\ell\).

\begin{proposition}\label{jaff:triangular}
We have \(w^\phi_d=w_0\), and for \(\ell\ge1\)
\begin{equation}\label{jaff:triangular-component}
 w^\phi_{d+\ell}
 =[w_0,\widehat\phi_\ell]+
 P_\ell(\phi_1,\ldots,\phi_{\ell-1}),
\end{equation}
where \(P_\ell\) is polynomial with values in \(\mathfrak g_{d+\ell}\).
For \(\ell\ge0\), restriction and projection induce isomorphisms
\begin{equation}\label{jaff:quotient-coordinates}
 \tau_\ell:
 \bigoplus_{j<r}\operatorname{Hom}_k^\ell(G^j,Q^j)
 \xrightarrow{\ \sim\ }\mathfrak g_\ell/\mathfrak p_\ell.
\end{equation}
Commutation with \(w_0\) induces
\[
 \operatorname{ad}_\ell:
 \mathfrak g_\ell/\mathfrak p_\ell
 \longrightarrow
 \mathfrak g_{\ell+d}/\mathfrak p_{\ell+d},
 \qquad A\longmapsto[w_0,A].
\]
In the coordinates of Proposition~\ref{jaff:graph-isomorphism}, the
stratum is defined scheme-theoretically by
\begin{equation}\label{jaff:stability-system}
 \operatorname{ad}_\ell\bigl(\tau_\ell(\phi_\ell)\bigr)
 =-\bigl(P_\ell(\phi_{<\ell})+\mathfrak p_{\ell+d}\bigr),
 \qquad \ell\ge1.
\end{equation}
\end{proposition}
\begin{proof}
The degree-\((d+\ell)\) component of
\((1+\widehat\phi)^{-1}w(1+\widehat\phi)\) is the finite sum of
products
\[
 (-1)^s\widehat\phi_{\ell_1}\cdots\widehat\phi_{\ell_s}
 w_{d+q}\widehat\phi_{\ell'}^{\,\epsilon},
 \qquad
 \ell_1+\cdots+\ell_s+q+\epsilon\ell'=\ell,
\]
where \(\ell_i,\ell'\ge1\), \(q\ge0\), and
\(\epsilon\in\{0,1\}\). When \(\epsilon=0\), the final factor and
its index \(\ell'\) are omitted. The positivity of the remaining
indices makes the sum finite in each degree.
The only terms involving \(\phi_\ell\) are
\(w_0\widehat\phi_\ell-\widehat\phi_\ell w_0\).
All other terms involve strictly smaller indices, proving
\eqref{jaff:triangular-component}. Positivity of the coordinate degrees
is the reason that no nonlinear term involving the current unknown
appears.

By \eqref{jaff:g-restriction} and
Lemma~\ref{jaff:adapted-generators}, restriction gives
\[
 \mathfrak g_\ell/\mathfrak p_\ell
 \simeq
 \bigoplus_{j<r}
 \operatorname{Hom}_k^\ell(G^j,\mathcal V^{\mathrm{gr}}/M^j).
\]
For \(\ell\ge0\), the image degrees are nonnegative, where \(Q^j\)
represents the quotient. This gives
\eqref{jaff:quotient-coordinates}.
Since \(w_0\in\mathfrak p_d\),
\([w_0,\mathfrak p_\ell]\subseteq\mathfrak p_{\ell+d}\).
Preservation of each graded module is equivalent to preservation by
each homogeneous component, so the preceding identities give
\eqref{jaff:stability-system}.

On \(E_H\), the components of the maps to the universal quotients are
precisely these equations. Every change of coordinates just used has
a polynomial inverse. Hence the equations identify the defining
ideals and not only their geometric zero sets. The calculation remains
valid over every coefficient algebra.
\end{proof}

\subsection{Surjectivity from generation}\label{jaff:surjectivity}

We prove surjectivity of the commutator maps by showing that every
functional on their cokernels vanishes. A residue pairing expresses
such a functional as an endomorphism, which generation will rule out.
This step is proved first over a field.

\begin{proposition}\label{jaff:ad-surjective}
If \(k[\Omega]M_0^0=V\), then
\(\operatorname{ad}_\ell\) is surjective for every \(\ell\ge0\).
\end{proposition}
\begin{proof}
\emph{The residue pairing.}
The module \(\mathcal V^{\mathrm{gr}}\) is free of rank \(eN\) over
\(k[u_0,u_0^{-1}]\). Let us choose a homogeneous basis
\((x_\alpha)\) of \(H_e\), with
\(\epsilon_\alpha=\deg x_\alpha\in\{0,\ldots,e-1\}\).
For \(A\in\mathfrak g_q\), the matrix entries have the form
\[
 A_{\beta\alpha}=
 \begin{cases}
  \lambda_{\beta\alpha}(A)u_0^s,
     &se=q+\epsilon_\alpha-\epsilon_\beta,\\
  0,&e\nmid q+\epsilon_\alpha-\epsilon_\beta,
 \end{cases}
 \qquad \lambda_{\beta\alpha}(A)\in k.
\]

Every allowed coefficient is independent by
\eqref{jaff:g-restriction}. We define
\[
 \langle A,B\rangle
 =\operatorname{Res}\operatorname{tr}(AB),
\]
where the trace is the matrix trace over \(k[u_0,u_0^{-1}]\), and
\(\operatorname{Res}\) extracts the coefficient of \(u_0^{-1}\).

The pairing vanishes on
\(\mathfrak g_q\times\mathfrak g_{q'}\) unless \(q+q'=-e\), and
\begin{equation}\label{jaff:trace-perfect}
 \mathfrak g_q\times\mathfrak g_{-q-e}\longrightarrow k
\end{equation}
is perfect. Indeed, let \(E_{\beta\alpha}\) denote the matrix unit
sending \(x_\alpha\) to \(x_\beta\). For an allowed homogeneous
unit \(u_0^sE_{\beta\alpha}\) of degree \(q\), the dual unit is
\(u_0^{-s-1}E_{\alpha\beta}\), of degree \(-q-e\), and
\[
 \bigl\langle u_0^sE_{\beta\alpha},
               u_0^{-s-1}E_{\alpha\beta}\bigr\rangle=1.
\]
Distinct matrix units have the corresponding Kronecker pairings.
This explains the shift by \(-e\) without a division by the rank
or any other integer. Cyclicity of matrix trace gives
\begin{equation}\label{jaff:trace-invariance}
 \langle[C,A],B\rangle=-\langle A,[C,B]\rangle.
\end{equation}

\emph{A dual obstruction.}
Suppose that \(\operatorname{ad}_\ell\) is not surjective, and put
\(h=\ell+d+e\). We lift a nonzero functional on its cokernel to
\(\mathfrak g_{\ell+d}\). It vanishes on both
\(\mathfrak p_{\ell+d}\) and \([w_0,\mathfrak g_\ell]\).
The perfect pairing \eqref{jaff:trace-perfect} represents it by a
nonzero \(\eta\in\mathfrak g_{-h}\).
Equation \eqref{jaff:trace-invariance} and perfectness imply
\([w_0,\eta]=0\), since this commutator has degree \(-\ell-e\) and
pairs to zero with every member of \(\mathfrak g_\ell\).
Since \(\eta\) already commutes with \(u_0\), the
identities \eqref{jaff:recover} show that it commutes with \(z\) and
\(\theta_0\). Consequently
\begin{equation}\label{jaff:dual-shift}
 \eta(z^iv)=z^{i-h}\eta_*(v),\qquad
 0\ne\eta_*\in\operatorname{End}_k(V),\qquad
 [\eta_*,\theta_0]=0.
\end{equation}

\emph{Vanishing on the generators.}
We claim that \(\eta_*M_0^0=0\). Otherwise, we choose
\(v_0\in M_0^0\) with \(y_0=\eta_*(v_0)\ne0\).
We write \(-h=i_1+j_1e\), where \(0\le i_1<e\), and put
\(y_1=\theta_0^{\mathsf b j_1}y_0\). Then
\[
 \eta(v_0)=u_0^{j_1}(z^{i_1}y_1).
\]
Let us choose the homogeneous basis of \(H_e\) to contain \(z^{i_1}y_1\),
and let
\(\xi_1:\mathcal V^{\mathrm{gr}}\to k[u_0,u_0^{-1}]\)
be its coordinate functional. We scale it to take the value \(u_0^{-1}\)
on \(\eta(v_0)\), and use \(v_0\) as the image vector:
\[
 \xi=u_0^{-1-j_1}\xi_1,\qquad A(v)=\xi(v)v_0.
\]

The coordinate functional \(\xi_1\) has degree \(-i_1\), so
\[
 \deg\xi=-e-j_1e-i_1=h-e=\ell+d.
\]
Thus \(A\in\mathfrak g_{\ell+d}\). For this rank-one map, positivity
forces preservation of the chain. For homogeneous \(v\in M^j\) of degree
\(i\ge0\), a nonzero value
\(\xi(v)\) is a scalar multiple of \(u_0^s\) with
\[
 se=i+\ell+d>0.
\]
Since \(\ell\ge0\) and \(d>0\), this forces \(s\ge1\), and
\[
 A(v)\in u_0^skv_0
 \subseteq u_0M^0=M^r\subseteq M^j.
\]

Hence \(A\in\mathfrak p_{\ell+d}\), so \(\langle A,\eta\rangle=0\).
But the trace of the rank-one endomorphism
\(A\eta:v\mapsto\xi(\eta(v))v_0\) is \(\xi(\eta(v_0))\).
Therefore \(\langle A,\eta\rangle=1\), contradicting the chosen
annihilation. This proves the claim.

\emph{Generation eliminates the obstruction.}
Finally, \(\eta_*\) commutes with \(\Omega=\theta_0-1\).
Generation and \(\eta_*M_0^0=0\) give
\[
 \eta_*V
 =\eta_*\!\left(\sum_{s=0}^{N-1}\Omega^sM_0^0\right)
 =\sum_{s=0}^{N-1}\Omega^s\eta_*M_0^0=0,
\]
contrary to \eqref{jaff:dual-shift}. The argument uses the trace
pairing on the full matrix algebra and makes no division by an
integer, so it is valid in every characteristic.
\end{proof}

\subsection{Solving the triangular system}\label{jaff:solve}

Surjectivity lets us solve each equation after the lower-degree
coordinates have been chosen. The following lemma records this
successive elimination as a polynomial isomorphism over the base.
The same argument will apply to the positive-weight equations of
the graded Quot cells in Section~\ref{sec:LB}.

\begin{lemma}[Triangular equations over a base]\label{jaff:triangular-elimination}
Let \(\mathcal E_i,\mathcal F_i\), \(1\le i\le s\), be vector bundles
on a scheme \(B\), and let \(A_i:\mathcal E_i\twoheadrightarrow
\mathcal F_i\) be surjections. Let
\(p_i:\bigoplus_{j<i}\mathcal E_j\to\mathcal F_i\) be morphisms of
total spaces over \(B\), polynomial in the fibre coordinates, and let
\(Z\) be the equation scheme
\[
 A_iv_i+p_i(v_1,\ldots,v_{i-1})=0\qquad(1\le i\le s).
\]
Zariski locally over \(B\), this scheme is isomorphic to the total
space of \(\bigoplus_i\ker A_i\). The isomorphisms commute with
arbitrary base change. In particular, if the sum of the kernel ranks
is \(d_{\mathrm{aff}}\), then \(Z\to B\) is locally trivial with fibre
\(\mathbb A^{d_{\mathrm{aff}}}\).
\end{lemma}
\begin{proof}
Locally we choose splittings \(s_i:\mathcal F_i\to\mathcal E_i\).
Once \(v_{<i}\) is known, a particular solution is
\(-s_ip_i(v_{<i})\), and the remaining freedom is \(\ker A_i\).
Successive substitution gives the inverse polynomial maps
\begin{equation}\label{jaff:recursive-coordinates}
 v_i=\zeta_i-s_ip_i(v_{<i}),\qquad
 \zeta_i=v_i+s_ip_i(v_{<i}),\qquad \zeta_i\in\ker A_i.
\end{equation}
Indeed, applying \(A_i\) gives the defining equation, and the two
formulas are inverse by induction on \(i\). They are identities over
every test scheme. Trivializing the kernels on a further open cover
gives the final assertion.
\end{proof}

\begin{proof}[Proof of Theorem~\ref{thm:B}]
The finite incidence description and independence of truncation were
proved after its statement. Lemma~\ref{jaff:normalize} reduces to
\(u=u_0\). We transport the map of
Proposition~\ref{jaff:ad-surjective} through
\eqref{jaff:quotient-coordinates}, obtaining surjections
\[
 A_\ell:\mathcal T_\ell\twoheadrightarrow\mathcal T_{\ell+d}
 \qquad(\ell\ge1).
\]
Explicitly, \(A_\ell=\tau_{\ell+d}^{-1}\operatorname{ad}_\ell\tau_\ell\).
For \(\phi\in\mathcal T_\ell\) and \(v\in G^j\), its \(j\)-th
component is
\begin{equation}\label{jaff:linear-coordinate-map}
 (A_\ell\phi)(v)
 =\operatorname{pr}_{Q^j}
   \bigl(w_0\widehat\phi(v)-\widehat\phi(w_0v)\bigr).
\end{equation}
Here \(\operatorname{pr}_{Q^j}\) is projection along \(M^j\), and
\(\widehat\phi\) is the extension commuting with \(u_0\) from
\eqref{jaff:g-restriction}. The expression has degree \(\ell+d\),
as required for the target coordinate space.

Let \(p_\ell\) be the transported polynomial term in
\eqref{jaff:stability-system}.
The equations become
\[
 A_\ell\phi_\ell=-p_\ell(\phi_1,\ldots,\phi_{\ell-1}).
\]
There are only finitely many nonzero coordinate spaces.
Lemma~\ref{jaff:triangular-elimination}, together with
Propositions~\ref{jaff:graph-isomorphism} and~\ref{jaff:triangular},
identifies the stratum with \(\prod_{\ell\ge1}\ker A_\ell\) as a scheme,
over every test \(k\)-algebra.

Its dimension is
\[
 \sum_{\ell\ge1}
   \bigl(\dim\mathcal T_\ell-\dim\mathcal T_{\ell+d}\bigr)
 =\sum_{\ell=1}^d\dim\mathcal T_\ell
 =\daff(\delta),
\]
where the coordinate spaces of degree greater than \(d\) cancel in
the first sum, and \eqref{jaff:T-rank} identifies the remaining terms.
\end{proof}

\subsection{The relative affine fibration}\label{jaff:relative}

The initial chain, residual operator, and higher operator coefficients
may now vary. Exact filtration ranks define the initial-chain
morphism. We trivialize it by choosing complements locally and
applying the same polynomial formulas. Nakayama's lemma supplies
surjectivity of the linear bundle maps.

Let \(B\) be a finite-type \(k\)-scheme, \(V_B\) a rank-\(N\)
vector bundle, and \(\Omega\) an endomorphism of \(V_B\) for which
\(\theta_0=1+\Omega\) is an automorphism.
Let \(\mathcal L\) be a formal vector bundle, locally isomorphic to
\(\mathcal O_B[[z]]^N\), with a fixed identification
\(\mathcal L/z\mathcal L=V_B\). Thus
\(\operatorname{gr}_z\mathcal L=V_B[z]\), canonically.
Suppose \(u,w\) are commuting filtered \(\mathcal O_B\)-linear operators
whose leading operators on this associated graded are
\[
 u_0=z^e(1+\Omega)^{-\mathsf b},\qquad
 w_0=z^d(1+\Omega)^{\mathsf a},
 \qquad
 \deg(u-u_0)\ge e+1,\quad\deg(w-w_0)\ge d+1
\]
in a local formal frame. The last inequalities mean equality of the
specified leading components and so are independent of the frame.
The eigenvalues and Jordan type may vary on \(B\).

Let us fix a compatible dimension datum
\(\delta=(\delta_i^j)_{i\ge0,\,0\le j<r}\):
\[
 0\le\delta_i^r\le\delta_i^{r-1}\le\cdots\le\delta_i^0\le N,
 \qquad
 \delta_i^r=\delta_{i-e}^0,\qquad
 \delta_i^0=0\quad(i<0).
\]
We also require \(\delta_i^0=N\) for \(i\ge h_0\) and
\(\delta_i^j=N\) for \(i\ge H_0\), \(0\le j\le r\).
These are the uniform tails \eqref{jaff:uniform-tail} of every
generating chain. For a subbundle \(W\subseteq V_B\), generation
means \(\mathcal O_B[\Omega]W=V_B\). By Lemma~\ref{jstr:krylov} it
is the open condition that \eqref{jstr:finite-krylov-map} be
surjective. It is compatible with arbitrary base change and can be
tested on residue fields, even over a nonreduced base.

Let \(Y_\delta(V_B,\Omega)\) be the relative scheme over \(B\) of
generating graded \(S_B\)-stable chains in \(V_B[z]\) with these
dimensions and endpoint \(M^r=u_0M^0\).
It is a locally closed subscheme of a finite product of relative
Grassmannians. Inclusions, stability, and the endpoint are incidence
equations, while \(\mathcal O_B[\Omega]M_0^0=V_B\) is the open
surjectivity condition just described. We use the full incidence
scheme structure, including on nonreduced test bases.

Let us choose any common \(H\ge H_0\).
Inside the relative finite flag scheme for
\(\mathcal E_H=\mathcal L/z^H\mathcal L\), we take the \(j\)-th term
to have rank \(\sum_{i<H}\delta_i^j\), and impose the exact ranks of
all intersections with the \(z\)-adic filtration prescribed by
\(\delta\). The inverse-image lattices then have
\(\operatorname{rank}(\mathcal L/L^0)=c(\delta)\) and
\(\operatorname{rank}(L^{j-1}/L^j)=\alpha_j\).

The associated graded bundles define a morphism to the relevant
product of relative Grassmannians, compatible with base change.
Imposing stability, the endpoint, and generation gives a scheme
\(\mathcal X_\delta(\mathcal L;u,w)\) and a morphism
\begin{equation}\label{jaff:initial-morphism}
 \begin{aligned}
 \rho_\delta:\mathcal X_\delta(\mathcal L;u,w)
 &\longrightarrow Y_\delta(V_B,\Omega),\\
 L^\bullet&\longmapsto\operatorname{gr}_zL^\bullet
 \end{aligned}
\end{equation}
over \(B\). Its degree-\(i\), term-\(j\) component is the subbundle
\[
 \frac{L^j\cap z^i\mathcal L}{L^j\cap z^{i+1}\mathcal L}
 \subseteq z^iV_B.
\]
The exact intersection-rank conditions ensure that these subbundles
and the morphism commute with base change. The morphism itself uses
no choice of complements. Those choices enter only its local
trivializations. Enlarging \(H\) adds only forced full graded pieces
and does not change the construction.

\begin{theorem}[Relative affine fibration]\label{rel:affine}
For the above admissible family with \(1+\Omega\) invertible,
the morphism \(\rho_\delta\) is Zariski locally trivial with fibre
\(\mathbb A^{\daff(\delta)}\).
More precisely, there is a finite Zariski open cover
\((U_s)\) of \(Y_\delta(V_B,\Omega)\) and isomorphisms over \(U_s\)
\[
 \mathcal X_\delta(\mathcal L;u,w)
 \times_{Y_\delta(V_B,\Omega)}U_s
 \simeq U_s\times\mathbb A^{\daff(\delta)}.
\]
The isomorphisms are valid on arbitrary test schemes, including
nonreduced schemes, and commute with arbitrary base change.
The residual operator \(\Omega\) and the higher coefficients of \(u,w\)
may vary on \(B\), with no Jordan-type stratification required.
\end{theorem}
\begin{proof}
\emph{Local coordinates.}
We work first over an open subset of \(B\) with a formal frame of
\(\mathcal L\), and pull this frame back to the graded-chain scheme.
In this frame, \(\theta_0\) has regular entries and invertible
determinant, so \(\theta_0^{-1}=\operatorname{adj}(\theta_0)/\det(\theta_0)\)
is regular as well. All integer powers occurring in the leading
operators and the normalization are therefore regular on the base.
For a map \(C\) raising degree, its inverse \((1+C)^{-1}\) modulo
\(z^H\) is the finite polynomial \(\sum_{j=0}^{H-1}(-C)^j\).
Applying the formula \eqref{jaff:normalizing-map} over this coefficient
ring makes \(u=u_0\) regularly on the chosen open subset.

On an open subset of \(Y_\delta(V_B,\Omega)\), we choose graded bundle
complements
\[
 M^j=G^j\oplus M^{j+1},\qquad
 V_B[z]=M^j\oplus Q^j
\]
in the finite range that is not forced to be full.
They exist because the universal degree pieces and their quotients
are vector bundles.

Iterating the split identity \(M^0=G\oplus u_0M^0\), where
\(G=\bigoplus_jG^j\), gives the decompositions of
Lemma~\ref{jaff:adapted-generators} over the coefficient ring.
We extend each correction on \(G^j\) by commuting with \(u_0\), and
form \(g_\phi=1+\widehat\phi\). Its inverse is the finite
geometric series on the truncation. Conversely, restriction of
the individual graph maps to \(G^j\) recovers the corrections.
The two graph formulas in Proposition~\ref{jaff:graph-isomorphism}
are thus inverse polynomial maps over this open base. Their
coordinate spaces are the vector bundles
\[
 \mathcal T_\ell
 =\bigoplus_{j<r}\bigoplus_{i\ge0}
   \operatorname{Hom}(G_i^j,Q_{i+\ell}^j),
 \qquad
 \operatorname{rank}\mathcal T_\ell
 =\sum_{j<r,i\ge0}
   (\delta_i^j-\delta_i^{j+1})(N-\delta_{i+\ell}^j).
\]

Proposition~\ref{jaff:triangular} gives polynomial bundle equations
\[
 A_\ell\phi_\ell=-p_\ell(\phi_{<\ell}),\qquad
 A_\ell:\mathcal T_\ell\longrightarrow\mathcal T_{\ell+d}.
\]
The linear maps \(A_\ell\) depend on the graded chain and on \(\Omega\),
but not on the higher coefficients of \(u,w\).
Formula~\eqref{jaff:linear-coordinate-map} expresses them through
the leading operators, the chosen complements, and the extension
commuting with \(u_0\). These are regular bundle maps on the chosen
open set, so the formula remains regular when the Jordan type of
\(\Omega\) changes.

\emph{Surjectivity and local splittings.}
After passage to every residue field,
Proposition~\ref{jaff:ad-surjective} makes \(A_\ell\) surjective.
Its cokernel is a finite module with zero residue-field fibres and
therefore vanishes by Nakayama's lemma, even when the base is
nonreduced. Hence each \(A_\ell\) is a surjection of vector bundles,
with locally free kernel, and has a splitting on a Zariski open cover.
Only finitely many \(\ell\) occur. After a common refinement, we choose
all these splittings and trivialize all the kernels.

\emph{The affine trivialization.}
Lemma~\ref{jaff:triangular-elimination} gives an isomorphism over
this open base to the product of the kernels.
The sum of their ranks telescopes to \(\daff(\delta)\), exactly as in
the fixed-chain proof. These polynomial trivializations commute with
every base change. All choices were made on Zariski opens of the
relative graded-chain scheme, and quasicompactness supplies a finite
subcover. The passage from residue fields to the base has been used
only for surjectivity of maps of vector bundles. All graph identities
and trivializations were constructed over the base itself.
\end{proof}

\begin{corollary}\label{jaff:constant-leading}
Suppose \(V_B=V\otimes_k\mathcal O_B\),
\(\mathcal L=V\otimes_k\mathcal O_B[[z]]\), and \(\Omega\) is a
fixed endomorphism of \(V\) with \(1+\Omega\) invertible.
Then \(Y_\delta(V_B,\Omega)=B\times_kY_{\Omega,\delta}\),
where \(Y_{\Omega,\delta}\) is the fixed graded-chain scheme over \(k\).
There is a finite open cover \((U_s)\) of \(Y_{\Omega,\delta}\) on
whose product opens \(B\times U_s\) the affine fibration is trivial.
\end{corollary}
\begin{proof}
The complements, the maps \(A_\ell\), their splittings, and the
kernel frames in the proof of Theorem~\ref{rel:affine} can all be
chosen on \(Y_{\Omega,\delta}\). Only the polynomial right sides
involve the higher coefficients of \(u,w\) on \(B\).
\end{proof}

In the saturation construction, \(\mathcal L\) is given as a kernel
with finite locally free quotient. Lemma~\ref{rel:formal-lattice}
supplies precisely the formal frames and finite truncations compatible
with base change that were used above. The relative affine theorem
therefore applies to that family, including its varying residual
operator.

\begin{remark}\label{jaff:scope}
The affine fibres lie over the initial-chain scheme
\(Y_\delta(V_B,\Omega)\). Its geometry is treated by the profile
factorization of Section~\ref{sec:structure} and the fixed Quot
pavings of Section~\ref{sec:LB}. After reduction, the local products
of the affine fibration give the ordinary relative
Grothendieck-ring identity
\[
 [\mathcal X_\delta(\mathcal L;u,w)\to Y_\delta(V_B,\Omega)]
 =\mathbb L^{\daff(\delta)}
 [Y_\delta(V_B,\Omega)\to Y_\delta(V_B,\Omega)].
\]
This uses a finite locally closed partition subordinate to the
trivializing cover, with all terms taken after reduction.

Exact initial-chain conditions remain essential even when all
geometric points have the same initial module. For
\(A_s=k[[t^2,t^{2s+1}]]\), \(s\ge2\), in rank one and colength
one, that module is always \(k\oplus t^2k[t]\). The full scheme is
\(\operatorname{Spec}k[a,b]/(b^s)\) by
Proposition~\ref{ex:nonreduced-line}, whereas the exact
initial-chain stratum imposes \(t^2O\subseteq L\), or \(b=0\),
and is an affine line. The extra nilpotent direction does not
satisfy the exact filtration conditions.
\end{remark}

\begin{remark}\label{jaff:truncation-padding}
The common truncation may be enlarged to accommodate any additional
uniform conductor bound. All added graded pieces are full, so their
quotient and graph-coordinate summands vanish. The functor and
\(\daff(\delta)\) are unchanged. Repeating chain terms has the same effect.
The added successive differences are zero and the new terms are forced
repetitions. Thus zero-increment padding is compatible with the
relative affine construction.
\end{remark}

\section{Affine pavings of graded Quot schemes}\label{sec:LB}\label{jquot:section}

The structure theorem reduces the fixed graded-chain factors to Quot
schemes of free weighted polynomial modules. We compute their classes
by constructing affine cells indexed by monomial quotient bases and
ordering these cells into a closed filtration.

The field $k$ is arbitrary. Here an affine paving means a finite
filtration by reduced closed subschemes whose nonempty successive
differences are affine spaces over $k$. We prove this statement for
the reduction of the graded Quot scheme and then deduce the relative
class for locally graded-free families.

\subsection{The graded Quot scheme}\label{sub:LBsetting}

Let $m,e',d'\ge1$, let $S'=k[x,y]$ with $\deg x=e'$ and $\deg y=d'$, and put
\[
\sP=\bigoplus_{l=1}^mS'\epsilon_l,\qquad \deg\epsilon_l=\beta_l\in\Z.
\]
A monomial $\eta=(l,a,b)$ denotes $x^ay^b\epsilon_l$, with degree
$ae'+bd'+\beta_l$. A staircase is a finite set $\sY$ of monomials closed
under taking divisors in each summand. Equivalently,
$x\eta\in\sY$ or $y\eta\in\sY$ implies $\eta\in\sY$.
We write $\sY_i$ for its degree-$i$ part.

\begin{definition}\label{def:gradedquot-functor}\label{jquot:functor}
For a finitely supported sequence $\underline n=(n_i)_{i\in\Z}$ of
nonnegative integers, let $\cQ(\underline n)$ be the functor of graded
submodules $\cI\subseteq\sP\otimes_kR$, for $k$-algebras $R$, such that
each $((\sP\otimes_kR)/\cI)_i$ is locally free of rank $n_i$.
Let $\operatorname{St}(\underline n)$ be the finite set of staircases
with $\#\sY_i=n_i$ for every $i$.
\end{definition}

Here is the correspondence with the fixed chain factor of
Lemma~\ref{lem:chainsquot}. First we pad the chain to a length
$r'\ge r$ coprime to $e$, as in Lemma~\ref{lem:padding}. The
weighted module used in this section then has data
\[
 (e',d')=(e,r'd),\qquad
 \beta_l=r'(e+d-\kappa_led),\qquad
 \underline n=\widetilde{\underline n}.
\]
Here $\widetilde{\underline n}$ is formed from the padded dimension
datum. In this application, $x$ is identified with the folded
variable $\widetilde x$ of that lemma. The original $x$ acts by its
$r'$th power. An original degree $i'$ is multiplied by $r'$, and
the $j$th copy receives the additional shift $e(j-1)$, giving
the degree $r'i'+e(j-1)$. This identifies the variables, grading,
and generator shifts in the Quot problem with those of the fixed
chain fibre.

The functor is empty if $n_i>\dim_k\sP_i$ for some $i$. Otherwise, for
$\underline n\ne0$, we set $i_{\min}=\min_l\beta_l$ and
$i_{\max}=\max\{i:n_i>0\}$. It is represented by the closed incidence
subscheme of
\[
\mathcal G=\prod_{i=i_{\min}}^{i_{\max}}
\Gr(\dim_k\sP_i-n_i,\sP_i)
\]
defined by $x\cI_i\subseteq\cI_{i+e'}$ and
$y\cI_i\subseteq\cI_{i+d'}$. These inclusions are the vanishing of maps
from universal subbundles to universal quotient bundles. Degrees with
$n_i=0$ prescribe $\cI_i=\sP_i\otimes_kR$, so all degrees above
$i_{\max}$ are included in $\cI$, over every test algebra.
Only finitely many incidence conditions remain. In particular,
$\cQ(\underline n)$ is projective over $k$. For $\underline n=0$ it is
$\operatorname{Spec}k$. The locally free quotient condition ensures that
the kernels and quotient sequences commute with arbitrary base change.

The Hilbert grading and the order used for the cells have separate
roles. The first fixes the quotient dimensions $n_i$. To choose
monomial bases and echelon relations within each degree, we introduce
a second, auxiliary weight. Let us choose an integral weight
$\rho=(\rho_1,\rho_2;\varrho_1,\ldots,\varrho_m)$ and set
$\rho(l,a,b)=a\rho_1+b\rho_2+\varrho_l$. We use the following conditions:
\begin{itemize}
\item[($\rho$1)] $\rho_1,\rho_2>0$ and
$\rho_1+\rho_2>\varrho_l-\varrho_{l'}$ for every $l,l'$.
\item[($\rho$2)] in each degree $i$ with $n_i>0$, distinct monomials have
distinct $\rho$-weights.
\end{itemize}

For $\sY\in\operatorname{St}(\underline n)$ we define $\cC_\sY$ as the
locally closed subscheme of $\cQ(\underline n)$ where the classes of
$\sY_i$ form a basis of the degree-$i$ quotient and, for $\eta\notin\sY$,
the unique quotient relation has the form
\begin{equation}\label{eq:cell}
\eta-\sum_{\substack{\eta'\in\sY,\ \deg\eta'=\deg\eta\\
                         \rho(\eta')>\rho(\eta)}}
c_{\eta,\eta'}\eta'\ \in\ \cI.
\end{equation}

The basis requirement is open, and the omitted coefficients vanish
scheme-theoretically on that chart. Only the finite range of degrees
above is needed. Conversely, the relations \eqref{eq:cell} and the
locally free quotient condition force the stated basis. In each degree
they give a surjection from a free module to a locally free module of
the same rank.

We record the cell dimension by a Laurent character. Its terms will
count matrix variables and subtract both the equations and the changes
of quotient basis. The proof below explains each contribution. We use the
Laurent polynomial ring in
$s_1,s_2,z_1,\ldots,z_m$, and let $f\mapsto\overline f$ invert all variables.
We set
\[
\mathsf v=\sum_{(l,a,b)\in\sY}z_ls_1^as_2^b,\qquad
\mathsf w=\sum_{l=1}^mz_l,
\]
\[
\Tan_\sY=
\overline{\mathsf w}\mathsf v+
\overline{\mathsf v}\mathsf w\,s_1^{-1}s_2^{-1}
-\overline{\mathsf v}\mathsf v(1-s_1^{-1})(1-s_2^{-1}).
\]
For $\chi=s_1^as_2^b\prod_lz_l^{c_l}$ we define
\[
\deg_0\chi=ae'+bd'+\sum_lc_l\beta_l,\qquad
\rho(\chi)=a\rho_1+b\rho_2+\sum_lc_l\varrho_l.
\]
Let $n^+(\sY)$ be the sum of the coefficients of those monomials in
$\Tan_\sY$ for which $\deg_0\chi=0$ and $\rho(\chi)>0$.

\begin{theorem}[Affine paving of graded Quot schemes]\label{lem:B}\label{jquot:paving}
\begin{enumerate}[label=\textup{(\alph*)}]
\item Under \textup{($\rho$1)}, for every
$\sY\in\operatorname{St}(\underline n)$ we have $n^+(\sY)\ge0$ and an
isomorphism of $k$-schemes
$\cC_\sY\simeq\mathbb A_k^{n^+(\sY)}$.
\item Under \textup{($\rho$2)}, the underlying spaces of the locally closed
subschemes $\cC_\sY$ partition $\cQ(\underline n)$.
\item Weights satisfying both conditions exist. For any such choice,
and upon taking $k=\F_q$,
\[
\#\cQ(\underline n)(\F_q)
=\sum_{\sY\in\operatorname{St}(\underline n)}q^{n^+(\sY)}.
\]
The indexing set and the exponents are independent of the field.
\item Under both conditions, $\cQ(\underline n)_{\mathrm{red}}$ has a
filtration by reduced closed subschemes whose successive differences are
the affine cells $\cC_\sY$.
\end{enumerate}
The closed filtration is imposed on the reduction. The individual
cells retain their full scheme structures.
In particular, if
\begin{equation}\label{jquot:counting-polynomial}
 b_{e',d',\beta,\underline n}(Q)
 =\sum_{\sY\in\operatorname{St}(\underline n)}Q^{n^+(\sY)},
\end{equation}
then $b_{e',d',\beta,\underline n}\in\mathbb Z_{\ge0}[Q]$ and
\begin{equation}\label{jquot:motivic-polynomial}
 [\cQ(\underline n)_{\mathrm{red}}]
 =b_{e',d',\beta,\underline n}(\LL)
 \quad\text{in }K_0(\operatorname{Var}_k).
\end{equation}
\end{theorem}

\begin{example}[A graded Quot scheme equal to a projective line]\label{ex:graded-projective-line}
Let $S=k[x,y]$ with both variables of degree $1$, take one generator
in degree $0$, and prescribe the quotient Hilbert function
$n_0=n_1=1$, $n_i=0$ otherwise. A homogeneous kernel has
\[
 I_0=0,\qquad I_1\subseteq S_1\text{ a line},\qquad I_i=S_i\ (i\ge2).
\]
All ideal conditions are automatic, so the full graded Quot scheme is
$\operatorname{Gr}_1(S_1)=\mathbb P^1$ over every test algebra.

Let us choose auxiliary weights $\rho_1=3$, $\rho_2=1$, and $\varrho_1=0$.
The staircase
$\{1,x\}$ gives the affine chart
\[
 I=(y-a x)+(x,y)^2,\qquad a\in\mathbb A^1,
\]
whereas $\{1,y\}$ gives the point $I=(x)+(x,y)^2$.
Thus the two cells have dimensions $1$ and $0$, and the class is
$1+\mathbb L$. This example separates the roles of the two gradings.
The Hilbert grading fixes the two-dimensional quotient, while the
auxiliary weight chooses its affine chart and boundary point.
\end{example}

For a fixed staircase, multiplication by $x,y$ gives commuting
matrices in its monomial basis. We solve their equations using the
auxiliary weights, then obtain the closed filtration from the ambient
Schubert cells.

\subsection{A matrix presentation of the cells}\label{sub:LB-schemes}

Let us fix $\sY$ and assume ($\rho$1). The basis indexed by $\sY$ identifies
the quotient with a fixed graded vector space $\sV$. The space $\sW$
records the generators of the free module. We set
\[
\sV=\bigoplus_{\eta\in\sY}ke_\eta,\qquad
\deg e_\eta=\deg\eta,\qquad
\sW=\bigoplus_{l=1}^mk\epsilon_l,\quad\deg\epsilon_l=\beta_l.
\]
For graded vector spaces, a subscript on $\Hom$ or $\End$ denotes the
degree of a homogeneous map. Let $\sE$ be the space of quadruples
$z=(B_1,B_2,I,J)$ with
\[
B_1\in\End(\sV)_{e'},\quad B_2\in\End(\sV)_{d'},\quad
I\in\Hom(\sW,\sV)_0,\quad
J\in\Hom(\sV,\sW)_{e'+d'}.
\]

The operators $B_1,B_2$ encode multiplication by $x,y$, and $I$
encodes the images of the generators. The quotient problem would
require these multiplication operators to commute. We introduce $J$
and the term $IJ$ to obtain a system whose linearization is
surjective at the monomial point. On the positive-weight locus used
for the cell, condition ($\rho$1) will force $J=0$, so that this
enlarged presentation returns the original quotient problem. We define
\[
\sm:\sE\longrightarrow\End(\sV)_{e'+d'},\qquad
\sm(B_1,B_2,I,J)=[B_1,B_2]+IJ.
\]

The auxiliary weights of its matrix coordinates are
\[
\begin{array}{ll}
B_1[\eta',\eta]:\rho(\eta')-\rho(\eta)-\rho_1,
&B_2[\eta',\eta]:\rho(\eta')-\rho(\eta)-\rho_2,\\
I[\eta',l]:\rho(\eta')-\varrho_l,
&J[l,\eta]:\varrho_l-\rho(\eta)-\rho_1-\rho_2.
\end{array}
\]
The component $\sm[\eta',\eta]$ is homogeneous of weight
$\rho(\eta')-\rho(\eta)-\rho_1-\rho_2$.
For any monomial $\eta=(l,a,b)$ set
\[
v_\eta(z)=B_1^aB_2^bI\epsilon_l,\qquad
c^\eta_{\eta'}(z)=[e_{\eta'}]v_\eta(z).
\]
The polynomial $c^\eta_{\eta'}$ has weight $\rho(\eta')-\rho(\eta)$,
since along each contributing matrix product the intermediate weights cancel.

The monomial point $z^\circ$ is defined by $J^\circ=0$,
\[
B_1^\circ e_\eta=
\begin{cases}e_{x\eta}&x\eta\in\sY,\\0&x\eta\notin\sY,\end{cases}
\qquad
B_2^\circ e_\eta=
\begin{cases}e_{y\eta}&y\eta\in\sY,\\0&y\eta\notin\sY,\end{cases}
\]
and $I^\circ\epsilon_l=e_{(l,0,0)}$ when $(l,0,0)\in\sY$, and $0$
otherwise. The staircase property gives
$v_\eta(z^\circ)=e_\eta$ for $\eta\in\sY$ and $0$ otherwise, as well as
$\sm(z^\circ)=0$. Every nonzero coordinate of $z^\circ$ equals $1$ and
has weight zero.

The matrices still depend on a choice of quotient basis. We remove
that freedom by requiring each staircase monomial to equal its
designated basis vector, defining the slice
$\Sigma=\{z:v_\eta(z)=e_\eta\text{ for all }\eta\in\sY\}$.
Over every test algebra these conditions are equivalent to the linear
column conditions
\[
\begin{aligned}
I\epsilon_l&=e_{(l,0,0)}&&\text{if }(l,0,0)\in\sY,\\
B_2e_{(l,0,b)}&=e_{(l,0,b+1)}&&\text{if }(l,0,b+1)\in\sY,\\
B_1e_\eta&=e_{x\eta}&&\text{if }x\eta\in\sY.
\end{aligned}
\]

To verify the equivalence, reach $(l,a,b)$ by applying $B_2^b$ to
$I\epsilon_l$ and then applying $B_1^a$. The staircase condition
keeps every predecessor in $\sY$. The displayed columns therefore
give $v_\eta=e_\eta$ by induction along this path. Conversely,
these equalities fix the generator columns, the $B_2$ columns on
the $y$-axis, and all the displayed $B_1$ columns. This argument
does not require $B_1$ and $B_2$ to commute.

Thus $\Sigma=z^\circ+\sE_0$ is an affine linear subspace, where $\sE_0$
consists of matrices vanishing in the displayed fixed columns.
Let $t_j$ be its free coordinates, of weights $\varsigma_j$, and put
$p_j=t_j(z^\circ)$. We define
\[
\Sigma^+=\{z\in\Sigma:t_j=p_j\text{ when }\varsigma_j\le0\}.
\]
At this stage the positive-weight coordinates are free, and the equations
$\sm=0$ have yet to be imposed. A homogeneous polynomial of
nonpositive weight is constant on $\Sigma^+$, with its value at
$z^\circ$. Indeed, negative-weight coordinates vanish, zero-weight
coordinates are fixed, and a monomial using a positive-weight
coordinate has positive total weight.

For $\eta=(l',a,b)$ we have
\[
\wt J[l,\eta]
=\varrho_l-\varrho_{l'}-(a+1)\rho_1-(b+1)\rho_2<0
\]
by ($\rho$1). Therefore $J=0$ on $\Sigma^+$ scheme-theoretically.

\begin{proposition}\label{prop:gradedquot-matrix-cell}\label{jquot:matrix-cell}
Let $Z^+=\Sigma^+\cap\sm^{-1}(0)$ with its equation scheme structure.
Then $Z^+\simeq\cC_\sY$.
\end{proposition}
\begin{proof}
We construct inverse maps on every $k$-algebra $R$.
For $z\in Z^+(R)$ we have $J=0$ and $[B_1,B_2]=0$. We give
$\sV\otimes_kR$ the $R[x,y]$-module structure with $x,y$ acting
as $B_1,B_2$. Then
\[
\phi_z:\sP\otimes_kR\longrightarrow\sV\otimes_kR,\qquad
x^ay^b\epsilon_l\longmapsto B_1^aB_2^bI\epsilon_l
\]
is $R[x,y]$-linear. Sending $e_\eta$ back to the monomial $\eta$
splits it as a graded $R$-linear surjection. Thus its kernel commutes
with base change and its quotient has the required free graded pieces.
If $\eta\notin\sY$ and $\rho(\eta')\le\rho(\eta)$, the homogeneous
coordinate $c^\eta_{\eta'}$ is constant on $\Sigma^+$ and equals
$c^\eta_{\eta'}(z^\circ)=0$. The resulting kernel relations are
\eqref{eq:cell}, so $\ker\phi_z\in\cC_\sY(R)$.

Conversely let $\cI\in\cC_\sY(R)$. Its specified monomial basis gives a
graded isomorphism
$\psi:(\sP\otimes_kR)/\cI\xrightarrow{\sim}\sV\otimes_kR$.
Transfer multiplication by $x,y$ through $\psi$, take
$I\epsilon_l=\psi(\bar\epsilon_l)$, and set $J=0$. Then
\begin{equation}\label{eq:vpsi}
v_\eta(z)=\psi(\bar\eta)\qquad\text{for every monomial }\eta.
\end{equation}
Consequently $z\in\Sigma$ and $\sm(z)=0$. A free column of $I$, $B_1$
or $B_2$ corresponds to a monomial outside $\sY$, except for the columns
$B_2e_{(l,a,b)}$ with $a\ge1$ and $(l,a,b+1)\in\sY$.
In the former case \eqref{eq:cell} permits only positive-weight
coefficients. In the latter case the column is exactly
$e_{(l,a,b+1)}$, its value at $z^\circ$. Thus all nonpositive-weight
coordinates agree with $z^\circ$, and $z\in Z^+(R)$.

Equation \eqref{eq:vpsi} proves that the two constructions are inverse.
They are natural in $R$ and take place in the represented quotient
charts, so they give an isomorphism of schemes.
\end{proof}

\subsection{Surjectivity on the slice}

We first prove surjectivity of the differential with all matrix
directions allowed, then show that fixing the quotient basis leaves
its image unchanged.

\begin{lemma}\label{lem:gradedquot-differential}\label{jquot:differential}
The differential of $\sm$ at $z^\circ$ restricts to a surjection
$\sE_0\to\End(\sV)_{e'+d'}$.
\end{lemma}
\begin{proof}
For $\zeta=(b_1,b_2,\iota,\jmath)$, bilinearity gives
\begin{equation}\label{eq:dm}
\mathrm d\sm(\zeta)
=[b_1,B_2^\circ]+[B_1^\circ,b_2]+I^\circ\jmath.
\end{equation}
The variation $\iota$ contributes nothing because $J^\circ=0$.
\emph{Surjectivity before fixing the basis.}
For every integer $h$, matrix trace gives perfect pairings
$\End(\sV)_h\times\End(\sV)_{-h}\to k$ and
$\Hom(\sV,\sW)_h\times\Hom(\sW,\sV)_{-h}\to k$.
Each allowed entry is paired with its transposed entry.
If $C\in\End(\sV)_{-e'-d'}$ annihilates the image of \eqref{eq:dm},
variation of $b_1,b_2,\jmath$ gives
\[
[B_2^\circ,C]=[C,B_1^\circ]=0,\qquad CI^\circ=0.
\]
The vectors $(B_1^\circ)^a(B_2^\circ)^bI^\circ\epsilon_l$ with
$(l,a,b)\in\sY$ form the monomial basis of $\sV$, so $C=0$.
This proves surjectivity on $\sE$.

\emph{Restriction to the slice.}
Let $\mathfrak{gl}_0=\End(\sV)_0$. Its infinitesimal change-of-basis
action at $z^\circ$ is
\[
\xi\cdot z^\circ=
([\xi,B_1^\circ],[\xi,B_2^\circ],\xi I^\circ,0).
\]
We claim
$\sE=\sE_0\oplus(\mathfrak{gl}_0\cdot z^\circ)$.
Given $\zeta$, we seek $\xi$ for which
$\zeta-\xi\cdot z^\circ$ vanishes in the columns fixed by the
slice. Reading those columns gives
\[
\begin{aligned}
\xi e_{(l,0,0)}&=\iota\epsilon_l,\\
\xi e_{(l,0,b+1)}&=b_2e_{(l,0,b)}+B_2^\circ\xi e_{(l,0,b)},\\
\xi e_{x\eta}&=b_1e_\eta+B_1^\circ\xi e_\eta.
\end{aligned}
\]

The first equation determines $\xi$ on the generators. Each later
equation determines it on one new staircase monomial from its already
determined predecessor. Thus there is a unique degree-zero $\xi$,
proving the direct sum decomposition. The recursions are homogeneous
for the auxiliary weights, so the decomposition preserves them.
Finally, the Jacobi identity gives
$\mathrm d\sm(\xi\cdot z^\circ)=[\xi,\sm(z^\circ)]=0$.
Thus the image of $\sE_0$ equals the already surjective image of $\sE$.
\end{proof}

\subsection{Positive-weight elimination and the dimension formula}

Positive weights turn the full equations into a triangular system.
The differential controls its linear part at each weight, so
Lemma~\ref{jaff:triangular-elimination} gives global polynomial
coordinates on the cell.

\begin{proof}[Proof of Theorem~\ref{lem:B}(a)]
We write the entries of $\sm|_\Sigma$ as $\sm_i$, of weights $\wt(i)$.
The differential matrix
$\cJ=(\partial\sm_i/\partial t_j)(z^\circ)$ has full row rank by
Lemma~\ref{lem:gradedquot-differential}. Its entry in row $i$, column
$j$ has weight $\wt(i)-\varsigma_j$. Since all nonzero coordinates
of $z^\circ$ have weight zero, this entry vanishes unless the two
weights agree. Thus $\cJ$ splits into weight blocks, each of full
row rank.
Let $\mathsf f_\varsigma$ and $\mathsf e_\varsigma$ denote its numbers
of columns and rows.

Equations of nonpositive weight are constant on $\Sigma^+$ and
vanish at $z^\circ$, so they impose no further condition.
For $\varsigma>0$, positive-weight homogeneity gives the equations
\[
\cJ_\varsigma t^{(\varsigma)}
=-\mathcal R_{\varsigma}(t^{(<\varsigma)}).
\]
Here $\mathcal R_{\varsigma}$ collects the terms in lower-weight
coordinates. Any nonlinear monomial involving only positive-weight
variables and having weight $\varsigma$ uses variables of weights smaller than
$\varsigma$. Terms involving fixed weight-zero coordinates contribute
to the displayed linear coefficient, which is the differential at
$z^\circ$. Negative-weight coordinates vanish.

Let us apply Lemma~\ref{jaff:triangular-elimination}, ordering the finitely
many positive weights increasingly and taking $A_i$ to be the
corresponding block $\cJ_\varsigma$. It gives
\[
 Z^+\simeq\bigoplus_{\varsigma>0}\ker\cJ_\varsigma
 \simeq\mathbb A_k^{\sum_{\varsigma>0}
 (\mathsf f_\varsigma-\mathsf e_\varsigma)}.
\]
The isomorphisms and their inverses are polynomial over $k$, hence
remain inverse over every test $k$-algebra, including nonreduced ones.
Thus the displayed isomorphism holds for the full equation scheme.

\emph{The dimension character.}
It remains to identify this dimension with $n^+(\sY)$.
We set $\chi_\eta=z_ls_1^as_2^b$ for $\eta=(l,a,b)$.
The six families of matrix entries have the following formal sums:
\[
\begin{array}{c|c}
\text{entries}&\text{sum of their Laurent weights}\\ \hline
B_1&\overline{\mathsf v}\mathsf v\,s_1^{-1}\\
B_2&\overline{\mathsf v}\mathsf v\,s_2^{-1}\\
I&\overline{\mathsf w}\mathsf v\\
J&\overline{\mathsf v}\mathsf w\,s_1^{-1}s_2^{-1}\\
\sm&\overline{\mathsf v}\mathsf v\,s_1^{-1}s_2^{-1}\\
\mathfrak{gl}_0&\overline{\mathsf v}\mathsf v .
\end{array}
\]
For example, a $B_1$-entry has Laurent weight
$\chi_{\eta'}\chi_\eta^{-1}s_1^{-1}$.
In each row, its permitted grading is precisely the condition
$\deg_0=0$, and its auxiliary weight is obtained by applying $\rho$.

The first four rows count the variables before fixing the quotient
basis. The slice decomposition removes one copy of the last row,
and the surjective differential removes one copy of the fifth row.
Both operations preserve weights. Their difference is exactly
$\Tan_\sY$. Therefore
$\mathsf f_\varsigma-\mathsf e_\varsigma$ is its coefficient sum in
degree zero and weight $\varsigma$, and the positive sum is
$n^+(\sY)$. Proposition~\ref{prop:gradedquot-matrix-cell} completes the
scheme isomorphism. Nonnegativity also follows from the full row rank
of each block.
\end{proof}

\begin{remark}\label{rem:context}
The slice decomposition and the surjectivity of its linearized equations
are the two exactness statements behind the dimension character.
Positive homogeneity makes the linearization sufficient for global
coordinates, since at each weight the nonlinear terms involve only variables
already treated. The proof supplies polynomial inverses on the entire
cell and requires no smoothness hypothesis on the ambient Quot scheme.
\end{remark}

\subsection{The Schubert filtration}

Row reduction gives the cell partition. The Schubert rank inequalities
in the ambient product of Grassmannians will order it into a paving.

\begin{proof}[Proof of Theorem~\ref{lem:B}(b),(d)]
\emph{The cell partition.}
Let us assume ($\rho$2). In each degree $i$ with $n_i>0$ order the monomials
by increasing $\rho$. For a subspace $\cI_i\subseteq\sP_i$ over a field,
row reduction with the smallest nonzero monomial as leading monomial
gives the unique echelon relations
\begin{equation}\label{eq:echelon}
\eta-\sum_{\substack{\eta'\notin\mathsf L_i,\ \deg\eta'=i\\
                     \rho(\eta')>\rho(\eta)}}
c_{\eta,\eta'}\eta'\in\cI_i,\qquad \eta\in\mathsf L_i,
\end{equation}
where $\mathsf L_i$ is the set of leading monomials and
$\#\mathsf L_i=\dim\cI_i$. For $n_i=0$, we set
$\mathsf L_i=\{\text{all monomials of degree }i\}$.

If $\eta$ is a leading monomial, multiply its echelon relation by
$x$. Stability puts this relation in $\cI_{i+e'}$.
Multiplication adds $\rho_1$ to every weight and preserves distinct
monomials. Its leading monomial is therefore $x\eta$ whenever the
target degree has a nonzero quotient.
In a degree with zero quotient the assertion is automatic.
The same argument holds for $y$. Consequently the complement $\sY$
of $\bigcup_i\mathsf L_i$ is a staircase with $\#\sY_i=n_i$.
Its echelon relations are exactly \eqref{eq:cell}, and uniqueness of
the leading monomials proves uniqueness of the cell.

\emph{A closed order on the ambient cells.}
We write the ordered degree-$i$ monomials as
$\eta_{i,1},\ldots,\eta_{i,D_i}$, $D_i=\dim_k\sP_i$.
The Grassmannian factor in $\mathcal G$ has Schubert cells indexed by
the non-pivot subsets
$Y_i=\{y_{i,1}<\cdots<y_{i,n_i}\}\subseteq\{1,\ldots,D_i\}$.
Their graph coordinates are
\[
\eta_{i,a}-\sum_{\substack{y\in Y_i\\y>a}}c_{a,y}\eta_{i,y},
\qquad a\notin Y_i.
\]
This is a scheme description over arbitrary test algebras.
Degree factors with $n_i=0$ are points.

Let $U_{i,a}$ be the span of the suffix
$\eta_{i,a},\ldots,\eta_{i,D_i}$, and let $\mathcal V_i$ be the universal
quotient bundle. On the $Y_i$-cell, the suffix monomials map to the
span of precisely the quotient basis vectors indexed by $y\in Y_i$
with $y\ge a$. Its image rank is therefore $\#\{y\in Y_i:y\ge a\}$.
The cell closure is contained in the
closed loci cut out by the minors expressing
\begin{equation}\label{eq:LB-schubert-ranks}
\rk(U_{i,a}\otimes_k\mathcal O\longrightarrow\mathcal V_i)
\le\#\{y\in Y_i:y\ge a\}.
\end{equation}
At a point of another echelon cell $Y'_i$, these inequalities are
equivalent to $y'_{i,j}\le y_{i,j}$ for every $j$.
Thus the closure of a cell is contained in the union of earlier cells
for this componentwise order.

We order the finitely many product Schubert cells by a linear extension
of the componentwise order. Any initial collection is downward closed,
and its union is closed. The closure of each included cell is contained
in that union, and closure commutes with finite unions.
We give these unions their reduced closed-subscheme structures,
\[
\varnothing=X_0\subseteq X_1\subseteq\cdots\subseteq X_t=\mathcal G.
\]
The difference $X_a\smallsetminus X_{a-1}$ is its product Schubert cell
as a scheme. Both have the same support and the same reduced
locally closed structure, given explicitly by the graph coordinates.

\emph{Restriction to the Quot scheme.}
We intersect each product cell with the full incidence scheme
$\cQ(\underline n)$. If its non-pivot monomials form a staircase $\sY$,
the intersection is exactly $\cC_\sY$ scheme-theoretically. Its equations
are the submodule incidences and \eqref{eq:cell}.
Otherwise the intersection is empty, since a point over its residue
field would contradict the leading-monomial argument above.
This proves (b).

Let us also assume ($\rho$1) and set
$Y_a=(\cQ(\underline n)\cap X_a)_{\mathrm{red}}$.
Its nonempty open differences are the cells just identified, since by (a)
these cells already are reduced affine spaces.
An empty difference is a genuine repetition between the reduced
closed subschemes $Y_{a-1},Y_a$, so it may be removed.
The remaining filtration ends at
$\cQ(\underline n)_{\mathrm{red}}$ and proves (d).
\end{proof}

\begin{proof}[Proof of Theorem~\ref{lem:B}(c)]
For $\underline n=0$, we use $\rho=(1,1;0,\ldots,0)$.
Otherwise we choose an integer $\mathsf B\ge0$ with
$\mathsf B d'>i_{\max}-\min_l\beta_l$, and put
\[
\varrho_l=l,\qquad \rho_2=m,\qquad \rho_1=m(\mathsf B+1).
\]
Then $\rho_1+\rho_2>m-1\ge\varrho_l-\varrho_{l'}$.
A monomial $(l,a,b)$ of degree at most $i_{\max}$ has $0\le b<\mathsf B$.
Its weight $m((\mathsf B+1)a+b)+l$ determines $l$ modulo $m$,
then $(\mathsf B+1)a+b$, and then $a,b$. Thus ($\rho$2) holds.
Parts (a),(b) give the count. The staircase sets and their character
formulas are independent of $k$.
\end{proof}

The scissor relation for the filtration proves
\eqref{jquot:motivic-polynomial}. The staircase indexing and the dimension
characters depend only on the integer grading data and auxiliary
weights, so they give the same polynomial over every field.
Different choices of admissible auxiliary weights give the same
polynomial. Their evaluations count the same functor over every finite
field, and two integer polynomials agreeing at all prime powers are
equal.

\subsection{Locally graded-free families}\label{jquot:families}

For the transfer, the free weighted module varies over a profile
scheme. The preceding result applies after choosing a local
homogeneous frame. The following relative formulation records
precisely the class identity obtained by making those local choices.

Let $B$ be a finite-type $k$-scheme, and let $\mathcal P$ be a graded
$\mathcal O_B[x,y]$-module that is Zariski locally isomorphic to
\[
 \bigoplus_{l=1}^m\mathcal O_B[x,y]\epsilon_l,
 \qquad \deg\epsilon_l=\beta_l.
\]
The weights of $x,y$ are $e',d'$ and the shifts are fixed on $B$.
Let $\cQ_B(\mathcal P,\underline n)$ parameterize graded submodules
whose graded quotient pieces are locally free of ranks $n_i$.
It is represented by the same finite incidence construction in the
product of the Grassmann bundles of $\mathcal P_i$.

\begin{corollary}\label{jquot:relative-class}
The morphism $\cQ_B(\mathcal P,\underline n)\to B$ is Zariski locally
a product with $\cQ(\underline n)$. In the ordinary relative
Grothendieck ring we have
\[
 [\cQ_B(\mathcal P,\underline n)\to B]
 =b_{e',d',\beta,\underline n}(\LL_B)[B],
 \qquad \LL_B=[\mathbb A^1_B\to B],
\]
where all classes are taken after reduction.
\end{corollary}
\begin{proof}
A local homogeneous frame of $\mathcal P$ identifies its quotient
functor with the base change of the fixed functor of
Definition~\ref{def:gradedquot-functor}. This is an isomorphism on
every test algebra and therefore an isomorphism of the representing
schemes. Let us take a finite cover by such opens and refine it to a finite
locally closed stratification of $B$. On each stratum the relative
class is the product of its class and
$b_{e',d',\beta,\underline n}(\LL)$ by
\eqref{jquot:motivic-polynomial}. Adding the strata proves the formula.
\end{proof}

The local homogeneous frames give the product isomorphisms required
in the transfer and multiply the base class by the fixed Quot
polynomial. The individual cell decompositions depend on these
frames. Their global consequence is the displayed relative class
identity.

\section{Motivic transfer and equisingular invariance}\label{sec:transfer}\label{sec:assembly}

We express the chain series of $A$ through those of its block
transform $A_1$. Over a fixed saturation $\Lambda=A_1L^0$, the
preceding sections give three factors, namely affine lifts of an initial
chain, graded Quot varieties over a profile locus, and the
profile-to-flag coefficients. The resulting invariant flags in
$\Lambda/\varpi\Lambda$ are chains on $A_1$. All three steps take
place over the saturation base, with its varying residual operator.

\subsection{Saturation as a morphism on rank strata}

Let $(A;u,w)$ have block transform $(A_1;\varpi,\omega)$ of type
$(e,d)$ and weight $g$, as in \eqref{eq:block-transform}. Let us fix the
module rank $n$, put $D=\val u=ge$ and $N=gn$, and fix
$\alpha=(\alpha_1,\ldots,\alpha_r)\models eN$.
Here $r=\ell(\alpha)$ is the chain length.
We also choose $C\ge1$ with
$t^CO\subseteq A$, so the same bound works for $A_1$.

Saturation is the image of a multiplication map. Its image defines a
family of lattices only after the corresponding exact image rank has
been fixed. The next lemma makes this construction in the finite
models of Section~\ref{sec:preliminaries}.

\begin{lemma}\label{rel:saturation}\label{jtrans:saturation}
The operation $L^0\mapsto A_1L^0$ is a morphism on the finite
locally closed stratification by saturation colength. On these
exact image-rank strata it commutes with arbitrary base change.
Its value is a generating $A_1$-lattice.
\end{lemma}
\begin{proof}
We use the common ambient space $U=O^n/t^{C+D}O^n$
and the finite algebra $B_1=A_1/t^{C+D}O$. Saturation is the image
of
\[
 B_1\otimes_k\overline{\mathcal L^0}
 \longrightarrow U\otimes_k\mathcal O.
\]
Here $\overline{\mathcal L^0}$ is the universal top lattice modulo
$t^{C+D}$ on the original chain scheme, and $\mathcal O$ denotes
its structure sheaf. On an exact image-rank locus the image and
cokernel of this multiplication map are bundles,
compatible with base change. The image thus defines a morphism
to the appropriate Grassmannian. It is $A_1$-stable by construction
and generating because it contains the original generating lattice.
It contains the conductor tail and lands in $E_{A_1}^{c_1}(O^n)$,
where $c_1$ is its colength.

Equivalently, we use pairs $(L^0,\Lambda)$ with $L^0\subseteq\Lambda$
and fixed flat quotients, imposing the open surjectivity condition
$B_1\otimes\overline{L^0}\twoheadrightarrow\overline\Lambda$.
Projection to $L^0$ identifies this incidence scheme with the
image-rank stratum, since its image subbundle is uniquely determined.
This is a functorial identification over every test algebra.
\end{proof}

\smallskip
\noindent\emph{The relative filtered model.}
Let us fix $c_1$ and put $B=E_{A_1}^{c_1}(O^n)$. Its universal lattice
$\Lambda$ has a residual vector bundle
\[
 V=\Lambda/\varpi\Lambda,\qquad \rk V=N,
 \qquad\Omega=\omega\bmod\varpi
\]
by Corollary~\ref{rel:universal-truncations}. The operator $\Omega$
is globally nilpotent because $\varpi\Lambda$ contains
$t^{C+g}O^n$, whereas a sufficiently high power of $\omega$ sends
$O^n$ into that tail. This is a uniform containment over $B$.

After multiplying $u,w$ by the nonzero constants
$\mathsf c^{\mathsf b},\mathsf c^{-\mathsf a}$, respectively,
the ring, stability conditions, and endpoint $uL^0$ are unchanged.
In any local formal $\varpi$-frame of $\Lambda$, the leading
operators are therefore
\[
 u_0=\varpi^e(1+\Omega)^{-\mathsf b},\qquad
 w_0=\varpi^d(1+\Omega)^{\mathsf a}.
\]
They have the form required by Theorem~\ref{rel:affine}, with
$z=\varpi$. All higher coefficients are regular in the finite
truncations of the universal lattice.

The initial degree-zero space $W$ is the image of $L^0$ in
$V=\Lambda/\varpi\Lambda$. The saturation condition can now be
read in this residual bundle as the generation condition
\begin{equation}\label{eq:saturation-generation}
 A_1L^0=\Lambda
 \quad\Longleftrightarrow\quad W+\Omega V=V.
\end{equation}
The forward implication follows by reducing modulo the maximal
ideal of $A_1$. For the converse, the right side means
$\Lambda=L^0+\varpi\Lambda+\omega\Lambda$. Since the maximal
ideal of $A_1$ is $(\varpi,\omega)$, iteration gives
$\Lambda=A_1L^0+\mathfrak m_{A_1}^s\Lambda$ for all $s$.
The second term eventually lies in a tail already contained in
$L^0$, giving the saturation equality. The uniform tail makes this
argument valid over every base algebra.
Since $\Omega$ is nilpotent, Lemma~\ref{jstr:krylov} identifies
$W+\Omega V=V$ with $\mathcal O_B[\Omega]W=V$, the generation
hypothesis of Theorems~\ref{thm:relative-structure}
and~\ref{rel:affine}.

\smallskip
\noindent\emph{Compatibility of the finite models.}
The affine-coordinate theorem uses a $\varpi$-adic truncation, whereas
the original lattice scheme uses the conductor and a $t$-adic
truncation. We must identify the two incidence functors, including
their locally free quotient conditions, before applying that theorem.
Let us choose a common exponent
\[
 H\ge Ned+e,\qquad gH\ge C+D.
\]
Then $\varpi^H\Lambda\subseteq t^{C+D}O^n\subseteq L^r$.

All initial-rank conditions are conditions on the finite bundle
$\Lambda/\varpi^H\Lambda$. The terms $L^j/\varpi^H\Lambda$
are subbundles. Indeed, the quotients in
\[
 0\longrightarrow\Lambda/L^j\longrightarrow O^n/L^j
 \longrightarrow O^n/\Lambda\longrightarrow0
\]
on the right, $O^n/L^j$ and $O^n/\Lambda$, are locally free.
The surjection onto $O^n/\Lambda$ splits locally over the base,
so its kernel $\Lambda/L^j$ is locally free as well.
Thus the initial-rank strata used in
the affine theorem apply to the actual saturation families.

Conversely, the graph families of Theorem~\ref{rel:affine} have
locally free quotients in $\Lambda$ and contain a fixed
$\varpi$-adic tail. They therefore contain a fixed $t$-adic tail.
Stability under $u,w$ implies stability under the completed $A$.
Equation~\eqref{eq:saturation-generation} gives $A_1L^0=\Lambda$
and hence $OL^0=O^n$. The conductor then forces
$t^CO^n\subseteq L^0$ and $t^{C+D}O^n\subseteq L^r$.
The quotient sequence shows that the ambient quotients are locally
free. On each exact initial-rank stratum, these mutually inverse
constructions identify the finite incidence functors over every
test algebra.

\subsection{The universal coefficients}

We record the affine lifts and the fixed graded Quot variety
together in $\beta_{\alpha,\kappa}^{e,d}$, indexed by the original
chain type $\alpha$ and the profile $\kappa$. Summing against the
profile-to-flag coefficients then gives
$\Theta_{\alpha,\gamma}^{e,d}$, indexed by the original chain type
$\alpha$ and the transformed chain type $\gamma$.

We first specify the possible graded dimensions. The accompanying
exponents record relative colength and the dimension of the affine
space of lifts.

Let $\mathcal D_{e,d,N}(\alpha)$ be the finite set of dimension
data $\delta=(\delta_i^j)$ with negative-index dimensions zero and
\begin{equation}\label{eq:universal-dimension-data}
 \begin{gathered}
 0\le\delta_i^r\le\cdots\le\delta_i^0\le N,\qquad
 \delta_i^r=\delta_{i-e}^0,\\
 \sum_{i\ge0}(\delta_i^{j-1}-\delta_i^j)=\alpha_j
 \quad(1\le j\le r),\\
 \delta_i^j=N\quad(i\ge Ned+e,\ 0\le j\le r).
 \end{gathered}
\end{equation}
The first line records inclusions and the endpoint, the second
records the quotient composition, and the third is the uniform
tail bound. The auxiliary graded Quot polynomial is zero for data
that admit no chain. We set
\begin{equation}\label{eq:universal-exponents}
 \begin{split}
 c(\delta)&=\sum_{i\ge0}(N-\delta_i^0),\\
 \daff(\delta)&=\sum_{j=0}^{r-1}\sum_{i\ge0}
 (\delta_i^j-\delta_i^{j+1})\sum_{h=1}^d(N-\delta_{i+h}^j).
 \end{split}
\end{equation}

Both are nonnegative. We write
$b_{\kappa,\delta}^{e,d,r}(Q)\in\mathbb Z_{\ge0}[Q]$ for the fixed
graded Quot polynomial constructed in \eqref{jstr:quot-polynomial},
including zero-increment padding when needed. We define
\begin{equation}\label{eq:beta-polynomial}
 \beta_{\alpha,\kappa}^{e,d}(Q,T)
 =\sum_{\delta\in\mathcal D_{e,d,N}(\alpha)}
 Q^{\daff(\delta)}T^{c(\delta)}b_{\kappa,\delta}^{e,d,r}(Q),
\end{equation}
which collects all initial dimension data for a fixed profile,
with their colength and lifting contributions.

Replacing that profile
by invariant flags gives the final transfer coefficient
\begin{equation}\label{eq:Theta-polynomial}
 \Theta_{\alpha,\gamma}^{e,d}(Q,T)
 =\sum_{\kappa\vdash N}
 \beta_{\alpha,\kappa}^{e,d}(Q,T)C_{\kappa,\gamma}(Q).
\end{equation}
The dependence on $N$ is understood from $|\alpha|=eN$ and
$|\gamma|=N$. These are finite integer polynomials whose
definitions contain no division. Only the profile-to-flag
coefficients can contribute signs. None of these ingredients
depends on the residual endomorphism or on the higher coefficients
of a branch equation.

\begin{theorem}[Motivic chain transfer]\label{mot:chain-transfer}\label{jtrans:chain-transfer}
For every frame and block transform as above, and every
$\alpha\models egn$, we have
\begin{equation}\label{eq:chain-transfer}
 \mathcal C_\alpha(A;u,w;n;T)
 =\sum_{\gamma\models gn}
 \Theta_{\alpha,\gamma}^{e,d}(\mathbb L,T)
 \mathcal C_\gamma(A_1;\varpi,\omega;n;T)
\end{equation}
in $K_0(\operatorname{Var}_k)[T]$.
\end{theorem}
\begin{proof}
\emph{Initial chains and profiles.}
Over $B=E_{A_1}^{c_1}(O^n)$, we stratify the saturation incidence
scheme by the initial dimension datum $\delta$.
Theorem~\ref{rel:affine} gives its relative class as
$\mathbb L_B^{\daff(\delta)}[Y_\delta(V,\Omega)\to B]$.

Next we stratify $Y_\delta(V,\Omega)$ by the profile $\kappa$ of
$M_0^0$. Theorem~\ref{thm:relative-structure} and
Corollary~\ref{cor:factor} make the map to this profile locus
locally a product with the fixed graded-chain factor. The graded
Quot calculation gives its class polynomial
$b_{\kappa,\delta}^{e,d,r}$. Weighting by
$T^{c(\delta)}$ and summing over $\delta$ therefore gives the
relative fibre series
\begin{equation}\label{eq:whole-base-fibre}
 \sum_{\kappa\vdash N}
 \beta_{\alpha,\kappa}^{e,d}(\mathbb L_B,T)
 [\mathcal G_{\kappa'}(V,\Omega)\to B].
\end{equation}
In this expression $T$ records the colength inside $\Lambda$.
The local product isomorphisms in the cited results justify each
multiplication of classes after refining their bases into finitely many
locally closed pieces and working in $K_0(\operatorname{Var}_B)$.

\smallskip
\noindent\emph{Profiles and transformed chains.}
Let us apply Corollary~\ref{cor:relative-profile} to
\eqref{eq:whole-base-fibre}. The result is
\[
 \sum_{\gamma\models N}
 \Theta_{\alpha,\gamma}^{e,d}(\mathbb L_B,T)
 [\operatorname{Fl}_\gamma(V,\Omega)\to B].
\]
The flag-to-chain map takes inverse images under
$\Lambda\to\Lambda/\varpi\Lambda$. Its inverse quotients every
chain term by $\varpi\Lambda$. Since stability under the residual
operator is precisely the remaining stability condition, these maps
identify the flag scheme with the relative scheme of $A_1$-stable
chains from $\Lambda$ to $\varpi\Lambda$. They preserve locally
free quotients and commute with arbitrary base change.

\smallskip
\noindent\emph{Colength and absolute classes.}
We push forward to $\Spec k$, multiply by $T^{c_1}$, and sum over
$c_1$. The quotient sequence gives
$c(L^0)=c_1+c(\delta)$, so the exponents agree. The flag schemes
over all $E_{A_1}^{c_1}$ give precisely the transformed chain
series in \eqref{eq:chain-transfer}.

To justify the final sum in the ordinary Grothendieck ring, all
partitions used above admit a common finite refinement. There are
only finitely many saturation ranks, initial
dimensions below the truncation, and Krylov ranks. On these exact
rank loci the requisite bundles commute with base change. Finite
open covers for formal frames, homogeneous relation bases, graded
complements, and graph splittings can be refined into finite
locally closed partitions. Enlarging the truncation adds only full
graded pieces, and hence changes neither exponent nor auxiliary
functor. Thus all products and sums are ordinary scissor identities.
\end{proof}

\begin{example}[One complete transfer for the cusp]\label{ex:cusp-transfer}
Let us take $A=k[[t^2,t^3]]$, use the frame $(u,w)=(t^2,t^3)$, and let
$n=1$ and $\alpha=(2)$. Here $(g,e,d)=(1,2,3)$, and the Bezout
pair $(-1,1)$ gives
\[
 \varpi=w/u=t,\qquad \omega=w^2/u^3-1=0,
 \qquad A_1=O.
\]
The only saturated lattice is $\Lambda=O$. Its residual space is
$V=k$ with $\Omega=0$, so $W=V$, $\kappa=(1)$, and the only
transformed chain type is $(1)$.

The initial module $M^0$ lies between $k[z^2,z^3]$ and $k[z]$.
These modules differ only in degree $1$, so there are exactly two
graded possibilities. In each case $M^1=z^2M^0$ is forced, and the
fixed graded-chain factor is a point. The data are
\[
\begin{array}{c|c|c|c}
 M^0&c(\delta)&\daff(\delta)&b_{(1),\delta}^{2,3,1}(Q)\\ \hline
 k[z]&0&0&1\\
 k[z^2,z^3]&1&1&1.
\end{array}
\]

For the second row, the sole missing nonnegative degree is $1$.
In \eqref{eq:universal-exponents} it contributes only at $i=0$,
which gives $\daff(\delta)=1$. The first row has no missing degrees
and gives $\daff(\delta)=0$. The profile-to-flag coefficient is $1$
in dimension one. Hence
\[
 \Theta_{(2),(1)}^{2,3}(Q,T)=1+QT,
 \qquad
 \mathcal C_{(2)}(A;t^2,t^3;1;T)=1+\mathbb L T.
\]

Over a test $k$-algebra $R$, the affine coordinate in the second
row is visible directly in the family
\[
 L=(1+a t)R+t^2R[[t]],\qquad a\in R.
\]
Thus this transfer separates the two graded possibilities and
recovers the one free lifting parameter. The higher-rank cusp
calculation is given in Proposition~\ref{jalg:cusp}.
\end{example}

\subsection{Induction on the multiplicity sequence}

The transformed branch has a new framing valuation and may require
any of several chain types. The induction must therefore prove the
statement for all valuations and chain types at once. It terminates
because the number of nonsmooth entries of the multiplicity sequence
decreases at each block transform.

\begin{theorem}[Chain polynomiality]\label{jtrans:chain-polynomiality}
For every realized tuple $(\MS,n,D,\alpha)$ there is a polynomial
\[
 R_{\MS,n,D,\alpha}(Q,T)\in\mathbb Z[Q,T]
\]
such that
\[
 \mathcal C_\alpha(A;u,w;n;T)
 =R_{\ms(A),n,D,\alpha}(\mathbb L,T)
\]
for every field and every frame with $\val u=D$ and
$\alpha\models Dn$.
\end{theorem}
\begin{proof}
We argue by induction on the number of entries of $\MS$ before its
first $1$, simultaneously for all $n,D,\alpha$. For the smooth branch,
Lemma~\ref{jpre:frame-normalization} and
Theorem~\ref{jprof:invariant-flag-motive} give the polynomial
\[
 R_{(1,1,\ldots),n,D,\alpha}(Q,T)
 =H_{\alpha,(D^n)}(Q).
\]
It is independent of $T$.

For a singular branch normalize the second frame generator by
Lemma~\ref{jpre:frame-normalization}. The values $g,e,d$ and
$\MS_1=\ms(A_1)$ are determined by $(\MS,D)$, and $\MS_1$ has
fewer nonsmooth entries. We define
\begin{equation}\label{eq:R-recursion}
 R_{\MS,n,D,\alpha}(Q,T)
 =\sum_{\gamma\models gn}
 \Theta_{\alpha,\gamma}^{e,d}(Q,T)
 R_{\MS_1,n,g,\gamma}(Q,T).
\end{equation}
The induction hypothesis and Theorem~\ref{jtrans:chain-transfer}
prove the asserted identity. Every sum is finite, and the
coefficients remain in $\mathbb Z[Q,T]$ throughout.
\end{proof}

\begin{proof}[Proof of Theorem~\ref{thm:main}]
Let us choose a frame with $D=\mu_0=\mult(A)$ and set
\[
 \mathcal P_{\MS,n}(Q,T)
 =R_{\MS,n,\mu_0,(\mu_0n)}(Q,T).
\]
Equation~\eqref{eq:onepart-chain} and
Theorem~\ref{jtrans:chain-polynomiality} prove
\eqref{eq:intro-main}. Lemma~\ref{jpre:E-functor} gives the upper
bound on colength and identifies the colength-zero scheme.
The scheme calculation in Proposition~\ref{ex:max-colength}, whose
proof is independent of the transfer, identifies the maximal-colength
scheme with $\mathbb A^{n^2\delta_A}$. The polynomial identification
argument below turns these geometric statements into the asserted
constant term, exact degree, and leading coefficient.
\end{proof}

\subsection{The universal polynomial and point counts}
\label{sub:polynomial-identification}

The recursion has produced a polynomial whose specialization at
$Q=\mathbb L$ is the motivic series. We now identify its coefficients
as integer polynomials, including the vanishing above the geometric
colength bound $n\delta_A$ and the two endpoint coefficients.
Lemma~\ref{jpre:polynomial-classes} gives uniqueness from the class
identity over any one realization. To make the comparison with
counting formulas explicit, we also construct prime-field models
and give the corresponding polynomial-identity argument.

\begin{lemma}[Models over prime fields]\label{jtrans:prime-field-model}
If a tuple $(\MS,D)$ is realized by a frame of a split plane branch
over some field, then it is realized over every prime field.
\end{lemma}
\begin{proof}
We record the successive Euclidean blocks after the normalization of
Lemma~\ref{jpre:frame-normalization}. At each step the recorded
data are the first valuation $D$, the pair $(e,d)$, the new first
valuation $g$, and the multiplicity-sequence tail. Over the chosen
prime field, let us start with the terminal smooth frame
$(t^{D_{\mathrm{last}}},t)$ and reconstruct backwards using
\[
 u=\varpi^e(1+\omega)^{-\mathsf b},\qquad
 w=\varpi^d(1+\omega)^{\mathsf a},
 \qquad\mathsf a e+\mathsf b d=1.
\]

All integer powers of $1+\omega$ are well defined because it is a
unit, so no extraction of roots or division by an integer is involved.
If the already reconstructed tail frame has $\val\varpi=g$, the
new frame has valuations $(ge,gd)$. The identities
$u^{\mathsf a}w^{\mathsf b}=\varpi$ and $w^e/u^d=1+\omega$
recover the tail frame in its fraction field. Hence the new ring has
normalization $O$ by Lemma~\ref{jpre:complete}, and
Proposition~\ref{jpre:transform} appends precisely the prescribed
prefix $g\eu(e,d)$ to its multiplicity sequence.
Induction reconstructs the original tuple. The intermediate
normalizations of the second generator leave the first valuation
and the ring unchanged, so they require no additional data.
\end{proof}

Let us fix such a finite-field realization over $\mathbb F_{q_0}$ and
extend its coefficient field to all $\mathbb F_{q_0^s}$.
The conductor model and the quadratic-transform formulas commute
with these extensions, preserving the multiplicity sequence.
Counting rational points takes $\mathbb L$ to $q_0^s$.
Thus any two universal integral polynomials representing the
same classes agree at infinitely many values of $Q$ and are equal
coefficientwise in $T$.

In particular the coefficients with $c>n\delta(\MS)$ vanish as
integer polynomials, and the coefficient of $T^0$ is $1$.
Proposition~\ref{ex:max-colength} similarly gives
$P_{\MS,n,n\delta(\MS)}(Q)=Q^{n^2\delta(\MS)}$, proving
the exact degree asserted in Theorem~\ref{thm:main}.

The same argument identifies $P_{\MS,n,c}$ with any previously
constructed universal fixed-colength counting polynomial and
identifies $\mathcal P_{\MS,n}(Q,1)$ with the polynomial
$P_{\MS,n}(Q)$ of \cite[Theorem~1.2]{Ob}. The spaces in that
statement are the same embedded modules, namely $A$-stable
$L\subseteq O^n$ with $OL=O^n$, without quotienting by changes
of basis. Their union over colength is our
$\bigsqcup_c E_A^c(O^n)$. Consequently its cardinality is
$\sum_cP_{\MS,n,c}(q)=\mathcal P_{\MS,n}(q,1)$ over every
finite-field realization, exactly the total count in that theorem.
The geometric transfer proves the class formula. Point counts here
identify its universal coefficient polynomials with the counting
polynomials in that theorem. No equality of Grothendieck classes is
inferred from equality of point counts.

\section{Admissible flags and integral extraction}
\label{sec:admissible-flags}

Admissible flags refine a standard module by successive
one-dimensional extensions whose new fine valuations occur in
increasing order. Our aim is to express their classes through the
ordinary invariant-chain classes already covered by the transfer.
The resulting formula is integral and works in every rank.

An admissible flag consists of its endpoints and an opposite full
flag in their quotient. We compute these endpoint classes by an
alternating sum of invariant chains and then account for standardness.
The resulting extraction is the geometric input for the flag
evaluator in the elliptic Hall formula.

Let $A=k[[u,w]]\subset O=k[[z]]$ be a split plane branch, put
$\mathfrak m_A=(u,w)$, $\delta=\dim_k(O/A)$, and
$D=\operatorname{val}_z(u)$, and fix a module rank $r\ge1$.
We write $N_{\mathrm{ch}}=rD$. All classes mean classes of reductions in
$K_0(\operatorname{Var}_k)$. Relative versions use
$K_0(\operatorname{Var}_B)$. In relative expressions, $\mathbb L$
acts by the affine-line class pulled back to the indicated base.
Every image, kernel, or intersection
used as a bundle is restricted to its exact determinantal rank locus.
The family constructions commute with arbitrary base change on those
specified loci. Global class identities use their finite
stratifications and the scissor relation.

\subsection{The standardness condition and admissible flags}
\label{flags:definitions}

A standard module is an embedded $A$-lattice $M\subset O^r$
with $OM=O^r$. Its colength-$c$ scheme is $E_A^c(O^r)$.
To recall its finite model, we choose $C\ge1$ with $z^CO\subset A$.
Over a test algebra $R$, standardness is the surjectivity of
$M\to R^r$ modulo $z$. Locally we choose $r$ lifts in $M$ of the
constant basis, and let $F\in\mathrm{GL}_r(R[[z]])$ be their
column matrix. Then
\[
 z^CR[[z]]^r=F(z^CR[[z]]^r)\subset F(A_R^r)\subset M.
\]
Thus the moduli problem is the open standardness locus in the
$A$-invariant Grassmannian for $(O/z^CO)^r$, with a universal
ambient quotient of rank $c$. Standard modules and their standard
flags use this conductor truncation.

For ordinary chains and
unrestricted intermediate lattices $uM\subseteq L\subseteq M$,
enlarge the truncation to $z^{C+D}O^r$. Every such $L$ contains
$uz^CO^r=z^{C+D}O^r$. This gives a common finite model for those
incidence constructions as well.

The fixed ordered basis $e_0,\ldots,e_{r-1}$ of $O^r$ gives the
fine valuation
\[
 \nu\left(\sum_i f_i(z)e_i\right)
 =\min_{f_i\ne0}\{r\operatorname{val}_z(f_i)+i\}.
\]
We set $\nu(0)=+\infty$ and use the decreasing filtration
$F^gO^r=\{v\in O^r:\nu(v)\ge g\}$. Its nonzero graded pieces
are one-dimensional, and every element of $\mathfrak m_A$ strictly
raises the filtration.

Let $\mathcal Z_{A,r}^{c,m}$ be the constructible locus of flags
\[
 M_0\subset M_1\subset\cdots\subset M_m=M,\qquad
 M\in E_A^c(O^r),\qquad \dim(M_i/M_{i-1})=1,
\]
all of whose terms are standard and whose newly added fine
valuations are strictly increasing. The unique new value at step
$i$ is smaller than the one at step $i+1$. In families these values
are specified by exact ranks against the fine-valuation filtration.
This gives finitely many locally closed incidence loci in the common
conductor truncation. In rank one write
$\mathcal Z_A^{c,m}=\mathcal Z_{A,1}^{c,m}$.

These are the standard flags of Cherednik--Philipp
\cite[\S2.2.4, (2.23)]{CPRank}. Our fine valuation is $r$ times
their default valuation in \cite[\S2.2.1, (2.13)]{CPRank}.
Their indexing by the deviation of the initial module is related
to ours by $\operatorname{dev}(M_0)=r\delta_A-c-m$
\cite[(2.11), (2.24)]{CPRank}. The finite incidence construction
specifies the family structure used in the class identities.

We use \emph{admissible-flag locus} for this constructible union.
Its class is the sum of the classes of the reduced incidence pieces.

The standard condition gives lifts in $M$ of every constant basis
vector. Their fine valuations are $0,\ldots,r-1$, so the fine
value set contains
$\bigcup_{i=0}^{r-1}(r\Gamma+i)$, where
$\Gamma=\operatorname{val}_z(A\setminus\{0\})$. The number of additional fine
values is therefore $r\delta-c$. In particular an admissible
flag is empty when $c+m>r\delta$.

The increasing valuation condition forces the quotient between the
endpoints to be annihilated by $\mathfrak m_A$.

\begin{lemma}[The endpoints of an admissible flag]
\label{flags:endpoints}
Every admissible flag satisfies $\mathfrak m_AM\subseteq M_0$.
Conversely, for standard endpoints
\[
 \mathfrak m_AM\subseteq L\subseteq M,\qquad
 \dim(M/L)=m,
\]
the admissible flags with those endpoints form, after stratifying
by the exact fine-valuation ranks, a Zariski locally trivial
affine-space bundle of dimension $\binom m2$ over the endpoint
incidence variety.
\end{lemma}

\begin{proof}
The case $m=0$ is immediate. We work over an exact-rank test base with
$m>0$ and put
\[
 \mathcal Q=M/M_0,\qquad F_i=M_i/M_0,\qquad
 \mathcal Q^g=\operatorname{im}(M\cap F^gO^r\longrightarrow \mathcal Q).
\]
The exact-rank conditions make these images, intersections, and
quotients vector bundles. Let $g_1<\cdots<g_m$ be the added fine
valuations and set $g_{m+1}=g_m+1$. The first $i$ additions occur at the first $i$ graded
pieces of $\mathcal Q$, so $F_i$ maps isomorphically to
$\mathcal Q/\mathcal Q^{g_{i+1}}$. This is precisely the opposition
condition between the module flag and the decreasing valuation flag, giving
\[
 \mathcal Q=\bigoplus_{i=1}^m L_i,\qquad
 L_i=F_i\cap \mathcal Q^{g_i},\qquad F_i\cap \mathcal Q^{g_{i+1}}=0,
\]
where $\mathcal Q^{g_1}=\mathcal Q$ and $\mathcal Q^{g_{m+1}}=0$.

For $\psi\in\mathfrak m_A$, stability preserves $F_i$, whereas
strict increase of fine valuation gives
$\psi \mathcal Q^{g_i}\subseteq \mathcal Q^{g_i+1}=\mathcal Q^{g_{i+1}}$. Hence
$\psi L_i\subseteq F_i\cap \mathcal Q^{g_{i+1}}=0$ for every $i$.
It follows that $\mathfrak m_A\mathcal Q=0$, proving the endpoint assertion
as an equality of bundle maps over the test base.

Conversely, the action of $A$ on $M/L$ factors through $k$, so every
flag of subbundles lifts by inverse image to $A$-submodules of $M$.
The induced fine-valuation filtration on $M/L$ has one-dimensional
nonzero successive quotients. Admissibility
means that the flag is opposite to this fixed decreasing full flag.
Such flags form the big Schubert cell, isomorphic to
$\mathbb A^{\binom m2}$. All intermediate modules are standard
because they contain $L$. On an exact valuation-rank locus we choose
a local basis adapted to the full flag. Unipotent matrix coordinates
give the asserted local product and its compatibility with base
change. The class identity follows by the scissor relation over
the finitely many valuation-rank loci.
\end{proof}

\subsection{The relative fibre over the top module}

Over a fixed generator-number stratum, bottom endpoints correspond
to subbundles of $M/\mathfrak m_AM$. Standardness requires their
images to surject onto the rank-$r$ constant quotient.

\begin{proposition}[The higher-rank fibre formula]
\label{flags:fibre}
For $b(M)=\dim_k M/\mathfrak m_AM$, let
$S_{c,b}\subset E_A^c(O^r)$ be the exact corank-$b$ locus of
multiplication by $w$ on the rank-$rD$ bundle $M/uM$. Then
$r\le b\le rD$, and
\begin{equation}\label{flags:fibre-formula}
 [\mathcal Z_{A,r}^{c,m}\to E_A^c(O^r)]
 =\sum_b
 \mathbb L^{rm+\binom m2}
 \gauss{b-r}{m}_{\mathbb L}
 [S_{c,b}\to E_A^c(O^r)].
\end{equation}
Equivalently,
\begin{equation}\label{flags:product}
 \sum_{m\ge0}[\mathcal Z_{A,r}^{c,m}\to E_A^c(O^r)]a^m
 =
 \sum_b[S_{c,b}\to E_A^c(O^r)]
 \prod_{i=r}^{b-1}(1+a\mathbb L^i).
\end{equation}
Thus no flag has length greater than $r(D-1)$.
\end{proposition}

\begin{proof}
By Lemma~\ref{flags:endpoints}, the endpoint pairs satisfying
$\mathfrak m_AM\subseteq L\subseteq M$, with $L$ standard and
$\dim(M/L)=m$, acquire a factor $\mathbb L^{\binom m2}$ upon
passing to admissible flags. It remains to compute their relative
class over $S_{c,b}$.

On $S_{c,b}$, let $\mathcal C=M/\mathfrak m_AM$. This is the rank-$b$
cokernel of $w$ on $M/uM$.
Taking constant coefficients gives a surjection
\[
 \varepsilon:\mathcal C\longrightarrow\mathcal O_{S_{c,b}}^{\,r}.
\]
This map is well defined because $\mathfrak m_AM\subset zO^r$,
and it is surjective because $M$ is standard. Its kernel $H$
has rank $b-r$. In particular $b\ge r$.
The quotient $M/uM$ has rank $rD$, so $b\le rD$.

To choose the bottom $L$, we choose its image
$U\subset\mathcal C$, a codimension-$m$ subbundle on which
$\varepsilon$ remains surjective. We make the choice in two steps.
First we choose its intersection $K=U\cap H$, a rank-$(b-r-m)$
subbundle of $H$. The choices of $K$ form the Grassmann bundle with
class $\gauss{b-r}{m}_{\mathbb L}[S_{c,b}]$.

For fixed $K$, the restriction of $\varepsilon$ identifies $U/K$
with $\mathcal O^{\,r}$. Thus choosing $U/K$ is precisely choosing
the image of a splitting of
\[
 0\longrightarrow H/K\longrightarrow\mathcal C/K
   \longrightarrow\mathcal O^{\,r}\longrightarrow0.
\]
Its splitting torsor is Zariski locally trivial under
$\operatorname{Hom}(\mathcal O^{\,r},H/K)$, a vector bundle
of rank $rm$. The inverse construction takes the inverse image
of $U$ in $M$.

This inverse image is $A$-stable, standard, and has locally free
ambient quotient. The latter is an extension of $O^r/M$ by $\mathcal C/U$.
Standardness forces the common conductor tail into it. Hence the
two constructions are inverse on test families, not merely on
geometric points. Multiplication by the opposite-flag contribution
$\mathbb L^{\binom m2}$ proves
\eqref{flags:fibre-formula}.
The finite Gaussian binomial identity gives
\eqref{flags:product}.
\end{proof}

\subsection{A relative alternating-flag identity}

An alternating sum over invariant partial flags imposes the vanishing
of the operator on their underlying quotient. The following identity
retains the affine factor needed for integral extraction.

\begin{lemma}[Motivic M\"obius identity]
\label{flags:mobius}
Let $\mathcal Q$ be a rank-$s$ vector bundle over a finite-type scheme $B$,
and let $\Omega$ be a nilpotent endomorphism. Let $B_0$ be the zero locus
of $\Omega$. Then
\begin{equation}\label{flags:mobius-identity}
 \sum_{\alpha\models s}(-1)^{\ell(\alpha)}
 [\operatorname{Fl}_\alpha(\mathcal Q,\Omega)\to B]
 =(-1)^s\mathbb L_B^{\binom s2}[B_0\to B]
\end{equation}
in $K_0(\operatorname{Var}_B)$. For $s=0$ the empty composition
contributes $[B]$.
\end{lemma}

\begin{proof}
We induct on $s$, the case $s=0$ being immediate. We write
$\mathfrak a(\mathcal Q,\Omega)$ for the left side. A descending
invariant flag is determined by its first proper term $U_j$ of rank
$j<s$ and the remaining flag inside $U_j$. The first quotient adds
one part to the composition, and hence reverses the sign. Therefore
\[
 \mathfrak a(\mathcal Q,\Omega)
 =-\sum_{j=0}^{s-1}(p_j)_*\mathfrak a(U_j,\Omega|_{U_j}),
\]
where $p_j:\operatorname{Gr}_j^\Omega(\mathcal Q)\to B$ forgets the
invariant rank-$j$ subbundle and $U_j$ is its universal bundle.
The decomposition and its inverse commute with base change.
Induction replaces the flags in $U_j$ by the zero locus of
$\Omega|_{U_j}$, with coefficient
$(-1)^j\mathbb L^{\binom j2}$. That zero locus is the incidence
condition $U_j\subseteq\ker\Omega$.

Let $B^{(h)}\subseteq B$ be the exact rank-$(s-h)$ stratum of $\Omega$.
Its kernel is a rank-$h$ bundle. Nilpotence gives $h>0$ on every
nonempty stratum. Subbundles killed by $\Omega$ form the ordinary
Grassmann bundles in this kernel. The preceding sum restricts to
\[
 -\left(\sum_{j=0}^{\min(h,s-1)}
 (-1)^j\mathbb L_{B^{(h)}}^{\binom j2}
 \gauss hj_{\mathbb L_{B^{(h)}}}\right)[B^{(h)}].
\]
If $h<s$, this is zero by Gaussian alternation
\eqref{jprof:gaussian-alternation}. If $h=s$, the omitted last term
gives $(-1)^s\mathbb L_{B^{(s)}}^{\binom s2}[B^{(s)}]$.
This stratum is the rank-zero locus of $\Omega$, hence $B^{(s)}=B_0$.
Summing the strata proves the identity in the ordinary relative
Grothendieck ring.
\end{proof}

\subsection{Integral extraction from ordinary invariant chains}

Let us apply the alternating identity to $M/L$, initially allowing
nonstandard bottom endpoints. Comparing with the standard-endpoint
fibre formula will then recover admissible flags.

For a composition $\beta\models N_{\mathrm{ch}}$, we write
$\mathcal C_{A,r}^{c,\beta}$ for the ordinary invariant-chain
scheme from $M\in E_A^c(O^r)$ to $uM$, with successive quotient
dimensions $\beta$. For $\alpha\models j\le N_{\mathrm{ch}}$, the notation
$\alpha\star(N_{\mathrm{ch}}-j)$ appends the part $N_{\mathrm{ch}}-j$ when $j<N_{\mathrm{ch}}$ and
means $\alpha$ when $j=N_{\mathrm{ch}}$. For $j=0$ the empty composition
therefore gives the one-part type $(N_{\mathrm{ch}})$. We define
\[
 B_j^c=(-1)^j\sum_{\alpha\models j}(-1)^{\ell(\alpha)}
 [\mathcal C_{A,r}^{c,\alpha\star(N_{\mathrm{ch}}-j)}],
 \qquad 0\le j\le N_{\mathrm{ch}},
\]
with the preceding conventions. In particular
$B_0^c=[E_A^c(O^r)]$.

\begin{theorem}[Integral higher-rank flag extraction]
\label{flags:integral-extraction}
For $0\le m\le N_{\mathrm{ch}}-r$,
\begin{equation}\label{flags:chain-extraction}
 \begin{split}
 [\mathcal Z_{A,r}^{c,m}]
 ={}&\sum_{j=0}^m(-1)^{m-j}
 h_{m-j}(1,\mathbb L,\ldots,\mathbb L^{r-1})B_j^c\\
 ={}&\sum_{j=0}^m\sum_{\alpha\models j}
 (-1)^{m-\ell(\alpha)}
 \gauss{r+m-j-1}{m-j}_{\mathbb L}
 [\mathcal C_{A,r}^{c,\alpha\star(N_{\mathrm{ch}}-j)}].
 \end{split}
\end{equation}
This is an identity in the ordinary Grothendieck ring.
The symbol $h_d$ denotes the complete symmetric polynomial.
In particular
$h_d(1,Q,\ldots,Q^{r-1})=\gauss{r+d-1}{d}_Q$.
\end{theorem}

\begin{proof}
Let $\mathcal I_j$ parametrize pairs of $A$-lattices
$uM\subseteq L\subseteq M$ with $M\in E_A^c(O^r)$ and
$M/L$ locally free of rank $j$ over the test base, without
imposing standardness on $L$.
The quotient $M/L$ is a rank-$j$ bundle with the endomorphism induced
by $w$. This operator is uniformly nilpotent, since $w^s\in uA$ for
some $s$. An invariant flag in $M/L$ lifts under $M\to M/L$ to a
chain ending at $L$. Adjoining the endpoint $uM$ gives type
$\alpha\star(N_{\mathrm{ch}}-j)$. Quotienting by $L$ is the inverse
construction, including the cases $j=0$ and $j=N_{\mathrm{ch}}$.

The operator vanishes on $M/L$ exactly when $wM\subseteq L$.
Together with $uM\subseteq L$, this is the condition
$\mathfrak m_AM\subseteq L$. Let us apply Lemma~\ref{flags:mobius} over
$\mathcal I_j$ and then push to $\operatorname{Spec}k$ through the
top-module scheme. Its sign
$(-1)^j$ cancels the prefactor in $B_j^c$, giving
\[
 B_j^c=\mathbb L^{\binom j2}
 [\{(M,L):\mathfrak m_AM\subseteq L\subseteq M,\
                  \dim(M/L)=j\}].
\]

Over $S_{c,b}$ the endpoint-pair variety is the full Grassmann
bundle of codimension-$j$ subspaces of $\mathcal C=M/\mathfrak m_AM$.
The Gaussian binomial identity therefore gives the product with
indices $0,\ldots,b-1$. Proposition~\ref{flags:fibre} gives the
product with indices $r,\ldots,b-1$ for standard endpoints. The
factor with indices $0,\ldots,r-1$ is independent of $b$, so
\begin{equation}\label{flags:factorization}
 \begin{split}
 \sum_{j=0}^{N_{\mathrm{ch}}} B_j^c a^j
 &=\sum_b[S_{c,b}]\prod_{i=0}^{b-1}(1+a\mathbb L^i)\\
 &=\left(\prod_{i=0}^{r-1}(1+a\mathbb L^i)\right)
       \sum_m[\mathcal Z_{A,r}^{c,m}]a^m.
 \end{split}
\end{equation}

The factor contributed by the constant quotient has constant
coefficient one, so it is invertible as a formal power series in
$a$ over the ordinary Grothendieck ring. Its inverse is
\[
 \prod_{i=0}^{r-1}(1+a\mathbb L^i)^{-1}
 =
 \sum_{d\ge0}(-a)^d
 h_d(1,\mathbb L,\ldots,\mathbb L^{r-1}).
\]
To extract the coefficient of $a^m$, only $B_0^c,\ldots,B_m^c$
are needed. This gives the first equality of
\eqref{flags:chain-extraction}. Substituting the definition
of $B_j^c$ proves the second, since
$(-1)^{m-j+j+\ell(\alpha)}=(-1)^{m-\ell(\alpha)}$.
No localization or cancellation of $\mathbb L$ occurs.
\end{proof}

For instance, when the indicated lengths are within range,
\[
 [\mathcal Z_{A,r}^{c,1}]
 =
 [\mathcal C_{A,r}^{c,(1,N_{\mathrm{ch}}-1)}]
 -(1+\mathbb L+\cdots+\mathbb L^{r-1})[E_A^c(O^r)].
\]
At length two the formula is
\[
 \begin{split}
 [\mathcal Z_{A,r}^{c,2}]
 ={}&
 [\mathcal C_{A,r}^{c,(1,1,N_{\mathrm{ch}}-2)}]
 -[\mathcal C_{A,r}^{c,(2,N_{\mathrm{ch}}-2)}]\\
 &-h_1(1,\mathbb L,\ldots,\mathbb L^{r-1})
       [\mathcal C_{A,r}^{c,(1,N_{\mathrm{ch}}-1)}]\\
 &+h_2(1,\mathbb L,\ldots,\mathbb L^{r-1})
       [E_A^c(O^r)].
 \end{split}
\]
In rank one the extraction simplifies to
\begin{equation}\label{flags:flag-chain-result}
 [\mathcal Z_A^{c,m}]
 =(-1)^m\sum_{j=0}^m\sum_{\alpha\models j}
 (-1)^{\ell(\alpha)}
 [\mathcal C_{A,1}^{c,\alpha\star(D-j)}].
\end{equation}
In rank one every complete-symmetric coefficient in the inverse
factor is $1$, giving the signed sum above with coefficients $\pm1$.
For $r>1$, the
complete-symmetric factors retain the contribution of all $r$
constant directions and are essential to the extraction.

\begin{corollary}[Universal motivic polynomiality in every rank]
\label{flags:polynomiality}\label{flags:flag-polynomiality}
Every $\mathcal Z_{A,r}^{c,m}$ has an explicit universal class
$F_{\MS,r,c,m}(\mathbb L)$, where
$F_{\MS,r,c,m}(Q)\in\mathbb Z[Q]$ and
$\MS=\operatorname{ms}(A)$.
For $D=\operatorname{mult}(A)$ it is given by
\[
 F_{\MS,r,c,m}(Q)
 =
 \sum_{j=0}^m\sum_{\alpha\models j}
 (-1)^{m-\ell(\alpha)}
 \gauss{r+m-j-1}{m-j}_Q
 [T^c]R_{\MS,r,D,\alpha\star(rD-j)}(Q,T).
\]
It is set to zero when $m>r(D-1)$ or $c+m>r\delta$.
In particular the series
\[
 \sum_{c,b}[S_{c,b}]T^c
       \prod_{i=r}^{b-1}(1+a\mathbb L^i)
 =
 \sum_{c,m}F_{\MS,r,c,m}(\mathbb L)T^ca^m
\]
has universal integral-polynomial motivic coefficients, without
requiring separate polynomiality for the loci $S_{c,b}$.
\end{corollary}

\begin{proof}
Let us apply Theorem~\ref{jtrans:chain-polynomiality} to each chain class
in Theorem~\ref{flags:integral-extraction}. The displayed expression
for $F_{\MS,r,c,m}$ is a finite sum of integer polynomials.
The endpoint bound and Proposition~\ref{flags:fibre} give the stated
zero cases. All input chain polynomials depend only on
$(\MS,r,D)$, so the resulting flag polynomial is universal.
\end{proof}

We define the full flag polynomial by
\begin{equation}\label{flags:universal-series}
 \mathcal P_{\MS,r}(Q,T,a)
 =\sum_{c,m}F_{\MS,r,c,m}(Q)T^ca^m.
\end{equation}
It satisfies
\[
 \sum_{c,m}[\mathcal Z_{A,r}^{c,m}]T^ca^m
 =\mathcal P_{\MS,r}(\mathbb L,T,a),\qquad
 \mathcal P_{\MS,r}(Q,T,0)
 =\mathcal P_{\MS,r}(Q,T),
\]
where the two-variable polynomial on the right is the
original generating-lattice polynomial. The entire identity
holds in the ordinary Grothendieck ring. Finite-field counts
and compactly supported Hodge--Deligne polynomials follow by
applying the corresponding realizations.

We can also apply the extraction before performing the transfer
by taking the same linear combination of its original chain types.
If $D=ge$, the row types of the geometric transfer are compositions of
$rge$ and its column types are compositions of $rg$. The
admissible-flag row is
\[
 \Xi_{r,m,\gamma}^{e,d}(Q,T)
 =\sum_{j=0}^m\sum_{\alpha\models j}
 (-1)^{m-\ell(\alpha)}
 \gauss{r+m-j-1}{m-j}_Q
 \Theta_{\alpha\star(rge-j),\gamma}^{e,d}(Q,T).
\]
Thus the transfer gives every flag-length coefficient directly from
ordinary chain classes. The intermediate generator-number strata
explain the extraction formula geometrically. No separate polynomiality
assertion about their individual classes is used.

\section{The chain characteristic and exterior evaluation}
\label{sec:chain-characteristic}

The chain characteristic collects ordinary chain polynomials in a
symmetric function. Its plethystic evaluation recovers admissible
flags, and its value at the smooth branch supplies the seed for the
elliptic Hall formula in Section~\ref{sec:full-weighted-operator}.

Let us fix $\MS=\operatorname{ms}(A)$, a module rank $r$, and a frame
$(u,w)$ with $D=\operatorname{val}(u)$. We set $N_{\mathrm{ch}}=rD$.
We use the integral ring $\Sym=\mathbb Z[e_1,e_2,\ldots]$ and
write $\Sym_{N_{\mathrm{ch}}}$ for its homogeneous component of
degree $N_{\mathrm{ch}}$, with Hall pairing
$\langle m_\lambda,h_\mu\rangle=\delta_{\lambda\mu}$.
We write $Y$ for the symmetric-function alphabet, $Q$ for the
motivic parameter, and $\omega_{\mathrm{sym}}$ for the involution
interchanging $e_j$ and $h_j$. This distinguishes it from the element
$\omega$ in a transformed branch frame.

For every partition $\lambda\vdash N_{\mathrm{ch}}$, let
$R_{\MS,r,D,\lambda}(Q,T)$ be the ordinary chain polynomial.
We define its counting characteristic by
\begin{equation}\label{cto:characteristic}
 \mathcal F_{\MS,r,D}(Q,T)
 =\sum_{\lambda\vdash N_{\mathrm{ch}}}
 R_{\MS,r,D,\lambda}(Q,T)m_\lambda(Y).
\end{equation}
Thus $\mathcal F_{\MS,r,D}(Q,T)$ belongs to
$\Sym_{N_{\mathrm{ch}}}\otimes_{\mathbb Z}\mathbb Z[Q,T]$.

The use of partitions in this definition requires the chain polynomial
to be unchanged by permuting the parts of its
composition. Over a finite field, we fix all terms of a chain except
the intermediate term between successive quotient dimensions $a,b$.
That term corresponds to an invariant subspace of dimension $b$
in the combined quotient of dimension $a+b$, with operator induced
by $w$. On each nilpotent Jordan block we choose the
nondegenerate bilinear form with ones on the anti-diagonal and zeros
elsewhere. The endomorphism is self-adjoint for this form, and
orthogonal complement sends the chosen subspace to an invariant
subspace of dimension $a$. Its inverse image in the chain gives
successive quotient dimensions $b,a$. Orthogonal complement is
involutive, so an adjacent transposition preserves the count.

The universal polynomials agree because this equality holds over every
constant-field extension of a finite-field model. The argument
compares counts and needs no isomorphism between the global chain
schemes for differently ordered compositions. It shows that pairing the
characteristic with $h_\beta$ recovers the polynomial for the
ordered chain type $\beta$:
\[
 \langle\mathcal F_{\MS,r,D}(Q,T),h_\beta\rangle
 =R_{\MS,r,D,\beta}(Q,T)
\]
for every composition $\beta$ of $N_{\mathrm{ch}}$, where
$h_\beta=\prod_i h_{\beta_i}$.

Square brackets denote plethystic evaluation. The virtual alphabet
$1-v$ is specified by $p_j[1-v]=1-v^j$, where $v$ is an auxiliary
scalar. The numerator below packages the alternating chain sums.
The denominator accounts for the rank-$r$ constant quotient in the
integral extraction formula.

\begin{proposition}[The reduced exterior evaluator]
\label{cto:evaluator}
With $p_j[1-v]=1-v^j$, we have
\begin{equation}\label{cto:evaluation}
 \mathcal P_{\MS,r}(Q,T,a)
 =\left.
 \frac{\mathcal F_{\MS,r,D}(Q,T)[1-v]}
      {\prod_{i=0}^{r-1}(1-vQ^i)}\right|_{v=-a}.
\end{equation}
The quotient in \eqref{cto:evaluation} is a polynomial in $a$.
In particular the numerator vanishes at $v=Q^{-i}$ for
$0\le i<r$, as an identity over $\mathbb Z[Q^{\pm1},T]$.
\end{proposition}
\begin{proof}
The Cauchy identity gives, for homogeneous
$f\in\Sym_{N_{\mathrm{ch}}}$ and coefficientwise after scalar extension,
\[
 f[1-v]=\sum_{j=0}^{N_{\mathrm{ch}}}(-v)^j
 \langle f,e_jh_{N_{\mathrm{ch}}-j}\rangle.
\]
We expand $e_j$ into products of complete functions. The term indexed
by a composition $\alpha\models j$ has sign
$(-1)^{j+\ell(\alpha)}$. Multiplication by $h_{N_{\mathrm{ch}}-j}$
appends the final part to the chain type. Thus, for
$f=\mathcal F_{\MS,r,D}(Q,T)$, this expansion identifies
$\langle f,e_jh_{N_{\mathrm{ch}}-j}\rangle$ with
\[
 B_j(Q,T)=(-1)^j\sum_{\alpha\models j}(-1)^{\ell(\alpha)}
 R_{\MS,r,D,\alpha\star(N_{\mathrm{ch}}-j)}(Q,T).
\]

With the endpoint conventions of Section~\ref{sec:admissible-flags},
$B_j(\mathbb L,T)=\sum_cB_j^cT^c$. Setting $v=-a$ in the Cauchy
identity therefore gives the generating series of these alternating
chain coefficients. Factorization~\eqref{flags:factorization} and
Lemma~\ref{jpre:polynomial-classes} identify its universal polynomial
with the constant-quotient factor times the admissible-flag polynomial.
This proves \eqref{cto:evaluation}. The coefficient formula
\eqref{flags:chain-extraction} performs the division integrally.
The flag-length bound makes the result a polynomial. No localization
of the Grothendieck ring is required.
\end{proof}

On the smooth terminal frame $(z,0)$, the only standard
top is $O^r$, and its period quotient is the zero endomorphism on
$k^r$. Every partial flag is therefore invariant, and the terminal
characteristic is
\begin{equation}\label{cto:seed}
 \widetilde h_r[Y;Q]
 =(Q;Q)_r h_r\!\left[\frac{Y}{1-Q}\right]
 =\sum_{\lambda\vdash r}
 \frac{(Q;Q)_r}{\prod_j(Q;Q)_{\lambda_j}}m_\lambda(Y),
 \qquad (Q;Q)_s=\prod_{j=1}^s(1-Q^j).
\end{equation}
The coefficient is the Gaussian multinomial, hence an integer
polynomial. It is the class of the corresponding ordinary partial
flag variety on the terminal quotient $k^r$.

\begin{lemma}[Involution of the smooth seed]\label{cto:seed-involution}
We have
\begin{equation}\label{cto:seed-involution-formula}
 \omega_{\mathrm{sym}}\widetilde h_r[Y;Q]
 =Q^{\binom r2}\widetilde h_r[Y;Q^{-1}].
\end{equation}
\end{lemma}
\begin{proof}
In the ring of symmetric functions over $\mathbb Q(Q)$,
\[
 (Q^{-1};Q^{-1})_r
 =(-1)^rQ^{-r(r+1)/2}(Q;Q)_r,
 \qquad
 h_r\!\left[\frac{Y}{1-Q^{-1}}\right]
 =(-1)^rQ^r e_r\!\left[\frac{Y}{1-Q}\right].
\]
The second identity uses the virtual-alphabet equality
$Y/(1-Q^{-1})=-QY/(1-Q)$.
Multiplying these identities gives
$\widetilde h_r[Y;Q^{-1}]
 =Q^{-\binom r2}(Q;Q)_r e_r[Y/(1-Q)]$,
which is \eqref{cto:seed-involution-formula}.
\end{proof}

The slope-operator convention uses the involuted characteristic.
To write the same exterior evaluation in that convention, we define the
algebra homomorphism
$\epsilon_a:\Sym\to\mathbb Z[a]$ by
\[
 \epsilon_a(e_j)=1+a\qquad(j>0).
\]
Over another coefficient ring we use its scalar extension.
Then, for every homogeneous symmetric function $f$,
\begin{equation}\label{cto:exterior-via-omega}
 \left.(\omega_{\mathrm{sym}}f)[1-v]\right|_{v=-a}
 =\epsilon_a(f).
\end{equation}
Indeed $h_j[1-v]=1-v$ for $j>0$, and the $e_j$ generate
$\Sym$. This equality fixes the evaluator used in the motivic
elliptic Hall formula below.

\section{Elliptic Hall formulas for motivic lattice and flag series}
\label{sec:full-weighted-operator}

We identify the universal motivic transfer of
Theorem~\ref{jtrans:chain-transfer} with an elliptic Hall slope
operator. Iteration then gives the formula for generating lattices
and admissible flags announced in Theorem~\ref{thm:intro-eha}.

The local coefficients depend on the residual dimension and the
chain types, so we may identify them in a family chosen for that
purpose. We use the homogeneous regular semisimple family, whose
invariant flags form finite covers with explicit permutation
characters. Recording those characters in a second alphabet
recovers every input column. The homogeneous affine Springer
formula then determines the transfer after normalization shifts
have been removed.

The node illustrates the role of this alphabet. Its unflagged
standard-lattice polynomial is $1+(Q-1)T$.
Interchanging the two branches acts on its colength-one
$\mathbb G_m$ stratum by inversion, with virtual character
$Q\mathbf1-\operatorname{sgn}$. The sign component records a
second operator column that the ordinary point count forgets.
The complete calculation is given at the end of this section.

We use $Q$ for the Lefschetz or weight variable, $T$ for colength,
and $X,Y$ for symmetric-function alphabets.  We write
$\omega_{\mathrm{sym}}$ for the usual involution on symmetric functions.
In a two-alphabet expression, $\omega_X$ denotes this involution
acting only in the alphabet $X$.
For coprime positive integers $e,d$, we set
\[
 \Delta_{e,d}(N)=\frac{edN^2-(e+d-1)N}{2}.
\]

In the conventions of Kim--Oh \cite[\S2.1]{KO26}, the elliptic Hall
algebra has a slope alphabet $X^{d,e}$.  For a homogeneous symmetric
function $f$ of degree $N$, we define
\begin{equation}\label{eq:full-eha-block}
 \mathsf E_{e,d}^{Q,T}(f)
 =\left.(f[-(1-q)(1-t)X^{d,e}]\cdot1)
   \right|_{q=Q^{-1},\,t=T}.
\end{equation}
The bracket denotes substitution into the slope subalgebra. The
resulting elliptic Hall algebra element then acts on the vacuum $1$
in the Fock representation. Thus $\mathsf E_{e,d}^{Q,T}$ maps
$\Sym_N$ to $\Sym_{eN}$ over $\mathbb Q(Q,T)$.
We extend it $\mathbb Q(Q,T)$-linearly. The substitution in
\eqref{eq:full-eha-block} changes the operator parameters, while
coefficients already present in the input $f$ remain fixed.

To compare operators, we first pass from chain types to symmetric
functions. By Section~\ref{sec:chain-characteristic}, the chain
polynomials are symmetric in the parts of their composition, so
partitions suffice to index the output coefficients. For
$\alpha\vdash eN$, we set
\[
 b_\alpha^{e,d,N}(Y;Q,T)
 =\sum_{\gamma\models N}
   \Theta_{\alpha,\gamma}^{e,d}(Q,T)h_\gamma[Y].
\]
The induced transfer operator is determined by
\begin{equation}\label{eq:full-induced-definition}
 \langle\mathsf T_{e,d,N}(Q,T)f,h_\alpha\rangle
 =\langle f,b_\alpha^{e,d,N}\rangle.
\end{equation}
Thus composition types with the same sorted partition contribute to
one input column. For example, $h_{(2,1)}=h_{(1,2)}$.
The operator determines these sums of composition columns.

\begin{theorem}[Full weighted block operator]\label{thm:full-block}
Let $\mathsf T_{e,d,N}$ be the operator induced by the motivic
transfer coefficients of Theorem~\ref{jtrans:chain-transfer}. Then
\begin{equation}\label{eq:full-block-identity}
 \mathsf T_{e,d,N}(Q,T)
 =Q^{\Delta_{e,d}(N)}
   \omega_{\mathrm{sym}}\,\mathsf E_{e,d}^{Q,T}\,
   \omega_{\mathrm{sym}}
 \quad\text{on }\Sym_N.
\end{equation}
The identity is one of symmetric-function operators over
$\mathbb Q(Q,T)$. In particular its right side has integral
polynomial matrix entries in the monomial basis.
\end{theorem}

The coefficients of $\mathsf T_{e,d,N}$ are universal. Once the
identity has been established through a family over $\mathbb C$,
it therefore holds over every base field to which
Theorem~\ref{jtrans:chain-transfer} applies.

\subsection{The local construction for an arbitrary residual operator}
\label{sub:full-residual}

The structural and lifting theorems were stated for arbitrary
residual operators with $1+\Omega$ invertible. We record their
consequence for the transfer coefficients, which will allow us to
use a regular semisimple residual family.

\begin{lemma}[Local construction with an invertible residual unit]
\label{lem:invertible-residual-extension}
Let $B$ be a finite-type $k$-scheme, let $V$ be a rank-$N$ vector
bundle with $N\ge1$, and let $\Omega\in\operatorname{End}(V)$
satisfy $\theta=1+\Omega\in\operatorname{Aut}(V)$. Let $\mathcal L$
be a formal vector bundle with $\mathcal L/z\mathcal L=V$, and let
$u,w$ be commuting filtered operators on it as in
Section~\ref{jaff:relative}, with leading operators
$u_0=z^e\theta^{-\bzb}$ and $w_0=z^d\theta^{\bza}$, where
$e,d\ge1$ are coprime and $\bza e+\bzb d=1$.
For $\alpha\models eN$ with $r$ parts and
$\delta\in\mathcal D_{e,d,N}(\alpha)$, let
$\mathcal X_\delta(\mathcal L;u,w)\to B$ be the scheme of
$u,w$-stable chains $L^0\supseteq\cdots\supseteq L^r=uL^0$ in
$\mathcal L$ with initial dimension datum $\delta$ whose
degree-zero subbundle $W$ satisfies the generation condition
$\mathcal O_B[\Omega]W=V$. Then
\begin{equation}\label{eq:general-krylov-generation}
 \begin{split}
 \sum_{\delta\in\mathcal D_{e,d,N}(\alpha)}
   [\mathcal X_\delta(\mathcal L;u,w)\to B]\,T^{c(\delta)}
 &=\sum_{\kappa\vdash N}\beta_{\alpha,\kappa}^{e,d}(\mathbb L_B,T)
   [\mathcal G_{\kappa'}(V,\Omega)\to B]\\
 &=\sum_{\gamma\models N}\Theta_{\alpha,\gamma}^{e,d}(\mathbb L_B,T)
   [\operatorname{Fl}_\gamma(V,\Omega)\to B]
 \end{split}
\end{equation}
in $K_0(\operatorname{Var}_B)[T]$, with the coefficients
\eqref{eq:beta-polynomial} and \eqref{eq:Theta-polynomial} of the
nilpotent case. The constructions on exact rank strata commute with
arbitrary base change.
\end{lemma}
\begin{proof}
By Lemma~\ref{jstr:krylov}, generation is the open condition that
\eqref{jstr:finite-krylov-map} be surjective. It is the generation
hypothesis of Theorems~\ref{thm:relative-structure}
and~\ref{rel:affine}.

Let us fix $\delta$. The affine-lifting theorem shows that
$\rho_\delta:\mathcal X_\delta(\mathcal L;u,w)\to
Y_\delta(V,\Omega)$ is Zariski locally trivial with fibre
$\mathbb A^{\daff(\delta)}$, and the relative structure theorem,
through \eqref{jstr:polynomial-factorization}, gives
\[
 [\mathcal X_\delta(\mathcal L;u,w)\to B]
 =\mathbb L_B^{\daff(\delta)}\sum_{\kappa\vdash N}
   b_{\kappa,\delta}^{e,d,r}(\mathbb L_B)
   [\mathcal G_{\kappa'}(V,\Omega)\to B].
\]
Empty profile loci contribute zero through their classes in this
identity.

Summing over $\delta$ with the weight $T^{c(\delta)}$ gives the
first equality, by \eqref{eq:beta-polynomial}. The relative profile
identity \eqref{eq:relative-profile}, valid for every endomorphism,
gives the second, by \eqref{eq:Theta-polynomial}. The cited results
include the asserted base-change compatibility.
\end{proof}

Generation in the sense $\mathcal O_B[\Omega]W=V$ is essential
here. The weaker
condition $W+\Omega V=V$ holds for $\Omega=1_V$ and $W=0$
over $\mathbb C$, although $W$ then generates nothing.
The finite-filtration arguments instead use the nilpotence of
the parameter on a quotient killed by a fixed power of that
parameter. This is the hypothesis of
Lemma~\ref{rel:formal-lattice} and remains valid for arbitrary
residual $\Omega$.

\subsection{Homogeneous standard lattices and their monodromy}
\label{sub:full-monodromy}

We work over $\mathbb C$. The integer $N$ continues to denote the
residual rank. In the auxiliary family it will be realized as the
number of branches, each of normalization rank one. The preceding
lemma allows the same local coefficients to be read from this
family.

Let $B$ parametrize unordered configurations
of $N$ distinct nonzero numbers $\xi_1,\ldots,\xi_N$.
The universal finite \'etale algebra of degree $N$ supplies a rank-$N$
bundle $V$ and an invertible regular semisimple operator $\theta$.
At an ordered configuration, the fibre of $V$ is the algebra
$\mathbb C^N$ of functions on the eigenvalues, and $\theta$ is
multiplication by the function with values $\xi_i$. We set $\Omega=\theta-1$ and
use the homogeneous operators of Lemma~\ref{lem:invertible-residual-extension}.
After passing to the ordered cover, their normalization is
\[
 \mathcal O=\bigoplus_{i=1}^N\mathbb C[[z_i]],\qquad
 u_i=z_i^e\xi_i^{-\bzb},\qquad
 w_i=z_i^d\xi_i^{\bza}.
\]
The resulting reduced plane curve has equation
\begin{equation}\label{eq:homogeneous-probe-curve}
 \prod_{i=1}^N(w^e-\xi_i u^d)=0.
\end{equation}
Viewed as an endomorphism of an $eN$-dimensional
$\mathbb C((u))$-space, multiplication by $w$ is regular semisimple
and homogeneous of slope $d/e$.

Let $\mathcal S_\alpha^c\to B$ parametrize invariant chains of type
$\alpha\models eN$, from $L$ to $uL$, with
$L\subseteq\mathcal O$, $\dim(\mathcal O/L)=c$, and
$\mathcal O L=\mathcal O$.  This last condition is componentwise
standardness.  If $W=(L+z\mathcal O)/z\mathcal O$, it is equivalent
to $\mathbb C[\Omega]W=V$. Modulo $z$, saturation is exactly
generation over the finite \'etale algebra, and Nakayama then gives
the equality before reduction.

Let us apply Lemma~\ref{lem:invertible-residual-extension} to the constant
lattice $\mathcal L=V[[z]]$ with $u=u_0$ and $w=w_0$. By the uniform
tail \eqref{jaff:uniform-tail}, every chain of
$\mathcal S_\alpha^c$ contains $z^{Ned+e}\mathcal L$, so
$\mathcal S_\alpha^c$ is the finite disjoint union of its exact
initial-rank strata $\mathcal X_\delta(\mathcal L;u,w)$, where
$\delta\in\mathcal D_{e,d,N}(\alpha)$ and $c(\delta)=c$. The
identity \eqref{eq:general-krylov-generation} therefore reads
\begin{equation}\label{eq:standard-relative-monodromy}
 \sum_c[\mathcal S_\alpha^c\to B]T^c
 =\sum_{\gamma\models N}
   \Theta_{\alpha,\gamma}^{e,d}(\mathbb L_B,T)
   [\operatorname{Fl}_\gamma(V,\Omega)\to B].
\end{equation}
Because $\Omega$ is regular semisimple, the flag scheme on the
right is finite \'etale. Its fibre is the set of ordered decompositions
of the $N$ eigenlines into subsets of sizes $\gamma_j$.  Its
monodromy representation is
$\operatorname{Ind}_{S_{\gamma_1}\times\cdots}^{S_N}\mathbf1$,
whose Frobenius characteristic is $h_\gamma[Y]$.
The functions $h_\lambda[Y]$, for partitions $\lambda\vdash N$,
form a basis. Thus the characters of these covers distinguish
exactly the collected columns in \eqref{eq:full-induced-definition}.

\emph{From relative classes to variations.}
To read the transfer coefficients from
\eqref{eq:standard-relative-monodromy}, we must retain the
monodromy of the flag covers. We use the compactly supported
relative Hodge realization
\[
 \chi^H_{c,B}:K_0(\operatorname{Var}_B)
       \longrightarrow K_0(D^b\operatorname{MHM}(B)),
 \qquad
 [f:Z\longrightarrow B]\longmapsto[f_!\mathbb Q_Z^H].
\]
Here $\mathbb Q_Z^H=a_Z^*\mathbb Q_{\mathrm{pt}}^H$, where
$a_Z:Z\to\mathrm{pt}$, is the constant Hodge-module \emph{complex}.
Its underlying rational complex is $\mathbb Q_Z$ in ordinary degree
zero.  In general it is not an object of the abelian category
$\operatorname{MHM}(Z)$.  The localization triangle gives the
scissor relation, and relative K\"unneth identifies products with
derived tensor products.  This is the relative realization of
\cite[\S5, equation~(45)]{BSY05}. The underlying rational complex
and the smooth shift are specified in
\cite[\S5, equations~(48)--(49)]{BSY05}.

Let us choose a connected smooth dense open $B^\circ\subseteq B$ on
which all the cohomology objects occurring in
\eqref{eq:standard-relative-monodromy} are smooth.  There are only
finitely many such objects because standard lattices have bounded
colength, and the chain types and profile types are finite.
Smooth mixed Hodge modules on $B^\circ$ correspond to admissible
graded polarizable rational variations of mixed Hodge structure
\cite[Theorem~2.2, p.~155]{Saito89}.

We write $\operatorname{AVMHS}(B^\circ)$ for this category and put
$b=\dim B^\circ$. Passing from Hodge modules to variations
removes a shift by the base dimension. We include its sign so
that the resulting class uses ordinary cohomological degrees.
Explicitly, if $K\in D^b\operatorname{MHM}(B^\circ)$ has smooth
cohomology objects, its variation class is
\[
 \operatorname{var}_{B^\circ}[K]
 =(-1)^b\sum_j(-1)^j
       [\mathcal V(\mathcal H^j_{\operatorname{MHM}}K)]
       \quad\text{in }K_0(\operatorname{AVMHS}(B^\circ)),
\]
where $\mathcal V(M)$ removes the shift $[b]$ from the underlying
local system of a smooth Hodge module $M$.

Indeed, the variation $\mathcal V$ corresponds to a Hodge module
with underlying perverse sheaf $\mathcal V[b]$. Ordinary
cohomology in degree $i$ therefore occurs in Hodge-module
cohomological degree $i+b$.  Thus, for a family $f:Z\to B$,
\[
 \operatorname{var}_{B^\circ}
       [\left.f_!\mathbb Q_Z^H\right|_{B^\circ}]
 =\sum_i(-1)^i
       [\left.R^if_!\mathbb Q\right|_{B^\circ}].
\]
The notation on the right includes the induced variation of
mixed Hodge structure.

With these signs, an affine-space factor
has the expected positive Tate class. Indeed,
$\chi^H_{c,B}(\mathbb L_B^s)
 =[\mathbb Q_B^H(-s)[-2s]]$.
After the preceding normalization this is the Tate variation
$\mathbb Q(-s)$, of weight $2s$, which we record by $Q^s$.

\emph{Recovering the representation-valued polynomial.}
Let $\widetilde B^\circ\to B^\circ$ be the ordering cover and,
for a rational $S_N$-representation $W$, let $\mathscr L_W$ be
its associated variation of type $(0,0)$.  There is an injective
ring homomorphism
\[
 \iota:R_{\mathbb Q}(S_N)[Q,Q^{-1}]
       \hookrightarrow K_0(\operatorname{AVMHS}(B^\circ)),
 \qquad [W]Q^s\longmapsto[\mathscr L_W(-s)],
\]
where the product in the representation ring is tensor product.

Injectivity is what permits us to read a polynomial character
from the relative class. First, $\widetilde B^\circ$ is a
nonempty open subset of the irreducible ordered configuration
space.  It is connected, so
$\pi_1(B^\circ)\twoheadrightarrow S_N$.
Consequently, different irreducible rational representations
give different simple variations $\mathscr L_W$.
The twist $\mathscr L_W(-s)$ has weight $2s$.
Exactness of the weight-graded functors separates the different
$s$. Within a fixed weight, Jordan--H\"older multiplicities
separate the irreducible representations.  These observations
prove the claimed injectivity.  Exactness of the weight
filtration is part of the mixed-Hodge-module formalism
\cite[Proposition~1.5, p.~147]{Saito89}.

Let us apply $\operatorname{var}_{B^\circ}\chi^H_{c,B}$ to
\eqref{eq:standard-relative-monodromy}.  A finite \'etale flag
cover contributes the permutation variation corresponding to
$\operatorname{Ind}_{S_{\gamma_1}\times\cdots}^{S_N}\mathbf1$.
Hence the resulting alternating class lies in the image of
$\iota$, coefficient by coefficient in $T$.
Its \emph{weighted monodromy character} means the inverse under
$\iota$, followed by the ordinary Frobenius characteristic in
the alphabet $Y$.  We obtain
\begin{equation}\label{eq:standard-kernel}
 \mathcal K^{\mathrm{std}}_{e,d,N}(X,Y;Q,T)
 =\sum_{\alpha\vdash eN}m_\alpha[X]
      \sum_{\gamma\models N}
       \Theta_{\alpha,\gamma}^{e,d}(Q,T)h_\gamma[Y].
\end{equation}

The two alphabets describe the two sides of the transfer. Pairing
in $X$ with $h_\alpha[X]$ selects the output chain type, while
pairing in $Y$ gives
\[
 \big\langle\mathcal K^{\mathrm{std}}_{e,d,N}(X,Y;Q,T),f[Y]\big\rangle_Y
 =\bigl(\mathsf T_{e,d,N}(Q,T)f\bigr)[X].
\]
Thus the kernel determines the induced transfer operator, with
columns collected as in \eqref{eq:full-induced-definition}.

The standard-family kernel records an alternating class in a
Grothendieck group, and cancellation between cohomological degrees
is allowed. Thus the relative identity gives a virtual
$S_N$-character with Tate weights. It does not imply evenness,
Tate purity, or factorization through $S_N$ for the individual
cohomology groups of the standard family.
Lemma~\ref{lem:positive-parahoric-character} will establish these
stronger properties for the positive family.
All subsequent comparisons of infinite positive series are
understood coefficientwise, so no common smoothness open for
infinitely many direct-image complexes is required.

\subsection{Removing normalization shifts}
\label{sub:full-shifts}

The character formula to be imported concerns all positive
lattices. Our transfer concerns standard lattices, whose
saturation is the normalization itself. We relate the two by
recording the possible shifts of the saturation on each branch.

Let $\mathcal P_\alpha^c$ denote the same chain family with only the
positivity condition $L\subseteq\mathcal O$.  Every positive lattice
has a unique saturation
\[
 \mathcal O L=\bigoplus_{i=1}^N z_i^{s_i}\mathbb C[[z_i]],
 \qquad s_i\ge0.
\]
Here and below these saturation strata are taken after reduction.
Exact ranks of the projections to finite branch jets define them
as locally closed subvarieties. Let us fix a tuple
$\mathbf s=(s_1,\ldots,s_N)$ with
$|\mathbf s|:=\sum_i s_i\le c$.

Over the ordering cover $\widetilde B$, multiplication of every
chain term by $(z_i^{s_i})_i$ gives an algebraic isomorphism from
the standard family of colength $c-|\mathbf s|$ to the stratum
with this saturation. Its inverse multiplies by
$(z_i^{-s_i})_i$. Both maps preserve $u,w$-stability and the
quotient composition. Reduction is needed because over a nonreduced test
base, a family of saturated ideals need not be monomial.

The descent to unordered branches makes the representation factor
explicit. Let $S_{\mathbf s}\subseteq S_N$ be the stabilizer of
$\mathbf s$, and let
$B_{[\mathbf s]}=\widetilde B/S_{\mathbf s}\to B$ be the finite
\'etale cover that assigns the multiset of shifts to the branches.
We write $\widetilde{\mathcal S}_\alpha^{c-|\mathbf s|}$ for the
pullback of the reduced standard family to $\widetilde B$. Simultaneous
permutation of the branch coordinates makes the preceding maps
$S_N$-equivariant, hence gives
\begin{equation}\label{eq:shift-stratum-product}
 \bigl(\mathcal P_{\alpha,[\mathbf s]}^c\bigr)_{\mathrm{red}}
 \simeq
 \bigl(\widetilde{\mathcal S}_\alpha^{c-|\mathbf s|}
          \times S_N/S_{\mathbf s}\bigr)/S_N
 \simeq
 \bigl(\mathcal S_\alpha^{c-|\mathbf s|}\bigr)_{\mathrm{red}}
          \times_B B_{[\mathbf s]}.
\end{equation}
The middle expression is the contracted product for the diagonal
action. It records all placements of the same shifts at once.
The coordinate $z=u^{\bza}w^{\bzb}$ is intrinsic in this frame,
so the maps require no choice of an $e$th root.

The tuples $(s_i)$ index a monomial basis for the symmetric algebra
of the permutation representation $\mathbb C^N$, graded by
$\sum_i s_i$. The product \eqref{eq:shift-stratum-product}
therefore identifies the positive virtual character with the
tensor product of the standard character with this graded
representation. A permutation fixes a monomial precisely when
the exponents are constant on its cycles. A cycle of length
$\ell$ contributes $\sum_{s\ge0}T^{\ell s}$, so a permutation
of cycle type $(\ell_1,\ldots,\ell_s)$ has graded trace
$\prod_j(1-T^{\ell_j})^{-1}$. Passing to Frobenius
characteristics gives
\begin{equation}\label{eq:normalization-shift-plethysm}
 \mathcal K^{\mathrm{pos}}(X,Y;Q,T)
 =\mathcal K^{\mathrm{std}}\left(X,\frac{Y}{1-T};Q,T\right),
 \qquad
 \mathcal K^{\mathrm{std}}(X,Y;Q,T)
 =\mathcal K^{\mathrm{pos}}(X,(1-T)Y;Q,T).
\end{equation}

The substitution acts in the monodromy alphabet. On power sums it is
\[
 p_j\!\left[\frac{Y}{1-T}\right]
 =\frac{p_j[Y]}{1-T^j},\qquad
 p_j[(1-T)Y]=(1-T^j)p_j[Y].
\]
Each cycle of length $j$ therefore contributes its own shift factor.
The inverse substitution removes these shifts while retaining the
permutation character of the standard family.

\subsection{Positive parahoric characters and their gradings}
\label{sub:full-positive}

The comparison with the homogeneous affine Springer family treats
parameters and branch permutations, lattice duality, and the grading
by index in turn.

\emph{Parameters and monodromy.}
We construct the comparison over $B$ itself. The parameters of
Boixeda Alvarez--Hameister--Ma are
$(M,N,d,m,n)=(Nd,Ne,N,d,e)$, with source notation on the left
and our notation on the right. Their space
$\mathfrak q^{\mathrm{rs}}$ consists of regular semisimple cyclic
block matrices with nonzero eigenvalues
\cite[Definition~3.21 and \S5.2]{BAHM26}.
We set $R_0=\mathbb C[B]$ and
$\chi(s)=\prod_i(s-\xi_i)\in R_0[s]$. The universal algebra is
$V=R_0[s]/(\chi(s))$, with $\theta$ acting by multiplication by
the class of $s$. It is free on $1,s,\ldots,s^{N-1}$, and
$\theta$ is invertible because $\chi(0)$ is a unit.

\begin{lemma}[Comparison over the configuration space]
\label{lem:homogeneous-family-pullback}
We write $d=a_0e+b_0$ with $0\le b_0<e$, and set
$\varepsilon_p=0$ for $p\le e-b_0$ and $\varepsilon_p=1$ otherwise.
There is an $R_0[[u]]$-linear decomposition
\begin{equation}\label{eq:homogeneous-reference-basis}
 \mathcal O=V[[z]]
   =\bigoplus_{p=1}^e z^{e-p}V[[u]],
 \qquad z^e=u\theta^{\bzb}.
\end{equation}
In this basis the matrix of multiplication by $w$ has its only
nonzero block in row $p$, column $p+b_0$ modulo $e$, equal to
\begin{equation}\label{eq:homogeneous-matrix-block}
 u^{a_0+\varepsilon_p}
       \theta^{\bza+\bzb(a_0+\varepsilon_p)}.
\end{equation}
Let $\Gamma_{\mathrm{cyc}}$ be the matrix obtained by setting
$u=1$. Then
\begin{equation}\label{eq:homogeneous-cyclic-polynomial}
 \Gamma_{\mathrm{cyc}}^e=\operatorname{diag}(\theta,\ldots,\theta),
 \qquad
 \det(s-\Gamma_{\mathrm{cyc}})
       =\det(s^e-\theta)=\prod_i(s^e-\xi_i).
\end{equation}
Consequently $j:B\to\mathfrak q^{\mathrm{rs}}$,
$j(b)=\Gamma_{\mathrm{cyc}}(b)$, is a morphism whose pullback of
the source's homogeneous endomorphism $\gamma_x$ is multiplication
by $w$. Its pullback of the cover ordering the roots of $Q_x$,
defined by $\det(s-x)=Q_x(s^e)$, is the ordering cover
$\widetilde B\to B$.
\end{lemma}
\begin{proof}
We write a formal series uniquely as $\sum_{n\ge0}z^nf_n$ with
$f_n\in V$. For $n=ke+e-p$, its term is
$z^{e-p}u^k\theta^{\bzb k}f_n$.
Since every $\theta^{\bzb k}$ is invertible, collecting these
terms gives the direct sum in
\eqref{eq:homogeneous-reference-basis}, including uniqueness.

For a vector $v$ in block $p'$, multiplication by $w$ gives
$z^{d+e-p'}\theta^{\bza}v$.
If $p'>b_0$, we set $p=p'-b_0$. Then
$d+e-p'=a_0e+e-p$ and $\varepsilon_p=0$.
If $p'\le b_0$, we set $p=p'+e-b_0$. Then
$d+e-p'=(a_0+1)e+e-p$ and $\varepsilon_p=1$.
Substituting $z^e=u\theta^{\bzb}$ proves
\eqref{eq:homogeneous-matrix-block} in both cases.

For $e>1$, coprimality makes $p\mapsto p+b_0$ a single cycle
of length $e$. The product of its blocks is
\[
 \theta^{e\bza+\bzb(ea_0+b_0)}
       =\theta^{e\bza+\bzb d}=\theta,
\]
because exactly $b_0$ of the $\varepsilon_p$ equal one.
This proves the power identity. On the ordering cover, each
$\theta$-eigenline gives a cyclic matrix of size $e$ whose
entry product is $\xi_i$. Its characteristic polynomial is
$s^e-\xi_i$, since only the identity
and the full cycle contribute to the determinant expansion. The cycle has sign $(-1)^{e-1}$ and
its entries in $s-\Gamma_{\mathrm{cyc}}$ carry the factor $(-1)^e$,
so it contributes $-\xi_i$. This gives the second
identity, which descends to $R_0$. When $e=1$, the matrix is
$\theta$ and both identities are immediate.

The blocks are regular functions on $B$, even for negative
powers of $\theta$. The polynomial in
\eqref{eq:homogeneous-cyclic-polynomial} has distinct nonzero
roots, so $j$ lands in $\mathfrak q^{\mathrm{rs}}$.
The rule $x\mapsto\gamma_x$ in \cite[\S5.2]{BAHM26}
multiplies the block in row $p$ by $u^{a_0+\varepsilon_p}$.
It therefore recovers precisely the matrix of $w$.
Finally $Q_{j(b)}(s)=\chi(s)$, so the root-ordering covers are
identical over $B$.
\end{proof}

The same basis identifies the lattice-chain functors over test
schemes. For $Z\to B$, we write $j_Z$ for the composite
$Z\to B\xrightarrow{j}\mathfrak q^{\mathrm{rs}}$ and put
$R_Z=\mathcal O_Z[[u]]$. The source reference lattice
$R_Z^{eN}$ maps isomorphically to $V_Z[[z]]$ by
\eqref{eq:homogeneous-reference-basis}.

Its standard parahoric
chain of type $\mu=(\mu_1,\mu_2,\ldots)$ is the increasing
chain from $uR_Z^{eN}$ to $R_Z^{eN}$ obtained by successively
adjoining the first $\mu_1+\cdots+\mu_j$ basis vectors.
Its stabilizer is the inverse image of the block upper triangular
parabolic of type $\mu$. This is the subgroup $P_\mu$ of
\cite[\S5]{BAHM26}, the preimage of the standard parabolic of that
type. With the opposite ordering convention the type would be
reversed, which does not change the characters, by the reordering
step in the proof of Lemma~\ref{lem:positive-parahoric-character}.
For $G=\operatorname{GL}_{eN}$,
a point of the fpqc quotient $G((u))/P_\mu$ thus gives a
periodic lattice chain with these quotient ranks. Conversely,
locally a basis adapted to the flag in $L_+/uL_+$ lifts to a
basis of $L_+$ by formal Nakayama. Two adapted bases differ by
$P_\mu$.

Under our basis map, the condition
$\operatorname{Ad}(g^{-1})\gamma_{j_Z}\in\operatorname{Lie}(P_\mu)$
is exactly $w$-stability of every chain term.
These inverse constructions commute with base change and are
algebraic on every finite lattice truncation. They identify the
represented chain functors and their reductions over $B$.
In particular, the source condition of containing the reference
lattice with index $c$ becomes
$L_+\supseteq\mathcal O$ with
$\operatorname{rank}(L_+/\mathcal O)=c$.

\emph{Lattice duality and colength.}
The positive cells in
\cite[Proposition~5.3 and Definition~5.9]{BAHM26} are indexed by
the source's coweights $-\check\lambda$, with
$\check\lambda_i\ge0$. Since the Iwahori subgroup preserves
the reference lattice, its cell through $u^{-\check\lambda}\mathcal O$
consists of superlattices exactly when all these inequalities
hold. Containment of the reference lattice is a closed incidence
condition on finite truncations. Hence the reduced positive locus
of the source is precisely the reduced superlattice locus.

To compare it with our sublattices, we set $R=\mathbb C[[u]]$ and define
\[
 \mathsf B_i(f,g)=[z_i^{e-1}](fg),\qquad
 \mathsf B=\sum_i\mathsf B_i,
\]
where the coefficient is taken in the $R$-basis
$1,z_i,\ldots,z_i^{e-1}$. Intrinsically, take the $z^{e-1}$
coefficient in the universal \'etale algebra and then its trace.
Since $z_i^e=\xi_i^{\bzb}u$, this pairing is unimodular.
Its matrix on each branch is anti-diagonal with entries one.
Multiplication by $w$ is self-adjoint because the pairing extracts
a coefficient of the product. Consequently the dual of a
$w$-stable lattice is again $w$-stable. The map $L\mapsto L^\vee$
exchanges positive sublattices and superlattices, preserves their
indices, and commutes with branch permutations.

More precisely,
a descending chain
$L=L^0\supseteq\cdots\supseteq L^{\ell(\alpha)}=uL$
of type $\alpha$ maps to the source's increasing chain
\[
 uL^\vee\subseteq u(L^1)^\vee\subseteq\cdots
             \subseteq u(L^{\ell(\alpha)})^\vee=L^\vee,
\]
with the same successive quotient ranks
$\alpha_1,\ldots,\alpha_{\ell(\alpha)}$.
Duality is involutive, algebraic on finite lattice Grassmannians,
and compatible with base change. After duality and reduction, the
pullback along $j$ of the positive index-$c$ source family is
isomorphic to $(\mathcal P_\alpha^c)_{\mathrm{red}}$. Reduction is
taken after the pullback in this comparison.

We write $L_+=L^\vee$. The positive-cell dictionary in
\cite[Proposition~5.3 and Definition~5.9]{BAHM26}, and the
area calculation in the proof of its Corollary~5.11, give
\[
 \operatorname{area}(\Delta)=\sum_i\check\lambda_i
 =\operatorname{length}_R(L_+/\mathcal O).
\]
After duality this is the colength $c=\operatorname{length}_R
(\mathcal O/L)$, so the Hikita variable becomes $T$ without
inverting it.

For monodromy, let $\epsilon:\pi_1(B,b)\to S_N$ be the
permutation of the branches, and let
$\vartheta:\pi_1(\mathfrak q^{\mathrm{rs}},j(b))\to S_N$
be the root-permutation quotient of
\cite[Propositions~3.27 and~5.2]{BAHM26}.
Lemma~\ref{lem:homogeneous-family-pullback} identifies their
covering spaces and gives $\vartheta\circ j_*=\epsilon$.
Proposition~5.2 and the discussion concluding its proof apply to
finite closed unions of the relative strata, explicitly including
positive area truncations and every parahoric type.
The determinant index is locally constant on the affine flag
variety. The index-$c$ family is therefore an open-and-closed
part of the positive truncation of area at most $c$.
If $\rho_{\mathrm{src}}$ denotes its $S_N$-representation,
the functorial identification above gives the monodromy
representation over $B$ as
\begin{equation}\label{eq:positive-monodromy-factorization}
 \rho=\rho_{\mathrm{src}}\circ\vartheta\circ j_*
      =\rho_{\mathrm{src}}\circ\epsilon.
\end{equation}
This proves factorization over the original configuration space
and identifies the representation used in the character formula.

\emph{The parahoric sums.}
We define the two-alphabet series directly from the parahoric
formula of \cite[Corollary~5.23]{BAHM26}. For
$\mu\vdash eN$, we set
\begin{align}
 C_\mu(Y;T,Q)
  &=\sum_{\substack{(\Delta,f)\ \mathrm{dominant}\\
          \Delta\in I^+_{Nd,Ne},\ \operatorname{content}(f)=\mu}}
       T^{\operatorname{area}(\Delta)}
       Q^{\operatorname{codinv}(\Delta,f)}
       \frac{\Xi_{\mathfrak m(\Delta,f)}(Y,Q)}
            {\operatorname{Aut}_Q(\alpha_{(\Delta,f)})},
       \label{eq:BAHM-parahoric-sum}\\
 \mathscr H_{Nd,Ne}[X,Y;T,Q]
  &=\sum_{\mu\vdash eN}m_\mu[X]C_\mu(Y;T,Q).
       \label{eq:parahoric-kernel-definition}
\end{align}

The indexing notation in \eqref{eq:BAHM-parahoric-sum} is that
of the source. The set $I^+_{Nd,Ne}$ consists of cofinite subsets
of $\mathbb Z_{>0}$ stable under addition by $Nd$ and $Ne$.
The function $f$ labels the $Ne$-generators, with content $\mu$, and satisfies
$f(g)\le f(g+Nd)$ whenever both arguments are such generators.
Dominance chooses the representative specified in
\cite[Definition~4.11]{BAHM26}. The associated cyclic
Hessenberg space $\mathfrak m(\Delta,f)$ and parabolic tuple
$\alpha_{(\Delta,f)}$ are those of
\cite[Definition~5.21 and Theorem~5.22]{BAHM26}. The function $\Xi$ is its cyclic
chromatic symmetric function, and
\[
 \operatorname{Aut}_Q(\alpha)
   =\prod_{j,i}[\alpha_i^{(j)}]_Q!,
 \qquad [a]_Q!=\prod_{h=1}^a(1+Q+\cdots+Q^{h-1}),
\]
as in the source's Theorem~3.29. Formula
\eqref{eq:parahoric-kernel-definition} packages these ordinary
$S_N$-monodromy characters. The alphabet $X$ indexes the
parahoric types.

\begin{lemma}[Positive parahoric comparison]
\label{lem:positive-parahoric-character}
Let $\alpha\models eN$ and $c\ge0$. The fibres of
$\mathcal P_\alpha^c\to B$ are projective and have affine pavings.
Their compactly supported cohomology is concentrated in even degrees,
with $H_c^{2i}$ pure of Tate type $(i,i)$, and its monodromy factors
through $S_N$. For the series
\eqref{eq:parahoric-kernel-definition} and a base point $b\in B$,
\begin{equation}\label{eq:positive-parahoric-character}
 \sum_{i\ge0}Q^i\operatorname{Frob}_{S_N}
       H_c^{2i}((\mathcal P_\alpha^c)_b,\mathbb Q)
 =\left\langle[T^c]\mathscr H_{Nd,Ne}[X,Y;T,Q],
                    h_\alpha[X]\right\rangle_X.
\end{equation}
In particular,
$\mathcal K^{\mathrm{pos}}(X,Y;Q,T)
 =\mathscr H_{Nd,Ne}[X,Y;T,Q]$.
\end{lemma}

\begin{proof}
\emph{Projectivity.}
A colength-$c$ sublattice contains $u^c\mathcal O$, since $u$ is
nilpotent on its $c$-dimensional quotient. Every chain from $L$ to
$uL$ therefore lies in $\mathcal O/u^{c+1}\mathcal O$.
The prescribed dimensions, inclusions, and $u,w$-stability give a
closed locus in a product of Grassmannians. Here the image $uL$ has
constant dimension because the kernel of $u$ in this truncation is
$u^c\mathcal O/u^{c+1}\mathcal O\subseteq L$, and the endpoint
condition is its inclusion in a term of that same dimension. This proves projectivity
for the reduced varieties under consideration.

\emph{The affine paving and purity.}
The geometric input is the theorem of
Goresky--Kottwitz--MacPherson
\cite[Theorem~0.2]{GKM}. It gives an affine paving of every
parahoric affine Springer fibre of a regular integral equivalued
element in $\mathfrak{gl}_{eN}$ over $\mathbb C$.
Indeed, every maximal torus of $\operatorname{GL}_{eN}$ is weakly
Coxeter, as observed before that theorem.

Let us fix $b\in B$ and order its parameters $\xi_1,\ldots,\xi_N$.
The eigenvalues of multiplication by $w$ are
$\zeta\xi_i^{1/e}u^{d/e}$, where $\zeta^e=1$.
Their constant coefficients are distinct, so each eigenvalue and
each difference of distinct eigenvalues has $u$-adic valuation
$d/e$. Thus this operator is regular integral equivalued.
We next choose the paving explicitly to ensure compatibility
with the bound $L\subseteq\mathcal O_b$.

We set $R=\mathbb C[[u]]$ and use the $R$-basis
$v_{i,j}=z_i^j$ of $\mathcal O_b$, where
$1\le i\le N$ and $0\le j<e$. Let us choose the apartment point
$\mathbf x$ with coordinates
\[
 x_{i,j}=\frac je+\frac{i}{e(N+1)}=\frac{j(N+1)+i}{e(N+1)}.
\]
The numerators $j(N+1)+i$ are distinct integers between $1$ and
$e(N+1)-1$, so these coordinates are distinct and lie in $(0,1)$.
Consequently the associated subgroup $I=G_{\mathbf x}$ is an
Iwahori contained in $\operatorname{GL}_R(\mathcal O_b)$.
If $j+d=pe+\ell$ with $0\le\ell<e$, then
\[
 wv_{i,j}=\xi_i^{\bza+\bzb p}u^p v_{i,\ell},
 \qquad
 p+x_{i,\ell}-x_{i,j}=p+\frac{\ell-j}{e}=\frac de.
\]
Thus every nonzero matrix entry has Moy--Prasad degree $d/e$.
Its initial matrix has characteristic polynomial
$\prod_i(s^e-\xi_i)$ and is regular semisimple.
This is the good initial vector required in \cite[\S3.2]{GKM},
with filtration parameter $t=0$ and degree $s=d/e$ in that
paper's notation.

The construction in \cite[\S\S3.3--3.7]{GKM} now describes each
intersection with an $I$-orbit in the partial affine flag variety
as an iterated affine-space bundle over a Hessenberg variety for
the reductive quotient of $I$. This quotient is a torus, so the
Hessenberg base is a point or empty. The successive bundles are
torsors under vector spaces pulled back from that point.
Inductively, each torsor is trivial over an affine space, so every
nonempty intersection is an affine space.

Since $I$ preserves $\mathcal O_b$, positivity is constant on
each $I$-orbit. Colength is also constant. The positive
colength-$c$ locus is therefore a union of whole cells in this
paving. The bounds
$u^{c+1}\mathcal O_b\subseteq L^j\subseteq\mathcal O_b$
leave only finitely many such orbits. The Bruhat closure order
gives a finite closed filtration of the bounded ambient flag
variety, and its intersection with the affine Springer fibre
gives a finite affine paving of $(\mathcal P_\alpha^c)_b$.
The open--closed cohomology sequences for this paving show that
$H_c^{2i+1}=0$ and that $H_c^{2i}$ is pure of Tate type $(i,i)$.

\emph{Monodromy.}
The monodromy assertion is
\eqref{eq:positive-monodromy-factorization}, whose construction
applies on this positive index component.

\emph{The parahoric character and its grading.}
Corollary~5.23 of \cite{BAHM26} identifies
$C_\mu(Y;T,Q)$ with the ordinary $S_N$-character of the
associated graded positive parahoric homology of type $\mu$.
The Hikita filtration is split by the locally constant lattice
index here, so its degree-$c$ term is the homology of the
index-$c$ component.
Since $\langle m_\mu,h_\nu\rangle=\delta_{\mu\nu}$, pairing with
$h_\mu$ in the definition
\eqref{eq:parahoric-kernel-definition} extracts that character
with exactly this grading.

\emph{Reordering the quotient composition.}
The series was indexed by partitions, so we also need invariance
under reordering the parts of a composition.
Let us fix all terms except the intermediate term between two successive
quotients of dimensions $\alpha_j,\alpha_{j+1}$.
The combined quotient has an endomorphism induced by $w$,
nilpotent because $w$ acts nilpotently on the common finite
lattice truncation.

We stratify the base of these shorter chains by its exact Jordan type.
On each open admitting a Jordan frame, we choose the anti-diagonal
nondegenerate form on each block. The endomorphism is self-adjoint,
so orthogonal complement exchanges its invariant subspaces of
dimensions $\alpha_j,\alpha_{j+1}$. These local isomorphisms give equality of the
relative Grothendieck classes after a finite locally closed
refinement. Hence they give equality of the monodromy weight
characters. Adjacent transpositions handle every reordering.

Finally, Borel--Moore homology is dual to compactly supported
cohomology, and every rational $S_N$-representation is self-dual.
Together with Tate purity, this identifies the ordinary
half-homological-degree character with the left side of
\eqref{eq:positive-parahoric-character}.
\end{proof}

\subsection{Insertion of the homogeneous character formula}
\label{sub:full-character}

The preceding lemma identifies our positive kernel with the
ordinary parahoric character. We now express that character by
slope operators and remove the normalization shifts.

In $\mathscr H_{Nd,Ne}[X,Y;T,Q]$, the first scalar variable
records Hikita degree and the second half the Borel--Moore
homological degree. We spell out the imported formula in
Kim--Oh's variables before making any substitution.
For coprime $m,n>0$ and $k\ge1$, we set
$\delta_{\mathrm{KO}}=((km-1)(kn-1)+k-1)/2$ and let
$\mathscr G_{km,kn}[X,Y;q,t]$ denote the parahoric sum
\eqref{eq:parahoric-kernel-definition} with Hikita variable $q$
and homological variable $t$. Then
\cite[(1.2), Theorem~A, and (2.5)]{KO26} give
\begin{align}
 \mathscr F_{km,kn}[X,Y;q,t]
 &=\sum_{\lambda\vdash kn}m_\lambda[X]
   \sum_{\substack{\pi^\bullet\in
         \overline{\mathrm{cPF}}_{m,n}^{\,k}(\lambda)\\
                     \pi^\bullet\ \mathrm{dominant}}}
   \frac{t^{\operatorname{area}(\pi^\bullet)}
         q^{\overline{\operatorname{stat}}(\pi^\bullet)}}
        {[\alpha'(\pi^\bullet)]_q!}
       \Xi_{\mathbf m^\bullet(\pi^\bullet)}
                   \left[\frac{Y}{1-q};q\right],
       \label{eq:KO-source-sum}\\
 \omega_X\bigl(e_k[-X^{m,n}_{q,t}Y]\cdot1\bigr)
 &=\mathscr F_{km,kn}[X,Y;q,t]
  =q^{\delta_{\mathrm{KO}}}
     \mathscr G_{km,kn}
          \left[X,\frac{Y}{1-q};t,q^{-1}\right].
       \label{eq:KO-source-identity}
\end{align}

The inner sum is over the source's dominant tuples of weak cyclic
parking functions of content $\lambda$. The statistic
$\overline{\operatorname{stat}}$ is defined in \cite[\S3.1]{KO26},
and the symbols $\mathbf m^\bullet$ and $\alpha'$ in
\cite[\S5.2]{KO26}. Their Remark~5.4 identifies these tuples
with the dominant labelled invariant sets of
\eqref{eq:BAHM-parahoric-sum}, preserving area and the parabolic
factor. Let $D_H$ be the dimension of the associated cyclic
Hessenberg variety and
$r_H=D_H-\sum_j\binom{\alpha'_j}{2}$ that of its parabolic quotient.
The display following that remark gives
\[
 \overline{\operatorname{stat}}(\pi^\bullet)
   =\delta_{\mathrm{KO}}-\operatorname{codinv}(\Delta,f)-r_H.
\]

The function $\Xi_{\mathfrak m}(Y,q)$ is palindromic in $q$, with
$\Xi_{\mathfrak m}(Y,q^{-1})=q^{-D_H}\Xi_{\mathfrak m}(Y,q)$
\cite[Proposition~3.10]{BAHM26}, and
$[a]_{q^{-1}}!=q^{-\binom a2}[a]_q!$. Hence the character
$\Xi_{\mathfrak m}/\operatorname{Aut}$ of the parabolic variety at
$q^{-1}$ is $q^{-r_H}$ times its value at $q$, as Poincar\'e
duality requires. Thus each summand of
$q^{\delta_{\mathrm{KO}}}\mathscr G_{km,kn}[X,Y;t,q^{-1}]$ has
precisely the $q$-exponent and the factorial denominator in
\eqref{eq:KO-source-sum}.
The equivariant replacement is exactly
$\Xi(Y,t)\mapsto\Xi[Y/(1-t^{-1}),t]$, as displayed in
\cite[(16) and Corollary~5.25]{BAHM26}.
After reversing the homological variable, this becomes
$Y\mapsto Y/(1-q)$, the same substitution
$p_j\mapsto p_j/(1-q^j)$ in every summand.

There is one useful normalization check within the source formulas.
Kim--Oh define
\[
 \operatorname{cLLT}_{\mathbf m^\bullet}[Y;q]
   =(1-q)^k
     \Xi_{\mathbf m^\bullet}\left[\frac{Y}{1-q};q\right].
\]
Thus replacing the plethystic $\Xi$ in
\eqref{eq:KO-source-sum} by its cyclic LLT expansion introduces
the single factor $(1-q)^{-k}$ displayed in their (6.6).
There is no additional scalar factor in
\eqref{eq:KO-source-sum} or \eqref{eq:KO-source-identity}.

Now we set $(m,n,k)=(d,e,N)$. The exponent
$\delta_{\mathrm{KO}}$ becomes $\Delta_{e,d}(N)$, and
\eqref{eq:KO-source-identity} reads
\begin{equation}\label{eq:KO-normalized}
 \omega_X\bigl(e_N[-X^{d,e}_{q,t}Y]\cdot1\bigr)
 =q^{\Delta_{e,d}(N)}
   \mathscr H_{Nd,Ne}\left[X,\frac{Y}{1-q};t,q^{-1}\right].
\end{equation}
We substitute $Y\mapsto(1-q)Y$ and then
$q=Q^{-1},t=T$. We obtain
\[
 \mathscr H_{Nd,Ne}[X,Y;T,Q]
 =Q^{\Delta_{e,d}(N)}\omega_X
       \bigl(e_N[-(1-Q^{-1})X^{d,e}_{Q^{-1},T}Y]\cdot1\bigr).
\]
Lemma~\ref{lem:positive-parahoric-character} identifies this with
$\mathcal K^{\mathrm{pos}}$. Applying the separate substitution
$Y\mapsto(1-T)Y$ from \eqref{eq:normalization-shift-plethysm} yields
\begin{equation}\label{eq:full-standard-EHA-kernel}
 \mathcal K^{\mathrm{std}}_{e,d,N}(X,Y;Q,T)
 =Q^{\Delta_{e,d}(N)}\omega_X
  \left(e_N[-(1-Q^{-1})(1-T)X^{d,e}_{Q^{-1},T}Y]\cdot1\right).
\end{equation}
The factor $1-Q^{-1}$ is the algebraic inverse of the equivariant
plethystic factor in \eqref{eq:KO-normalized}. The factor $1-T$
removes normalization shifts of positive lattices.

The kernel identity determines the action on any input by Hall
pairing in $Y$. The dual Cauchy identity gives, for every
$f\in\Sym_N$ and virtual alphabet $\mathcal A$,
\[
 \left\langle e_N[\mathcal A Y],f[Y]\right\rangle_Y
   =(\omega_{\mathrm{sym}}f)[\mathcal A].
\]
Pair \eqref{eq:standard-kernel} and
\eqref{eq:full-standard-EHA-kernel} with $f[Y]$.
The former gives $\mathsf T_{e,d,N}f$ by
\eqref{eq:full-induced-definition}. In the latter, Cauchy duality
substitutes $\omega_{\mathrm{sym}}f$ into the slope alphabet.
The output involution $\omega_X$ remains. This is
\eqref{eq:full-block-identity}, proving
Theorem~\ref{thm:full-block}.
The homogeneous character formula supplies the output involution
$\omega_X$, and Cauchy
duality supplies the input involution.

The order of the argument matters. The geometric transfer already
has universal integer polynomial entries. The weight-character
comparison identifies those polynomials with the elliptic Hall
expression. Evaluating the resulting polynomial identity at the
affine-line class gives the motivic statement without using
injectivity of a realization on arbitrary Grothendieck classes.

\subsection{The motivic elliptic Hall formula}

Let $\mathcal W=((e_\ell,d_\ell;g_\ell))_{\ell=1}^s$ be a
complete geometric block word in the sense of
Definition~\ref{jpre:complete-block-word}, with initial frame
valuation $D=g_0$. We define
\[
 B_r(\mathcal W)=\binom r2+
       \sum_{\ell=1}^s\Delta_{e_\ell,d_\ell}(rg_\ell),
 \qquad
 \mathsf E_{\mathcal W}^{Q,T}
 =\mathsf E_{e_1,d_1}^{Q,T}\circ\cdots\circ
       \mathsf E_{e_s,d_s}^{Q,T}.
\]
The composite multiplies degree by $D$, and the rightmost
operator acts first. The empty composite is the identity. The word
and its exponent record the chosen
sequence of transforms. The theorem identifies the normalized
output on the smooth initial characteristic with the geometric
chain characteristic.

The terminal smooth characteristic is the Gaussian function
$\widetilde h_r[Y;Q]$ of \eqref{cto:seed}. Let us recall the algebra
homomorphism $\epsilon_a:\Sym\to\mathbb Z[a]$ defined by
$\epsilon_a(e_j)=1+a$ for every $j>0$, and its evaluation identity
\eqref{cto:exterior-via-omega},
\begin{equation}\label{eq:full-exterior-evaluator}
 \epsilon_a(f)
 =\left.(\omega_{\mathrm{sym}}f)[1-v]\right|_{v=-a}.
\end{equation}
Here $v$ is an auxiliary scalar, substituted after evaluation in
the virtual alphabet $1-v$. Both sides are polynomial in $a$, so
they can be evaluated at $a=0$.

\begin{theorem}[Motivic elliptic Hall formula]
\label{thm:motivic-elliptic-hall}\label{cor:full-weighted-flag-series}
Let $A$ be a split plane branch, put $\MS=\ms(A)$, let $r\geq1$,
and use a complete geometric block word and the notation above. The ordinary chain
characteristic and the admissible-flag polynomial are
\begin{align}
 \mathcal F_{\MS,r,D}(Q,T)
 &=Q^{B_r(\mathcal W)}\omega_{\mathrm{sym}}
     \mathsf E_{\mathcal W}^{Q,T}
       (\widetilde h_r[Y;Q^{-1}]),
       \label{eq:full-chain-EHA}\\
 \mathcal P_{\MS,r}(Q,T,a)
 &=\frac{Q^{B_r(\mathcal W)}\epsilon_a\left(
       \mathsf E_{\mathcal W}^{Q,T}
       (\widetilde h_r[Y;Q^{-1}])\right)}
       {\prod_{i=0}^{r-1}(1+aQ^i)}.
       \label{eq:full-flag-EHA}
\end{align}
The right side of \eqref{eq:full-flag-EHA} lies in
$\mathbb Z[Q,T,a]$. In the ordinary Grothendieck ring we have
\begin{align}
 \sum_{c,m}[\mathcal Z_{A,r}^{c,m}]T^ca^m
 &=\mathcal P_{\ms(A),r}(\mathbb L,T,a),
 \label{eq:full-EHA-flag-motives}\\
 \sum_c[E_A^c(O^r)]T^c
 &=\mathcal P_{\ms(A),r}(\mathbb L,T,0).
 \label{eq:full-EHA-lattice-motives}
\end{align}
In particular, every individual class $[E_A^c(O^r)]$ is the
coefficient of $T^c$ in the elliptic Hall expression at $a=0$.
All classes are classes of reductions. One first computes the
polynomial in $Q,T,a$ and then evaluates $Q=\mathbb L$. No
localization in $\mathbb L$ or in the displayed denominator is
required.
\end{theorem}

\begin{proof}
We first establish the polynomial transfer for every frame in the
chosen word. We write $\MS_\ell=\ms(A_\ell)$ and $g_0=D$.
We claim the polynomial identity
\begin{equation}\label{eq:arbitrary-word-polynomial-transfer}
 \mathcal F_{\MS_{\ell-1},r,g_{\ell-1}}(Q,T)
  =\mathsf T_{e_\ell,d_\ell,rg_\ell}(Q,T)
       \mathcal F_{\MS_\ell,r,g_\ell}(Q,T).
\end{equation}

Theorem~\ref{jtrans:chain-transfer} gives it after the evaluation
$Q=\mathbb L$, as an identity of classes in the monomial basis.
Changing the second generator after a block leaves the chain
functor unchanged, since the ring and the first parameter stay
fixed.
By Theorem~\ref{jtrans:chain-polynomiality}, both chain
characteristics are universal integral polynomials. The matrix of
$\mathsf T$ also has integral polynomial entries by its
definition. Let us apply Lemma~\ref{jpre:polynomial-classes} over the
field realizing this word, coefficientwise in $T$ and in the
monomial symmetric-function basis. It turns the geometric
identity into \eqref{eq:arbitrary-word-polynomial-transfer} as
a formal polynomial identity. Thus this identity holds even when
the chosen frame is not the normalized frame used to define the
recursion \eqref{eq:R-recursion}.

Let us now start with the smooth characteristic $\widetilde h_r[Y;Q]$ and
apply Theorem~\ref{thm:full-block} along the word, beginning with
its rightmost block. At block $\ell$ the input has degree
$rg_\ell$, so the scalar contributed by this block is
$Q^{\Delta_{e_\ell,d_\ell}(rg_\ell)}$. Adjacent involutions
cancel. By Lemma~\ref{cto:seed-involution}, the remaining input
involution acts on the smooth characteristic by
$\omega_{\mathrm{sym}}\widetilde h_r[Y;Q]
 =Q^{\binom r2}\widetilde h_r[Y;Q^{-1}]$.
Its scalar contributes the initial term $\binom r2$ in
$B_r(\mathcal W)$, and the output involution remains. This gives
\eqref{eq:full-chain-EHA}. For the empty word, the same formula
follows by applying $\omega_{\mathrm{sym}}$ once more to the
same identity. Finally, Proposition~\ref{cto:evaluator} expresses
$\mathcal P_{\MS,r}(Q,T,a)$ through
$\mathcal F_{\MS,r,D}(Q,T)[1-v]$ at $v=-a$ and shows that the
quotient is a polynomial. Substituting \eqref{eq:full-chain-EHA}
and applying \eqref{eq:full-exterior-evaluator} to
$f=\mathsf E_{\mathcal W}^{Q,T}(\widetilde h_r[Y;Q^{-1}])$ proves
\eqref{eq:full-flag-EHA}.
\end{proof}

\begin{corollary}[Independence of the complete word]
\label{cor:block-word-independence}
For every complete geometric block word $\mathcal W$ realized by
a frame of a split plane branch of multiplicity sequence $\MS$,
the normalized exterior expression
\[
 \frac{Q^{B_r(\mathcal W)}\epsilon_a\!\left(
   \mathsf E_{\mathcal W}^{Q,T}
      (\widetilde h_r[Y;Q^{-1}])\right)}
      {\prod_{i=0}^{r-1}(1+aQ^i)}
\]
is the same polynomial $\mathcal P_{\MS,r}(Q,T,a)$.
In particular it is independent of the word and of the initial
frame valuation $D$. For fixed $D$, the normalized chain output
\[
 Q^{B_r(\mathcal W)}\omega_{\mathrm{sym}}
   \mathsf E_{\mathcal W}^{Q,T}
      (\widetilde h_r[Y;Q^{-1}])
\]
is also independent of the word and equals
$\mathcal F_{\MS,r,D}(Q,T)$. The latter has symmetric-function
degree $rD$ and retains its dependence on $D$.
\end{corollary}
\begin{proof}
Theorem~\ref{thm:motivic-elliptic-hall} identifies each displayed
expression with its universal geometric polynomial. The first
polynomial depends only on $(\MS,r)$, and the second only on
$(\MS,r,D)$, including when the words are realized over different
coefficient fields.
The degree statement follows from
$\prod_\ell e_\ell=D$ in Lemma~\ref{jpre:block-completion}.
\end{proof}

Some changes of word also give identities on every input.
For example, \cite[(2.3)--(2.4)]{KO26} give
$\mathsf E_{1,1}^{Q,T}=\nabla_{Q^{-1},T}$ and the conjugation
that sends the slope alphabet $X^{d,e}$ to $X^{d+e,e}$.
Since $\nabla 1=1$, applying that conjugation to
\eqref{eq:full-eha-block} gives
\begin{equation}\label{eq:elementary-word-shear}
 \mathsf E_{1,1}^{Q,T}\circ\mathsf E_{e,d}^{Q,T}
     =\mathsf E_{e,d+e}^{Q,T}.
\end{equation}
The identity
\[
 \Delta_{1,1}(eN)+\Delta_{e,d}(N)
       =\Delta_{e,d+e}(N)
\]
then gives the corresponding identity for the motivic transfers,
$\mathsf T_{1,1,eN}\circ\mathsf T_{e,d,N}
 =\mathsf T_{e,d+e,N}$.
For annular symmetric functions, \cite[Proposition~4.20]{KTv4}
states that applying $\nabla$ replaces the last
Newton pair $(p,q)$ by $(p,q+p)$.

Geometrically the slope change replaces $w$ by $\widehat w=uw$.
The equation $w^e=\xi u^d$ becomes
$\widehat w^{\,e}=\xi u^{d+e}$.
In the ring $k[[u,uw]]$, we use the frame $(u,u+uw)$. Its
initial equal-valuation block has type $(1,1)$ and, with
$(\bza,\bzb)=(1,0)$, transforms it to $(u,w)$.
This explains the two words with $D=2$ in
Example~\ref{jpre:cusp-words}. Let us take $u=t^2$, $w=t$, so that
the direct frame is $(t^2,t^3)$ and the reframed pair is
$(t^2,t^2+t^3)$.

For an arbitrary complete word, the exponent also has the form
\begin{equation}\label{eq:word-exponent-general}
 B_r(\mathcal W)
 =r^2\delta_A+
    \left(D+\sum_{\ell=1}^s d_\ell g_\ell\right)\binom r2.
\end{equation}
Indeed the subtractive Euclidean recursion gives
$\sum_{j\in\eu(e,d)}j^2=ed$ and
$\sum_{j\in\eu(e,d)}j=e+d-1$. Both follow by replacing
$(e,d)$ with $(e,d-e)$ when $e<d$, and by symmetry otherwise,
starting at $(1,1)$. The delta-drop formula therefore yields
$\delta_A=\sum_\ell\Delta_{e_\ell,d_\ell}(g_\ell)$.
Now
\[
 \Delta_{e,d}(rg)
 =r^2\Delta_{e,d}(g)+(e+d-1)g\binom r2,
\]
and $\sum_\ell(e_\ell-1)g_\ell=D-1$ telescopes, proving
\eqref{eq:word-exponent-general}.

For the Puiseux word of Lemma~\ref{jpre:puiseux-frames}, we assume
that $m_A$ is invertible in $k$ and let
$(m_A;\beta_1,\ldots,\beta_h)$ be the Puiseux characteristic.
Here $m_A=\operatorname{mult}(A)$ and $D=m_A$.
We set $g_0=m_A$, $\beta_0=0$, and
\[
 g_i=\gcd(m_A,\beta_1,\ldots,\beta_i),\qquad
 e_i=g_{i-1}/g_i,\qquad
 d_i=(\beta_i-\beta_{i-1})/g_i.
\]
Then $g_h=1$ and $\sum_i d_i g_i=\beta_h$, so
\[
 B_r(\mathcal W_{\mathrm{Puiseux}})
 =r^2\delta_A+(m_A+\beta_h)\binom r2.
\]
For a smooth branch, $h=0$, $m_A=1$, and $\beta_h=\beta_0=0$.
The word is empty and this gives $B_r=\binom r2$.
The Puiseux multiplicity $m_A$ in this formula is not an arbitrary
first-parameter valuation. Other complete words use
\eqref{eq:word-exponent-general} or the defining block sum.

The zero-colength boundary has a direct geometric description.
If $m=\operatorname{mult}(A)$, colength zero consists of the unique
lattice $O^r$, and $\dim_k(O^r/\mathfrak m_AO^r)=rm$. Therefore
\begin{equation}\label{eq:zero-colength-normalization}
 \mathcal P_{\MS,r}(Q,0,a)
 =\prod_{i=r}^{rm-1}(1+aQ^i).
\end{equation}
This boundary description shows that the
$a=0$ specialization has constant coefficient one.

\subsection{The weighted node}

For $e=d=1,N=2$, let
$A=\{(f,g)\in\mathbb C[[u]]^2:f(0)=g(0)\}$, the node.
Its standard lattices consist of the normalization at colength zero
and a $\mathbb G_m$ family at colength one.  The latter consists of
lines in $\mathbb C^2$ projecting nontrivially onto each coordinate.
Thus the standard unflagged polynomial is
\[
 1+(Q-1)T.
\]
Its specialization at $T=1$ is $Q$, while the variable $T$
distinguishes the two colength strata.

More precisely, write $s_2=s_{(2)}$ and $s_{11}=s_{(1,1)}$.
The chain characteristic of the normalization is
$\widetilde h_2=s_2+Qs_{11}$.  On the colength-one family, the
residual endomorphism has one Jordan block and its chain
characteristic is $h_2=s_2$.  Interchanging the two branches sends
the coordinate of $\mathbb G_m$ to its inverse.  Its compactly
supported weighted monodromy character is
$Q\mathbf1-\operatorname{sgn}$, since inversion acts by $-1$ on
$H_c^1$ and by $+1$ on $H_c^2$.  Therefore
\begin{equation}\label{eq:node-joint-kernel}
 \mathcal K^{\mathrm{std}}_{1,1,2}
 =(s_2[X]+Qs_{11}[X])s_2[Y]
   +T s_2[X]\bigl(Qs_2[Y]-s_{11}[Y]\bigr).
\end{equation}

Hall pairing gives
\[
 \mathsf T_{1,1,2}(s_2)=(1+QT)s_2+Qs_{11},\qquad
 \mathsf T_{1,1,2}(s_{11})=-Ts_2.
\]
In the ordered Schur basis $(s_2,s_{11})$, its matrix is
\[
 \begin{pmatrix}1+QT&-T\\Q&0\end{pmatrix}
   =Q\,\omega_{\mathrm{sym}}\nabla_{Q^{-1},T}\omega_{\mathrm{sym}}.
\]

The negative coefficient comes from the sign representation.
Forgetting monodromy recovers the ordinary node characteristic
$\widetilde h_2+(Q-1)Th_2$, whereas keeping it recovers the whole
operator. Finally, \cite[(2.4)]{KO26} gives
$\mathsf E_{1,d}^{Q,T}=\nabla_{Q^{-1},T}^d$, so
Theorem~\ref{thm:full-block} yields the all-degree integral-slope
identity $\mathsf T_{1,d,N}=Q^{d\binom N2}
\omega_{\mathrm{sym}}\nabla_{Q^{-1},T}^d\omega_{\mathrm{sym}}$.

\section{Quot series and bounded affine Springer fibres}\label{sec:quot-springer}

An arbitrary $A$-lattice $M\subseteq O^n$ determines an
$O$-lattice $\Lambda=OM$, and $M$ generates $\Lambda$. This separates
the Quot problem into the position of $\Lambda$ inside $O^n$ and a
generating lattice inside $\Lambda$. Formal frames give local products
after reduction, and the universal $O$-lattice series supplies the
denominator in Theorem~\ref{thm:quot}. We also identify the bounded
lattice and chain functors with affine Springer loci.

\subsection{A reduced finite model for punctual Quot varieties}

The Quot coefficients are the stable reductions of finite
truncations. We establish this stabilization in the category of
reduced schemes.

Let us fix a conductor exponent $C\ge1$. For $b\ge1$ let
$Q_{A,b}^\ell(O^n)$ be the closed $A$-stability subscheme of
\[
 \Gr(nb-\ell,(O/t^bO)^n).
\]
Stability under a frame is equivalent to stability under
the completed algebra in this finite truncation. Its points over a
test algebra parametrize submodules containing $t^bO_R^n$ with finite
locally free quotient of rank $\ell$.

\begin{lemma}\label{jquot:reduced-model}
The reductions of these schemes are canonically independent of $b$
for $b\ge C+\ell$. They define a projective reduced variety
$Q_A^\ell(O^n)$ whose geometric points are all $A$-submodules of
$O^n$ of colength $\ell$.
\end{lemma}
\begin{proof}
Over a field extension, let $M$ be such a submodule and set
$\Lambda=OM$. If $j=\dim(O^n/\Lambda)$, then $0\le j\le\ell$.
The length-$j$ module $O^n/\Lambda$ is killed by $t^j$, so
$\Lambda\supseteq t^jO^n$. Moreover the conductor implies
\[
 M\supseteq t^C\Lambda\supseteq t^{C+j}O^n
 \supseteq t^{C+\ell}O^n.
\]
For $b'\ge b\ge C+\ell$, we take inverse images under the projection
$(O/t^{b'}O)^n\to(O/t^bO)^n$. This embeds the smaller-truncation
scheme as the closed locus of submodules containing
$(t^bO/t^{b'}O)^n$. The bound just proved shows that this locus has
every geometric point of the larger scheme. Their reduced closed
subschemes therefore agree, proving canonical stabilization and
projectivity.
\end{proof}

Infinitesimal families with set-theoretic support at the origin can
require larger truncations than their geometric fibres. For example, over
$R=k[\varepsilon]/(\varepsilon^2)$, the ideal $(t-\varepsilon)$ in
$R[[t]]$ has a rank-one quotient and does not contain $tR[[t]]$.
For the generating functor $E_A^c$, Lemma~\ref{jpre:E-functor}
provides a uniform conductor bound over every test algebra.

\subsection{Saturation by the normalization}

Let $H_{j,b}^n=Q_{O,b}^j(O^n)$ be the bounded $O$-lattice
scheme, and let $H_j^n=Q_O^j(O^n)$ be its stable reduction.
The universal lattice $\Lambda$ on $H_j^n$ contains $t^jO^n$.
Indeed, the map from that fixed tail to the universal quotient vanishes at
all geometric points, and hence vanishes on the reduced base.

\begin{proposition}\label{jquot:saturation-product}
For every $\ell\ge0$ we have, in the ordinary Grothendieck ring,
\begin{equation}\label{eq:quot-saturation-product}
 [Q_A^\ell(O^n)]
 =\sum_{j+c=\ell}[H_j^n]\,[E_A^c(O^n)].
\end{equation}
More precisely, the locus of saturation colength $j$ has a morphism
to $H_j^n$ that is Zariski locally a product with $E_A^{\ell-j}(O^n)$
after taking reductions.
\end{proposition}
\begin{proof}
\emph{The saturation map.}
We work modulo $t^b$ with $b\ge C+\ell$. Saturation is the image of
the finite bundle map
\[
 (O/t^bO)\otimes_k\overline{\mathcal M}
 \longrightarrow (O/t^bO)^n\otimes_k\mathcal O.
\]
Let us fix the exact image rank $nb-j$. The image is then an $O$-stable
subbundle with quotient rank $j$, so it defines a morphism to the
bounded scheme $H_{j,b}^n$. Equivalently, we record pairs $(M,\Lambda)$
with $OM=\Lambda$. The unique image subbundle recovers $\Lambda$
from $M$. This identifies the incidence scheme with the rank stratum,
and its kernels, images, and quotient sequences commute with base
change there.

To work over the reduced saturation base, we pull back this incidence
scheme along
$(H_{j,b}^n)_{\mathrm{red}}=H_j^n\hookrightarrow H_{j,b}^n$.
The immersion is defined by a nilpotent ideal. Its pullback therefore
has the same reduction as the original incidence scheme. We may
construct local products on this pullback over arbitrary test
algebras, then take reductions to recover the desired stratum.

\smallskip
\noindent\emph{Local products.}
Let us choose an open $U\subseteq H_j^n$ with a formal frame, supplied by
Lemma~\ref{rel:formal-lattice} with $z=t$. Over a test algebra $R$
with $\operatorname{Spec}R\to U$, we write it as
$h:O_R^n\xrightarrow{\sim}\Lambda$.
Since $h$ is $O_R$-linear, it commutes with the scalar action of
$A_R$. Hence
\[
 M\longmapsto h^{-1}M
\]
identifies an incidence pair over $U$ with an $A$-stable lattice
generating $O_R^n$. Its quotient has rank $\ell-j$. Conversely,
$L\in E_A^{\ell-j}(O^n)(R)$ gives $M=hL$. It obeys
$M\supseteq t^C\Lambda\supseteq t^{C+j}O_R^n\supseteq t^bO_R^n$,
so the fixed truncation is respected over every test algebra.

The exact sequence
\[
 0\longrightarrow\Lambda/M\longrightarrow O_R^n/M
 \longrightarrow O_R^n/\Lambda\longrightarrow0
\]
shows that the quotient conditions are equivalent. For an incidence
pair, the middle and right terms are locally free, hence so is the
kernel. Conversely, $M=hL$ gives locally free end terms, hence a
locally free middle term. The sequence splits locally over $R$, and
the quotient ranks add. The maps are mutually
inverse morphisms of the finite incidence functors. Taking reductions
over $U$ gives the local products
$(U\times E_A^{\ell-j})_{\mathrm{red}}$ as asserted.
A finite partition subordinate to the trivializing cover gives the
product formula for classes. Summing the finitely many possible $j$
proves \eqref{eq:quot-saturation-product}.
\end{proof}

To compute the normalization factor, project an $O$-lattice to its
last coordinate and record its intersection with $O^{n-1}$. The
remaining choice will be a section of the smaller lattice quotient.

\begin{lemma}\label{jquot:DVR}
The reduced $O$-lattice varieties satisfy
\begin{equation}\label{eq:DVR-series}
 \sum_{j\ge0}[H_j^n]T^j
 =\prod_{i=0}^{n-1}(1-\mathbb L^iT)^{-1}.
\end{equation}
Equivalently, $[H_j^n]=h_j(1,\mathbb L,\ldots,\mathbb L^{n-1})$,
where $h_j$ is the complete symmetric polynomial.
\end{lemma}
\begin{proof}
For $n=1$, the unique lattice of colength $j$ over every field
extension is $t^jO$, so $H_j^1=\operatorname{Spec}k$.
Suppose $n>1$, and let $\mathcal Q=O^n/M$ be the universal
rank-$j$ quotient on $H_j^n$. We stratify by the exact rank $b$ of
the image of $O^{n-1}\to\mathcal Q$, and take the reduction of
each stratum. We set $a=j-b$. All maps can be formed modulo $t^h$
for one fixed $h>j$.

The quotient by that image is generated by the last coordinate. It
is a rank-$a$ bundle whose geometric fibres are $O/t^aO$.
Multiplication by $t^a$ therefore vanishes on the reduced stratum.
The induced surjection from $O/t^aO$ is an isomorphism between
rank-$a$ bundles. The kernel of the map from the last copy of $O$
is therefore $t^aO$. By definition, this kernel is the last-coordinate
image of $M$. This identification now commutes
with arbitrary base change. Meanwhile
$\Lambda=M\cap O^{n-1}$ is the kernel of the map onto the
rank-$b$ image bundle. It defines the smaller bounded lattice.
Because the stratum is reduced, the resulting morphism factors
through $H_b^{n-1}$.

Let $\mathcal Q_b=O^{n-1}/\Lambda$ denote the universal rank-$b$
quotient on $H_b^{n-1}$. It is annihilated by $t^b$, since this holds
on every geometric fibre, and $H_b^{n-1}$ is reduced.
We lift $t^a$ locally to an element $(v,t^a)$ of $M$. Its first
coordinate gives a class in $\mathcal Q_b$. Two such lifts differ
by an element of $\Lambda$, so these classes glue to a section
$\bar v\in\mathcal Q_b$.

Conversely, a section $\bar v$
over a test algebra $R$ determines
\[
 M_{\bar v}
 =\{(x,t^af)\in O_R^{n-1}\oplus O_R:
                  x\bmod\Lambda=f\bar v\}.
\]
Its ambient quotient fits into an exact sequence
\[
 0\longrightarrow\mathcal Q_b\longrightarrow O_R^n/M_{\bar v}
 \longrightarrow O_R/t^aO_R\longrightarrow0.
\]
The end terms are locally free over $R$, so this quotient has
rank $a+b=j$. Since $t^b\mathcal Q_b=0$, it is killed by
$t^{a+b}$. Hence the construction respects the fixed truncation.
These inverse constructions are morphisms of the finite incidence
functors and commute with base change. The total space of
$\mathcal Q_b$ is reduced, so its morphism to the bounded lattice
scheme factors through the reduced rank stratum. We have therefore
identified that stratum with $\operatorname{Tot}(\mathcal Q_b)$.

It follows that
\[
 [H_j^n]=\sum_{a+b=j}\mathbb L^b[H_b^{n-1}].
\]
Writing $Z_n(T)=\sum_{j\ge0}[H_j^n]T^j$, this says
$Z_n(T)=(1-T)^{-1}Z_{n-1}(\mathbb LT)$.
The initial value $Z_1(T)=(1-T)^{-1}$ proves
\eqref{eq:DVR-series} by induction.
\end{proof}

\begin{proof}[Proof of Theorem~\ref{thm:quot}]
We multiply the finite coefficient identity
\eqref{eq:quot-saturation-product} by $T^\ell$ and sum over $\ell$.
Theorem~\ref{thm:main} and Lemma~\ref{jquot:DVR} give
\eqref{eq:intro-quot}. No element of the coefficient ring is inverted, since
each $1-\mathbb L^iT$ is a unit in the formal power-series ring.
\end{proof}

In particular the polynomial for the coefficient of $T^\ell$ is
\begin{equation}\label{eq:quot-coefficient}
 Z_{\MS,n,\ell}(Q)=
 \sum_{c=0}^{\min(\ell,n\delta(\MS))}
 P_{\MS,n,c}(Q)
 h_{\ell-c}(1,Q,\ldots,Q^{n-1}).
\end{equation}
Over finite fields the same formula counts rational points. The
identity between the Quot-series numerator and the extension-fibre
series has the antecedent \cite[Corollary~6.3]{HJ}. The proof above
also checks the local trivializations and reduced-model convention
over an arbitrary coefficient field.

\subsection{The affine Springer interpretation}\label{sub:affine-springer}

The affine Springer description uses one frame coordinate as the
coefficient parameter and the other as an endomorphism. Its ambient
rank is therefore the rank over $k[[u]]$, which differs from the
module rank over the normalization.

Let us fix a frame $(u,w)$ of $A$, put $D=\val u$, and set
\[
 O_u=k[[u]],\qquad K_u=k((u)),\qquad
 \mathcal V=K'^n,
 \qquad\Lambda_0=O^n.
\]
Thus $\mathcal V$ has dimension $Dn$ over $K_u$, and $\Lambda_0$
is a free $O_u$-lattice. Multiplication by $w$ defines
$\Gamma\in\operatorname{End}_{K_u}(\mathcal V)$ preserving $\Lambda_0$.
The generalized affine Springer functor for $\Gamma$ is the subfunctor
of the $\GL_{Dn}$ affine Grassmannian consisting of $O_u$-lattices
$L$ such that $\Gamma L\subseteq L$. We use this definition without
assuming that $\Gamma$ is regular or semisimple.

For the bounded loci we use the following precise family
convention. Over a $k$-algebra $R$, we set
$\Lambda_{0,R}=R[[t]]^n\simeq R[[u]]^{Dn}$.
A bounded colength-$\ell$ point is a submodule
$u^h\Lambda_{0,R}\subseteq L\subseteq\Lambda_{0,R}$,
stable under $u$ and $w$, for which $\Lambda_{0,R}/L$ is
locally free over $R$ of rank $\ell$.
Lemma~\ref{rel:formal-lattice} proves that $L$ is then
locally a free formal $R[[u]]$-module of rank $Dn$.

\begin{proposition}\label{jquot:Springer}
Let $h$ be large enough for the indicated conductor bound.
\begin{enumerate}[label=\textup{(\roman*)}]
\item The reduced locus in the affine Springer functor satisfying
\[
 u^h\Lambda_0\subseteq L\subseteq\Lambda_0,
 \qquad\dim_k(\Lambda_0/L)=\ell
\]
is $Q_A^\ell(O^n)$ when $hD\ge C+\ell$.
\item The open generating locus of colength $c$ in the bounded
affine Springer scheme, before taking reductions, is $E_A^c(O^n)$
when $hD\ge C$.
\item For a composition $\alpha=(\alpha_1,\ldots,\alpha_r)\models Dn$, consider the
$\Gamma$-stable periodic chains in the partial affine flag functor
with
\[
 u^h\Lambda_{0,R}\subseteq L^r\subseteq\cdots\subseteq L^0
 \subseteq\Lambda_{0,R},\qquad L^r=uL^0,
\]
\[
 O_RL^0=O_R^n,\qquad
 \operatorname{rank}_R(\Lambda_{0,R}/L^0)=c,\qquad
 \operatorname{rank}_R(L^{j-1}/L^j)=\alpha_j,
\]
where each indicated quotient is locally free. The displayed segment
is extended periodically by $L^{j+r}=uL^j$.
This finite family functor is $\mathcal C_A^{c,\alpha}$
when $hD\ge C+D$.
\end{enumerate}
The identifications in \textup{(ii)} and \textup{(iii)} are
identifications of the specified finite family functors, not only
of geometric points.
\end{proposition}
\begin{proof}
Modulo $u^h\Lambda_0=t^{hD}O^n$, an $O_u$-lattice is exactly a
$u$-stable subbundle with locally free quotient. Its kernel is
locally a formal $R[[u]]$-lattice by
Lemma~\ref{rel:formal-lattice}. The additional affine Springer
condition is stability under $w$. Together these are the closed
$A$-stability equations, since the completed $A$-action factors
through the finite truncation. Lemma~\ref{jquot:reduced-model}
then proves (i).

The condition $OL=O^n$ is the open surjectivity condition
$L\to O^n/tO^n$. Its conductor bound holds over arbitrary test
algebras by Lemma~\ref{jpre:E-functor}, proving (ii). For chains,
the quotient $L^0/uL^0$ is a vector bundle of rank $Dn$. We pull back
an invariant flag under $L^0\to L^0/uL^0$ to obtain the chain
segment. Quotienting its terms by $uL^0$ is the inverse. Multiplication
by powers of $u$ extends that segment periodically. The uniform tail
and endpoint constructions of Section~\ref{sub:chains} give the
required bound and locally free quotients, proving (iii) compatibly
with base change.
\end{proof}

The distinction between the ambient rank $Dn$ and the normalization
rank $n$ also determines whether the operator is regular.
Let $f_w$ be the minimal polynomial
of $w$ over $K_u$. Since $K_u(w)=K'$, it has degree $D$ and
\[
 \operatorname{char}_\Gamma(\xi )=f_w(\xi )^n,
 \qquad \operatorname{min}_\Gamma(\xi )=f_w(\xi ).
\]
Its commutant is $\operatorname{Mat}_n(K')$, of $K_u$-dimension
$Dn^2$. Thus $\Gamma$ is regular exactly when $n=1$. It is
regular semisimple exactly when $n=1$ and $K'/K_u$ is separable.
If the extension is separable, $\Gamma$ is semisimple for every $n$.
The preceding proposition remains valid when the extension is
inseparable. The Grothendieck classes considered here concern the
specified bounded loci. The unbounded ind-scheme is used only as
their ambient moduli space.

The parabolic rank-one correspondence belongs to the setting of
\cite[\S1.3, Propositions~7.2 and~7.4]{KiTr}. The direct lattice
description above records the ambient group, the bounds, and the
family conditions for the higher-rank spaces used in this paper.

\begin{example}[The cusp operator in arbitrary module rank]
\label{ex:cusp-springer}
For $A=k[[t^2,t^3]]$, we choose $u=t^2$ and $w=t^3$.
In the $k((u))$-basis $(1,t)$ of $k((t))$, multiplication by $w$ is
\[
 \Gamma_1=\begin{pmatrix}0&u^2\\ u&0\end{pmatrix},
 \qquad \Gamma=\Gamma_1^{\oplus n}\in\mathfrak{gl}_{2n}(k((u))).
\]
The minimal polynomial is $\xi ^2-u^3$, and the characteristic
polynomial is $(\xi ^2-u^3)^n$. Thus the operator is semisimple when
$\operatorname{char}k\ne2$, but is not regular for $n>1$.
In characteristic $2$ the parameter extension is inseparable and
the operator is not semisimple. These differences do not alter the
bounded lattice functor of Proposition~\ref{jquot:Springer}.

Its generating colength-$c$ locus is, for $0\le c\le n$,
\[
 E_A^c(O^n)\simeq
 \Tot\!\left(\Hom(k^n,\mathcal Q_c)\right)
 \longrightarrow\Gr(n-c,n),
 \qquad
 [E_A^c(O^n)]=\mathbb L^{nc}\gauss nc_{\mathbb L},
\]
by Proposition~\ref{jalg:cusp}. This gives an explicit bounded
affine Springer locus for the ambient group $\GL_{2n}$, with the
same class formula in the separable and inseparable cases.
\end{example}

\section{Computing the universal polynomials}\label{sec:algorithm}

The geometric transfer gives a finite algorithm for the universal
polynomials. Each block requires two kinds of coefficients. The
profile coefficients come from the incidence recursion, and the
graded Quot polynomials come from staircases and their tangent
characters. Combining them gives the transfer from the transformed
branch. We specify the inputs, the recursion, and the finite bounds
for both coefficient procedures. Section~\ref{sec:examples} then
interprets several of the resulting polynomials geometrically.

\subsection{A finite algorithm over the integers}

The input consists of a realized multiplicity sequence
$\MS$, the module rank $n$, the first frame valuation $D$, and a
composition $\alpha\models Dn$, with chain length $r=\ell(\alpha)$.
Only the finite initial segment of $\MS$ preceding its first $1$
needs to be stored. A branch equation is unnecessary. The module
rank $n$ remains fixed throughout the recursion, while the residual
dimension and the chain type change from block to block.

\begin{proposition}\label{jalg:algorithm}
The following procedure computes
$R_{\MS,n,D,\alpha}(Q,T)$ using finite enumeration and arithmetic
in $\mathbb Z[Q,T]$.
\begin{enumerate}[label=\textup{(\arabic*)},leftmargin=*]
\item If $\MS=(1,1,\ldots)$, return
$H_{\alpha,(D^n)}(Q)$, computed by the socle recursion
\eqref{jprof:semisimple-recursion} and the refinement sum
\eqref{jprof:invariant-flag-polynomial}.

\item Otherwise put $m_0=\mu_0$,
$g=\gcd(D,m_0)$, $e=D/g$, $d=m_0/g$, and $N=gn$.
Remove the prefix $g\eu(e,d)$ from $\MS$ to obtain $\MS_1$.
For every partition $\kappa\vdash N$, compute
$C_{\kappa,\gamma}(Q)$ by the coefficient-vector recursion
\eqref{jalg:coefficient-vector} below.

\item Enumerate the dimension data in
$\mathcal D_{e,d,N}(\alpha)$ and compute $c(\delta)$ and
$\daff(\delta)$ by \eqref{eq:universal-exponents}.
For every $\kappa\vdash N$, compute
$b_{\kappa,\delta}^{e,d,r}(Q)$ by the graded quotient procedure below.

\item Form $\beta_{\alpha,\kappa}^{e,d}$ and
$\Theta_{\alpha,\gamma}^{e,d}$ by
\eqref{eq:beta-polynomial} and \eqref{eq:Theta-polynomial}.
Return
\[
 \sum_{\gamma\models N}
 \Theta_{\alpha,\gamma}^{e,d}(Q,T)
 R_{\MS_1,n,g,\gamma}(Q,T),
\]
computing the smaller terms recursively.
\end{enumerate}
Taking $D=\mu_0$ and $\alpha=(\mu_0n)$ gives
$\mathcal P_{\MS,n}(Q,T)$.
\end{proposition}

\begin{proof}
First we consider termination.
Lemma~\ref{jpre:frame-normalization} determines the block and its
tail from $(\MS,D)$. Proposition~\ref{jpre:transform} strictly
decreases the number of nonsmooth entries.
The finite bound $Ned+e$ makes the dimension-data enumeration finite.
The profile recursion strictly decreases the nonnegative weight
$\mathfrak w(a,b)=\sum_i(2a_i-b_i)$ from the proof of
Theorem~\ref{thm:relative-phi}. The graded quotient
procedure is finite by the bound established below.

For correctness, the smooth initial values are those of
Theorem~\ref{jprof:invariant-flag-motive}, and the transfer identity
\eqref{eq:chain-transfer} identifies each recursive return with the
required universal polynomial.
\end{proof}

The dimension data in step (3) can be enumerated using a fixed
finite array. We set $H=Ned+e$, choose entries
$0\le\delta_i^j\le N$ for $0\le i<H$ and $0\le j\le r$,
and extend them by $0$ for $i<0$ and by $N$ for $i\ge H$.
We retain the arrays satisfying the inequalities in
\eqref{eq:universal-dimension-data}, the endpoint identities through
$i=H+e-1$, and the chain-rank sums through $i=H-1$.
All further conditions are automatic. Both sums
in \eqref{eq:universal-exponents} may then be taken over $0\le i<H$,
using the prescribed tail for their inner terms.

\subsection{The profile and invariant-flag coefficients}
\label{jalg:profile-coefficients}

The coefficient-one recursion can be evaluated with formal
invariant-flag symbols in place of classes. This produces a
coefficient vector that can subsequently be applied to any residual
endomorphism.

For $N\ge1$, let $F_N$ be the free $\mathbb Z[Q]$-module with basis
$\mathbf e_\gamma$ indexed by compositions $\gamma\models N$.
For sequences $a,b$ of length $s\ge1$, we define
$\mathbf C_N(a,b)\in F_N$ as follows. It is zero unless
\eqref{jprof:admissibility} holds. If $a=b$, we set
\[
 \mathbf C_N(a,a)=\mathbf e_{\gamma(a)},\qquad
 \gamma(a)=\operatorname{pos}
 (N-a_1,a_1-a_2,\ldots,a_{s-1}-a_s,a_s),
\]
where $\operatorname{pos}$ deletes zero entries. Otherwise we set
$a_{s+1}=b_{s+1}=0$, $b_0=N$, and use
\begin{equation}\label{jalg:coefficient-vector}
\begin{aligned}
 \mathbf C_N(a,b)={}&
 \sum_{b_{i+1}\le j_i\le b_i}
 \left(\prod_{i=1}^s
 \gauss{b_{i-1}-2b_i+j_i}{a_i-2b_i+j_i}_Q\right)
 \mathbf C_N(b,j)\\
 &-\sum_{\substack{b_i\le k_i\le a_i\\\mathbf k\ne b}}
 \left(\prod_{i=1}^s
 \gauss{k_i-a_{i+1}}{b_i-a_{i+1}}_Q\right)
 \mathbf C_N(a,\mathbf k).
\end{aligned}
\end{equation}
Here $j=(j_i)$ and $\mathbf k=(k_i)$ are integer sequences. Every coordinate
inequality in the sums is imposed for $1\le i\le s$.
This sequence length is independent of the input chain length $r$.
An inadmissible Gaussian coefficient is zero. We omit these summands.

Every remaining recursive call has smaller weight
\[
 \mathfrak w(a,b)=\sum_i(2a_i-b_i).
\]
Indeed the second sum increases at least one $b_i$ while holding
$a$ fixed. In the first sum, a nonzero Gaussian coefficient
forces $2b_i-j_i\le a_i$, so
$\mathfrak w(b,j)\le\sum_i a_i
<\mathfrak w(a,b)$.
The weight therefore gives a finite evaluation order. Working in
the free module selects a definite coefficient vector even when the
invariant-flag classes satisfy relations.

To extract the coefficients for a profile $\kappa$, we use its
conjugate partition, whose parts are the successive Krylov rank
increments. Let $\lambda=\kappa'$, let $s=\ell(\lambda)$,
and put $p_j=\sum_{h=1}^j\lambda_h$ for $0\le j\le s$.
We initialize the length-$s$ recursion with
\begin{equation}\label{jalg:profile-initialization}
 a_i=p_{s-i+1},\qquad b_1=N,\qquad
 b_i=2a_i-a_{i-1}\quad(2\le i\le s).
\end{equation}
The coefficient of $\mathbf e_\gamma$ in $\mathbf C_N(a,b)$ is
$C_{\kappa,\gamma}(Q)$.

\begin{example}[The cyclic-line coefficient vector]
\label{jalg:cyclic-line-vector}
For $N=3$ and $\kappa=(3)$, the initial pair is
$a=(3,2,1)$, $b=(3,1,0)$, and the recursion gives
\[
\begin{aligned}
 \mathbf C_3(a,b)={}&(1+Q+Q^2)\mathbf e_{(3)}
 -(1+Q)\mathbf e_{(1,2)}\\
 &-\mathbf e_{(2,1)}+\mathbf e_{(1,1,1)}.
\end{aligned}
\]

The coefficients have a direct geometric interpretation. Let
$\Omega $ act on a rank-three bundle
$V/B$ and suppress $(V,\Omega )$ from the flag notation. We stratify the
noncyclic lines by their exact Krylov ranks. They are either invariant
or have a two-dimensional invariant Krylov span. The latter locus
is a projective-line bundle over the invariant
planes, with the invariant-line flags removed. Its relative class is
$(1+\mathbb L_B)[\Fl_{(1,2)}]-[\Fl_{(1,1,1)}]$.
Subtracting the two noncyclic loci from the line Grassmannian gives
the displayed vector.

For a single nilpotent Jordan block of size
$3$, all reduced invariant-flag varieties are points, so the
profile polynomial is $Q^2$. Its cyclic lines are uniquely
$\langle e_3+a e_2+b e_1\rangle$, where
$\Omega e_3=e_2$, $\Omega e_2=e_1$, and $\Omega e_1=0$.
\end{example}

The smooth-branch initial value is obtained from the invariant-flag
recursion. We enumerate all
compositions $\underline r$ refining $\alpha$, equivalently those
whose proper partial sums contain the proper partial sums of $\alpha$,
and use \eqref{jprof:invariant-flag-polynomial}.
For each $a_{\nu,\underline r}$ in that formula, the socle recursion
\eqref{jprof:semisimple-recursion} has initial values
$a_{\varnothing,()}=1$ and zero for incompatible dimensions.
When both indices are nonempty, enumerate integers
\[
 0\le h_j\le k_j-k_{j+1}\quad(0\le j<L),\qquad
 \sum_{j=0}^{L-1}h_j=r_s,
 \qquad d_j=\sum_{a=j}^{L-1}h_a,
\]
with $L=\nu_1$, $k_j=\nu'_{j+1}$, and $k_L=d_L=0$.
These are exactly the sequences in $\mathcal D_\nu(r_s)$.
Each recursive call removes the positive last part $r_s$ and
replaces $\nu$ by the smaller partition \eqref{jprof:quotient-type}.
Thus the base-case routine terminates by decreasing $|\nu|$.

\subsection{The graded Quot coefficient}
\label{jalg:graded-coefficient}

The graded quotient procedure in step (3) has three stages. We pad the
chain to a length coprime to $e$, form the folded Hilbert function,
and enumerate the staircases with that Hilbert function. Their
positive tangent dimensions give the powers of $Q$.

We set $m=\ell(\kappa)$. If $\delta_0^0\ne m$, we return zero.
Otherwise we pad the chain to the smallest $r'\ge r$ coprime to $e$.
Explicitly, including the endpoint needed below, we set
\[
 (\delta')_i^j=
 \begin{cases}
 \delta_i^j&0\le j<r,\\
 \delta_{i-e}^0&r\le j\le r'.
 \end{cases}
\]
This is the padding of \eqref{jstr:padding-data}. We use the polynomial
ring with weights and generator degrees
\[
 e'=e,\qquad d'=r'd,\qquad
 \beta_l=r'(e+d-\kappa_l ed)\quad(1\le l\le m).
\]

For the unique expression $h=r'i'+e(j-1)$, $1\le j\le r'$, we set
\begin{equation}\label{jalg:hilbert}
 \widetilde n_h=
 \begin{cases}
 (\delta')^j_{e-i'}-\displaystyle\sum_l\min(\kappa_l,r_{-i'})
       &-Ned<i'\le e,\\
 0&\text{otherwise},
 \end{cases}
 \qquad
 r_a=\#\{(p,q)\in\mathbb Z_{\ge0}^2:pe+qd=a\}.
\end{equation}

Negative entries give zero.
Otherwise we enumerate the staircases $\sY$ with this Hilbert function
and return
\[
 b_{\kappa,\delta}^{e,d,r}(Q)=
 \sum_{\sY}Q^{n^+(\sY)}.
\]

The exponent is computed from the Laurent character in
Section~\ref{sub:LBsetting}, with the weights and shifts just specified.
For a nonzero Hilbert function, an explicit admissible auxiliary weight is
\[
 \varrho_l=l,\qquad \rho_2=m,\qquad
 \rho_1=m(B_0+1),\qquad
 B_0d'>i_{\max}-\min_l\beta_l,
\]
where $i_{\max}=\max\{h:\widetilde n_h>0\}$ and $B_0$ is any
nonnegative integer satisfying the last inequality.
Theorem~\ref{lem:B} proves that these weights separate the required
monomials and that the extracted exponent is nonnegative.

To make the enumeration bound explicit, let
$L=\sum_h\widetilde n_h$. Every staircase of cardinality $L>0$ lies in
\[
 \{(l,a,b):1\le l\le m,\ 0\le a,b<L\}.
\]
Indeed a monomial $x^ay^b\epsilon_l$ in a staircase forces all
$a+1$ divisors $x^q\epsilon_l$ and all $b+1$ divisors
$y^q\epsilon_l$ to lie in it. This gives a finite search through
order ideals in $m$ finite rectangles, followed by the Hilbert-function
test. When $L=0$, there is one empty staircase and the quotient
scheme is a point. Formula~\eqref{jalg:hilbert} is exactly the
folding formula \eqref{jstr:folded-hilbert}. It is not an additional
geometric assumption.

These bounds establish finiteness without asserting polynomial
running time.
Repeated chain states and profile states can be stored and reused,
and a desired range of colengths can be computed by truncating in
$T$ throughout.

\section{Geometric examples}\label{sec:examples}

The examples relate the universal polynomials to the geometry of
their moduli spaces. We begin with the first and last colengths,
which admit uniform descriptions in every rank. We treat  the cusp, the
rank-one family $k[[t^2,t^{2s+1}]]$, and the branch $k[[t^3,t^4]]$
and show how the full generating polynomials arise from explicit
coordinates. These examples also distinguish an affine reduced
locus from its possibly nonreduced moduli scheme. The final two
examples explain the signs in the profile identity and the role of
exact-rank conditions in families.

\subsection{The first and last colengths}
\label{ex:extreme-coefficients}

Two coefficients of the generating polynomial admit direct geometric
descriptions for every split plane branch. The coefficient of $T$
depends only on the multiplicity, whereas the last nonzero coefficient
depends only on the delta invariant. The first calculation concerns
reduced varieties. The second identifies the entire scheme, including
its functor on nonreduced test algebras.

\begin{proposition}[Colength one]\label{ex:colength-one}
Let $m=\mult(A)$ and $n\ge1$. There are isomorphisms of reduced
$k$-schemes
\[
 Q_A^1(O^n)\simeq\mathbb P^{mn-1}_k,
 \qquad
 (E_A^1(O^n))_{\mathrm{red}}
 \simeq\mathbb P^{mn-1}_k\setminus\mathbb P^{n-1}_k,
\]
where the removed projective space is linear. Consequently
\begin{equation}\label{ex:first-coefficient}
 P_{\ms(A),n,1}(Q)=\sum_{j=n}^{mn-1}Q^j.
\end{equation}
For $m=1$ the complement is empty and the sum is zero.
\end{proposition}

\begin{proof}
We first identify the reduced Quot variety by showing that the
maximal ideal acts trivially on its universal line quotient. The
generating condition will then remove a linear projective subspace.
We write $\mathfrak m_A$ for the maximal ideal. An element of valuation
$m$ generates $t^mO$ as an $O$-ideal, so
\[
 \mathfrak m_AO=t^mO,
 \qquad
 V_m:=O^n/\mathfrak m_AO^n=(O/t^mO)^n.
\]
We use the convention that $\mathbb P(V_m)$ parametrizes line
quotients of $V_m$.

Let us choose a finite truncation defining the reduced Quot variety of
Section~\ref{sec:quot-springer}. Its universal quotient is a line
bundle. Every element of $\mathfrak m_A$ acts nilpotently on the
truncated ambient module, hence acts on this line bundle by a
nilpotent local function. That function vanishes on a reduced base.
Thus the universal quotient on $Q_A^1(O^n)$ factors through $V_m$.
Conversely every line quotient of $V_m$ has $A$-stable kernel, since
$\mathfrak m_A$ acts trivially. These constructions are inverse on
the universal families and give
$Q_A^1(O^n)\simeq\mathbb P(V_m)$.

It remains to identify the generating condition. Let
$q:O_R^n\twoheadrightarrow Q$ be a line quotient factoring through
$V_m\otimes_kR$, and let $L=\ker q$. There is an exact sequence
\[
 L\longrightarrow O_R^n/tO_R^n
 \longrightarrow Q/q(tO_R^n)\longrightarrow0.
\]
Hence $O_RL=O_R^n$ if and only if $q(tO_R^n)=Q$.
On $\mathbb P(V_m)$ this is the open condition that the restriction
to $tV_m$ be surjective. Its complement parametrizes the line
quotients factoring through $V_m/tV_m=k^n$, and is therefore the
linear subspace $\mathbb P(k^n)\simeq\mathbb P^{n-1}$.
This proves the stated reduced-scheme description. The projective
space formula gives
\[
 [E_A^1(O^n)]
 =\sum_{j=0}^{mn-1}\mathbb L^j
  -\sum_{j=0}^{n-1}\mathbb L^j
 =\sum_{j=n}^{mn-1}\mathbb L^j.
\]
Since this description holds over every field, the uniqueness of
the universal polynomial established in Section~\ref{sec:transfer}
gives \eqref{ex:first-coefficient}.
\end{proof}

The reduction in Proposition~\ref{ex:colength-one} is essential.
On a nonreduced test algebra the action of $\mathfrak m_A$ on a
line quotient can be nonzero and nilpotent. At maximal colength,
generation forces the lattice to be free over $A$. A unique basis
normal form then gives affine coordinates on the entire scheme.

\begin{proposition}[Maximal colength]\label{ex:max-colength}
We set $\delta=\dim_k(O/A)$. For every $n\ge1$ there is an isomorphism
of $k$-schemes
\begin{equation}\label{ex:maximal-affine-space}
 E_A^{n\delta}(O^n)\simeq\mathbb A_k^{n^2\delta}.
\end{equation}
It identifies the full lattice functors over arbitrary $k$-algebras.
In particular
\begin{equation}\label{ex:last-coefficient}
 P_{\ms(A),n,n\delta}(Q)=Q^{n^2\delta},
 \qquad
 \deg_T\mathcal P_{\ms(A),n}(Q,T)=n\delta.
\end{equation}
\end{proposition}

\begin{proof}
The proof has three parts. We show that every lattice is a translate
of $A_R^n$, put its translating matrix in a unique normal form
supported on the semigroup gaps, and verify that these coordinates
define inverse morphisms over arbitrary test algebras.

\emph{Every maximal-colength lattice is free over $A_R$.}
Let us choose $C\ge1$ with $t^CO\subseteq A$, and let $R$ be a
$k$-algebra. A generating lattice $L$ admits, locally on
$\operatorname{Spec}R$, vectors whose reductions modulo $t$ are
the standard basis. Their column matrix $h$ satisfies $h(0)=I_n$
and belongs to $\GL_n(O_R)$. Stability gives $hA_R^n\subseteq L$.
The quotient $O_R^n/hA_R^n$ is locally free of rank $n\delta$, since
multiplication by $h^{-1}$ identifies it with
$(O/A)^n\otimes_kR$. If $L$ has colength $n\delta$, the natural
surjection
\[
 O_R^n/hA_R^n\longrightarrow O_R^n/L
\]
is a surjection between locally free modules of equal rank, hence
an isomorphism. Therefore $L=hA_R^n$.

\emph{A normal form for the choice of basis.}
Let
\[
 \Gamma_A=\{\val(a):0\ne a\in A\},
 \qquad
 G_A=\mathbb N\setminus\Gamma_A.
\]
The conductor bound implies $G_A\subseteq\{1,\ldots,C-1\}$.
Let us choose a valuation-adapted basis of $\bar A=A/t^CO$,
\[
 \bar a_0=1,
 \qquad
 \bar a_s=t^s+\sum_{s<i<C}a_{s,i}t^i
 \quad(s\in\Gamma_A,\ 0<s<C).
\]
Such a basis is obtained by elimination along the $t$-adic
filtration. Its leading terms also show that the gap monomials
$t^g$, $g\in G_A$, form a basis of $O/A$. In particular $|G_A|=\delta$.

We work modulo $t^C$. Starting with the normalized matrix $h$, visit
the positive values $s\in\Gamma_A\cap[0,C)$ in increasing order. If
$M_s$ is its current coefficient of $t^s$, multiply on the right by
\[
 I_n-\bar a_sM_s\in\GL_n(\bar A\otimes_kR).
\]
This matrix is invertible because $\bar a_s$ is nilpotent.
Since $h(0)=I_n$, the multiplication makes the coefficient of
$t^s$ zero and changes no coefficient of lower degree. It preserves
the $\bar A\otimes_kR$-submodule generated by the columns.
At the end the matrix has the form
\begin{equation}\label{ex:gap-matrix}
 H=I_n+\sum_{g\in G_A}t^gM_g,
 \qquad M_g\in\operatorname{Mat}_n(R).
\end{equation}
Both $hA_R^n$ and $HA_R^n$ contain $t^CO_R^n$, so equality of
their images modulo $t^C$ gives $L=HA_R^n$.

The form \eqref{ex:gap-matrix} is unique over every $R$.
Indeed, if two such matrices $H,H'$ generate the same lattice,
then $B=H^{-1}H'\in\GL_n(A_R)$ and $B(0)=I_n$. If the image
of $B-I_n$ modulo $t^C$ is nonzero, its least nonzero coefficient
has degree $s\in\Gamma_A\cap(0,C)$. This follows from the displayed
valuation-adapted basis after tensoring with $R$. It requires no
reducedness assumption on $R$. The least nonzero coefficient of
$H(B-I_n)$ is the same matrix in degree $s$, because $H(0)=I_n$.
But $H(B-I_n)=H'-H$, whose nonzero coefficients have degrees in
$G_A$. This is impossible. Thus $H'=H$ modulo $t^C$, and hence
$H'=H$, since both matrices in \eqref{ex:gap-matrix} have degree
less than $C$.

\emph{The scheme isomorphism.}
An arbitrary collection of $\delta$ matrices $M_g$ defines
$H\in\GL_n(O_R)$ by \eqref{ex:gap-matrix}. The lattice
$HA_R^n$ is $A_R$-stable, generating, and has locally free
quotient of rank $n\delta$. Modulo $t^C$ its subbundle is the
image of the fixed subbundle $(\bar A\otimes_kR)^n$ under
the invertible matrix $H$. This defines a morphism
\[
 \mathbb A_k^{n^2\delta}\longrightarrow E_A^{n\delta}(O^n).
\]

For its inverse, we choose the normalized columns of the universal
lattice locally on the parameter scheme. They can be chosen as
regular sections because the universal subbundle modulo $t^C$ maps
surjectively to the constant rank-$n$ bundle, and that surjection
splits locally. Every operation in the finite elimination above
is polynomial in their coefficients. It therefore produces regular
functions $M_g$ on each such open set. Uniqueness of the normal form
over arbitrary test algebras makes these functions agree on overlaps
and commute with base change. They define the inverse morphism,
proving \eqref{ex:maximal-affine-space}.

The class identity gives the first formula in
\eqref{ex:last-coefficient} by the universal-polynomial
identification of Section~\ref{sub:polynomial-identification}.
This coefficient is nonzero, and the colength bound of
Lemma~\ref{jpre:E-functor} gives the upper bound $n\delta$ for
the degree in $T$, proving the second formula. The scheme-isomorphism
proof is independent of the transfer and supplies the leading-coefficient
input to Theorem~\ref{thm:main}.
\end{proof}

For instance, the cusp has $G_A=\{1\}$. Its maximal-colength
lattices are $(I_n+tM)A_R^n$, with $M\in\operatorname{Mat}_n(R)$,
which recovers the last term $Q^{n^2}T^n$ of the cusp polynomial.
For $A=k[[t^2,t^5]]$ we have $G_A=\{1,3\}$, and the corresponding
normal form is $I_n+tM_1+t^3M_3$. These coordinates describe the
whole maximal-colength scheme. Their existence does not imply
that the loci of smaller colength are reduced.

\subsection{Smooth branches and the cusp}

For the smooth branch, generation forces $L=O^n$. Hence
\[
 \mathcal P_{(1,1,\ldots),n}(Q,T)=1,\qquad
 \sum_{\ell\ge0}[Q_O^\ell(O^n)]T^\ell
 =\prod_{i=0}^{n-1}(1-\mathbb L^iT)^{-1}.
\]

For the cusp, the conductor quotient has only two layers. A
generating lattice is determined by a subspace in the second layer
and a graph over the first, so its entire moduli scheme is a vector
bundle over a Grassmannian.

\begin{proposition}\label{jalg:cusp}
Let $A=k[[t^2,t^3]]=k+t^2O$. For $0\le c\le n$, there is an
isomorphism of schemes
\[
 E_A^c(O^n)\simeq
 \Tot\!\left(\Hom(k^n,\mathcal Q_c)\right)
 \longrightarrow \Gr(n-c,n),
\]
where $\mathcal Q_c$ is the universal rank-$c$ quotient.
Consequently
\[
 P_{(2,1,\ldots),n,c}(Q)=Q^{nc}\gauss nc_Q
 \quad(0\le c\le n),
\]
and the polynomial is zero otherwise.
\end{proposition}
\begin{proof}
Every generating lattice contains $t^2O_R^n$. We work in the fixed
decomposition
\[
 O_R^n/t^2O_R^n=R^n\oplus tR^n.
\]
Generation says that projection of $\overline L$ onto $R^n$
is surjective. Its kernel is a subbundle
$W\subseteq tR^n$ of rank $n-c$, since the quotient $tR^n/W$
is the locally free ambient quotient of rank $c$.

Modulo $W$, the subbundle $\overline L/W$ is the graph of a
unique map $R^n\to tR^n/W$. Conversely every such pair
$(W,f)$ gives a generating lattice by inverse image.
All positive-valuation elements of $A$ vanish in this truncation,
so no further stability equations occur. The construction is natural
over every test algebra and is exactly the indicated vector-bundle
functor. Its rank is $nc$, proving the class formula.
\end{proof}

For example, the first two ranks give
\[
 \mathcal P_{(2,1,\ldots),1}(Q,T)=1+QT,
\]
\[
 \mathcal P_{(2,1,\ldots),2}(Q,T)
   =1+(Q^2+Q^3)T+Q^4T^2.
\]
The corresponding full Quot series follow by dividing by
$1-T$ and $(1-T)(1-\mathbb LT)$, respectively, in the formal
power-series ring. In rank two the colength-one Quot variety
has class $1+\mathbb L+\mathbb L^2+\mathbb L^3$.
This is the projective space $\mathbb P^3$ from
Proposition~\ref{ex:colength-one}. A length-one quotient over a field
factors through $O^2/\mathfrak m_AO^2=k^4$.
The resulting stability equations vanish on the reduced Quot
variety, giving this identification of reduced schemes.

\subsection{A rank-one family and its infinitesimal structure}
\label{ex:double-branch-family}

The branches
\[
 A_s=k[[t^2,t^{2s+1}]]
     =k[[t^2]]+t^{2s}O,\qquad s\ge1,
\]
give a family in which every reduced generating locus is an affine
space, while the moduli scheme can carry a nontrivial nilpotent
thickening. We first describe the reduced loci in every colength,
then determine the full scheme in colength one.
Their conductor is \(t^{2s}O\), their delta invariant is \(s\), and
their multiplicity sequence is
\(\MS^{(s)}=(\underbrace{2,\ldots,2}_{s\text{ times}},1,1,\ldots)\).
Indeed, the missing monomials are \(t,t^3,\ldots,t^{2s-1}\), and a
quadratic transform replaces \(A_s\) by \(A_{s-1}\), where \(A_0=O\).

\begin{proposition}\label{ex:double-branch}
For every field \(k\) and every \(0\le c\le s\), we have
\[
 \bigl(E_{A_s}^c(O)\bigr)_{\mathrm{red}}\simeq\mathbb A_k^c.
\]
For \(c>s\) the scheme is empty. More precisely, when \(1\le c\le s\)
the natural closed immersion
\[
 E_{A_c}^c(O)\longrightarrow E_{A_s}^c(O)
\]
identifies its source with the reduction of its target, and
\(E_{A_c}^c(O)\simeq\mathbb A_k^c\) as a scheme.
The corresponding universal reduced lattice is
\begin{equation}\label{ex:double-branch-normal-form}
 L(h)=\bigl(1+t h(t^2)\bigr)R[[t^2]]+t^{2c}R[[t]],
 \qquad
 h(z)=h_0+h_1z+\cdots+h_{c-1}z^{c-1},
\end{equation}
over a test algebra \(R\).
Consequently
\[
 \mathcal P_{\MS^{(s)},1}(Q,T)=\sum_{c=0}^s Q^cT^c.
\]
\end{proposition}

\begin{proof}
\emph{Classification of the underlying points.}
We set \(z=t^2\) and \(B=k[[z]]\), so that \(O=B\oplus tB\).
Let \(L\) be a generating \(A_s\)-lattice. It contains a unit
\(f\), and \(M=f^{-1}L\) is an \(A_s\)-module containing \(1\).
In particular \(B\subseteq M\). Subtracting the even part of any
element of \(M\) shows that
\[
 M=B\oplus tI
\]
for an ideal \(I\subseteq B\). Finite colength gives \(I=z^cB\)
for some \(c\ge0\), with
\[
 \dim_k(O/L)=\dim_k(O/M)=\dim_k(B/I)=c.
\]
Since \(A_s\subseteq M\), we have \(z^sB\subseteq I\), hence \(c\le s\).
Thus \(M=A_c\) and \(L=fA_c\). In particular every such lattice
contains \(t^{2c}O\), because multiplication by the unit \(f\)
preserves this ideal. The argument applies over every extension
field of \(k\).

\emph{The maximal-colength scheme for \(A_c\).}
The gap set of \(A_c\) is \(\{1,3,\ldots,2c-1\}\), and its delta
invariant is \(c\). Proposition~\ref{ex:max-colength}, applied in
rank one to \(A_c\), therefore identifies \(E_{A_c}^c(O)\) with
\(\mathbb A_k^c\) over every test algebra. Its gap-matrix normal form is
\[
 H=1+\sum_{i=0}^{c-1}h_it^{2i+1}=1+t h(t^2).
\]
Since \(A_c=k[[t^2]]+t^{2c}O\) and \(H\) is a unit, the universal
lattice is
\[
 HA_{c,R}=H R[[t^2]]+t^{2c}R[[t]],
\]
which is exactly \eqref{ex:double-branch-normal-form}. Thus the
scheme statement and the displayed coordinates follow from the same
normal-form theorem.

\emph{Passage to the reduction for \(A_s\).}
For \(c\le s\), we impose \(t^{2c}O\subseteq L\) on \(E_{A_s}^c(O)\).
This is a closed condition on its finite conductor model. An
\(A_s\)-stable lattice satisfying it is automatically \(A_c\)-stable, since
it is stable under \(t^2\), and multiplication by \(t^{2c+1}\) has
image in the prescribed tail. Thus the resulting closed subscheme
is exactly \(E_{A_c}^c(O)\). The field classification shows that
this closed subscheme has the same underlying points as
\(E_{A_s}^c(O)\). Since it is an affine space and hence reduced,
it is the reduction of the latter scheme.
For \(c=0\) the quotient is zero and \(L=O\). For \(c>s\) there
are no field-valued points, so the finite-type scheme is empty.
The class formula follows.
\end{proof}

In rank one, the normalization-saturation formula therefore becomes
\begin{equation}\label{ex:double-branch-quot}
 \sum_{\ell\ge0}[Q_{A_s}^{\ell}(O)]T^\ell
   =\frac{1+\mathbb LT+\cdots+\mathbb L^sT^s}{1-T},
 \qquad
 [Q_{A_s}^{\ell}(O)]
   =\sum_{c=0}^{\min(s,\ell)}\mathbb L^c.
\end{equation}
For example, \(A_2=k[[t^2,t^5]]\) has generating polynomial
\(1+QT+Q^2T^2\). Its Quot coefficients are \(1\), \(1+\mathbb L\),
and \(1+\mathbb L+\mathbb L^2\) for every \(\ell\ge2\).
For \(A_3=k[[t^2,t^7]]\), the generating polynomial is
\(1+QT+Q^2T^2+Q^3T^3\), and the Quot coefficients stabilize at
\(1+\mathbb L+\mathbb L^2+\mathbb L^3\) for \(\ell\ge3\).
These are identities of classes. The formulas alone do not identify
the Quot varieties with projective spaces.

Although every reduced generating locus in this example is an affine
space, the original moduli scheme need not be reduced. This is already
visible in colength one.

\begin{proposition}\label{ex:nonreduced-line}
For every \(s\ge1\) there is an isomorphism of schemes
\[
 E_{A_s}^{1}(O)
   \simeq \operatorname{Spec} k[a,b]/(b^s)
   =\mathbb A_k^1\times\operatorname{Spec}k[b]/(b^s).
\]
For its universal quotient \(q:O\to O/L\), the section \(q(t)\)
is a canonical basis of the quotient line. In this basis,
\begin{equation}\label{ex:nonreduced-line-quotient}
 q(t^{2j})=ab^j,\qquad q(t^{2j+1})=b^j
 \quad(0\le j<s),
\end{equation}
and \(q\) vanishes on \(t^{2s}O\).
\end{proposition}

\begin{proof}
Let \(R\) be any \(k\)-algebra and let \(Q=R[[t]]/L\) be the
locally free rank-one quotient of a generating \(A_s\)-lattice.
The conductor gives \(t^{2s}R[[t]]\subseteq L\). Multiplication by
\(t^2\) therefore acts on \(Q\) by a scalar \(b\in R\) with \(b^s=0\).
Here the scalar is intrinsic. For a rank-one projective module,
the canonical map \(R\to\operatorname{End}_R(Q)\) is an isomorphism.
The sections \(q(1)\) and \(q(t)\) generate \(Q\), since all other
monomials in the conductor quotient are their scalar multiples
under powers of \(b\).

The generating condition supplies \(l\in L\) with constant
coefficient \(1\). Modulo the conductor, its image in \(Q\) has the
form
\[
 0=q(l)=U(b)q(1)+V(b)q(t),\qquad U(0)=1.
\]
Nilpotence of \(b\) makes \(U(b)\) a unit. Hence \(q(1)\) is an
\(R\)-multiple of \(q(t)\), and \(q(t)\) generates \(Q\).
It is therefore a basis. There is a unique \(a\in R\) for which
\(q(1)=a\,q(t)\), and multiplication by \(t^2\) gives
\eqref{ex:nonreduced-line-quotient}.

Conversely, given \(a,b\in R\) with \(b^s=0\), the displayed formulas
define a surjection
\[
 q:R[[t]]/t^{2s}R[[t]]\longrightarrow R.
\]
They satisfy \(q(t^2v)=bq(v)\). Multiplication by \(t^{2s+1}\)
acts trivially. Its inverse-image kernel is therefore \(A_s\)-stable.
It is generating because \(1-at\) lies in the kernel and is a unit
in \(R[[t]]\). The quotient is free of rank one, and its canonical
basis is \(q(t)=1\). The two constructions are inverse and natural
in \(R\), proving the assertion for the full moduli functor.
\end{proof}

For \(s\ge2\), taking \(R=k[\varepsilon]/(\varepsilon^2)\),
\(a=0\), and \(b=\varepsilon\) gives an infinitesimal family with
\(q(t)=1\) and \(q(t^3)=\varepsilon\). It does not factor through
the reduced locus \(b=0\), even though its only geometric fibre
lies there. Thus the class
\([E_{A_s}^{1}(O)]=\mathbb L\) retains no information about this
nilpotent direction. This example explains concretely why the
class theorem is formulated using reductions, while the geometric
constructions in its proof are checked on arbitrary test algebras.

\subsection{A complete calculation for the branch $k[[t^3,t^4]]$}
\label{ex:three-four}

For $A=k[[t^3,t^4]]\subseteq O=k[[t]]$ in module rank $1$, the
valuation sets reduce the classification to five Grassmann cells.
We determine the stability equations on each cell over arbitrary
test algebras, and then pass to the reduced colength strata.
The value semigroup is $\langle3,4\rangle$, its gaps are $1,2,5$,
and its conductor and delta invariant are $6$ and $3$. Every generating
$A$-lattice contains $t^6O$, so the problem takes place in the
six-dimensional space $O/t^6O$ with basis $1,t,\ldots,t^5$.
We shall obtain
\begin{equation}\label{ex:three-four-polynomial}
 \mathcal P_{\ms(A),1}(Q,T)
 =1+(Q+Q^2)T+Q^2T^2+Q^3T^3.
\end{equation}

Over a field extension, we write $\Delta(L)$ for the set of valuations
of the nonzero elements of $L$. Generation gives $0\in\Delta(L)$,
and stability gives
$\Delta(L)+\langle3,4\rangle\subseteq\Delta(L)$.
Consequently $\Delta(L)$ contains $0,3,4$ and every integer at least
$6$. If it contains either $1$ or $2$, it also contains $5$.
Thus the missing-exponent set
$G(L)=\mathbb N\smallsetminus\Delta(L)$ is one of the five sets
in the table below. Its cardinality is the colength of $L$.

The table gives row-reduced echelon bases modulo $t^6O$. The
stability calculation below shows that the listed parameters are
free over every test $k$-algebra. Thus each exact cell intersection,
with its full equation scheme structure, is the displayed affine
space.
\[
\renewcommand{\arraystretch}{1.35}
\begin{array}{c|c|l|c}
 G(L) & c & \text{basis of }L/t^6O & \text{cell} \\ \hline
 \varnothing &0&1,t,t^2,t^3,t^4,t^5&\mathbb A^0\\
 \{1\}&1&1+at,\ t^2,t^3,t^4,t^5&\mathbb A^1\\
 \{2\}&1&1+at^2,\ t+bt^2,\ t^3,t^4,t^5&\mathbb A^2\\
 \{1,2\}&2&1+at+bt^2,\ t^3,t^4,t^5&\mathbb A^2\\
 \{1,2,5\}&3&
 \begin{gathered}
 1+at+bt^2+ht^5,\\[-2pt]
 t^3+(b-a^2)t^5,\quad t^4+at^5
 \end{gathered}&\mathbb A^3
\end{array}
\]

In the first four rows, multiplication of every displayed basis
vector by $t^3$ or $t^4$ is already in its span modulo $t^6$. Hence there are no
equations on the parameters. For the final row, start with the
unconstrained echelon basis
\[
 f_0=1+at+bt^2+ht^5,\qquad
 f_3=t^3+\eta_3t^5,\qquad f_4=t^4+\eta_4t^5.
\]
Modulo $t^6$ we have
\[
 t^4f_0-f_4=(a-\eta_4)t^5,\qquad
 t^3f_0-f_3-af_4=(b-\eta_3-a\eta_4)t^5.
\]
Since $t^5$ is a non-pivot monomial, stability is equivalent to
$\eta_4=a$ and $\eta_3=b-a^2$. All products of $f_3,f_4$ by $t^3,t^4$
vanish modulo $t^6$. Eliminating $\eta_3,\eta_4$ therefore leaves the three
free coordinates $a,b,h$. This proves the last row over arbitrary
coefficient algebras, in every characteristic.

The valuation argument exhausts the geometric points of each
colength stratum, and the exact Grassmann-cell intersections are
reduced by the displayed equations.
For colength $2$ or $3$ there is only one possible pivot set. Its
open pivot condition contains the whole stratum, and its closed
rank conditions vanish on the reduced universal family. Thus the
reduction factors through that single cell, giving
\[
 (E_A^2(O))_{\mathrm{red}}\simeq\mathbb A^2,
 \qquad
 (E_A^3(O))_{\mathrm{red}}\simeq\mathbb A^3,
\]
and decomposes $(E_A^1(O))_{\mathrm{red}}$ into an $\mathbb A^1$
and an $\mathbb A^2$. These are assertions about the reductions of
the complete colength strata. The cell computations themselves
were made with their full equation scheme structures.
Adding their classes proves \eqref{ex:three-four-polynomial}.

There is also a short geometric description of the colength-one
stratum. On its reduction the nilpotent operators $t^3,t^4$ act by
zero on the universal rank-one quotient. Thus its kernel contains
$t^3O$, and it is a hyperplane in $O/t^3O$. The generating condition
excludes the single hyperplane $tO/t^3O$. Consequently
\[
 (E_A^1(O))_{\mathrm{red}}
 \simeq\mathbb P^2\smallsetminus\{[1:0:0]\},
 \qquad [E_A^1(O)]=\mathbb L+\mathbb L^2,
\]
in agreement with the two cells in the table. Finally,
Theorem~\ref{thm:quot} gives the full normalization-module series
\[
 \sum_{\ell\ge0}[Q_A^\ell(O)]T^\ell
 =\frac{1+(\mathbb L+\mathbb L^2)T+
                 \mathbb L^2T^2+\mathbb L^3T^3}{1-T}.
\]

\subsection{A signed profile class}\label{jalg:signed-profile}

The signs in the relative profile identity reflect the geometry of
intermediate generating-subspace loci. We derive a rank-four
identity and then exhibit a torus factor responsible for its
negative coefficient.
Let $B$ be a finite-type $k$-scheme, let $V$ be a rank-four
vector bundle on $B$, and let $\Omega\in\End(V)$. We set
$I_a=\InvGr_a(V,\Omega)$. Then
\begin{equation}\label{jalg:rank-four}
 [\mathcal G_{(2,2)}(V,\Omega)\to B]
 =(\mathbb L_B^4+\mathbb L_B^2)[B]
 -(\mathbb L_B^2+\mathbb L_B)[I_1\to B]
 +\mathbb L_B[I_2\to B].
\end{equation}
For a direct derivation, we set
$P=\Phi_\Omega((4,2),(4,1))$. The two incidence identities are
\[
 [\mathcal G_{(2,2)}]+[P]+[I_2]=\gauss42_{\mathbb L_B}[B],
\]
\[
 [P]+(1+\mathbb L_B)[I_2]
 =\bigl(\gauss41_{\mathbb L_B}[B]-[I_1]\bigr)
 +(1+\mathbb L_B+\mathbb L_B^2)[I_1].
\]
We eliminate $[P]$ and use
$\gauss42_Q-\gauss41_Q=Q^4+Q^2$.

For nilpotent type $(3,1)$, the invariant line and invariant
two-plane varieties both have class $1+\mathbb L$.
For the latter, we choose
$\Omega e_1=e_2$, $\Omega e_2=e_3$, $\Omega e_3=\Omega f=0$.
There is the point $\ker\Omega$ and the affine family
$\langle e_3,e_2+bf\rangle$, $b\in k$. These describe the
reductions of the two rank loci for the restricted operator.
The rank-one description is recovered regularly from the
corresponding Grassmann graph chart, so it is an isomorphism
of reduced varieties.
Formula~\eqref{jalg:rank-four} therefore gives
\[
 [\mathcal G_{(2,2)}(J_{(3,1)})]=\mathbb L^4-\mathbb L^3.
\]

We can see the scheme directly. A generating two-plane is uniquely
\[
 W=\langle e_1+a e_2+b e_3,\ f+c e_2+d e_3\rangle.
\]
Its first Krylov enlargement is all of $V$ exactly when $c$ is a
unit. Thus the exact-profile locus is
$\mathbb A^3\times\mathbb G_m$ over every field.

Over a finite field it cannot have a finite disjoint decomposition
into locally closed affine spaces defined over that field.
Indeed, counting over all constant-field extensions
would express $Q^4-Q^3$ as a polynomial with nonnegative coefficients.
This is an intermediate profile variety, not a counterexample to
positivity for the final polynomials $P_{\MS,n,c}$.

\subsection{Why exact ranks are needed in families}\label{jalg:exact-ranks}

A family can have the prescribed profile in every geometric fibre
without factoring through the corresponding exact-rank stratum.
The following example isolates the infinitesimal obstruction. Over
$R=k[\varepsilon]/(\varepsilon^2)$, let
$V=Re_1\oplus Re_2\oplus Re_3\oplus Rf$, and put
\[
 \Omega e_3=e_2,\quad\Omega e_2=e_1,\quad
 \Omega e_1=\Omega f=0,\qquad
 W=Re_3+R(f+\varepsilon e_2).
\]

Its geometric fibre has Krylov ranks $2,3,4$, hence profile
partition $\kappa=(3,1)$ with $\kappa'=(2,1,1)$, but
\[
 W+\Omega W=Re_3+Rf+Re_2+\varepsilon Re_1
\]
is not a subbundle. A rank-three minor is a unit, but the
four-by-four determinant is $\pm\varepsilon$. The latter must
vanish on the exact-rank-three Krylov stratum, so this family does
not factor through it. Requiring the minors to vanish in the base
ring, rather than only on its geometric points, is what excludes
this infinitesimal rank jump in the relative constructions.


\begin{thebibliography}{99}

\bibitem{AR}
D. Aggarwal and S. Ram,
\emph{Splitting subspaces of linear operators over finite fields},
Finite Fields Appl. \textbf{78} (2022), 101982.
\href{https://doi.org/10.1016/j.ffa.2021.101982}
{doi:10.1016/j.ffa.2021.101982}.
Preprint: \url{https://arxiv.org/abs/2012.08411v4}.


\bibitem{BGLX}
F. Bergeron, A. Garsia, E. Leven, and G. Xin,
\emph{Compositional $(km,kn)$--Shuffle Conjectures},
arXiv:1404.4616v2 (7 July 2014).
\url{https://arxiv.org/abs/1404.4616v2}.

\bibitem{BHMPS}
J. Blasiak, M. Haiman, J. Morse, A. Pun, and G.~H. Seelinger,
\emph{A shuffle theorem for paths under any line},
Forum Math. Pi \textbf{11} (2023), e5, 1--38.
\href{https://doi.org/10.1017/fmp.2023.4}{doi:10.1017/fmp.2023.4}.
Preprint: arXiv:2102.07931v4 (2021).
\url{https://arxiv.org/abs/2102.07931v4}.


\bibitem{BAHM26}
P. Boixeda Alvarez, T. Hameister, and X. Ma,
\emph{Affine Springer fibers, Cherednik algebra modules and Hilbert schemes:
torus link case}, arXiv:2611.14190v1 (10 November 2026).
\url{https://arxiv.org/abs/2611.14190v1}.

\bibitem{BSY05}
J.-P. Brasselet, J. Sch\"urmann, and S. Yokura,
\emph{Hirzebruch classes and motivic Chern classes for singular spaces},
arXiv:math/0503492v2 (2005).
\url{https://arxiv.org/abs/math/0503492v2}.


\bibitem{CM}
E. Carlsson and A. Mellit,
\emph{A proof of the shuffle conjecture},
J. Amer. Math. Soc. \textbf{31} (2018), no.~3, 661--697.
Preprint: \url{https://arxiv.org/abs/1508.06239}.

\bibitem{CT}
E. Chen and D. Tseng,
\emph{The splitting subspace conjecture},
Finite Fields Appl. \textbf{24} (2013), 15--28.
\href{https://doi.org/10.1016/j.ffa.2013.05.006}
{doi:10.1016/j.ffa.2013.05.006}.
Numbered references use the preprint
\url{https://arxiv.org/abs/1208.0851v2}.

\bibitem{ChMot}
I. Cherednik,
\emph{Riemann Hypothesis for DAHA superpolynomials and plane curve
singularities},
Commun. Number Theory Phys. \textbf{12} (2018), no.~3, 409--490.
Numbered references use the preprint
\url{https://arxiv.org/abs/1709.07589v7}.

\bibitem{CPFlags}
I. Cherednik and I. Philipp,
\emph{DAHA and plane curve singularities},
Algebr. Geom. Topol. \textbf{18} (2018), no.~1, 333--385.
\href{https://doi.org/10.2140/agt.2018.18.333}
{doi:10.2140/agt.2018.18.333}.
Numbered references use the preprint
\url{https://arxiv.org/abs/1605.00978v4}.

\bibitem{CPRank}
I. Cherednik and I. Philipp,
\emph{Modules over plane curve singularities in any ranks and DAHA},
J. Algebra \textbf{520} (2019), 186--236.
\href{https://doi.org/10.1016/j.jalgebra.2018.11.006}
{doi:10.1016/j.jalgebra.2018.11.006}.
Numbered references use the preprint
\url{https://arxiv.org/abs/1711.07605v2}.

\bibitem{DMP}
F. De Mari, C. Procesi, and M.~A. Shayman,
\emph{Hessenberg varieties},
Trans. Amer. Math. Soc. \textbf{332} (1992), no.~2, 529--534.
\href{https://doi.org/10.1090/S0002-9947-1992-1043857-6}
{doi:10.1090/S0002-9947-1992-1043857-6}.

\bibitem{FLS}
A. Frommer, K. Lund, and D.~B. Szyld,
\emph{Block Krylov subspace methods for functions of matrices},
Electron. Trans. Numer. Anal. \textbf{47} (2017), 100--126.
\href{https://doi.org/10.1553/etna_vol47s100}
{doi:10.1553/etna\_vol47s100}.

\bibitem{GKM}
M. Goresky, R. Kottwitz, and R. MacPherson,
\emph{Purity of equivalued affine Springer fibers},
Represent. Theory \textbf{10} (2006), 130--146.
Numbered references use the authors' preprint
\url{https://www.math.ias.edu/~goresky/pdf/Springer.pdf}.

\bibitem{GM}
E. Gorsky and M. Mazin,
\emph{Compactified Jacobians and $q,t$-Catalan numbers, I},
J. Combin. Theory Ser. A \textbf{120} (2013), no.~1, 49--63.
Preprint: \url{https://arxiv.org/abs/1105.1151}.

\bibitem{GMO}
E. Gorsky, M. Mazin, and A. Oblomkov,
\emph{Generic curves and non-coprime Catalans},
arXiv:2210.12569v2 (20 June 2024).
\url{https://arxiv.org/abs/2210.12569v2}.

\bibitem{HMZ}
J. Haglund, J. Morse, and M. Zabrocki,
\emph{A compositional shuffle conjecture specifying touch points of
the Dyck path},
Canad. J. Math. \textbf{64} (2012), no.~4, 822--844.
Preprint: \url{https://arxiv.org/abs/1008.0828}.

\bibitem{Horiguchi}
T. Horiguchi,
\emph{Regular nilpotent partial Hessenberg varieties},
Doc. Math. (2025), published online first.
\href{https://doi.org/10.4171/DM/1038}{doi:10.4171/DM/1038}.
\url{https://ems.press/journals/dm/articles/14299130}.

\bibitem{HJ}
Y. Huang and R. Jiang,
\emph{Motivic Coh and Quot zeta functions of singular curves},
arXiv:2312.12528v3 (2025).
\url{https://arxiv.org/abs/2312.12528v3}.

\bibitem{HJO}
Y. Huang, R. Jiang, and A. Oblomkov,
\emph{Quot scheme of points on torus knot singularities},
arXiv:2608.16086v1 (2026).
\url{https://arxiv.org/abs/2608.16086v1}.

\bibitem{KO26}
D. Kim and J. Oh,
\emph{The elliptic Hall algebra and the combinatorics of affine Springer fibers},
arXiv:2611.14177v2 (11 November 2026).
\url{https://arxiv.org/abs/2611.14177v2}.

\bibitem{KiTr}
O. Kivinen and M.-T.~Q. Trinh,
\emph{The Hilb-vs-Quot conjecture},
J. Reine Angew. Math. \textbf{828} (2025), 83--126.
\href{https://doi.org/10.1515/crelle-2025-0058}
{doi:10.1515/crelle-2025-0058}.
Preprint: \url{https://arxiv.org/abs/2310.19633v3}.

\bibitem{KTv4}
O. Kivinen and C.-C. Tsai,
\emph{Shalika germs for tamely ramified elements in $\mathrm{GL}_n$},
arXiv:2209.02509v4 (2026).
\url{https://arxiv.org/abs/2209.02509v4}.

\bibitem{Mel}
A. Mellit,
\emph{Toric braids and $(m,n)$-parking functions},
Duke Math. J. \textbf{170} (2021), no.~18, 4123--4169.
Preprint: \url{https://arxiv.org/abs/1604.07456}.

\bibitem{Ob}
A. Oblomkov,
\emph{Cabling and equisingularity for lattice counts on plane curve singularities},
arXiv:2611.39280v1 (2026).
\url{https://arxiv.org/abs/2611.39280v1}.

\bibitem{ObProfiles}
A. Oblomkov,
\emph{Profile components, Hall--Littlewood functions, and rational parking functions for plane branches},
companion paper (2026).

\bibitem{PR}
A. Prasad and S. Ram,
\emph{Set partitions, tableaux, and subspace profiles under regular
diagonal matrices},
European J. Combin. \textbf{124} (2025), 104060.
\href{https://doi.org/10.1016/j.ejc.2024.104060}
{doi:10.1016/j.ejc.2024.104060}.
Numbered references use the preprint
\url{https://arxiv.org/abs/2112.00479v4}.

\bibitem{Ram}
S. Ram,
\emph{Subspace profiles over finite fields and $q$-Whittaker expansions
of symmetric functions},
Forum Math. Sigma \textbf{14} (2026), e48, 1--24.
\href{https://doi.org/10.1017/fms.2026.10193}
{doi:10.1017/fms.2026.10193}.

\bibitem{Saito89}
M. Saito,
\emph{Introduction to mixed Hodge modules},
Ast\'erisque \textbf{179--180} (1989), 145--162.
\url{https://www.numdam.org/item/AST_1989__179-180__145_0/}.

\bibitem{Tsai15}
C.-C. Tsai,
\emph{Inductive structure of Shalika germs and affine Springer fibers},
arXiv:1512.00445v1 (2015).
\url{https://arxiv.org/abs/1512.00445v1}.

\end{thebibliography}
\end{document}